\documentclass[11pt]{article}

\usepackage{amsmath,amsthm,amsfonts,amssymb}
\usepackage{mathtools}
\usepackage{needspace} %
\newcommand\x{\times}
\makeatletter
\renewenvironment{proof}[1][\proofname] {\par\pushQED{\qed}\normalfont\topsep6\p@\@plus6\p@\relax\trivlist\item[\hskip\labelsep\bfseries#1\@addpunct{.}]\ignorespaces}{\popQED\endtrivlist\@endpefalse}
\makeatother
\DeclareFontFamily{OMX}{MnSymbolE}{}
\DeclareSymbolFont{MnLargeSymbols}{OMX}{MnSymbolE}{m}{n}
\SetSymbolFont{MnLargeSymbols}{bold}{OMX}{MnSymbolE}{b}{n}
\DeclareFontShape{OMX}{MnSymbolE}{m}{n}{
    <-6>  MnSymbolE5
   <6-7>  MnSymbolE6
   <7-8>  MnSymbolE7
   <8-9>  MnSymbolE8
   <9-10> MnSymbolE9
  <10-12> MnSymbolE10
  <12->   MnSymbolE12
}{}
\DeclareFontShape{OMX}{MnSymbolE}{b}{n}{
    <-6>  MnSymbolE-Bold5
   <6-7>  MnSymbolE-Bold6
   <7-8>  MnSymbolE-Bold7
   <8-9>  MnSymbolE-Bold8
   <9-10> MnSymbolE-Bold9
  <10-12> MnSymbolE-Bold10
  <12->   MnSymbolE-Bold12
}{}

\DeclareMathDelimiter{\llangle}{\mathopen}%
                     {MnLargeSymbols}{'164}{MnLargeSymbols}{'164}
\DeclareMathDelimiter{\rrangle}{\mathclose}%
                     {MnLargeSymbols}{'171}{MnLargeSymbols}{'171}
\makeatother

\makeatletter
\@ifundefined{acks}{%
  \newenvironment{acks}[1][Acknowledgments]{\section*{#1}}{\par}%
}{}
\makeatother

\newcommand{\R}{{\mathbb{R}}}

\newcommand{\id}{\mathrm{id}}

\usepackage[dvipsnames]{xcolor}

\makeatletter
\newcommand*{\rom}[1]{\expandafter\@slowromancap\romannumeral #1@}
\makeatother

\newcommand{\cB}{{\mathcal{B}}}
\newcommand{\cC}{{\mathcal{C}}}

\newcommand{\cG}{{\mathcal{G}}}
\newcommand{\cH}{{\mathcal{H}}}
\newcommand{\cI}{{\mathcal{I}}}

\newcommand{\cL}{{\mathcal{L}}}

\newcommand{\cP}{{\mathcal{P}}}
\newcommand{\cQ}{{\mathcal{Q}}}

\newcommand{\cS}{{\mathcal{S}}}

\newcommand{\cU}{{\mathcal{U}}}
\newcommand{\cV}{{\mathcal{V}}}

\newcommand{\cX}{{\mathcal{X}}}
\newcommand{\cY}{{\mathcal{Y}}}

\usepackage{xparse}

\DeclareFontFamily{U}{txmia}{}
\DeclareFontShape{U}{txmia}{m}{it}{<-> txmia }{}
\DeclareFontShape{U}{txmia}{b}{it}{<-> txbmia }{}
\DeclareSymbolFont{txletters}{U}{txmia}{m}{it}
\SetSymbolFont{txletters}{bold}{U}{txmia}{b}{it}

\ExplSyntaxOn
\NewDocumentCommand{\varmathbb}{m}
 {
  \tl_map_inline:nn { #1 }
   { \use:c { varbb##1 } }
 }
\tl_map_inline:nn { ABCDEFGHIJKLMNOPQRSTUVWXYZ }
 {
  \exp_args:Nc \DeclareMathSymbol{varbb#1}{\mathord}{txletters}{\int_eval:n { `#1+64 }}
 }
\ExplSyntaxOff

\newcommand{\hT}{{\mathbb{T}}}

\newcommand{\vone}{{\mathbf{1}}}

\newcommand{\bA}{{\mathbf{A}}}

\newcommand{\bG}{{\mathbf{G}}}
\newcommand{\bH}{{\mathbf{H}}}
\newcommand{\bI}{{\mathbf{I}}}

\newcommand{\TV}{{\mathrm{TV}}} %
\newcommand{\KL}{{\mathrm{KL}}} %

\DeclareMathOperator*{\argmin}{argmin}

\definecolor{lightgrey}{gray}{0.8}
\definecolor{medgrey}{gray}{0.6}
\definecolor{darkgrey}{gray}{0.4}

\DeclarePairedDelimiter{\norm}{\lVert}{\rVert}

\DeclarePairedDelimiter{\abs}{\lvert}{\rvert}

\newcommand{\matnorm}[1]{{\left\vert\kern-0.2ex\left\vert\kern-0.2ex\left\vert #1 
    \right\vert\kern-0.2ex\right\vert\kern-0.2ex\right\vert}}

\makeatletter
\newlength{\doublefracgap}
\DeclareRobustCommand{\doublefrac}[2]{%
  \mathinner{\mathpalette\doublefrac@{{#1}{#2}}}%
}
\newcommand{\doublefrac@}[2]{\doublefrac@@#1#2}
\newcommand{\doublefrac@@}[3]{%
  \ooalign{%
    \raisebox{\doublefracgap}{$\m@th#1\frac{#2}{\phantom{#3}}$}\cr
    \raisebox{-\doublefracgap}{$\m@th#1\frac{\phantom{#2}}{#3}$}\cr
  }%
}

\makeatother

\newcommand{\Romannumeral}[1]{\uppercase\expandafter{\romannumeral #1\relax}}

\DeclareMathOperator*{\E}{{\mathbb{E}}}
\newcommand{\vol}{{\mathrm{vol}}}

\newcommand{\lesssimneq}{%
  \mathrel{\vcenter{\offinterlineskip
  \halign{\hfil##\hfil\cr
    $\lesssim$\cr
    \noalign{\kern-0.8ex}
    \kern-1.1ex$\scriptscriptstyle\not$\cr}}}}

\usepackage{comment}
\usepackage[authoryear]{natbib}

\usepackage{booktabs}
\usepackage{array}
\usepackage{graphicx}
\usepackage{placeins}
\usepackage{geometry}
\usepackage{algorithm2e}
\usepackage[normalem]{ulem}
\usepackage{tikz}
\usetikzlibrary{arrows.meta,calc,decorations.pathreplacing}
\usepackage{empheq}
\usepackage{thmtools}
\usepackage{thm-restate}

\usepackage{hyperref}
\usepackage[capitalize]{cleveref}

\definecolor{mPrimary}{RGB}{15,76,129}
\definecolor{CUDorange}{RGB}{230,159,0}
\definecolor{blue}{RGB}{0,114,178}
\definecolor{verm}{RGB}{213,94,0}
\definecolor{green}{RGB}{0,158,115}

\hypersetup{
    colorlinks=true,
    linkcolor=blue,
    citecolor=blue,
    urlcolor=blue,
    bookmarksnumbered=true,
    pdfborder={0 0 0}
}

\newcommand{\tsmooth}{{\beta_T}}
\newcommand{\xsmooth}{{\beta_X}}

\newcommand{\Pobs}[1]{\mathbb P_{#1}}
\newcommand{\Psnap}[1]{\mathbb P_{#1}^{\mathrm{snap}}}
\newcommand{\Ptraj}[1]{\mathbb P_{#1}^{\mathrm{traj}}}
\newcommand{\Esnap}[1]{{\mathbb{E}_{#1}^{\mathrm{snap}}}}
\newcommand{\Etraj}[1]{{\mathbb{E}_{#1}^{\mathrm{traj}}}}

\declaretheorem[style=plain,numberwithin=section,name=Theorem]{theorem}
\declaretheorem[style=plain,sibling=theorem]{lemma}
\declaretheorem[style=plain,sibling=theorem]{corollary}

\declaretheorem[style=definition,sibling=theorem]{remark}
\declaretheorem[style=definition,sibling=theorem]{fact}
\declaretheorem[style=definition,sibling=theorem]{definition}
\declaretheorem[style=plain,sibling=theorem]{proposition}



\title{Minimax Estimation of Velocity Fields from Snapshots and Trajectories}
\author{
  Soheun Yi\thanks{Department of Statistics and Data Science, Carnegie Mellon University.
  Email: \texttt{soheuny@andrew.cmu.edu}.}
  \and
  Sivaraman Balakrishnan\thanks{Department of Statistics and Data Science and Machine Learning Department, Carnegie Mellon University.
  Email: \texttt{siva@stat.cmu.edu}.}
  \and
  Gonzalo Mena\thanks{Department of Statistics and Data Science, Carnegie Mellon University.
  Email: \texttt{gmena@andrew.cmu.edu}.}
}
\date{}

\begin{document}

\maketitle
\begin{abstract}
Many data sources, including measurements of single-cell transcriptomes and repeated cross-sectional surveys, provide snapshots of an evolving population: these reveal how the population is distributed at each observation time but not how individual particles move between observation times.
The full curve of marginal distributions determines a canonical velocity field, the tangent velocity field, which minimizes kinetic energy among all compatible fields.
We study how accurately this field can be estimated from finitely many empirical snapshots.
We establish the minimax estimation rate in the snapshot experiment, where \(N\) independent samples are observed at each of \(M\) regularly spaced times, and construct a quadratic estimator that attains it.
This estimator also connects velocity estimation with optimal transport map estimation: a semi-dual optimal transport estimator evaluated along a temporally smoothed empirical curve converges to it as the time separation vanishes.
To quantify the effect of not tracing particles, we derive the minimax rate for the trajectory experiment, in which we observe \(N\) particles at all \(M\) times along trajectories generated by the tangent velocity field.
Neither experiment uniformly dominates the other across all allocations \((M,N)\), but under a common recorded-position budget \(M N\asymp B\), the optimal allocation yields a strictly faster rate for trajectory data.
Finally, we implement the quadratic estimator using a cosine basis for the potential, select tuning parameters by two-stage cross-validation, and illustrate its feasibility in numerical experiments.
\end{abstract}



\setcounter{tocdepth}{3}
\tableofcontents
\clearpage

\section{Introduction}
\label{s:intro}

For dynamical systems, which often appear across various disciplines including biology, economics, and ecology, it is commonly infeasible to observe individual trajectories, and only snapshots of populations at different times are available.
Examples include destructive measurements of cellular transcriptomes \citep{MacoskoEtAl2015,SchiebingerEtAl2019}, household surveys that form a series of independent cross-sections \citep{Deaton1985}, and weather-radar density maps of migrating birds \citep{VanDorenHorton2018}.
While these observations specify marginal distributions at each observation time point, they do not determine how individual particles move between sampling time points.

A natural model for such data describes the movement of the particles by a deterministic velocity field:
\begin{equation*}
  \dot X_t=u_t(X_t),
  \qquad
  X_0\sim P_0.
\end{equation*}
We write \(P_t(dx)=p_t(x)\,dx\) for the law of \(X_t\).
With the no-flux boundary condition, the induced density curve satisfies the continuity equation
\begin{equation*}
  \partial_t p_t+\nabla\cdot(p_tu_t)=0 \text{ in } \cX,
  \qquad
  (p_tu_t)\cdot\nu=0 \text{ on } \partial\cX.
\end{equation*}
Here \(\cX\) is the spatial domain and \(\nu\) is the outward unit normal on \(\partial\cX\).

However, this equation does not identify the full velocity field: if \(z_t\) satisfies \(\nabla\cdot(p_tz_t)=0\) and \((p_tz_t)\cdot\nu=0\), then \(u_t\) and \(u_t+z_t\) generate the same density curve.
This ambiguity already appears in a simple example on \(\R^2\).
Let \(Z_1\), \(Z_2\) be independent standard Gaussian variables, and set \(X_t=(Z_1\cos t-Z_2\sin t,\,Z_1\sin t+Z_2\cos t)\).
These particles follow the rotational velocity field \(u_t(x)=(-x_2,x_1)\), which moves each particle at unit angular speed along the circle through its current position.
The law of \(X_t\) stays standard Gaussian at every time \(t\) given its rotational symmetry.
The resulting marginal curve coincides with the one the zero velocity field generates.
Therefore, we cannot determine the direction or speed of the rotation solely from snapshots of particles.

A standard way to resolve this ambiguity is to consider a canonical velocity field that is identified from the marginal curve, namely the \emph{tangent velocity field} of \(t\mapsto P_t\):
\begin{equation}
  v_t
  \coloneqq
  \operatorname*{argmin}_{u\in L^2(P_t;\R^d)}
  \left\{
    \int_{\cX}\|u(x)\|_2^2p_t(x)\,dx
    \,\middle|\,
    -\nabla\cdot(p_tu)=\partial_t p_t,\;
    (p_tu)\cdot\nu=0
  \right\}.
  \label{eq:tangent-velocity}
\end{equation}
The objective is the mean squared particle speed, which is twice the kinetic energy of the population at unit particle mass.
For an absolutely continuous curve in quadratic Wasserstein space, this minimizer exists and is unique in \(L^2(P_t;\R^d)\) for almost every \(t\) \citep[Theorem~8.3.1 and Proposition~8.4.5]{AmbrosioGigliSavare2008}.
Under mild conditions on \(p_t\), the tangent velocity field is a gradient, \(v_t=\nabla\varphi_t\); see \Cref{ss:compatibility-and-tangent-velocity}.

Under the gradient model, estimating \(v_t\) pools snapshots across the experiment to show where particles move at a given time and provides the basis for reconstructing their trajectories.
Accordingly, the tangent velocity field is the target of existing methods for velocity estimation from temporal marginals, including one-dimensional Wasserstein gradients \citep{ChenMuller2021}, Action Matching \citep{NeklyudovEtAl2023}, and discretization of the weak continuity equation \citep{BlickhanEtAl2025}.
Its statistical analysis, however, remains incomplete: to our knowledge, the minimax rate for estimating the tangent velocity field from finitely many empirical snapshots has not been established in general dimension.
We establish the minimax rate and construct an estimator that attains it.

One way to estimate \(v_t = \nabla \varphi_t\) is a plug-in approach: estimate the density \(p_t\) and its time derivative \(\partial_t p_t\), then solve for the potential \(\varphi_t\) in the elliptic equation
\begin{equation*}
  -\nabla\cdot(p_t\nabla\varphi_t)=\partial_t p_t,
\end{equation*}
with these estimates in place of \(p_t\) and \(\partial_t p_t\).

Estimation error rates for this approach therefore rest on those for density estimation, whose minimax analyses generally require spatial smoothness of the density \citep{Tsybakov2009,Efromovich2007,LiNeykovBalakrishnan2022}.
However, our estimand, the tangent velocity field, can be smooth and estimable even when the density is not.
For example, a stationary model \(p_t=p_0\) with a discontinuous \(p_0\) has tangent velocity field \(v_t\equiv0\), which is smooth of every order, although \(p_0\) falls outside the smooth density classes covered by these analyses. 
Our parameter class in \Cref{ss:parameter_classes} includes such models, and our estimator, which bypasses density estimation, attains the minimax rate for velocity estimation without requiring any positive-order spatial smoothness of \(p_t\).

Optimal transport suggests a second route through the Brenier map between nearby marginals.
For almost every \(t\), the optimal-plan tangent theorem of \citet[Proposition~8.4.6]{AmbrosioGigliSavare2008}, together with uniqueness of the Brenier map from the absolutely continuous source \(P_t\), recovers the tangent velocity field from the infinitesimal behavior of the Brenier maps between nearby marginals:
\begin{equation}
  \frac{T_{P_t,P_{t+\delta}}-\id}{\delta}
  \longrightarrow
  v_t
  \qquad
  \text{in }L^2(P_t)
  \quad\text{as }\delta\to0.
  \label{eq:intro-tangent-velocity-brenier-map-limit}
\end{equation}
Here \(\id\) is the identity map, and \(T_{P_t,P_{t+\delta}}\) is the Brenier map from \(P_t\) to \(P_{t+\delta}\): the quadratic-cost optimal transport map which pushes \(P_t\) forward to \(P_{t+\delta}\) with the smallest mean squared displacement.
This suggests estimating a finite-displacement optimal transport map and rescaling its displacement by \(\delta\).
If the map is analyzed through a generic stability bound for optimal transport maps \citep{ManoleEtAl2024,BalakrishnanManole2026}, the map error is controlled by the 2-Wasserstein distance between the estimated and true marginals.
The rescaling by \(\delta\) is the weak point of this construction: it multiplies this error's contribution to the squared velocity error by \(\delta^{-2}\), so taking \(\delta\) small reduces the bias of the tangent approximation but amplifies the map estimation error.
Our semi-dual estimator in \Cref{ss:connection_to_ot} estimates the same map, but the limit \eqref{eq:intro-tangent-velocity-brenier-map-limit} carries over to the estimator level: as \(\delta\to0\), the semi-dual estimator converges to the quadratic estimator constructed below, which does not involve \(\delta\), and therefore avoids this amplification.

We introduce the quadratic estimator, which minimizes a quadratic criterion built from marginal moments and thereby avoids both difficulties described above.

For an integrable function \(f\), we write \(P_t[f]\coloneqq\int_{\cX}f\,dP_t\).
We measure estimation error by the \(P\)-weighted integrated squared error
\begin{equation*}
  \cL_P(\widehat v,v)
  \coloneqq
  \int_0^1 P_t[\|\widehat v_t-v_t\|_2^2]\,dt.
\end{equation*}
For each time \(t\), define the population quadratic criterion
\begin{equation}
  \cQ_t(\psi)
  \coloneqq
  \frac12P_t[\|\nabla\psi\|_2^2]
  -
  \partial_tP_t[\psi].
  \label{eq:intro-quadratic-criterion}
\end{equation}
A simple integration by parts using the no-flux boundary condition \((p_t\nabla\varphi_t)\cdot\nu=0\) gives
\begin{equation*}
  \cQ_t(\psi)-\cQ_t(\varphi_t)
  =
  \frac12P_t[\|\nabla\psi-\nabla\varphi_t\|_2^2],
\end{equation*}
so the integral of this excess over time equals \(\frac12\cL_P(\nabla\psi,v)\).
To construct the estimator, we adopt the Galerkin principle \citep{Cea1964,Gockenbach2006understanding,BrennerScott2008}, approximating the minimizer of this objective in a finite-dimensional function space of potentials, which we call a potential sieve.
The resulting estimator is a sieve estimator of least-squares type \citep{Grenander1981,vandeGeer2000,Chen2007}.

To quantify the statistical value of tracking particles, we consider a trajectory experiment in which particle identities are tracked over time, with the same tangent-velocity target and loss.
Both experiments record \(M N\) positions but differ in their dependence across time: the snapshot experiment takes \(N\) fresh independent draws from the corresponding marginal at each of \(M\) regularly spaced times, whereas the trajectory experiment observes the same \(N\) particles at all \(M\) times along trajectories generated by the tangent velocity field.

The parameter classes are defined in \Cref{ss:parameter_classes}.
For spatial and temporal smoothness indices $\xsmooth$ and $\tsmooth$, let
\(\cP_{\xsmooth,\tsmooth}^{\mathrm{snap}}\),
\(\cP_{\xsmooth,\tsmooth}^{\mathrm{traj}}\), and
\(\cP_{\xsmooth,\tsmooth}^{\mathrm{comp}}\)
denote the snapshot, trajectory, and comparison parameter classes of pairs \((p_0,v)\), respectively, where \(p_0\) is the initial density and \(v\) is the velocity field.
The index \(\xsmooth\) controls the spatial smoothness of \(v\) in all three classes.
The snapshot parameter class uses \(\tsmooth\) to control the temporal regularity of the density derivative \(\partial_t p_t\) in \({\dot H^{-1}}\), the dual of \({\dot H^1}\) (\Cref{ss:notations} and \Cref{def:snapshot-parameter-class}), whereas the trajectory parameter class uses it to control the material velocity \(v_t(X_t)\), the velocity evaluated along a particle trajectory (\Cref{def:trajectory-parameter-class}).
The comparison parameter class \(\cP_{\xsmooth,\tsmooth}^{\mathrm{comp}}=\cP_{\xsmooth,\tsmooth}^{\mathrm{snap}}\cap\cP_{\xsmooth,\tsmooth}^{\mathrm{traj}}\) imposes both temporal conditions, so that the two experiments can be compared on a common set of parameters.
We restrict \(\tsmooth\le\xsmooth\) so that, after optimizing the bound of \Cref{thm:quadratic-estimator-risk-bound}, the error from estimating the term \(P_t[\|\nabla\psi\|_2^2]\) of the quadratic criterion \(\cQ_t\) is no larger in order than the error from estimating its other term, \(\partial_tP_t[\psi]\).
We also take \(\xsmooth\ge1\), so that each \(v_t\) is uniformly Lipschitz in space and the bounds on the initial density propagate along its flow.

Our contributions are as follows.
\begin{itemize}
\setlength{\itemsep}{\smallskipamount}
\item \textbf{Snapshot minimax theory.}
We establish the minimax rate for estimating the tangent velocity field from empirical snapshots and construct an estimator that attains it.
For \(n\ge2\), define
\begin{equation*}
  r_{\mathrm{snap}}(n)
  \coloneqq
  \begin{cases}
    n^{-\frac{2}{2+3/\tsmooth}},
      & d=1,\\
    \left(\dfrac{\log n}{n}\right)^{\frac{2}{2+3/\tsmooth}},
      & d=2,\\
    n^{-\frac{2}{2+3/\tsmooth+(d-2)/\xsmooth}},
      & d>2.
  \end{cases}
\end{equation*}
When the data come from the snapshot experiment, \Cref{thm:snapshot_rate} shows that, for all sufficiently large \(M,N\),
\begin{equation*}
  \inf_{\widehat v}
  \sup_{\theta=(p_0,v)\in
    \cP_{\xsmooth,\tsmooth}^{\mathrm{snap}}}
  \Esnap{\theta}
  \cL_P(\widehat v,v)
  \asymp
  M^{-2\tsmooth}
  \vee
  r_{\mathrm{snap}}(M N).
\end{equation*}
Here \(\Esnap{\theta}\) denotes expectation over snapshot data generated from \(\theta\) at \(M\) observation times with \(N\) positions per time.
The term \(M^{-2\tsmooth}\) is the cost of estimating the velocity between consecutive observation times, where the evolution is unobserved.
The term \(r_{\mathrm{snap}}(M N)\) is the statistical cost of estimating the velocity from \(M N\) independent snapshot positions.
Its form changes at \(d=2\), as in smooth optimal transport map estimation \citep{HutterRigollet2021,ManoleEtAl2026CLT}; in \Cref{s:minimax_rates}, we give more intuition on this behavior.
The quadratic estimator \(\widehat v_t\), introduced above and developed in \Cref{ss:quadratic-estimator}, attains this rate over the full snapshot parameter class (\Cref{thm:quadratic-estimator-risk-bound}).
Since Action Matching \citep{NeklyudovEtAl2023} estimates the velocity by minimizing the time integral of the quadratic criterion, this result also gives a statistical theory for an Action Matching estimator with finite-dimensional bases.

\item \textbf{Connection to optimal transport estimation.}
We show that the quadratic velocity estimator is the small-displacement limit of an optimal transport estimator (\Cref{thm:small-displacement-semidual-estimator}).
We construct \(\widehat v_{t,\delta}\) by minimizing the semi-dual objective to estimate an optimal transport map between the marginals at \(t\) and \(t+\delta\) along the same time-smoothed empirical curve.
Up to scaling and an additive constant, this objective converges uniformly as \(\delta\to0\) to the empirical quadratic objective that we minimize to construct the quadratic estimator \(\widehat v_t\).
On an event of high probability, the resulting velocity estimators satisfy 
\begin{equation*}
  \widehat v_{t,\delta}
  =
  \frac{\widehat T_{t,\delta}-\id}{\delta}
  \longrightarrow
  \widehat v_t
  \qquad
  \text{in }L^2(P_t).
\end{equation*}
This is the finite-sample analogue of the population identity \eqref{eq:intro-tangent-velocity-brenier-map-limit}.
Moreover, the semi-dual estimator attains the same snapshot minimax rate as the quadratic estimator for sufficiently small \(\delta\) (\Cref{ss:connection_to_ot}).

\item \textbf{Snapshots versus trajectories.}
Having established the snapshot minimax rate, we derive the minimax rate for the trajectory experiment and compare the two rates under a common estimand and loss, both at fixed \((M,N)\) and under a common recorded-position budget.
Trajectory data permit a different route to velocity estimation: we first differentiate each observed trajectory to obtain approximate velocity labels and then reconstruct the field from the locations visited by the \(N\) trajectories.
When the data come from the trajectory experiment, \Cref{thm:trajectory_rate} shows that
\begin{equation*}
  \inf_{\widehat v}
  \sup_{\theta=(p_0,v)\in
    \cP_{\xsmooth,\tsmooth}^{\mathrm{traj}}}
  \Etraj{\theta}
  \cL_P(\widehat v,v)
  \asymp
  M^{-2\tsmooth}
  \vee
  N^{-2\xsmooth/d}.
\end{equation*}
Here \(\Etraj{\theta}\) denotes the corresponding expectation over trajectory data; its superscript distinguishes it from the snapshot expectation \(\Esnap{\theta}\).
The first term is again the temporal-grid term, while the second is the statistical term arising from only \(N\) independently initialized trajectories.

The trajectory minimax rate remains the same on the comparison parameter class \(\cP_{\xsmooth,\tsmooth}^{\mathrm{comp}}\) in every dimension, and the snapshot minimax rate remains the same on this comparison parameter class when \(d=1\) or \(d>2\) (\Cref{cor:common-comparison-class-rates}).
In dimension two, the snapshot lower and upper bounds on this class differ only by the logarithmic factor in \(r_{\mathrm{snap}}(M N)\).
These results altogether indicate that neither experiment uniformly dominates the other across all fixed allocations \((M,N)\).
If instead the two experiments share a common recorded-position budget \(M N\asymp B\) and the statistician optimizes the allocation \((M,N)\) for each experiment, the trajectory rate is strictly faster: the order of the snapshot statistical term depends only on \(B\), whereas the trajectory experiment can balance \(M\) against \(N\) (\Cref{cor:allocation-comparison}).
This result quantifies the tradeoff between sampling more time points \(M\) and sampling more particles \(N\) per time point, providing a guide for how to split a fixed measurement budget.

\item \textbf{Implementation and two-stage cross-validation.}
We implement the quadratic estimator with general differentiable bases and select its tuning parameters, namely the temporal bandwidth, the sieve size, and the ridge regularization strength, by two-stage cross-validation (\Cref{s:implementation}).
A naive validation score, which estimates \(\partial_tP_t[\psi]\) in \eqref{eq:intro-quadratic-criterion} by differencing validation-sample averages of the basis functions in time, is highly variable.
We reduce its variance by smoothing these averages in time, with the smoothing bandwidth chosen by an inner cross-validation within each training fold.
On four toy examples, the tuned estimator improves as both \(M\) and \(N\) grow.
\end{itemize}

The rest of the paper is organized as follows.
\Cref{s:related_work,s:setup} provide the literature context and the formal definitions of the target, experiments, and parameter classes.
\Cref{s:minimax_rates} states the minimax theorems and compares the two experiments along allocation regimes \(M\asymp N^\gamma\) and under a fixed total recorded-position budget \(M N\asymp B\).
\Cref{s:snapshot_estimation} develops the quadratic and semi-dual estimators for the snapshot experiment and the matching lower bounds.
\Cref{s:trajectory_estimation} proves the trajectory bounds, and \Cref{s:implementation} describes the implementation and data-driven tuning of the quadratic snapshot estimator.
\Cref{s:discussion} discusses possible extensions and open problems.

\section{Related work}
\label{s:related_work}

\subsection{Velocity estimation from temporal marginals}

The closest previous statistical work in terms of the estimand is that of \citet{ChenMuller2021}, who estimate one-dimensional Wasserstein temporal gradients using quantile coordinates and local Fr\'echet regression and establish convergence rates.
Their method relies on the quantile representation of the one-dimensional Wasserstein distance, which has no analog in higher dimensions, so the approach does not extend directly to our setting in general dimensions.

At the population level, Action Matching selects the tangent velocity through an objective whose excess at a candidate gradient \(\nabla\psi\) is exactly \(\tfrac12\cL_P(\nabla\psi,v)\) \citep{NeklyudovEtAl2023}.
That work does not, however, provide a finite-sample velocity risk bound or a joint \((M,N)\)-dependent minimax result.
Because the Action Matching objective is the time integral of our quadratic criterion \eqref{eq:interval-action-matching-identity}, our analysis supplies such a theory for its sieve version.

DICE estimates a gradient velocity by approximating the continuity equation through changes in expectations of test functions between observation times \citep{BlickhanEtAl2025}.
Its population analysis quantifies temporal discretization error but does not derive a nonasymptotic velocity field risk in \(N\).
\citet{Nakano2026} constructs an objective using a reproducing kernel Hilbert space to minimize the time-integrated kinetic energy over velocity fields that produce an entire prescribed marginal curve.
This work is the closest to ours in terms of data setup: using \(N\) particles at each of \(M\) uniformly drawn times, the paper proves convergence of the penalized population problem and characterizes the \(O(1/M)\) bias of its sample objective, but leaves rates in \(M\) and \(N\) open.
Our analysis goes further by proving risk bounds with explicit dependence on both \(M\) and \(N\) and establishing matching minimax lower bounds.

Flow Matching also estimates a velocity field, but its regression labels are generated from an auxiliary coupling and interpolation \citep{LipmanEtAl2023,AlbergoBoffiVandenEijnden2025,LeeEtAl2025MMSFM}.
These methods construct the coupling and target velocity field themselves, whereas our target is the tangent velocity of the observed marginal curve.

To our knowledge, matching minimax upper and lower bounds have not previously been established in general dimension for estimation of the tangent velocity from \(N\) independent observations at each of \(M\) fixed times under the loss \(\cL_P\).

\subsection{Statistical estimation of evolving marginal laws}

A substantial statistical literature estimates \(t\mapsto P_t\) itself, often through its density.
When \(P_t\) has density \(p_t\), treating time as a covariate reduces estimation of \(t\mapsto p_t\) to conditional density estimation.
\citet{HyndmanBashtannykGrunwald1996} analyze kernel estimators through bias, variance, integrated mean-square error, and bandwidth choice.
\citet{Efromovich2007} provides a sharp rate over anisotropic Sobolev classes of $p_t$, while \citet{LiNeykovBalakrishnan2022} give minimax theory under total-variation smoothness.
Both works consider a setup in which time (the conditioning variable) and particle position are sampled jointly at random and derive a minimax rate in terms of the overall sample size, whereas our work separately tracks temporal and within-time sample sizes.
These works estimate \(p_t\) itself, with estimation rates based on the spatial smoothness of \(p_t\).
Our target is instead the tangent velocity, and our parameter class does not require a similar type of spatial regularity on $p_t$.

\citet{YaoEtAl2025DensityEvolution} estimate $p_t$ from snapshot samples collected in a setup similar to ours, providing an error rate that explicitly depends on both the number of snapshots and the number of particles within each snapshot.
\citet{Kim2026TemporalSpatial} instead studies the minimax risk of forecasting a future marginal in Wasserstein distance, comparing tracked particles, unlabeled observations of the same particles, and independent snapshots.
The main difference of these works from ours lies in the estimand: both works target marginal distributions, whereas we aim to estimate the tangent velocity field and establish matching minimax bounds.

\subsection{Velocity estimation from trajectory experiments}

Trajectories provide correspondence between particles observed at different time points, allowing us to approximate their velocities from local increments in position.
Much of the work on trajectory data assumes that the measurements are noisy, in which case taking differences over short time intervals and dividing by the elapsed time amplifies the noise.
Classical work considers the estimation of finite-dimensional ODE parameters from longitudinal observations \citep{Varah1982,RamsayHookerCampbellCao2007,Brunel2008}.
In the nonparametric setting, \citet{PaulPengBurman2016} estimate a scalar autonomous vector field by nonlinear least squares, while \citet{SneedKomaee2021} jointly smooth noisy flow curves and estimate their derivatives to reconstruct the vector field.
Recent work establishes upper and lower bounds for vector field estimation from noisy observations of many short trajectories or a few long trajectories \citep{Schotz2026,SchotzSiebel2026}.
\citet{Henneuse2025} likewise studies noisy trajectories under random initialization and derives pointwise rates that are minimax optimal up to logarithmic factors.

To compare the two experiments under the same measurement conditions, we observe particle positions without noise in both.
This setup largely differs from that of previous works which assume the presence of measurement noise, resulting in a different bias--variance decomposition.
Furthermore, the tangent velocity field \(v_t\) that generates the trajectories is time-dependent rather than autonomous, so our setting does not reduce to theirs.
We prove matching minimax bounds of order \(M^{-2\tsmooth} \vee N^{-2\xsmooth/d}\) for the same loss \(\cL_P\) as in the snapshot experiment, allowing a direct comparison of the information in the two data types.

\section{Background and problem setup}
\label{s:setup}

This section introduces notation and defines the tangent velocity field, snapshot and trajectory experiments, and their parameter classes.

\subsection{Notation}
\label{ss:notations}

For a finite set \(S\), \(\abs{S}\) denotes its cardinality.
For \(u,w\in\R^d\), we write \(u\cdot w=u^\top w\) for the Euclidean inner product and \(\|u\|_2\) for the Euclidean norm.
For \(a,b\in\R\), we write \(a \wedge b\coloneqq\min\{a,b\}\) and \(a \vee b\coloneqq\max\{a,b\}\).
For a function \(f\) of a scalar variable \(t\), we write \(\dot f\) for its first derivative and \(\partial_t^rf\) for its \(r\)th derivative with respect to \(t\).
When \(f\) takes vector or matrix values, we take these derivatives entrywise.
We write $a \lesssim b$ if $a \le C b$ for some positive constant $C$ independent of $M$ and $N$.
This constant may depend on \(d,\xsmooth,\tsmooth,L,p_-,p_+\), the domain, and the fixed bump or basis functions.
When both $a \lesssim b$ and $a \gtrsim b$ hold, we write $a \asymp b$.

We equip the unit cube \(\cX=[0,1]^d\) with Lebesgue measure \(dx\).
For a measure \(P\) on \(\cX\), we write \(P[\psi]\coloneqq\int_\cX\psi\,dP\) for a $P$-integrable function \(\psi\).
When \(P \ll dx\), we denote its Lebesgue density by \(p\coloneqq dP/dx\).
For a measurable map \(T\colon \cX \to \cY\), we define the pushforward measure \(T_\#P\) on \(\cY\) by \((T_\#P)(A)\coloneqq P\bigl(T^{-1}(A)\bigr)\) for every measurable \(A\subseteq \cY\).
For probability measures \(P\) and \(Q\), we write the total-variation distance between $P$ and $Q$ as \(\TV(P,Q)\coloneqq\sup_A|P(A)-Q(A)|\), and the Kullback--Leibler divergence as \(\KL(P\,\|\,Q)\coloneqq\int\log(dP/dQ)\,dP\) if \(P\ll Q\) and \(\KL(P\,\|\,Q)\coloneqq\infty\) otherwise.

For a positive measure \(P\), \(L^2(P)\) denotes the space of vector-valued or scalar-valued functions on \(\cX\) with finite norm \(\|f\|_{L^2(P)}\coloneqq\bigl(\int_\cX\|f(x)\|_2^2\,dP(x)\bigr)^{1/2}\). For Lebesgue measure, we write \(\|f\|_{L^2(\cX)}\) and omit domains from space and norm notation when they are clear from context.

The space \(H^1(\cX)\) consists of square-integrable functions with square-integrable weak gradient.
Following \citet[Section~1.1]{Peyre2018}, we define the class of mean-zero functions equipped with the gradient norm:
\begin{equation*}
  {\dot H^1}(\cX)
  \coloneqq
  \left\{
    \psi\in H^1(\cX)
    \,\middle|\,
    \int_\cX\psi\,dx=0
  \right\},
  \qquad
  \|\psi\|_{{\dot H^1}}=\|\nabla\psi\|_{L^2}.
\end{equation*}
We write \({\dot H^{-1}}(\cX)\) for the dual space of \({\dot H^1}(\cX)\).
For a curve \(t\mapsto P_t\) of probability measures on \(\cX\) with densities \(p_t\), at each time at which the density derivative is defined, we write
\begin{equation*}
  \partial_tP_t[\xi]
  \coloneqq
  \frac{d}{dt}P_t[\xi],
  \qquad
  \xi\in {\dot H^1}(\cX).
\end{equation*}
When the test function itself varies with time, the same notation always freezes it:
\begin{equation*}
  \partial_tP_t[\xi_t]
  \coloneqq
  \left.\frac{d}{ds}P_s[\xi_t]\right|_{s=t}.
\end{equation*}

For \(\beta>0\), set \(m\coloneqq\lceil\beta\rceil-1\) and \(\alpha\coloneqq\beta-m\in(0,1]\).
For a Banach space \(V\), derivatives are understood as limits in the norm of \(V\), and we use the standard Banach-valued H\"older norm \citep[Section~0.2]{Lunardi1995}.
We let \(C^\beta([0,1];V)\) consist of functions \(f\colon[0,1]\to V\) whose derivatives through order \(m\) exist on \((0,1)\), extend continuously to \([0,1]\), and have finite norm
\begin{equation*}
  \|f\|_{C^\beta([0,1];V)}
  \coloneqq
  \sum_{r=0}^{m}
  \sup_{t\in[0,1]}\|(\partial_t^r f)(t)\|_V
  +
  \sup_{\substack{s,t\in[0,1]\\s\ne t}}
  \frac{
    \|(\partial_t^m f)(t)-(\partial_t^m f)(s)\|_V
  }{
    |t-s|^\alpha
  }.
\end{equation*}
When \(\beta\) is an integer, \(m=\beta-1\) and \(\alpha=1\), so this convention gives \(C^\beta([0,1];V)=C^{\beta-1,1}([0,1];V)\).
H\"older-space conventions on closed spatial domains and the wavelet realization of Sobolev norms are detailed in \Cref{s:analytical_preliminaries}.

\subsection{The tangent velocity and the weighted Neumann problem}
\label{ss:compatibility-and-tangent-velocity}

The tangent velocity field \eqref{eq:tangent-velocity} is characterized by a Neumann problem for the weighted Laplacian \(\psi\mapsto-\nabla\cdot(p_t\nabla\psi)\), which we call the weighted Neumann problem.
Given a time-dependent velocity \(u_t\), let \(F\) denote its flow, i.e., the map such that for every \(x\in\cX\), \(t\mapsto F_t(x)\) is the unique solution of
\begin{equation*}
  \partial_t F_t(x)=u_t(F_t(x)),
  \qquad
  F_0(x)=x.
\end{equation*}
If \(X_0\sim P_0\) and \(X_t=F_t(X_0)\), we write \(P_t(dx)\coloneqq p_t(x)\,dx\) for the law of \(X_t\), so that \(P_t=(F_t)_\#P_0\).
Assuming that \(p_t\) is uniformly bounded above and below by positive constants, the continuity equation for the marginal curve \(t\mapsto P_t\) at time \(t\) reads, in weak form,
\begin{equation}
  P_t[u_t\cdot\nabla\xi]
  =
  \partial_tP_t[\xi],
  \qquad
  \xi\in {\dot H^1}(\cX).
  \label{eq:weak-continuity-equation}
\end{equation}
Since the test functions are unconstrained on \(\partial\cX\), this weak form also encodes the no-flux boundary condition.

For an absolutely continuous curve in quadratic Wasserstein space, the marginal curve need not determine the velocity uniquely, yet the minimizer in \eqref{eq:tangent-velocity}, with the constraint understood in the weak sense \eqref{eq:weak-continuity-equation}, exists for almost every \(t\) and lies in the \(L^2(P_t)\)-closure of gradients of smooth functions on \(\cX\) \citep[Theorem~8.3.1 and Proposition~8.4.5]{AmbrosioGigliSavare2008}.
Since the \(L^2(P_t)\) and \(L^2(\cX)\) norms are equivalent, this closure is \(\{\nabla\varphi\,|\,\varphi\in{\dot H^1}(\cX)\}\), so the minimizer has the form \(v_t=\nabla\varphi_t\) with \(\varphi_t\in{\dot H^1}(\cX)\) satisfying
\begin{equation}
  P_t[\nabla\varphi_t\cdot\nabla\xi]=\partial_tP_t[\xi],
  \qquad
  \xi\in {\dot H^1}(\cX).
  \label{eq:weighted-neumann-problem}
\end{equation}
Conversely, let \(v_t=\nabla\varphi_t\) satisfy \eqref{eq:weighted-neumann-problem}.
If \(u_t\in L^2(P_t;\R^d)\) is another velocity field satisfying \eqref{eq:weak-continuity-equation}, then \(z_t\coloneqq u_t-v_t\) satisfies \(P_t[z_t\cdot\nabla\xi]=0\) for every \(\xi\in{\dot H^1}(\cX)\).
Taking \(\xi=\varphi_t\) gives \(P_t[z_t\cdot v_t]=0\), and hence \(P_t[\|u_t\|_2^2]=P_t[\|v_t\|_2^2]+P_t[\|z_t\|_2^2]\).
Thus a gradient field satisfying \eqref{eq:weak-continuity-equation} is the unique such field of minimum kinetic energy, and \eqref{eq:weighted-neumann-problem} determines the tangent velocity field from the marginal curve alone.
In \Cref{ss:parameter_classes}, we therefore parameterize the snapshot model directly by gradient velocity fields.
We impose the same restriction on the trajectory experiment that its particles move along the tangent velocity field, for a fair comparison between the two experiments.

\subsection{Experiments and parameter classes}
\label{ss:parameter_classes}

For integers \(M\ge2\) and \(N\ge1\), both experiments observe \(N\) positions at each of the \(M\) regular times
\begin{equation*}
  \tau_i=\frac{i-1}{M-1},
  \qquad
  i=1,\ldots,M.
\end{equation*}
We write
\begin{equation*}
  \boldsymbol X_{M,N}
  \coloneqq
  (X_{\tau_i}^{r})_{1\le i\le M,\,1\le r\le N}
  \in
  \cX^{M N}
\end{equation*}
for the complete observed array.
Both datasets have \(M N\) particle observations in total.
Snapshots consist of mutually independent particles, whereas trajectories retain particle identities across time.

\begin{definition}[Snapshot experiment]
\label{def:snapshot_experiment}
Given a parameter \(\theta=(p_0,v)\) and its induced marginal curve \((P_t)_{t\in[0,1]}\), generate \(\boldsymbol X_{M,N}\) according to
\begin{equation*}
  X_{\tau_i}^1,\ldots,X_{\tau_i}^N
  \stackrel{\mathrm{i.i.d.}}{\sim}
  P_{\tau_i},
  \qquad
  i=1,\ldots,M,
\end{equation*}
independently across \(i\).
The resulting snapshot observation law on \(\cX^{M N}\) is
\begin{equation*}
  \Psnap{\theta}
  \coloneqq
  \bigotimes_{i=1}^M P_{\tau_i}^{\otimes N}.
\end{equation*}
\end{definition}

\begin{definition}[Trajectory experiment]
\label{def:trajectory_experiment}
Given a parameter \(\theta=(p_0,v)\) and its induced flow \(F\), generate \(\boldsymbol X_{M,N}\) by drawing
\begin{equation*}
  X_0^1,\ldots,X_0^N
  \stackrel{\mathrm{i.i.d.}}{\sim}
  P_0
\end{equation*}
and setting
\begin{equation*}
  X_{\tau_i}^{r}=F_{\tau_i}(X_0^{r}),
  \qquad
  i=1,\ldots,M,
  \quad
  r=1,\ldots,N.
\end{equation*}
The resulting trajectory observation law on \(\cX^{M N}\) is
\begin{equation*}
  \Ptraj{\theta}
  \coloneqq
  \Bigl(\bigl(x\mapsto(F_{\tau_1}(x),\ldots,F_{\tau_M}(x))\bigr)_\#P_0\Bigr)^{\otimes N}.
\end{equation*}
\end{definition}
We write \(\Esnap{\theta}\) and \(\Etraj{\theta}\) for expectations under \(\Psnap{\theta}\) and \(\Ptraj{\theta}\), respectively.
We note that the dependence on \((M,N)\) in both the laws and the expectations is omitted.

Our primary loss for an estimator \(\widehat v\) of \(v\) is the \(P\)-weighted integrated squared error
\begin{equation*}
  \cL_P(\widehat{v},v)
  \coloneqq
  \int_0^1 P_t[\|\widehat{v}_t-v_t\|_2^2]\,dt.
\end{equation*}
The loss \(\cL_P(\widehat v,v)\) averages the squared pointwise error over \(X_t\sim P_t\) with \(\widehat v\) held fixed and then integrates over time.
We also use
\begin{equation}
  \rho^2(\widehat{v},v)
  \coloneqq
  \int_0^1\|\widehat{v}_t-v_t\|_{L^2(\cX)}^2\,dt
  \label{eq:fixed-lower-bound-metric}
\end{equation}
for analyzing the lower bounds.

We consider two parameter classes for the snapshot and trajectory experiments, both of which share the following base conditions.
\begin{definition}[Base parameter class]
\label{def:base-parameter-class}
Fix \(d\ge1\), \(\xsmooth\ge1\), and class parameters \(L>0\) and \(0<p_-<1<p_+<\infty\).
The class \(\cP_{\xsmooth}^{\mathrm{base}}(L,p_-,p_+)\) contains pairs \((p_0,v)\) such that \(v\colon[0,1]\times\cX\to\R^d\) is continuous,
\begin{equation*}
  p_-\le p_0(x)\le p_+,
  \qquad
  \int_\cX p_0(x)\,dx=1,
  \qquad
  \sup_{t\in[0,1]}
  \|v_t\|_{C^{\xsmooth}(\cX;\R^d)}
  \le L.
\end{equation*}
Furthermore, \(v_t=\nabla\varphi_t\) for every \(t\in[0,1]\), for some \(\varphi_t\in{\dot H^1}(\cX)\), and the flow \(F\) of \(v\) satisfies \(F_t(\cX)=\cX\) for every \(t\in[0,1]\).
\end{definition}

A consequence of the base parameter class is that the initial density bounds propagate along the flow.
Since \(\xsmooth\ge1\), \(v_t\) is uniformly spatially Lipschitz, and \Cref{lem:flow-propagates-density-bounds} gives
\begin{equation*}
  \underline p
  \coloneqq
  p_- e^{-dL}
  \le
  p_t(x)
  \le
  p_+ e^{dL}
  \eqqcolon
  \overline p,
  \qquad
  t\in[0,1],
\end{equation*}
for almost every \(x\).
Consequently, for every parameter in the base parameter class and every candidate \(\widehat v\),
\begin{equation*}
  \underline p\,\rho^2(\widehat{v},v)
  \le
  \cL_P(\widehat{v},v)
  \le
  \overline p\,\rho^2(\widehat{v},v),
\end{equation*}
as stated in \Cref{cor:weighted-unweighted-loss-equivalence}.
We use this equivalence in the trajectory upper bound and in the separation calculations for the lower bounds.

The parameter classes for the snapshot and trajectory experiments differ in the temporal smoothness conditions they impose.
We first present the snapshot parameter class, which adds a temporal smoothness condition on the marginal distribution curve to the base conditions.

\begin{definition}[Snapshot parameter class]
\label{def:snapshot-parameter-class}
For \(\tsmooth>0\), let \(\cP_{\xsmooth,\tsmooth}^{\mathrm{snap}}(L,p_-,p_+)\) be the set of parameters \((p_0, v)\) in \(\cP_{\xsmooth}^{\mathrm{base}}(L,p_-,p_+)\) such that the density derivative satisfies
\begin{equation*}
  \|\partial_t p_\cdot\|_{C^{\tsmooth}([0,1];{\dot H^{-1}}(\cX))}
  \le L.
\end{equation*}
\end{definition}
The condition in \Cref{def:snapshot-parameter-class} imposes no additional restriction on the initial density: every stationary parameter with \(v_t=0\) and \(p_t=p_0\) allowed by \Cref{def:base-parameter-class} satisfies it.
The choice of \({\dot H^{-1}}(\cX)\) in \Cref{def:snapshot-parameter-class} comes from the weak continuity equation \eqref{eq:weak-continuity-equation}.
Its two sides differ by one derivative: the velocity acts on the gradient \(\nabla\xi\), whereas \(\partial_tP_t\) acts on \(\xi\) itself.
Measuring \(\partial_tP_t\) by its dual norm \(\|\partial_tp_t\|_{{\dot H^{-1}}(\cX)}=\sup\{\partial_tP_t[\xi]\,|\,\|\nabla\xi\|_{L^2(\cX)}\le1\}\) as a linear functional on \({\dot H^1}(\cX)\) therefore matches the size of the velocity:
\begin{equation*}
  \underline p^{1/2}
  \|\nabla\varphi_t\|_{L^2(P_t)}
  \le
  \|\partial_tp_t\|_{{\dot H^{-1}}(\cX)}
  \le
  \overline p^{1/2}
  \|\nabla\varphi_t\|_{L^2(P_t)},
\end{equation*}
where the upper bound follows from the Cauchy--Schwarz inequality and the lower bound from taking \(\xi=\varphi_t\).
Holding \(p_t\) fixed, the same equivalence relates the \(L^2(P_t)\) error of the velocity to the \({\dot H^{-1}}\) error of a density-derivative perturbation in \({\dot H^{-1}}(\cX)\).
Since the marginals are observed at only a finite number of time points, we smooth the moment curves \(t\mapsto P_t[\xi]\) to estimate \(\partial_tP_t\) at an arbitrary time \(t\).
We bound the bias induced by such smoothing using the \(C^{\tsmooth}([0,1];{\dot H^{-1}})\)-norm bound on \(\partial_t p_\cdot\).

The trajectory experiment motivates a different temporal condition.
Since the same particles are observed at successive times, our estimator differentiates their trajectories to estimate velocity.
The following parameter class imposes the temporal smoothness needed for this step.

\begin{definition}[Trajectory parameter class]
\label{def:trajectory-parameter-class}
Let \(\cP_{\xsmooth,\tsmooth}^{\mathrm{traj}}(L,p_-,p_+)\) be the set of parameters \((p_0, v)\) in \(\cP_{\xsmooth}^{\mathrm{base}}(L,p_-,p_+)\) such that the trajectory derivative satisfies
\begin{equation*}
  \sup_{x\in\cX}
  \|\partial_t F_\cdot(x)\|_{C^{\tsmooth}([0,1];\R^d)}
  \le L.
\end{equation*}
\end{definition}
For a reference position \(x\in\cX\), the defining ODE gives \(\partial_t F_t(x)=v_t(F_t(x))\) for every \(t\in[0,1]\).
Therefore, this smoothness condition requires the material velocity \(v_t(F_t(x))\) to be \(\tsmooth\)-H\"older in time \(t\), uniformly in the initial coordinate \(x\).
The snapshot parameter class controls the temporal smoothness of the density derivative in \({\dot H^{-1}}\)-norm, whereas the trajectory parameter class controls the velocity along each trajectory.
The comparison parameter class below imposes both conditions, which we use for comparing the two experiments.

\begin{definition}[Comparison parameter class]
\label{def:comparison-parameter-class}
Define
\begin{equation*}
  \cP_{\xsmooth,\tsmooth}^{\mathrm{comp}}(L,p_-,p_+)
  \coloneqq
  \cP_{\xsmooth,\tsmooth}^{\mathrm{snap}}(L,p_-,p_+)
  \cap
  \cP_{\xsmooth,\tsmooth}^{\mathrm{traj}}(L,p_-,p_+).
\end{equation*}
\end{definition}

\section{Main results}
\label{s:minimax_rates}

Recall the expectations \(\Esnap{\theta}\) and \(\Etraj{\theta}\) defined after \Cref{def:trajectory_experiment}, for integers \(M\ge2\) and \(N\ge1\).
For a parameter class \(\Theta\), we define the minimax risk of the snapshot experiment by
\begin{equation*}
  \mathfrak R_{\mathrm{snap}}(M,N;\Theta)
  \coloneqq
  \inf_{\widehat v}
  \sup_{\theta\in\Theta}
  \mathbb E_\theta^{\mathrm{snap}}
  \cL_P(\widehat v,v).
\end{equation*}
We define the trajectory risk \(\mathfrak R_{\mathrm{traj}}(M,N;\Theta)\) in the same way with \(\mathbb E_\theta^{\mathrm{traj}}\).
The infimum ranges over all Borel-measurable estimators \(\widehat v=\widehat v(\boldsymbol X_{M,N})\) taking values in \(L^2([0,1]\times\cX;\R^d)\).

We now state the minimax rates for the snapshot and trajectory experiments, first over their respective parameter classes and then over the comparison parameter class.

\begin{restatable}[Minimax rates of the snapshot experiment]{theorem}{snapshotrate}
\label{thm:snapshot_rate}
Let \(\xsmooth\ge1\) and \(0<\tsmooth\le\xsmooth\).
Suppose that the class parameters \(L\), \(p_-\), \(p_+\) are as in \Cref{def:base-parameter-class}.
Under the snapshot experiment in \Cref{def:snapshot_experiment}, for all sufficiently large \(M,N\),
\begin{equation*}
  \mathfrak R_{\mathrm{snap}}
  \left(
    M,N;
    \cP_{\xsmooth,\tsmooth}^{\mathrm{snap}}(L,p_-,p_+)
  \right)
  \asymp
  M^{-2\tsmooth}
  \vee
  r_{\mathrm{snap}}(M N),
\end{equation*}
where, for \(n\ge2\), we define
\begin{equation}
  r_{\mathrm{snap}}(n)
  \coloneqq
  \begin{cases}
    n^{-\frac{2}{2+3/\tsmooth}},
      & d=1,\\
    \left(\dfrac{\log n}{n}\right)^{\frac{2}{2+3/\tsmooth}},
      & d=2,\\
    n^{-\frac{2}{2+3/\tsmooth+(d-2)/\xsmooth}},
      & d>2.
  \end{cases}
  \label{eq:snapshot-statistical-rate}
\end{equation}
\end{restatable}

The dimension-dependent form of the snapshot minimax rate comes from the \({\dot H^{-1}}\) geometry discussed in \Cref{ss:parameter_classes}.
Our estimator expands the potential in a wavelet series truncated at level \(J\), and \Cref{lem:weighted-neumann-energy-comparison} shows that a level-\(j\) coefficient of the density-derivative error contributes to the squared velocity error with weight \(2^{-2j}\).
There are on the order of \(2^{dj}\) coefficients at level \(j\), each estimated with comparable variance.
Thus, up to a common variance factor, level \(j\) contributes on the order of \(2^{(d-2)j}\).
Summing over \(j\le J\) gives a term of order \(1\) when \(d=1\), \(J\) when \(d=2\), and \(2^{(d-2)J}\) when \(d>2\).
This explains why the form of the snapshot rate changes at $d=2$: the variance grows exponentially in \(J\) only when \(d>2\), creating a tradeoff between the variance and the spatial approximation bias \(2^{-2\xsmooth J}\).
The same effect appears in optimal transport map estimation, as discussed in \Cref{ss:connection_to_ot}.

For the trajectory experiment, the statistical risk term depends on the number \(N\) of independent trajectories.
\begin{restatable}[Minimax rates of the trajectory experiment]{theorem}{trajectoryrate}
\label{thm:trajectory_rate}
Let \(\xsmooth\ge1\) and \(\tsmooth>0\), and suppose that the class parameters \(L\), \(p_-\), \(p_+\) are as in \Cref{def:base-parameter-class}.
Then the trajectory experiment in \Cref{def:trajectory_experiment} satisfies, for all sufficiently large \(M,N\),
\begin{equation*}
  \mathfrak R_{\mathrm{traj}}
  \left(
    M,N;
    \cP_{\xsmooth,\tsmooth}^{\mathrm{traj}}(L,p_-,p_+)
  \right)
  \asymp
  M^{-2\tsmooth}
  \vee
  N^{-2\xsmooth/d}.
\end{equation*}
\end{restatable}

\Cref{thm:snapshot_rate,thm:trajectory_rate} give sharp rates over their respective parameter classes.
The term \(M^{-2\tsmooth}\) in both rates reflects the lack of observations between consecutive grid points.
Even if the marginals or trajectories were identified on a grid with spacing of order \(M^{-1}\), we could not determine the exact velocity field of particles between adjacent times.
Under \(\tsmooth\)-H\"older regularity, this uncertainty is of order \(M^{-2\tsmooth}\) in the squared loss.

The remaining term in each minimax rate reflects the sampling scheme of the corresponding experiment.
Snapshots provide \(M N\) independent positions across the observation times, so their statistical term is a function of \(M N\), namely \(r_{\mathrm{snap}}(M N)\).
The trajectory experiment, by contrast, follows only \(N\) independently initialized particles, yielding a statistical term of \(N^{-2\xsmooth/d}\).

The snapshot theorem requires \(\tsmooth\le\xsmooth\), while the trajectory theorem does not.
In \Cref{cor:common-comparison-class-rates}, we impose this restriction on the comparison parameter class to retain the snapshot rate up to a logarithmic factor at \(d=2\).

\begin{restatable}[Minimax rates on the comparison parameter class]{corollary}{comparisonclassrates}
\label{cor:common-comparison-class-rates}
Under the same class parameter restrictions as in \Cref{thm:snapshot_rate}, consider the snapshot and trajectory experiments in \Cref{def:snapshot_experiment,def:trajectory_experiment}.
For all sufficiently large \(M,N\), the trajectory experiment satisfies
\begin{equation*}
  \mathfrak R_{\mathrm{traj}}
  \left(
    M,N;
    \cP_{\xsmooth,\tsmooth}^{\mathrm{comp}}(L,p_-,p_+)
  \right)
  \asymp
  M^{-2\tsmooth}
  \vee
  N^{-2\xsmooth/d}.
\end{equation*}
For snapshots, if \(d=1\) or \(d>2\), then
\begin{equation*}
  \mathfrak R_{\mathrm{snap}}
  \left(
    M,N;
    \cP_{\xsmooth,\tsmooth}^{\mathrm{comp}}(L,p_-,p_+)
  \right)
  \asymp
  M^{-2\tsmooth}
  \vee
  r_{\mathrm{snap}}(M N),
\end{equation*}
where \(r_{\mathrm{snap}}(M N)\) is defined as in \Cref{thm:snapshot_rate}.
If \(d=2\), then
\begin{align*}
  M^{-2\tsmooth}
  \vee
  (M N)^{-\frac{2}{2+3/\tsmooth}}
  &\lesssim
  \mathfrak R_{\mathrm{snap}}
  \left(
    M,N;
    \cP_{\xsmooth,\tsmooth}^{\mathrm{comp}}(L,p_-,p_+)
  \right)\\
  &\lesssim
  M^{-2\tsmooth}
  \vee
  \left(
    \frac{\log(M N)}{M N}
  \right)^{\frac{2}{2+3/\tsmooth}}.
\end{align*}
\end{restatable}

On the comparison parameter class, the two experiments share the same parameter pair \((p_0,v)\), induced density curve, estimation target, and loss, and each records \(M N\) positions.
Any difference between the two rates therefore comes solely from the observation design.

The logarithmic factor is sharp over the full snapshot parameter class $\cP_{\xsmooth,\tsmooth}^{\mathrm{snap}}$ in dimension two, while the bounds over the comparison parameter class $\cP_{\xsmooth,\tsmooth}^{\mathrm{comp}}$ leave this factor unresolved.
We therefore compare the rates of \Cref{cor:common-comparison-class-rates} at polynomial order, ignoring the logarithmic factor at \(d=2\), so that \(r_{\mathrm{snap}}(n)\) is of order \(n^{-2/\mathfrak d_{\mathrm{snap}}}\) with
\begin{equation}
  \mathfrak d_{\mathrm{snap}}
  \coloneqq
  \begin{cases}
    2+3/\tsmooth,
      & d\le2,\\
    2+3/\tsmooth+(d-2)/\xsmooth,
      & d>2.
  \end{cases}
  \label{eq:snapshot-effective-denominator}
\end{equation}

\begin{corollary}[Snapshot versus trajectory allocations]
\label{cor:allocation-comparison}
Under the parameter restrictions of \Cref{thm:snapshot_rate}, the minimax rates over \(\cP_{\xsmooth,\tsmooth}^{\mathrm{comp}}(L,p_-,p_+)\) at polynomial order compare as follows:
\begin{enumerate}
\item Let \(M\asymp N^{\gamma}\) with \(\gamma>0\), and set
\(\gamma_1^*\coloneqq1/(\tsmooth\mathfrak d_{\mathrm{snap}}-1)\) and \(\gamma_2^*\coloneqq\xsmooth\mathfrak d_{\mathrm{snap}}/d-1\).
Then \(\gamma_1^*<\gamma_2^*\); the two rates coincide for \(0<\gamma\le\gamma_1^*\) and at \(\gamma=\gamma_2^*\); the trajectory rate is faster for \(\gamma_1^*<\gamma<\gamma_2^*\); and the snapshot rate is faster for \(\gamma>\gamma_2^*\).
\item Let \(M N\asymp B\) with \(M,N\to\infty\) as \(B\to\infty\), and let each experiment choose its allocation \((M,N)\) separately.
Then the optimal snapshot rate is \(B^{-2/\mathfrak d_{\mathrm{snap}}}\), the optimal trajectory rate is \(B^{-2\tsmooth\xsmooth/(d\tsmooth+\xsmooth)}\), and the trajectory exponent is strictly larger.
\end{enumerate}
\end{corollary}
\Cref{cor:allocation-comparison} follows from \Cref{cor:common-comparison-class-rates} by comparing exponents; \Cref{prop:polynomial-allocation-regimes,prop:budget-optimal-allocations} give the calculations.

For \(\gamma\le\gamma_1^*\), temporal-grid resolution limits both experiments.
For \(\gamma>\gamma_1^*\), the snapshot statistical term dominates its temporal-grid term, and the comparison turns on the crossover exponent \(\gamma_2^*\).
Thus neither experiment dominates uniformly over fixed polynomial allocations: for \(\gamma>\gamma_2^*\), the snapshot experiment has the faster rate.
Although the formal results assume \(M,N\to\infty\), the limiting case \(N=1\) and \(M\to\infty\) illustrates this tradeoff.
The snapshot experiment continues to acquire samples at independent locations, ultimately reducing the minimax risk to zero.
The trajectory experiment, on the other hand, collects only a single trajectory in the limit, leaving high uncertainty in the velocity field away from that trajectory.
Therefore, snapshots can be faster in this limit.
Conversely, at intermediate temporal resolutions, trajectory increments can be more informative than differences in expectations estimated from independent snapshots.

When each experiment optimizes its allocation under a common budget \(M N\asymp B\), trajectories are faster.
The order of the snapshot statistical term depends only on \(B\), so taking \(M\asymp B^{1/(\tsmooth\mathfrak d_{\mathrm{snap}})}\) and \(N\asymp B/M\to\infty\) makes the temporal-grid term match the statistical term.
The trajectory experiment faces a different tradeoff.
Increasing \(M\) reduces the temporal risk term but worsens the spatial risk term \(N^{-2\xsmooth/d}\asymp (M/B)^{2\xsmooth/d}\).
Balancing the two gives a faster rate than that of the snapshot experiment.
See \Cref{cor:allocation-comparison} for details.

\Cref{s:snapshot_estimation,s:trajectory_estimation} develop the estimators for the two experiments and explain how we establish the corresponding upper and lower bounds.
\Cref{thm:snapshot_rate} combines the upper bound \eqref{eq:main-quadratic-snapshot-optimized-rate} of \Cref{thm:quadratic-estimator-risk-bound} with the matching lower bound of \Cref{thm:snapshot-minimax-lower-bounds}, and \Cref{thm:trajectory_rate} combines \Cref{thm:trajectory-estimator-risk-bound} with \Cref{thm:trajectory-minimax-lower-bounds}.
Since \(\cP_{\xsmooth,\tsmooth}^{\mathrm{comp}}=\cP_{\xsmooth,\tsmooth}^{\mathrm{snap}}\cap\cP_{\xsmooth,\tsmooth}^{\mathrm{traj}}\), \Cref{cor:common-comparison-class-rates} follows in the same way: the upper bounds are inherited from the same two estimators, and the lower bounds on the comparison parameter class are established in \Cref{thm:snapshot-minimax-lower-bounds,thm:trajectory-minimax-lower-bounds}.

\section{Velocity estimation from snapshots}
\label{s:snapshot_estimation}

We now construct a velocity estimator for the snapshot experiment, namely the quadratic estimator, which minimizes an empirical version of the quadratic criterion \eqref{eq:intro-quadratic-criterion}.
We prove a risk bound for this estimator that matches the snapshot minimax rate when optimized over its hyperparameters.
We then relate the snapshot problem to optimal transport map estimation in \Cref{ss:connection_to_ot} and prove the matching lower bounds in \Cref{ss:temporal_lower_strategy}.

\subsection{Quadratic estimator and risk bound}
\label{ss:quadratic-estimator}

The population criterion is chosen so that its excess value equals one half of the instantaneous squared estimation loss.
Define
\begin{equation}
  \cQ_t(\psi)
  \coloneqq
  \frac12 P_t[\|\nabla\psi\|_2^2]
  -
  \partial_tP_t[\psi].
  \label{eq:population-quadratic-criterion}
\end{equation}
Let \(\varphi_t\) be the zero-mean potential associated with the tangent velocity field \(v_t=\nabla\varphi_t\).
The tangent-velocity weak equation \eqref{eq:weighted-neumann-problem} gives
$
  P_t[\nabla\psi\cdot\nabla\varphi_t]
  =
  \partial_tP_t[\psi].
$
Expanding the square yields the exact excess-criterion identity
\begin{equation}
  \cQ_t(\psi)
  -
  \cQ_t(\varphi_t)
  =
  \frac12
  P_t[\|\nabla\psi-\nabla\varphi_t\|_2^2].
  \label{eq:population-quadratic-excess}
\end{equation}
Consequently, \(\varphi_t\) minimizes \(\cQ_t\) over zero-mean potentials, and the excess criterion is exactly one half of the squared \(L^2(P_t)\) error at time \(t\).

Integrating the criterion \(\cQ_t\) over \([t,t+\delta]\) yields the Action Matching objective \citep{NeklyudovEtAl2023}
\begin{equation}
  \label{eq:interval-action-matching-identity}
    \cL^{\mathrm{AM}}_{t,t+\delta}(\psi)
    \coloneqq
    \int_t^{t+\delta}\cQ_s(\psi_s)\,ds
    =
    P_t[\psi_t]
    -
    P_{t+\delta}[\psi_{t+\delta}]
    +
    \int_t^{t+\delta}
    P_s\left[
      \partial_s\psi_s
      +
      \frac12\|\nabla\psi_s\|_2^2
    \right]\,ds,
\end{equation}
where the equality follows by integration by parts in time, for \(0\le t<t+\delta\le1\) and a sufficiently regular potential curve \((\psi_s)_{s\in[t,t+\delta]}\).
Taking \(t=0\) and \(\delta=1\) and integrating \eqref{eq:population-quadratic-excess} over time gives
\(\cL^{\mathrm{AM}}_{0,1}(\psi)-\cL^{\mathrm{AM}}_{0,1}(\varphi)=\tfrac12\cL_P(\nabla\psi,v)\),
so the Action Matching objective and \(\psi\mapsto\cL_P(\nabla\psi,v)\) have the same minimizer, the potential \(\varphi\) of the tangent velocity field.
Therefore, the quadratic estimator defined below at each \(t\) can be viewed as an Action Matching estimator whose potential belongs to a finite-dimensional sieve.
\Cref{rem:endpoint-semidual} also uses this objective to connect velocity estimation and optimal transport map estimation.

The criterion \(\cQ_t(\psi)\) depends only on marginal moments of the candidate potential \(\psi\).
We estimate these moments from the snapshots and, following the standard Galerkin principle \citep{Cea1964,BrennerScott2008}, construct a finite-dimensional sieve \(M\)-estimator \citep{Grenander1981,ShenWong1994,Chen2007} by minimizing the resulting empirical criterion over
\begin{equation*}
  V_J
  =
  \left\{
    \mathbf c^\top\boldsymbol{\psi}_J
    \,\middle|\, \mathbf c\in\R^{D_J}
  \right\},
\end{equation*}

  where \(D_J\asymp 2^{dJ}\) is the number of coefficients, and the components of \(\boldsymbol{\psi}_J\colon\cX\to\R^{D_J}\) are wavelet basis functions of resolution at most \(J\), with each level-\(j\) wavelet multiplied by \(2^{-j}\) so that \(\|\mathbf c\|_2\) is comparable to \(\|\nabla(\mathbf c^\top\boldsymbol{\psi}_J)\|_{L^2(\cX)}\) uniformly in \(J\) (\Cref{lem:uniform-gradient-gram-conditioning}).
The construction of the wavelet sieve and its coordinates is given in \Cref{ss:gradient_sieve_and_coordinates,def:h1-scaled-wavelet-coordinates}.

At each snapshot time \(\tau_i\), let
\begin{equation*}
  \widehat P_{\tau_i}
  \coloneqq
  \frac1N\sum_{r=1}^N\delta_{X_{\tau_i}^r}
\end{equation*}
denote the empirical measure.
To reconstruct the time-dependent moments in the criterion, we use local-polynomial smoothing weights \(w_i(t;h)\) with bandwidth \(h\): they are smooth in \(t\), are localized to observation times within order \(h\) of \(t\), and reproduce polynomials in time up to degree \(\lceil 1+\tsmooth\rceil-1\), so that \(\sum_{i}w_i(t;h)P_{\tau_i}\) and its time derivative approximate \(P_t\) and \(\partial_tP_t\) (\Cref{lem:local-polynomial-smoothing-weights}).

Define the smoothed empirical and population measures
\begin{equation}
  \widehat P_t^h
  \coloneqq
  \sum_{i=1}^M w_i(t;h)\widehat P_{\tau_i},
  \qquad
  \overline P_t^h
  \coloneqq
  \Esnap{\theta}\widehat P_t^h
  =
  \sum_{i=1}^M w_i(t;h)P_{\tau_i}.
  \label{eq:main-smoothed-empirical-marginals}
\end{equation}
Because local-polynomial weights sum to one but may be negative, \(\widehat P_t^h\) and \(\overline P_t^h\) are signed measures of total mass one.
The compact convex constraint set \(\cC_J\) of coefficients whose sieve potentials have bounded gradient and Hessian (\Cref{def:coefficient-constraint-set}) keeps the quadratic estimator bounded even when the empirical Gram matrix fails to be positive definite.
We then define the tangent velocity estimator \(\widehat v\) by
\begin{equation}
  \widehat{\mathbf c}_t
  \in
  \operatorname*{argmin}_{\mathbf c\in\cC_J}
  \widehat{\cQ}_t(\mathbf c),
  \qquad
  \widehat\varphi_t
  \coloneqq
  \widehat{\mathbf c}_t^{\top}\boldsymbol{\psi}_J,
  \qquad
  \widehat v_t
  \coloneqq
  \nabla\widehat\varphi_t
  =
  \widehat{\mathbf c}_t^{\top}\nabla\boldsymbol{\psi}_J.
  \label{eq:main-quadratic-estimator}
\end{equation}

The empirical criterion \(\widehat{\cQ}_t\) is obtained from \(\cQ_t\) in \eqref{eq:population-quadratic-criterion} by replacing \(P_t\) with \(\widehat P_t^h\).
It admits the quadratic representation
\begin{equation}
  \widehat{\cQ}_t(\mathbf c)=\frac12 \mathbf c^\top\widehat{\bG}_t \mathbf c-\widehat{\mathbf g}_t^\top \mathbf c,
  \label{eq:main-quadratic-criterion}
\end{equation}
where
\begin{equation}
  \begin{aligned}
    \widehat{\bG}_t
    &\coloneqq
    \sum_{i=1}^M w_i(t;h)\widehat P_{\tau_i}
    [(\nabla\boldsymbol{\psi}_J)(\nabla\boldsymbol{\psi}_J)^\top]
    \in\R^{D_J\times D_J},
    \\
    \widehat{\mathbf g}_t
    &\coloneqq
    \sum_{i=1}^M \partial_t w_i(t;h)\widehat P_{\tau_i}
    [\boldsymbol{\psi}_J]
    \in\R^{D_J}.
  \end{aligned}
  \label{eq:main-empirical-quadratic-coefficients}
\end{equation}
If \(\widehat{\bG}_t\) is positive definite, then \(\widehat{\cQ}_t\) is strictly convex, so \(\widehat{\mathbf c}_t\) is its unique minimizer over \(\cC_J\).
We establish in \Cref{ss:empirical-gram-conditioning} that this positive-definiteness condition holds with high probability.
The following theorem states the oracle inequality and the resulting optimized risk bound informally; \Cref{thm:quadratic-estimator-risk-bound-formal} in \Cref{ss:quadratic-oracle-inequality} gives the precise statement and its proof.

\begin{theorem}[Risk bound for the quadratic estimator, informal]
  \label{thm:quadratic-estimator-risk-bound}
  Let the parameter restrictions of \Cref{thm:snapshot_rate} hold, and let \(\widehat v\) be the quadratic estimator defined above.
  For each \(\theta=(p_0,v)\) in \(\cP_{\xsmooth,\tsmooth}^{\mathrm{snap}}(L,p_-,p_+)\), the following bound holds for almost every \(t\), every sieve resolution \(J\), and every bandwidth \(h\) with \(1/M\lesssim h\lesssim1\), with constants independent of \(\theta\), \(t\), \(h\), and \(J\):
\begin{equation}
  \begin{aligned}
    &\Esnap{\theta}
    \|\widehat v_t-v_t\|_{L^2(P_t)}^2 \\
    &\quad\lesssim
    2^{-2\xsmooth J}
    +
    h^{2\tsmooth}
    +
    \frac{\Gamma_d(J)}{M N h^3}
    +
    2^{2J}h^{2(1+\tsmooth)}
    +
    \frac{D_J}{M N h}
    +
    D_J
    \exp\left(
      -c\frac{M N h}{D_J}
    \right),
  \end{aligned}
  \label{eq:main-quadratic-oracle}
\end{equation}
where \(\Gamma_d(J) \coloneqq \sum_{0\le j\le J} 2^{(d-2)j}\).
Choosing \(h\) and \(J\) to optimize the risk bound gives
\begin{equation}
  \sup_{\theta=(p_0,v)\in
  \cP_{\xsmooth,\tsmooth}^{\mathrm{snap}}(L,p_-,p_+)}
  \Esnap{\theta} \cL_P(\widehat v,v)
  \lesssim
  M^{-2\tsmooth}
  \vee
  r_{\mathrm{snap}}(M N),
  \label{eq:main-quadratic-snapshot-optimized-rate}
\end{equation}
where \(r_{\mathrm{snap}}(M N)\) is defined as in \Cref{thm:snapshot_rate}.
\end{theorem}

\begin{proof}[Proof sketch]
The excess identity \eqref{eq:population-quadratic-excess} converts the estimation problem into control of the empirical criterion around a finite-dimensional approximation of \(\varphi_t\).
The term \(2^{-2\xsmooth J}\) in \eqref{eq:main-quadratic-oracle} is the squared spatial approximation error, while smoothing the estimate of \(\partial_tP_t\) contributes the squared bias \(h^{2\tsmooth}\).
The leading covariance term combines temporal differentiation with the one-derivative spatial smoothing of the Neumann problem.
By \eqref{eq:smooth-path-derivative-stability}, the derivatives of the local-polynomial weights satisfy \(\sum_{i=1}^M[\partial_t w_i(t;h)]^2\lesssim(M h^3)^{-1}\).
Indeed, each weight is \(O((Mh)^{-1})\), and differentiation with respect to time contributes a factor \(h^{-1}\).
Therefore, the derivatives of the weights have size \(O((Mh^2)^{-1})\).
Since there are \(O(Mh)\) observation time points in a window of width \(h\), summing the squared derivative weights gives \(O((Mh^3)^{-1})\).
At wavelet level \(j\), there are \(\asymp 2^{dj}\) wavelet coefficients of the density-derivative error, each contributing to the velocity error with a factor \(2^{-2j}\) as exhibited in \Cref{lem:weighted-neumann-energy-comparison}.
The resulting aggregate scale is therefore \(2^{(d-2)j}\), and summing across levels gives
\begin{equation*}
  \Gamma_d(J)
  = \sum_{0 \le j \le J} 2^{(d-2)j}
  \asymp
  \begin{cases}
    1, & d=1,\\
    1+J, & d=2,\\
    2^{(d-2)J}, & d>2,
  \end{cases}
\end{equation*}
and hence the covariance term \(\Gamma_d(J)/(M N h^3)\).
Replacing \(P_t\) by \(\widehat P_t^h\) in the quadratic term contributes the squared bias \(2^{2J}h^{2(1+\tsmooth)}\) and variance \({D_J}/(M N h)\), while the last exponential term bounds the probability that \(\widehat{\bG}_t\) fails to remain uniformly positive definite.

Balancing spatial approximation, temporal smoothing bias, and the leading variance gives the unconstrained bandwidth \(h_\star\asymp r_{\mathrm{snap}}(M N)^{1/(2\tsmooth)}\), producing the three cases in \(r_{\mathrm{snap}}(M N)\), including the logarithm when \(d=2\).
Because the observation grid imposes \(h\gtrsim M^{-1}\), we take \(h\asymp M^{-1}\vee h_\star\) and \(2^{-\xsmooth J}\asymp h^{\tsmooth}\); then \(\Gamma_d(J)/(M N h^3)\lesssim h^{2\tsmooth}\asymp 2^{-2\xsmooth J}\), and the restriction \(\tsmooth\le\xsmooth\) ensures that the errors from estimating \(P_t[\|\nabla\psi\|_2^2]\) are of no larger order.
Therefore, \eqref{eq:main-quadratic-oracle} yields \eqref{eq:main-quadratic-snapshot-optimized-rate} under the tuning in \Cref{prop:joint-snapshot-bandwidth-resolution-tuning}, and integrating the pointwise \(L^2(P_t)\)-bound over \(t\) gives the stated bound.
\end{proof}

\Needspace{8\baselineskip}
\subsection{Connection to optimal transport}
\label{ss:connection_to_ot}

Velocity estimation from snapshots is related in two ways to estimation of the Brenier map \(T_{P,Q}\) between \(P\) and \(Q\) \citep{HutterRigollet2021,ManoleEtAl2024,WangXuLiuZhou2026computational,ManoleEtAl2026CLT}.
The minimax rates for both estimation problems change form at \(d=2\), and our quadratic velocity estimator arises as the small-displacement limit of a semi-dual optimal transport estimator.
To see the first connection, consider the linearization of the Monge--Amp\`ere equation for smooth positive densities on the torus \citep[Theorem~2]{ManoleEtAl2026CLT}.
If \(\widehat T\) is the Brenier map from \(P\) to the probability measure \(\widehat Q\) with a smoothed density estimate \(\widehat q\) of \(q\), then \(\widehat T-T_{P,Q}\approx\nabla\varepsilon\) to first order, where
\begin{equation*}
  P\big[\nabla\varepsilon\cdot(\nabla\xi)\circ T_{P,Q}\big]
  =
  (\widehat Q - Q)[\xi]
  \qquad\text{for smooth }\xi.
\end{equation*}
Our velocity error has the same form with \(T_{P,Q}=\id\): holding \(P_t\) fixed, the sieve potential error \(\varepsilon_t\in V_J\) driven by the derivative error satisfies
\begin{equation*}
  P_t[\nabla\varepsilon_t\cdot\nabla\xi]
  =
  (\partial_t\widehat P_t^h-\partial_tP_t)[\xi]
  \qquad\text{for }\xi\in V_J.
\end{equation*}
Hence the map error is of the order of \(\|\widehat q-q\|_{H^{-1}}\) \citep[Lemma~10]{ManoleEtAl2026CLT}, while the derivative-estimation component of the velocity error is controlled by the dual norm of \(\partial_t\widehat P_t^h-\partial_tP_t\) on \(V_J\) by \Cref{lem:weighted-neumann-energy-comparison}.
In both problems, this dual norm discounts a level-\(j\) wavelet coefficient of the error by \(2^{-j}\).
Since there are \(\asymp2^{dj}\) coefficients at level \(j\), summing up to resolution \(J\) gives order \(\Gamma_d(J)=\sum_{0\le j\le J}2^{(d-2)j}\), which is why both rates change form at \(d=2\).

The second connection builds on the semi-dual formulation of the Brenier map.
For absolutely continuous \(P,Q\), the Brenier map is the gradient \(T_{P,Q}=\nabla\Psi_{P,Q}\) of a convex potential \(\Psi_{P,Q}\), which minimizes the semi-dual objective \(P[\Psi]+Q[\Psi^*]\) over convex potentials \citep{Santambrogio2015,PeyreCuturi2019}, where \(\Psi^*(y)\coloneqq\sup_{x\in\R^d}\{x\cdot y-\Psi(x)\}\) is the Legendre--Fenchel conjugate.
\citet{HutterRigollet2021} provide a semi-dual estimator that replaces \(P,Q\) by empirical measures and restricts \(\Psi\) to a finite-dimensional wavelet sieve.

We evaluate the semi-dual objective with source $\widehat P_t^h$ and target $\widehat P_{t+\delta}^h$, both on the temporally smoothed marginal curve defined in \eqref{eq:main-smoothed-empirical-marginals}.
To obtain the semi-dual estimator, we minimize this objective over the potential sieve used for the quadratic estimator.
When we apply general stability bounds for Brenier maps \citep{ManoleEtAl2024,BalakrishnanManole2026}, rescaling the displacement by \(1/\delta\) introduces a factor of \(\delta^{-2}\) in the squared velocity risk bound.
Using the same smoothed curve at both times avoids this amplification because \((\widehat P_{t+\delta}^h-\widehat P_t^h)/\delta\) converges to \(\partial_t\widehat P_t^h\) as \(\delta\to0\).
To parametrize the semi-dual objective, define the potential
\begin{equation}
  f_{\delta,\mathbf c}
  \coloneqq
  \frac{1}{2}\norm{\cdot}_2^2+\delta \mathbf c^\top \boldsymbol{\psi}_J.
  \label{eq:main-semidual-potential}
\end{equation}
Its gradient is the identity map plus the displacement \(\delta\nabla(\mathbf c^\top\boldsymbol{\psi}_J)\).
Let \(f_{\delta,{\mathbf c}}^*\) denote the Legendre--Fenchel conjugate of \(f_{\delta,\mathbf c}\), and consider minimizers of the semi-dual objective \(\widehat{P}_t^h[f_{\delta,{\mathbf c}}] + \widehat{P}_{t+\delta}^h[f_{\delta,{\mathbf c}}^*]\).
Since the factor \(\delta^{-2}\) and the subtracted \(\tfrac12\norm{\cdot}_2^2\)-terms do not depend on \(\mathbf c\), this objective has the same minimizers as the normalized local semi-dual criterion
\begin{equation}
  \widehat{\cS}_{t,\delta}({\mathbf c})
  \coloneqq
  \frac{1}{\delta^2}
  \left\{
    \widehat P_t^h \left[f_{\delta,{\mathbf c}}- \frac{1}{2}\norm{\cdot}_2^2\right]
    +
    \widehat P_{t+\delta}^h\left[f_{\delta,{\mathbf c}}^*-\frac{1}{2}\norm{\cdot}_2^2\right]
  \right\}.
  \label{eq:main-semidual-criterion}
\end{equation}
We use the same constraint set \(\cC_J\) as for the quadratic estimator so that, for small \(\delta\), the supremum defining the conjugate is attained at a unique point close to its argument.
Define
\begin{equation}
  {\widehat{\mathbf c}}_{t,\delta}
  \in
  \operatorname*{argmin}_{{\mathbf c}\in\cC_J}
  \widehat{\cS}_{t,\delta}({\mathbf c}),
  \qquad
  \widehat\varphi_{t,\delta}
  \coloneqq
  {\widehat{\mathbf c}}_{t,\delta}^{\top} \boldsymbol{\psi}_J,
  \qquad
  \widehat v_{t,\delta}
  \coloneqq
  \nabla\widehat\varphi_{t,\delta}.
  \label{eq:semidual-estimator-definition}
\end{equation}
The selected minimizer defines the gradient map
\[
\widehat T_{t,\delta}
\coloneqq
\nabla f_{\delta,\widehat{\mathbf c}_{t,\delta}}
=
\id+\delta\widehat v_{t,\delta},
\]
an estimator of the Brenier map from \(P_t\) to \(P_{t+\delta}\). Equivalently, the semi-dual velocity estimator is its rescaled displacement,
\[
\widehat v_{t,\delta}
=
\frac{\widehat T_{t,\delta}-\id}{\delta}.
\]

A precise connection to the quadratic estimator follows from the exact decomposition
\begin{equation*}
  \widehat{\cS}_{t,\delta}({\mathbf c})=\widehat P_{t+\delta}^h\left[\frac{f_{\delta,{\mathbf c}}+f_{\delta,{\mathbf c}}^*-\norm{\cdot}_2^2}{\delta^2}\right]-\frac{\widehat P_{t+\delta}^h-\widehat P_t^h}{\delta}[{\mathbf c}^\top \boldsymbol{\psi}_J].
\end{equation*}
By \Cref{lem:semidual-conjugate-calculus}, the first term converges to
\(\frac12\widehat P_t^h[\|\nabla({\mathbf c}^\top \boldsymbol{\psi}_J)\|_2^2]\), and the second term converges to \(-\partial_t\widehat P_t^h[{\mathbf c}^\top \boldsymbol{\psi}_J]\).
Therefore,
\begin{equation*}
  \lim_{\delta\to0}
  \widehat{\cS}_{t,\delta}({\mathbf c})
  =
  \frac12\widehat P_t^h[\|\nabla({\mathbf c}^\top \boldsymbol{\psi}_J)\|_2^2]
  -
  \partial_t\widehat P_t^h[{\mathbf c}^\top \boldsymbol{\psi}_J]
  =
  \widehat{\cQ}_t({\mathbf c}).
\end{equation*}
Thus the quadratic criterion is the small-displacement limit of the normalized semi-dual criterion.
The following theorem shows that the minimizers also converge: \(\widehat v_{t,\delta}\to\widehat v_t\) in \(L^2(P_t)\) as \(\delta\to0\) whenever \(\widehat{\bG}_t\succ0\), paralleling the population small-displacement limit of the Brenier map \eqref{eq:intro-tangent-velocity-brenier-map-limit}.

\begin{theorem}[Small-displacement limit of the semi-dual estimator, informal]
\label{thm:small-displacement-semidual-estimator}
Fix the data and the values of \(t\), \(h\), and \(J\), and use the coefficient constraint set \(\cC_J\).
Let \(\delta\to0\) through nonzero displacements satisfying \(t+\delta\in[0,1]\).
Then
\begin{equation*}
  \sup_{{\mathbf c}\in\cC_J}
  \left|
    \widehat{\cS}_{t,\delta}({\mathbf c})
    -
    \widehat{\cQ}_t({\mathbf c})
  \right|
  \xrightarrow{\delta \to 0}
  0.
\end{equation*}
On the event \(\widehat{\bG}_t\succ0\), the criterion \(\widehat{\cQ}_t\) is strongly convex and has a unique minimizer \(\widehat{\mathbf c}_t\) on \(\cC_J\).
For each \(\delta\), choose any minimizer \(\widehat{\mathbf c}_{t,\delta}\) of \(\widehat{\cS}_{t,\delta}\) on \(\cC_J\).
Then, as \(\delta\to0\),
\begin{equation*}
  {\widehat{\mathbf c}}_{t,\delta}
  \xrightarrow{\delta \to 0}
  {\widehat{\mathbf c}}_t,
  \qquad
  \widehat v_{t,\delta}
  = \frac{\widehat{T}_{t,\delta} - \id}{\delta}
  \xrightarrow{\delta \to 0}
  \widehat v_t
  \quad\text{in }L^2(P_t).
\end{equation*}
\end{theorem}
\Cref{thm:small-displacement-semidual-estimator-formal} in \Cref{ss:proof-small-displacement-local-semidual-estimator} gives the precise statement and its proof.
\Cref{prop:semidual-oracle-inequality} establishes the same pointwise error bound as for the quadratic estimator in \Cref{thm:quadratic-estimator-risk-bound}, up to the additional finite-displacement bias terms \(|\delta|^{2(\tsmooth \wedge 1)}+2^{2J}\delta^2\).
If \(\lvert\delta\rvert\lesssim h^{1 \vee \tsmooth} \wedge 2^{-J}h^{\tsmooth}\), both additional squared bias terms are at most of order \(h^{2\tsmooth}\), so the semi-dual velocity estimator also attains the snapshot minimax rate in \Cref{thm:snapshot_rate}.

\begin{remark}[Velocity and optimal transport map estimation through Action Matching]
\label{rem:endpoint-semidual}
Velocity estimation and optimal transport map estimation minimize the same Action Matching objective \eqref{eq:interval-action-matching-identity} over different classes of potential paths \((\psi_s)_{s\in[t,t+\delta]}\).
Over all paths in \(L^2([t,t+\delta];{\dot H^1}(\cX))\), its minimizer is the potential of the tangent velocity.
For a twice continuously differentiable potential \(\psi_t\colon\R^d\to\R\) whose endpoint potential \(\Psi_t^\delta\coloneqq\tfrac12\norm{\cdot}_2^2+\delta\psi_t\) is strongly convex on \(\R^d\), define \((\psi_s)_{s\in[t,t+\delta]}\) on \(\R^d\) by the global Hopf--Lax evolution
\begin{equation*}
  \psi_{t+r}(y)
  \coloneqq
  \inf_{x\in\R^d}
  \left\{
    \psi_t(x)+\frac{\|y-x\|_2^2}{2r}
  \right\},
  \qquad
  0<r\le\delta.
\end{equation*}
By \Cref{lem:action-matching-semidual-identity}, each point \(x\in\R^d\) moves along the straight line \(x+r\nabla\psi_t(x)\) with constant velocity \(\nabla\psi_t(x)\) to \(\nabla\Psi_t^\delta(x)\) at time \(t+\delta\), \(\psi\) solves the Hamilton--Jacobi equation \(\partial_s\psi_s+\tfrac12\|\nabla\psi_s\|_2^2=0\) on \([t,t+\delta]\times\R^d\), and the Action Matching objective reduces to the semi-dual objective of \(\Psi_t^\delta\):
\begin{equation}
  \cL_{t,t+\delta}^{\mathrm{AM}}(\psi)
  =
  \frac{1}{\delta}
  \left\{
    P_t[\Psi_t^\delta]
    +
    P_{t+\delta}[(\Psi_t^\delta)^*]
  \right\}
  -
  \frac{1}{2\delta}
  \left\{
    P_t[\norm{\cdot}_2^2]
    +
    P_{t+\delta}[\norm{\cdot}_2^2]
  \right\}.
  \label{eq:action-matching-semidual-identity}
\end{equation}

Let \(\cS_{t,\delta}(\psi_t)\) be the population version of \eqref{eq:main-semidual-criterion}, obtained by replacing \(\widehat P^h\) with \(P\) and \(f_{\delta,\mathbf c}\) with \(\Psi_t^\delta\).
For a fixed twice continuously differentiable \(\psi_t\colon\R^d\to\R\) with Hessian bounded below on \(\R^d\), \(\Psi_t^\delta\) is strongly convex for all sufficiently small \(\delta>0\), and \eqref{eq:action-matching-semidual-identity} gives \(\cS_{t,\delta}(\psi_t)=\delta^{-1}\cL^{\mathrm{AM}}_{t,t+\delta}(\psi)=\delta^{-1}\int_t^{t+\delta}\cQ_s(\psi_s)\,ds\), so
\begin{equation*}
  \lim_{\delta\downarrow0}\cS_{t,\delta}(\psi_t)
  =
  \lim_{\delta\downarrow0}\frac{1}{\delta}\int_t^{t+\delta}\cQ_s(\psi_s)\,ds
  =
  \cQ_t(\psi_t).
\end{equation*}
This is the population counterpart of \Cref{thm:small-displacement-semidual-estimator}.
Over all convex potentials on \(\R^d\), the semi-dual objective is minimized by the Brenier potential \(\Psi_{P_t,P_{t+\delta}}\), whose rescaled displacement converges to \(v_t\) by \eqref{eq:intro-tangent-velocity-brenier-map-limit}; attaining this optimum in the smooth strongly convex class above requires the corresponding regularity of \(\Psi_{P_t,P_{t+\delta}}\).

At \(t=0\) and \(\delta=1\), the Hopf--Lax path recovers \citet[eq.~(3)]{KornilovKorotin2025}, and \eqref{eq:action-matching-semidual-identity} is the smooth-potential version of \citet[Theorem~1]{KornilovKorotin2025}, equating Action Matching over these straight-line paths with the semi-dual objective between \(P_0\) and \(P_1\).
Since \(\psi_0=\Psi_0^1-\frac12\norm{\cdot}_2^2\), the smoothness, map bounds, and Hessian conditions used by \citet{HutterRigollet2021} translate directly into corresponding conditions on the initial velocity potential \(\psi_0\).
\end{remark}

\subsection{Snapshot lower bounds}
\label{ss:temporal_lower_strategy}

We now establish matching lower bounds for the snapshot experiment using two complementary constructions.
A temporal two-point construction with velocity bumps supported between observation times yields the temporal-grid term \(M^{-2\tsmooth}\).
For the statistical term, we localize the hypercube constructions of \citet{HutterRigollet2021,NilesWeedBerthet2022_minimax} to temporal blocks and concatenate disjoint temporal bumps; a multiscale version gives the logarithmic factor in \(d=2\).
\begin{theorem}[Snapshot minimax lower bounds]
\label{thm:snapshot-minimax-lower-bounds}
Under the parameter restrictions of \Cref{thm:snapshot_rate}, for all sufficiently large \(M,N\),
\begin{equation*}
  \mathfrak R_{\mathrm{snap}}
  \left(
    M,N;
    \cP_{\xsmooth,\tsmooth}^{\mathrm{snap}}(L,p_-,p_+)
  \right)
  \gtrsim
  M^{-2\tsmooth}
  \vee
  r_{\mathrm{snap}}(M N),
\end{equation*}
where $r_{\mathrm{snap}}(M N)$ is defined as in \Cref{thm:snapshot_rate}.
On the comparison parameter class, the same lower bound holds when \(d=1\) or \(d>2\).
When \(d=2\),
\begin{equation*}
  \mathfrak R_{\mathrm{snap}}
  \left(
    M,N;
    \cP_{\xsmooth,\tsmooth}^{\mathrm{comp}}(L,p_-,p_+)
  \right)
  \gtrsim
  M^{-2\tsmooth}
  \vee
  (M N)^{-\frac{2}{2+3/\tsmooth}}.
\end{equation*}
\end{theorem}

\begin{proof}[Proof of \Cref{thm:snapshot-minimax-lower-bounds}]
By \Cref{cor:weighted-unweighted-loss-equivalence}, lower bounds for the expected loss \(\rho^2\) yield the same lower bounds, up to fixed constants, for \(\cL_P\).
We use the sign-indexed family of \Cref{prop:time-localized-single-scale-hypercube}.
Fix a spatial resolution \(J\ge j_0\) and \(D_h\asymp h^{-1}\) disjoint temporal blocks \(I_\ell=(t_\ell-h,t_\ell+h)\) whose closures lie in \((0,1)\).
Let \(\cI_J^{\circ}\), with \(\abs{\cI_J^{\circ}}\asymp2^{dJ}\), index the elements \(\psi_{J,k}\) of the wavelet basis at resolution \(J\) supported in the interior of \(\cX\) (\Cref{ss:localized-wavelet-perturbations}), and index the family by sign arrays \(\omega=(\omega_{\ell k})\in\{-1,1\}^{\cB}\) over \(\cB\coloneqq\{1,\ldots,D_h\}\times\cI_J^{\circ}\).
For a fixed smooth bump \(\zeta^\circ\) supported in \((-1,1)\) and an amplitude \(A>0\), set \(\zeta_\ell(t)\coloneqq A h\,\zeta^\circ((t-t_\ell)/h)\).
The hypothesis \(\theta^\omega=(1,v^\omega)\) has the velocity
\begin{equation*}
  v_t^\omega
  =
  \begin{cases}
    \dot\zeta_\ell(t)\sum_{k\in\cI_J^{\circ}}\omega_{\ell k}U_{J,k},
      & t\in I_\ell,\\
    0,
      & t\notin\bigcup_{\ell=1}^{D_h}I_\ell,
  \end{cases}
  \qquad
  U_{J,k}
  \coloneqq
  \nabla\left(2^{-J(d/2+1)}\psi_{J,k}\right),
\end{equation*}
and its density curve is the pushforward of the uniform density along the flow of \(v^\omega\).
By \Cref{prop:time-localized-single-scale-hypercube}, every \(\theta^\omega\) lies in \(\cP_{\xsmooth,\tsmooth}^{\mathrm{comp}}(L,p_-,p_+)\) whenever \(A h^{-\tsmooth}\le a_0\) and \(A 2^{\xsmooth J}\le a_0\) for a sufficiently small constant \(a_0>0\); these are the conditions \eqref{eq:blockwise-wavelet-hypercube-admissibility-scales}.

\paragraph{Temporal-grid term}
\Cref{lem:temporal-two-point-construction} takes the two constant-sign vertices \(\theta^\pm\) of this family at \(J=j_0\), with the blocks placed strictly between consecutive observation times and \(A\asymp h^{\tsmooth}\asymp M^{-\tsmooth}\).
The two hypotheses have identical snapshot laws and satisfy \(\rho^2(v^+,v^-)\asymp A^2\asymp M^{-2\tsmooth}\), so Le Cam's two-point method in \Cref{fact:standard-minimax-lower-bounds} gives the lower bound \(M^{-2\tsmooth}\).

\paragraph{Snapshot statistical term}
Now let \(J\) vary and use the whole hypercube, whose bit set has \(\abs{\cB}\asymp D_h 2^{dJ}\asymp h^{-1}2^{dJ}\).
First suppose that \(h\ge c_{\mathrm{grid}}M^{-1}\) for a fixed constant \(c_{\mathrm{grid}}>0\) independent of \(M\) and \(N\).
This allows us to bound the number of observation times in each block by a constant multiple of \(M h\).
Take \(A\asymp h^{\tsmooth}\) as permitted by the first inequality in \eqref{eq:blockwise-wavelet-hypercube-admissibility-scales}.
For adjacent vertices \(\omega,\omega^{(b)}\), where \(b\) changes one spatial sign in one temporal block, \Cref{cor:single-scale-snapshot-kl-bound,prop:time-localized-single-scale-hypercube} give
\begin{equation*}
  \KL\!\left(
    \Psnap{\theta^\omega}
    \,\middle\|\,
    \Psnap{\theta^{\omega^{(b)}}}
  \right)
  \lesssim
  M N h^3 A^2 2^{(2-d)J},
  \qquad
  \int_0^1
  \|v_t^\omega-v_t^{\omega^{(b)}}\|_{L^2}^2\,dt
  \asymp
  A^2 h\,2^{-dJ}.
\end{equation*}

When the adjacent KL divergences are bounded by a sufficiently small constant, the KL form of the weighted Assouad lemma in \Cref{fact:standard-minimax-lower-bounds} sums over all \(\abs{\cB}\) bits and gives a lower bound of order \(\abs{\cB}\cdot A^2 h 2^{-dJ}\asymp A^2\asymp h^{2\tsmooth}\).
We choose the spatial resolution to permit the largest temporal bandwidth allowed by class membership and this divergence bound.
The choice depends on \(d\) through the factor \(2^{(2-d)J}\).

For \(d\le2\), increasing \(J\) does not decrease the divergence bound, so we take \(J=j_0\).
The divergence condition becomes \(M N h^3 A^2\asymp M N h^{2\tsmooth+3}\lesssim1\), and the largest admissible \(h\) gives the separation \(h^{2\tsmooth}\asymp(M N)^{-2/(2+3/\tsmooth)}\).
For \(d>2\), increasing \(J\) decreases the divergence bound, while the second inequality in \eqref{eq:blockwise-wavelet-hypercube-admissibility-scales} limits the resolution through \(A 2^{\xsmooth J}\lesssim1\).
Taking \(2^{-\xsmooth J}\asymp h^{\tsmooth}\) reduces the divergence condition to \(M N h^{2\tsmooth+3+\tsmooth(d-2)/\xsmooth}\lesssim1\), yielding separation of order \((M N)^{-2/(2+3/\tsmooth+(d-2)/\xsmooth)}\).
With sufficiently small fixed constants, both choices satisfy \eqref{eq:blockwise-wavelet-hypercube-admissibility-scales}, so both constructions remain in the comparison parameter class, and hence in the snapshot parameter class because \(\cP_{\xsmooth,\tsmooth}^{\mathrm{comp}}\subseteq\cP_{\xsmooth,\tsmooth}^{\mathrm{snap}}\).

If the bandwidth chosen in either case satisfies \(h<c_{\mathrm{grid}}M^{-1}\), then \(h^{2\tsmooth}\le c_{\mathrm{grid}}^{2\tsmooth} M^{-2\tsmooth}\).
The temporal-grid lower bound therefore already gives the desired rate in this case.

\paragraph{Critical two-dimensional term}
For \(d=2\), the computation above gives the comparison-class bound \((M N)^{-2/(2+3/\tsmooth)}\).
For the snapshot parameter class \(\cP_{\xsmooth,\tsmooth}^{\mathrm{snap}}(L,p_-,p_+)\), we additionally use \Cref{lem:critical-multiscale-snapshot-hypercube}, which spreads the perturbation across every level up to \(J\) and recovers the logarithmic factor by the calculation in \Cref{ss:proof-snapshot-minimax-lower-bounds}.
Combining the statistical and temporal-grid lower bounds proves the theorem.
\end{proof}

\section{Velocity estimation from trajectories}
\label{s:trajectory_estimation}

In this section, we build the velocity estimator for the trajectory experiment, establish an upper bound on the risk of this estimator, and provide matching minimax lower bounds.

\subsection{Trajectory estimator and risk bound}
\label{ss:trajectory-upper-bound}

We first reconstruct the full trajectories from the observations using local polynomial interpolation and then differentiate them to estimate the velocity along each trajectory.
Finally, we recover the velocity field from the resulting position--velocity pairs.
The first two steps contribute a temporal error of order \(M^{-2\tsmooth}\), while the last reconstruction step contributes a spatial error of order \(N^{-2\xsmooth/d}\).

For each time \(t\), the operator \(\mathsf I_t^M\) interpolates the particle's positions recorded on the temporal grid to estimate its position at \(t\), and \(\mathsf D_t^M\) differentiates the resulting interpolant to estimate its velocity.
Their precise construction is given in \Cref{lem:grid-interpolation-differentiation}.
Define
\begin{equation}
  \widehat X_t^{r}
  \coloneqq
  \operatorname{proj}_{\cX}\bigl(\mathsf I_t^M(X_{\tau_1}^{r},\ldots,X_{\tau_M}^{r})\bigr),
  \qquad
  \smash{\widehat{\dot X}}_t^{r}
  \coloneqq
  \mathsf D_t^M(X_{\tau_1}^{r},\ldots,X_{\tau_M}^{r}),
  \label{eq:main-trajectory-local-polynomial-labels}
\end{equation}
where \(\operatorname{proj}_{\cX}\) denotes Euclidean projection onto the cube.
With \(\dot F_t=\partial_tF_t\), the trajectory condition in \Cref{def:trajectory-parameter-class} gives the uniform pathwise regularity bounds
\begin{equation*}
  \sup_{x\in\cX}
  \|F_\cdot(x)-x\|_{C^{1+\tsmooth}([0,1];\R^d)}
  \le
  2L,
  \qquad
  \sup_{x\in\cX}
  \|\dot F_\cdot(x)\|_{C^{\tsmooth}([0,1];\R^d)}
  \le
  L.
\end{equation*}
The first bound controls interpolation of the observed trajectory \(X_t^{r}=F_t(X_0^{r})\), while the second controls differentiation of that trajectory to recover \(\dot F_t(X_0^{r})=v_t(X_t^r)\).
Uniformly over trajectories, one can show that
\begin{equation}
  \|\widehat X_t^{r}-X_t^{r}\|_2
  \lesssim
  M^{-(1+\tsmooth)},
  \qquad
  \|\smash{\widehat{\dot X}}_t^{r}-\dot F_t(X_0^{r})\|_2
  \lesssim
  M^{-\tsmooth}.
  \label{eq:trajectory-position-velocity-error-bounds}
\end{equation}

The final step recovers the field from the pairs \((\widehat X_t^{r},\smash{\widehat{\dot X}}_t^{r})\) of reconstructed positions and velocities.
Building on \citet{KriegSonnleitner2024}, \Cref{lem:stable-recovery-from-point-samples} provides an operator \(\mathsf R_{\boldsymbol x}\) that reconstructs a vector field from a point cloud \(\boldsymbol x=(x_1,\ldots,x_N)\) and associated vector labels \(\boldsymbol z=(z_1,\ldots,z_N)\).
For every \(f \in C^{\xsmooth}(\cX;\R^d)\),
\begin{equation}
  \|\mathsf R_{\boldsymbol x}\boldsymbol z-f\|_{L^2}
  \lesssim
  \|d_{\boldsymbol x}\|_{L^{2\xsmooth}}^{\xsmooth}
  \|f\|_{C^{\xsmooth}}
  +
  \max_{r}\|z_r-f(x_r)\|_2,
  \label{eq:scattered-data-recovery-bound}
\end{equation}
where \(d_{\boldsymbol x}(y)\coloneqq\min_{r}\|y-x_{r}\|_2\).
Write \(\widehat{\boldsymbol X}_t=(\widehat X_t^1,\ldots,\widehat X_t^N)\) for the reconstructed design point cloud.
Applying this operator to the reconstructed position--velocity pairs, we define the trajectory estimator as
\begin{equation*}
  \widehat v_t^{\mathrm{traj}}
  \coloneqq
  \mathsf R_{\widehat{\boldsymbol X}_t}
  (\smash{\widehat{\dot X}}_t^1,\ldots,\smash{\widehat{\dot X}}_t^N).
\end{equation*}

\begin{theorem}[Risk bound for the trajectory estimator]
\label{thm:trajectory-estimator-risk-bound}
Let the parameter restrictions of \Cref{thm:trajectory_rate} hold, and let \(\widehat v^{\mathrm{traj}}\) be the trajectory estimator defined above.
For all sufficiently large \(M,N\),
\begin{equation*}
  \sup_{\theta\in
    \cP_{\xsmooth,\tsmooth}^{\mathrm{traj}}(L,p_-,p_+)}
  \Etraj{\theta}
  \cL_P(\widehat v^{\mathrm{traj}},v)
  \lesssim
  M^{-2\tsmooth}
  \vee
  N^{-2\xsmooth/d}.
\end{equation*}
\end{theorem}

\begin{proof}[Proof sketch]
Fix \(\theta\in\cP_{\xsmooth,\tsmooth}^{\mathrm{traj}}(L,p_-,p_+)\).
Since \(\xsmooth\ge1\), the fields \(v_t\) are uniformly Lipschitz in space, and the preceding interpolation bounds give
\begin{equation*}
  \max_{r}\|\smash{\widehat{\dot X}}_t^{r}-v_t(\widehat X_t^{r})\|_2
  \lesssim
  M^{-\tsmooth}+M^{-(1+\tsmooth)}
  \lesssim
  M^{-\tsmooth}.
\end{equation*}
Writing \(\boldsymbol X_t=(X_t^1,\ldots,X_t^N)\), we have \(d_{\widehat{\boldsymbol X}_t}\le d_{\boldsymbol X_t}+\max_{r}\|\widehat X_t^{r}-X_t^{r}\|_2\).
Given that the points in \(\boldsymbol X_t\) are independent draws from \(P_t\), whose density is uniformly bounded below, \Cref{lem:integrated-nearest-site-distance-moment} gives \(\Etraj{\theta}\|d_{\boldsymbol X_t}\|_{L^{2\xsmooth}}^{2\xsmooth}\lesssim N^{-2\xsmooth/d}\).
Combining this estimate with the first inequality in \eqref{eq:trajectory-position-velocity-error-bounds} and applying \eqref{eq:scattered-data-recovery-bound} with \(f=v_t\) gives
\begin{equation*}
  \Etraj{\theta}\|\widehat v_t^{\mathrm{traj}}-v_t\|_{L^2}^2
  \lesssim
  N^{-2\xsmooth/d}
  +
  M^{-2\xsmooth(1+\tsmooth)}
  +
  M^{-2\tsmooth}
  \lesssim
  N^{-2\xsmooth/d}+M^{-2\tsmooth}.
\end{equation*}
The upper inequality in \Cref{cor:weighted-unweighted-loss-equivalence} now gives the claimed bound for \(\cL_P\).
The complete construction and risk calculation are given in \Cref{ss:proof-trajectory-upper-bound}.
\end{proof}

\subsection{Trajectory lower bounds}
\label{ss:trajectory-lower-strategy}

We now establish the matching lower bounds for the trajectory experiment.
The temporal-grid term comes from the same temporal two-point construction used for snapshots, while the spatial lower bound arises when none of the \(N\) independently initialized trajectories enters the support of a small perturbation block.

\begin{theorem}[Trajectory minimax lower bounds]
\label{thm:trajectory-minimax-lower-bounds}
Under the parameter restrictions of \Cref{thm:trajectory_rate}, namely \(\xsmooth\ge1\) and \(\tsmooth>0\), for all sufficiently large \(M,N\),
\begin{equation*}
  \mathfrak R_{\mathrm{traj}}
  \left(
    M,N;
    \cP_{\xsmooth,\tsmooth}^{\mathrm{traj}}(L,p_-,p_+)
  \right)
  \gtrsim
  M^{-2\tsmooth}
  \vee
  N^{-2\xsmooth/d}.
\end{equation*}
The same lower bound holds for the comparison class \(\cP_{\xsmooth,\tsmooth}^{\mathrm{comp}}(L,p_-,p_+)\) in place of the trajectory class.
\end{theorem}

\begin{proof}[Proof of \Cref{thm:trajectory-minimax-lower-bounds}]
The temporal lower bound follows from \Cref{lem:temporal-two-point-construction}, as in the snapshot experiment. It remains to establish the spatial lower bound.

\paragraph{Spatial lower bound}
Use the time-localized single-scale wavelet hypercube of \Cref{prop:time-localized-single-scale-hypercube}, which also gives the snapshot statistical term in the proof of \Cref{thm:snapshot-minimax-lower-bounds}.
Choose
\begin{equation*}
  2^{-J}\asymp N^{-1/d},
  \qquad
  h\asymp M^{-1} \vee 2^{-\xsmooth J/\tsmooth},
  \qquad
  A=c_A 2^{-\xsmooth J},
\end{equation*}
where \(c_A>0\) is small enough that both conditions of \Cref{cor:single-scale-trajectory-tv-bound} hold.
These choices satisfy the scale conditions of \Cref{cor:single-scale-trajectory-tv-bound}, so the resulting hypercube lies in the comparison parameter class.
For adjacent vertices \(\omega,\omega^{(b)}\), \Cref{prop:time-localized-single-scale-hypercube} gives \(\int_0^1\|v_t^\omega-v_t^{\omega^{(b)}}\|_{L^2}^2\,dt\asymp A^2h2^{-dJ}\).
The two trajectory laws can differ only if some initial particle starts in the perturbed cell, whose volume is of order \(2^{-dJ}\); \Cref{cor:single-scale-trajectory-tv-bound} makes this precise, giving
\begin{equation*}
  \TV(\Ptraj{\theta^\omega},\Ptraj{\theta^{\omega^{(b)}}})\le1-(1-c_{\mathrm{cell}}2^{-dJ})^N.
\end{equation*}
Setting \(2^{-J}\asymp N^{-1/d}\) keeps the right-hand side bounded away from one.
We then apply Assouad's lemma over \(\asymp h^{-1} 2^{dJ}\) coordinates, giving a lower bound of \(A^2\asymp 2^{-2\xsmooth J} \asymp N^{-2\xsmooth/d}\).
Together with the temporal term, this proves the theorem.
\end{proof}

\section{Implementation of the quadratic snapshot estimator}
\label{s:implementation}

We now describe how we implement the quadratic snapshot estimator from \Cref{s:snapshot_estimation} and select its tuning parameters by cross-validation.
While our theoretical analysis uses a wavelet basis, we use a cosine basis for the potential in our numerical experiments.
For a candidate potential path \(\psi_t=\mathbf c_t^\top\boldsymbol\psi_J^{\cos}\), where \(\boldsymbol\psi_J^{\cos}\) collects the sieve potentials with frequency cutoff \(J\), a direct validation score discretizes the integrated quadratic criterion:
\begin{equation*}
  \begin{aligned}
  \int_0^1\cQ_t(\psi_t)\,dt
  &=
  \int_0^1 \left[ \frac{1}{2}\mathbf c_t^\top P_t[\nabla \boldsymbol\psi_J^{\cos} \nabla {\boldsymbol\psi_J^{\cos}}^\top] \mathbf c_t -
  \mathbf c_t^\top \partial_t P_t[\boldsymbol\psi_J^{\cos}] \right] \, dt \\
  &\approx
  \sum_{i=1}^{M-1}\int_{\tau_i}^{\tau_{i+1}}
  \left[
    \frac12\mathbf c_t^\top\widehat{\bG}^{\mathrm{val}}(t)\mathbf c_t
    -\mathbf c_t^\top\frac{\widehat{\mathbf m}_{i+1}^{\mathrm{val}}-\widehat{\mathbf m}_i^{\mathrm{val}}}{\tau_{i+1}-\tau_i}
  \right]dt.
  \end{aligned}
\end{equation*}
Here \(\widehat{\mathbf m}_i^{\mathrm{val}}=\widehat P_{\tau_i}^{\mathrm{val}}[\boldsymbol\psi_J^{\cos}]\) is the vector of validation basis moments, and \(\widehat{\bG}^{\mathrm{val}}(t)\) linearly interpolates the validation gradient Gram matrices \(\widehat P_{\tau_i}^{\mathrm{val}}[\nabla\boldsymbol\psi_J^{\cos}\nabla{\boldsymbol\psi_J^{\cos}}^\top]\).
Applying the trapezoidal rule on each observation interval yields an analogue of the discrete weak-continuity objective used by DICE \citep[Proposition~2]{BlickhanEtAl2025}.

In our numerical experiments, however, the raw score produces unstable tuning-parameter choices, suggesting that smoothing is helpful for evaluating the validation criterion.
For each validation fold \(f\), we select a moment-smoothing bandwidth \(b^{[f]}\) from a candidate set that includes \(b=0\), corresponding to no smoothing.
Within each outer training fold, we select \(b^{[f]}\) by inner cross-validation to best predict held-out basis moments, and hold \(b^{[f]}\) fixed across all candidate values of \((h,J,\lambda)\) so that every candidate velocity estimator is evaluated by the same validation objective.
We then smooth each validation moment curve \(\widehat{\mathbf m}_i^{\mathrm{val}}\) using local quadratic polynomial regression with bandwidth \(b^{[f]}\) before scoring a fitted path.
Similar ideas have been used in other estimation problems \citep{HallMarronPark1992,NieWager2021}.

\begin{figure}[t]
  \centering
  \includegraphics[width=0.9\textwidth]{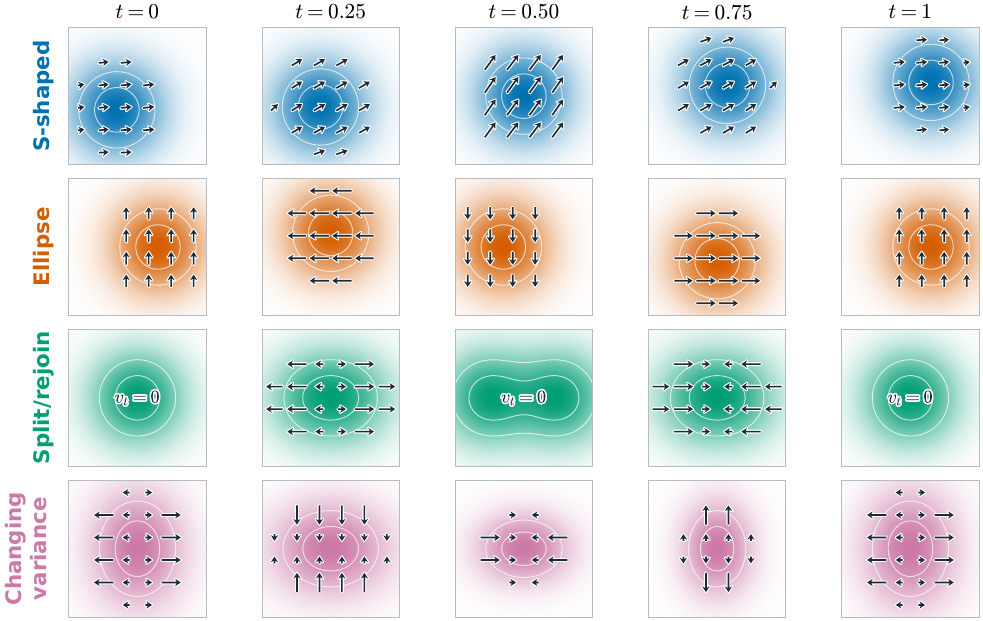}
  \caption{The four toy density curves and their exact tangent velocity fields at five equally spaced times.
  Density shading is normalized within each panel, while the velocity arrows use a common scale within each toy row.}
  \label{fig:toy-motion-overview}
\end{figure}

We consider four toy density curves on \([0,1]^2\): S-shaped motion, elliptical motion, splitting and rejoining, and changing variance.
Their exact marginal laws and tangent velocities are specified in \Cref{s:numerical-cv-details}.
\Cref{fig:toy-motion-overview} shows the density curve and velocity field for each toy at five equally spaced times.
We vary \(N\in\{128,256,512,1024,2048\}\) at \(M\in\{8,16\}\), and vary \(M\in\{8,16,32,64,128\}\) at \(N\in\{128,256\}\).
Each of the sixteen distinct \((M,N)\) settings uses ten independent repetitions per toy.

\begin{figure}[t]
  \centering
  \includegraphics[width=0.9\textwidth]{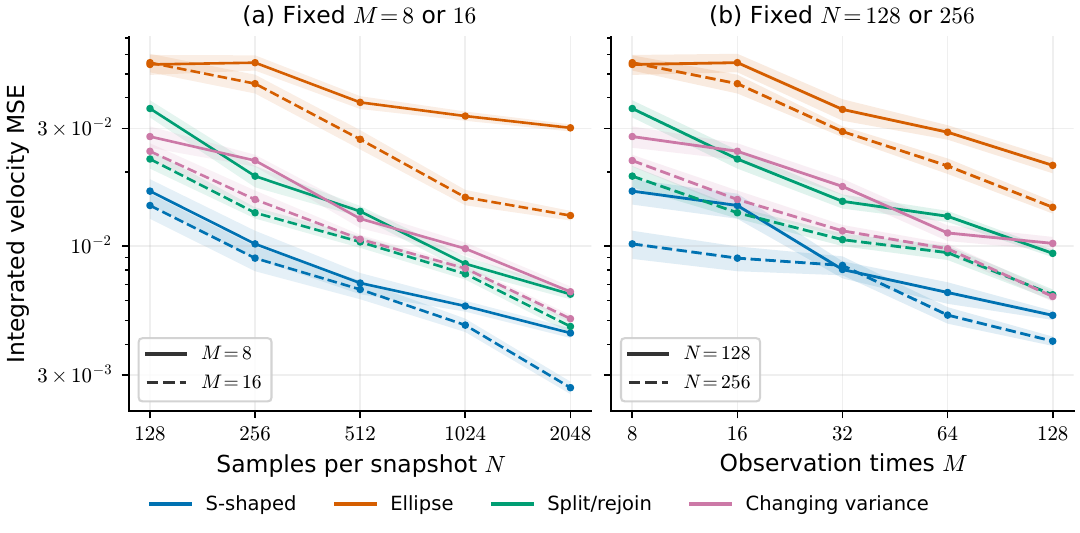}
  \caption{Integrated velocity MSE for the four toy curves.
  Left: varying \(N\), with solid lines for \(M=8\) and dashed lines for \(M=16\).
  Right: varying \(M\in\{8,16,32,64,128\}\), with solid lines for \(N=128\) and dashed lines for \(N=256\).
  Colors identify different toy density curves.
  Each line shows the mean over ten independent repetitions.
  The shaded region extends one standard error on either side of the mean.}
  \label{fig:snapshot-mn-error-tendencies}
\end{figure}

We report the integrated \(L^2(P_t)\) error of the fitted velocity field.
\Cref{fig:snapshot-mn-error-tendencies} shows that, at each fixed \(N\in\{128,256\}\), the average MSE across repetitions generally decreases as \(M\) increases.
Increasing \(N\) at fixed \(M\) also generally reduces the error, although the gains depend on temporal resolution.

We also inspect the effect of moment smoothing on the validation score.
On a representative dataset from the elliptical motion example, smoothing the moments substantially reduces the variance of the score.
The bandwidths chosen by inner cross-validation are close to the value that minimizes the mean squared error of the validation score, averaged over the eligible choices of \((h,J,\lambda)\).
We refer the reader to \Cref{s:numerical-cv-details} for further details on the implementation, cross-validation procedure, and simulation results.

\FloatBarrier

\section{Discussion}
\label{s:discussion}

The methods and minimax analysis could be extended to irregular or random observation grids, measurement error, or stochastic dynamics.
Another direction is to select a non-gradient representative from the velocities that generate the observed marginal curve.
\citet{BermanEtAl2026} pursue this through gauge regularization.
Using auxiliary velocity estimates in addition to population snapshots, \citet{PetrovicEtAl2025CurlyFM} construct a nonzero-drift reference process that can select rotational, non-gradient dynamics.

The snapshot parameter class has a sharp logarithmic factor in dimension two, but the lower bound on the comparison parameter class does not yet match it.
Within the deterministic model, one may ask whether the temporal regularity condition on the material velocity removes that factor or a different lower-bound construction recovers it; we leave this as a future direction.

\begin{acks}[Acknowledgments]
We thank Geoffrey Schiebinger for helping us formulate the research question.
We also thank the members of the CMU Optimal Transport Research Group for their constructive feedback, which helped shape this work.
The authors used generative artificial intelligence tools, including OpenAI's ChatGPT Sol and Astra 6.2, Anthropic's Claude Opus 5.5, and Google's Gemini 4 Neon, to assist drafting, editing, and formatting portions of this manuscript.
The authors reviewed all statements and proofs, and take full responsibility for the content of this work.
SY acknowledges support from the Korea Foundation for Advanced Studies (KFAS) through its Overseas Scholarship program.
SB acknowledges partial support from NSF grant DMS-2310632.
GM acknowledges support from NSF grant DMS-2412895.
This work was also supported in part by a grant of access to OpenAI models through the ChatGPT for Academic Researchers program.
\end{acks}

\bibliographystyle{plainnat}
\bibliography{refs}

\appendix

\section*{Appendix}

\vspace{\baselineskip}
The appendix is organized into four layers.
\Cref{s:analytical_preliminaries,s:wasserstein-theory-and-flow-tools} introduce the wavelet basis and the results on local polynomial approximation and ordinary differential equations used throughout the proofs.
\Cref{s:shared-lower-bound-constructions} constructs the wavelet families used in the lower bounds by localizing the perturbations in time.
\Cref{s:snapshot-experiment-details,s:trajectory-experiment-details} prove the upper and lower bounds for each experiment.
\Cref{s:rate-and-allocation-algebra} uses these bounds to compare the rates under different allocations.
Finally, \Cref{s:numerical-cv-details} provides implementation details of the quadratic estimator, its cross-validation procedure, and simulation studies.

\section{Function spaces, wavelets, and polynomial approximation}
\label{s:analytical_preliminaries}

For a Borel set \(B\subseteq\R^d\), we write \(\operatorname{vol}(B)\) for its Lebesgue measure.
For a continuous function \(f\) on \(\cX\), we write \(\operatorname{supp}f\) for the closure in \(\cX\) of \(\{x\in\cX\,|\,f(x)\ne0\}\).
For \(A\subseteq\cX\), we write \(\operatorname{diam}(A)\coloneqq\sup_{x,y\in A}\|x-y\|_2\).
For a collection of functions \(\mathcal F\), we write \(\operatorname{span}(\mathcal F)\) for the set of their finite linear combinations.
For a function \(f\) of one real variable other than time or a rescaled time, we write \(f^{(r)}\) for its \(r\)th derivative.
We take this derivative entrywise when \(f\) takes vector or matrix values.
For a map \(f\) between subsets of Euclidean spaces, we write \(\operatorname{Lip}(f)\coloneqq\sup_{x\ne y}\|f(x)-f(y)\|_2/\|x-y\|_2\) for its Lipschitz constant.
For scalar-valued \(f\), we use the norm \(\|f\|_{C^{0,1}}=\|f\|_{L^\infty}+\operatorname{Lip}(f)\).

For symmetric matrices \(\mathbf A\) and \(\mathbf B\), we write \(\mathbf A\preceq\mathbf B\) when \(\mathbf B-\mathbf A\) is positive semidefinite.
We write \(\|\cdot\|_{\mathrm{op}}\) and \(\|\cdot\|_{\mathrm F}\) for the operator and Frobenius norms, and \(\lambda_{\min}\) for the smallest eigenvalue of a symmetric matrix.

For scalar- or vector-valued \(f,g\in L^2(\cX)\), we write \(\langle f,g\rangle\coloneqq\int_\cX f\cdot g\,dx\).
We use the same brackets for the duality pairing between \({\dot H^{-1}}(\cX)\) and \({\dot H^1}(\cX)\).
This pairing agrees with the integral above whenever the first argument lies in \(L^2(\cX)\).
We extend the notation \(P[\psi]\) of \Cref{ss:notations} to finite signed measures.
For a finite signed measure \(\sigma\), we write \(\sigma[\psi]\coloneqq\int_\cX\psi\,d\sigma\) for every \(\psi\) integrable with respect to its total-variation measure.

For a nonnegative integer \(s\), we write \(H^s(\cX)\) for the space of square-integrable functions whose weak derivatives through order \(s\) are square-integrable.
For noninteger \(s>0\), we use the fractional Sobolev space specified by the wavelet norm in \eqref{eq:sobolev-wavelet-characterization}.

In the remainder of this section, we first introduce the function spaces and then the boundary-corrected wavelets. We use these wavelets to construct the gradient sieve. We also provide the local-polynomial approximation bound used throughout the paper.

\subsection{H\"older spaces and Sobolev norms}
\label{ss:holder-sobolev-norms}

Let \(\Omega\) be the closure of a bounded connected Lipschitz domain \(\Omega^\circ\subset\R^d\).
For a multi-index \(\gamma=(\gamma_1,\ldots,\gamma_d)\in\mathbb Z_{\ge0}^d\), we write \(\partial^\gamma f=\partial_{x_1}^{\gamma_1}\cdots\partial_{x_d}^{\gamma_d}f\) and \(|\gamma|=\sum_{i=1}^d\gamma_i\).
For an integer \(m\ge0\) and \(0<\alpha\le1\), let \(C^{m,\alpha}(\Omega)\) consist of continuous functions \(f\colon\Omega\to\R\) whose strong partial derivatives \(\partial^\gamma f\) of orders \(|\gamma|\le m\) exist on \(\Omega^\circ\), extend continuously to \(\Omega\), and satisfy
\begin{equation*}
  \|f\|_{C^{m,\alpha}(\Omega)}
  \coloneqq
  \sum_{|\gamma|\le m}
  \|\partial^\gamma f\|_{L^\infty(\Omega)}
  +
  \sum_{|\gamma|=m}
  \sup_{\substack{x,y\in\Omega\\x\ne y}}
  \frac{
    |\partial^\gamma f(x)-\partial^\gamma f(y)|
    }{
      \|x-y\|_2^\alpha
      }
      <
      \infty.
\end{equation*}
Here \(\partial^0 f=f\).
For \(\beta>0\), we set \(m\coloneqq\lceil\beta\rceil-1\) and \(\alpha\coloneqq\beta-m\in(0,1]\), and write \(C^\beta(\Omega)\coloneqq C^{m,\alpha}(\Omega)\) with the same norm.
This convention gives \(C^r(\Omega)=C^{r-1,1}(\Omega)\) for every integer \(r\ge1\).
We write \(C^0(\Omega)=C(\Omega)\) with the supremum norm.
For vector-valued functions, we apply the definition of the spatial H\"older norm to each component.

For a Banach space \(V\) and \(\beta>0\), we use the same \(m=\lceil\beta\rceil-1\) and \(\alpha=\beta-m\), and let \(C^\beta([0,1];V)\) consist of functions \(f\colon[0,1]\to V\) whose derivatives \(\partial_t^q f\) through order \(q \le m\) exist on \((0,1)\) as limits in the norm of \(V\), extend continuously to \([0,1]\), and satisfy
\begin{equation*}
  \|f\|_{C^\beta([0,1];V)}\coloneqq
  \sum_{q=0}^m\sup_{t\in[0,1]}\|(\partial_t^q f)(t)\|_V
  +\sup_{\substack{s,t\in[0,1]\\s\ne t}}
  \frac{\|(\partial_t^m f)(t)-(\partial_t^m f)(s)\|_V}{|t-s|^\alpha}<\infty.
\end{equation*}
For integer \(\beta=r\ge1\) this convention gives \(C^r([0,1];V)=C^{r-1,1}([0,1];V)\), in agreement with \Cref{ss:notations}.

Following \citet[Section~1.1]{Peyre2018}, we define
\begin{equation*}
  \dot H^1(\cX)\coloneqq
  \left\{\varphi\in H^1(\cX)\,\middle|\,\int_\cX\varphi(x)\,dx=0\right\},
  \qquad
  \|\varphi\|_{\dot H^1(\cX)}\coloneqq\|\nabla\varphi\|_{L^2(\cX)}.
\end{equation*}
Requiring the mean to vanish fixes the additive constant.
Poincar\'e's inequality then makes the gradient norm equivalent to the usual \(H^1\) norm on \(\dot H^1(\cX)\).
On the dual space \(\dot H^{-1}(\cX)\coloneqq(\dot H^1(\cX))^*\), we use the norm
\begin{equation*}
  \|g\|_{\dot H^{-1}(\cX)}\coloneqq
  \sup_{\substack{\xi\in\dot H^1(\cX)\\\|\nabla\xi\|_{L^2(\cX)}\le1}}
  |\langle g,\xi\rangle|.
\end{equation*}

\subsection{Boundary-corrected CDV wavelets and Sobolev characterization}
\label{ss:boundary_wavelets}

We use a boundary-corrected Cohen--Daubechies--Vial (CDV) wavelet system on \(\cX=[0,1]^d\).
Our construction follows \citet[Appendix~A.2.1]{ManoleEtAl2024}, which is based on the boundary construction of \citet[Section~4]{CohenDaubechiesVial1993}.
Fix the number of vanishing moments \(N_{\mathrm{wav}}\ge2\) sufficiently large that the system has H\"older regularity \(r_{\mathrm{wav}}\) satisfying \(2+\max\{\lceil\xsmooth\rceil,\lceil\tsmooth\rceil\}<r_{\mathrm{wav}}\le N_{\mathrm{wav}}\).
Let \(\phi^{\mathrm{1D}}\colon\R\to\R\) and \(\psi^{\mathrm{1D}}\colon\R\to\R\) be the order-\(N_{\mathrm{wav}}\) Daubechies scaling function and mother wavelet.
The family \(\{\phi^{\mathrm{1D}}(\cdot-k)\,|\,k\in\mathbb Z\}\cup\{2^{j/2}\psi^{\mathrm{1D}}(2^j \cdot-k)\,|\,j\ge0,\ k\in\mathbb Z\}\) is an orthonormal basis of \(L^2(\R)\), and the first set reproduces every polynomial of degree at most \(N_{\mathrm{wav}}-1\) through locally finite sums.
We use the support convention of \citet[Section~4]{CohenDaubechiesVial1993}:
\begin{equation*}
  \operatorname{supp}\phi^{\mathrm{1D}}\cup\operatorname{supp}\psi^{\mathrm{1D}}
  \subset[-N_{\mathrm{wav}}+1,N_{\mathrm{wav}}].
\end{equation*}
Both functions satisfy \(\|\phi^{\mathrm{1D}}\|_{L^2(\R)} = \|\psi^{\mathrm{1D}}\|_{L^2(\R)}=1\), and the wavelet has vanishing moments
\begin{equation*}
  \int_\R u^m\psi^{\mathrm{1D}}(u)\,du=0,
  \qquad
  m=0,\ldots,N_{\mathrm{wav}}-1.
\end{equation*}

Periodization gives a basis of \(L^2([0,1])\).
A smooth function on \([0,1]\), however, need not have a smooth periodic extension.
Its coefficients in this basis may therefore fail to reflect its smoothness at the endpoints.
The CDV construction keeps the Daubechies functions in the interior and replaces only those near the endpoints.
It thus preserves polynomial reproduction without imposing periodicity.

For \(\ell=0,\ldots,N_{\mathrm{wav}}-1\), let \(\phi^{\mathrm L}_\ell\) and \(\psi^{\mathrm L}_\ell\) be the scale-zero CDV scaling and wavelet generators on \([0,\infty)\), and let \(\phi^{\mathrm R}_\ell\) and \(\psi^{\mathrm R}_\ell\) be their right-endpoint counterparts on \((-\infty,0]\).
With indices running from each endpoint, their supports satisfy
\begin{equation*}
  \begin{aligned}
    \operatorname{supp}\phi^{\mathrm L}_\ell\cup\operatorname{supp}\psi^{\mathrm L}_\ell&\subset[0,N_{\mathrm{wav}}+\ell],\\
    \operatorname{supp}\phi^{\mathrm R}_\ell\cup\operatorname{supp}\psi^{\mathrm R}_\ell&\subset[-N_{\mathrm{wav}}-\ell,0].
  \end{aligned}
\end{equation*}
Fix an integer \(j_0\) with \(2^{j_0}\ge2 N_{\mathrm{wav}}\), and for \(j\ge j_0\) let \(K_j\coloneqq\{0,\ldots,2^j-1\}\).
For \(u\in[0,1]\) and \(k\in K_j\), we define the interval scaling functions and wavelets by
\begin{equation}
  \phi^{\mathrm{1D}}_{j,k}(u)\coloneqq2^{j/2}
  \begin{cases}
    \phi^{\mathrm L}_k(2^j u), & 0\le k<N_{\mathrm{wav}},\\
    \phi^{\mathrm{1D}}(2^j u-k), & N_{\mathrm{wav}}\le k<2^j-N_{\mathrm{wav}},\\
    \phi^{\mathrm R}_{2^j-1-k}(2^j(u-1)), & 2^j-N_{\mathrm{wav}}\le k<2^j,
  \end{cases}
  \label{eq:cdv-interval-scaling-functions}
\end{equation}
\begin{equation*}
  \psi^{\mathrm{1D}}_{j,k}(u)\coloneqq2^{j/2}
  \begin{cases}
    \psi^{\mathrm L}_k(2^j u), & 0\le k<N_{\mathrm{wav}},\\
    \psi^{\mathrm{1D}}(2^j u-k), & N_{\mathrm{wav}}\le k<2^j-N_{\mathrm{wav}},\\
    \psi^{\mathrm R}_{2^j-1-k}(2^j(u-1)), & 2^j-N_{\mathrm{wav}}\le k<2^j.
  \end{cases}
\end{equation*}
We write the corresponding orthonormal families as
\begin{equation*}
  \Phi_j^{\mathrm{1D}}\coloneqq\{\phi^{\mathrm{1D}}_{j,k}\,|\,k\in K_j\},
  \qquad
  \Psi_j^{\mathrm{1D}}\coloneqq\{\psi^{\mathrm{1D}}_{j,k}\,|\,k\in K_j\}.
\end{equation*}
We write \(\mathcal S_j\coloneqq\operatorname{span}\Phi_j^{\mathrm{1D}}\) and \(\mathcal D_j\coloneqq\operatorname{span}\Psi_j^{\mathrm{1D}}\).
The CDV refinement relations give \(\mathcal S_j\subset\mathcal S_{j+1}\), and \(\Psi_j^{\mathrm{1D}}\) is an orthonormal basis of the orthogonal complement of \(\mathcal S_j\) in \(\mathcal S_{j+1}\), with respect to \(L^2([0,1])\) \citep[Section~4]{CohenDaubechiesVial1993}.
Consequently,
\begin{equation}
  \mathcal S_{j+1}=\mathcal S_j\oplus\mathcal D_j,
  \qquad
  \dim\mathcal S_j=\dim\mathcal D_j=2^j.
  \label{eq:cdv-interval-multiresolution}
\end{equation}
Together, \(\Phi_{j_0}^{\mathrm{1D}}\cup\bigcup_{j\ge j_0}\Psi_j^{\mathrm{1D}}\) is an orthonormal basis of \(L^2([0,1])\) \citep[Theorem~4.4]{CohenDaubechiesVial1993}.
The boundary correction preserves polynomial reproduction: \(\mathcal S_j\) contains every polynomial of degree at most \(N_{\mathrm{wav}}-1\), including the constant \(1\) \citep[Proposition~4.1]{CohenDaubechiesVial1993}.

Following \citet{ManoleEtAl2024}, we obtain a basis on \(\cX = [0,1]^d\) by taking tensor products of the one-dimensional functions.
For families of such functions, we write \(\otimes\) for their family of tensor products.
We define the detail families by
\begin{equation}
  \Psi_j\coloneqq\bigl(\Phi_j^{\mathrm{1D}}\cup\Psi_j^{\mathrm{1D}}\bigr)^{\otimes d}
  \setminus\bigl(\Phi_j^{\mathrm{1D}}\bigr)^{\otimes d},
  \qquad j\ge j_0.
  \label{eq:tensor-cdv-wavelet-basis}
\end{equation}
Thus \(\Psi_j\) consists of all level-\(j\) tensor products with at least one wavelet factor.
We index its members as \((\psi_{j,k})_{k\in\cI_j}\), so that \(|\cI_j|=|\Psi_j|=(2^d-1)2^{d j}\).
Together with the coarse tensor-product family \(\bigl(\Phi_{j_0}^{\mathrm{1D}}\bigr)^{\otimes d}\), the family \(\bigcup_{j\ge j_0}\Psi_j\) forms an orthonormal basis of \(L^2(\cX)\).

For the mean-zero spaces used below, we fix an orthonormal basis \(\Phi_0\) of the coarse space, the span of \(\bigl(\Phi_{j_0}^{\mathrm{1D}}\bigr)^{\otimes d}\), whose first member is \(\phi_1=1\); this is possible because the coarse space contains the unit-norm constant function \(1\).
Every other member of \(\Phi_0\) is orthogonal to \(1\) and therefore has mean zero.
The resulting family \(\Phi_0\cup\bigcup_{j\ge j_0}\Psi_j\) remains an orthonormal basis of \(L^2(\cX)\), and every member other than \(\phi_1=1\) has mean zero.

For \(j\ge j_0\), we write \(\mathcal S_j^{\otimes d}\coloneqq\operatorname{span}(\Phi_j^{\mathrm{1D}})^{\otimes d}\), so that \(\operatorname{span}\Phi_0=\mathcal S_{j_0}^{\otimes d}\).
By \eqref{eq:cdv-interval-multiresolution}, \(\operatorname{span}\Psi_j\) is the orthogonal complement of \(\mathcal S_j^{\otimes d}\) in \(\mathcal S_{j+1}^{\otimes d}\), so summing over levels gives, for every \(J\ge j_0\),
\begin{equation}
  \mathcal S_{J+1}^{\otimes d}
  =
  \operatorname{span}\Bigl(\Phi_0\cup\bigcup_{j_0\le j\le J}\Psi_j\Bigr),
  \label{eq:cdv-tensor-multiresolution}
\end{equation}
and the family on the right-hand side is an orthonormal basis of this space.

\begin{lemma}[CDV localization, overlap, derivative bounds, and polynomial reproduction]
\label{lem:cdv-system-properties}
Uniformly over \(j\ge j_0\),
\begin{equation*}
  \sup_{\psi\in\Psi_j}\operatorname{diam}(\operatorname{supp}\psi)\lesssim2^{-j},
  \qquad
  \sup_{x\in\cX}\abs{\{\psi\in\Psi_j\,|\,x\in\operatorname{supp}\psi\}}\lesssim1.
\end{equation*}
Moreover, for every multi-index \(\gamma\) with \(|\gamma|<r_{\mathrm{wav}}\),
\begin{equation*}
  \sup_{\phi\in\Phi_0}\|\partial^\gamma\phi\|_{L^\infty}\lesssim1,
  \qquad
  \sup_{\psi\in\Psi_j}\|\partial^\gamma\psi\|_{L^\infty}\lesssim2^{j(d/2+|\gamma|)}.
\end{equation*}
The coarse space \(\operatorname{span}\Phi_0\) contains every polynomial of total degree at most \(N_{\mathrm{wav}}-1\).
\end{lemma}

\citet[Lemma~26]{ManoleEtAl2024} give these properties for the tensor products.
The localization and derivative bounds follow by dyadic rescaling with \(L^2\) normalization and by taking tensor products.
The constants in these bounds are uniform in \(j\) because the one-dimensional construction of \citet[Section~4]{CohenDaubechiesVial1993} uses only finitely many generators.
Proposition~4.1 of that paper and its analogue at the right endpoint establish polynomial reproduction.

\begin{lemma}[Sobolev norms in CDV coordinates]
\label{lem:cdv-sobolev-characterization}
For \(0\le s<r_{\mathrm{wav}}\),
\begin{equation}
  \|f\|_{H^s(\cX)}^2
  \asymp
  \sum_{\phi\in\Phi_0}|\langle f,\phi\rangle|^2
  +
  \sum_{j\ge j_0}2^{2sj}\sum_{\psi\in\Psi_j}|\langle f,\psi\rangle|^2,
  \qquad
  f\in H^s(\cX),
  \label{eq:sobolev-wavelet-characterization}
\end{equation}
and
\begin{equation}
  \|f\|_{{\dot H^{-1}}(\cX)}^2
  \asymp
\sum_{\phi\in\Phi_0,\,\phi\ne1}|\langle f,\phi\rangle|^2
  +
  \sum_{j\ge j_0}2^{-2j}\sum_{\psi\in\Psi_j}|\langle f,\psi\rangle|^2,
  \qquad
  f\in {\dot H^{-1}}(\cX).
  \label{eq:negative-sobolev-wavelet-characterization}
\end{equation}
Here the coefficients of \(f\in \dot H^{-1}(\cX)\) are duality pairings with the mean-zero basis functions.
\end{lemma}

\begin{proof}[Proof of \Cref{lem:cdv-sobolev-characterization}]
For \(s=0\), \eqref{eq:sobolev-wavelet-characterization} is Parseval's identity.
For \(s>0\), this is the wavelet characterization of Sobolev spaces on bounded domains \citep{Cohen2003}, which \citet[\S2.1.1 and Supplemental Appendix~E]{NilesWeedBerthet2022_minimax} also adopt for wavelet systems of this type.
The regularity and polynomial reproduction needed here follow from our choice of \(r_{\mathrm{wav}}\) and from \Cref{lem:cdv-system-properties}.

\paragraph{Upper bound}
To show that \(\|f\|_{\dot H^{-1}(\cX)}^2\) is at most a constant multiple of the right-hand side of \eqref{eq:negative-sobolev-wavelet-characterization}, fix \(\xi\in\dot H^1(\cX)\).
Since \(\xi\) has mean zero, its coefficient on \(\phi_1=1\) vanishes, so \eqref{eq:sobolev-wavelet-characterization} with \(s=1\) and Poincar\'e's inequality give
\begin{equation*}
  \sum_{\phi\in\Phi_0,\,\phi\ne1}|\langle\xi,\phi\rangle|^2
  +
  \sum_{j\ge j_0}2^{2j}\sum_{\psi\in\Psi_j}|\langle\xi,\psi\rangle|^2
  \asymp
  \|\xi\|_{H^1(\cX)}^2
  \lesssim
  \|\nabla\xi\|_{L^2}^2.
\end{equation*}
By the same equivalence, the expansion of \(\xi\) in the basis converges in \(\dot H^1(\cX)\), so the pairing with \(f\) can be evaluated termwise.
Splitting each level-\(j\) term as \(2^{-j}\langle f,\psi\rangle\cdot2^{j}\langle\xi,\psi\rangle\) and applying the Cauchy--Schwarz inequality to the resulting sum and then the preceding display gives
\begin{align*}
  |\langle f,\xi\rangle|
  &=
  \left|
  \sum_{\phi\in\Phi_0,\,\phi\ne1}\langle f,\phi\rangle\langle\xi,\phi\rangle
  +
  \sum_{j\ge j_0}\sum_{\psi\in\Psi_j}2^{-j}\langle f,\psi\rangle\,2^{j}\langle\xi,\psi\rangle
  \right|\\
  &\lesssim
  \left(
  \sum_{\phi\in\Phi_0,\,\phi\ne1}|\langle f,\phi\rangle|^2
  +
  \sum_{j\ge j_0}2^{-2j}\sum_{\psi\in\Psi_j}|\langle f,\psi\rangle|^2
  \right)^{1/2}
  \|\nabla\xi\|_{L^2}.
\end{align*}
Taking the supremum over \(\|\nabla\xi\|_{L^2}\le1\) proves the upper bound.

\paragraph{Lower bound}
For the reverse inequality, fix \(n\ge j_0\) and set
\begin{equation*}
  \xi_{n}
  \coloneqq
  \sum_{\phi\in\Phi_0,\,\phi\ne1}\langle f,\phi\rangle\phi
  +
  \sum_{j_0\le j\le n}2^{-2j}\sum_{\psi\in\Psi_j}\langle f,\psi\rangle\psi.
\end{equation*}
This is a finite sum of mean-zero functions, so \(\xi_n\in \dot H^1(\cX)\), and \(\langle f,\xi_n\rangle\) equals the right-hand side of \eqref{eq:negative-sobolev-wavelet-characterization} truncated at level \(n\).
The coefficients of \(\xi_n\) are \(\langle f,\phi\rangle\) and \(2^{-2j}\langle f,\psi\rangle\), so \eqref{eq:sobolev-wavelet-characterization} with \(s=1\) gives \(\|\nabla\xi_n\|_{L^2}^2 \le \|\xi_n\|_{H^1}^2 \lesssim\langle f,\xi_n\rangle\), and the duality pairing gives
\begin{equation*}
  \langle f,\xi_n\rangle
  \le\|f\|_{\dot H^{-1}}\|\nabla\xi_n\|_{L^2}
  \lesssim\|f\|_{\dot H^{-1}}\langle f,\xi_n\rangle^{1/2}.
\end{equation*}
Hence \(\langle f,\xi_n\rangle\lesssim\|f\|_{\dot H^{-1}}^2\) uniformly in \(n\), and letting \(n\to\infty\) proves the reverse bound.
\end{proof}

\subsection{Wavelet spaces, the gradient sieve, and its coordinates}
\label{ss:gradient_sieve_and_coordinates}

For integers \(J\ge j_0\), let \(\Pi_J\colon L^2(\cX)\to\mathcal S_{J+1}^{\otimes d}\) be the \(L^2(\cX)\)-orthogonal projection; by \eqref{eq:cdv-tensor-multiresolution},
\begin{equation*}
  \Pi_J f
  =
  \sum_{\phi\in\Phi_0}\langle f,\phi\rangle\phi
  +
  \sum_{j_0\le j\le J}\sum_{\psi\in\Psi_j}\langle f,\psi\rangle\psi,
\end{equation*}
and we define the mean-zero potential space
\begin{equation*}
  V_J
  \coloneqq
  \mathcal S_{J+1}^{\otimes d} \cap {\dot H^1}(\cX).
\end{equation*}
Because \(1\in\mathcal S_{J+1}^{\otimes d}\), applying \(\Pi_J\) to a function of mean zero leaves its mean unchanged.
On \(\dot H^1(\cX)\), this gives the \(L^2\)-orthogonal projection onto \(V_J\).

Since \(v_t=\nabla\varphi_t\), we approximate the tangent velocity by projecting the potential and then taking its gradient, which gives \(\nabla\Pi_J\varphi_t\).
In \Cref{lem:cdv-projection-bounds}, the first inequality bounds the derivatives of the approximation error, and \eqref{eq:cdv-endpoint-stability} gives the \(C^{1,1}\) stability of the projection, which also covers the case \(\xsmooth=1\).

\begin{lemma}[CDV projection bounds]
\label{lem:cdv-projection-bounds}
Uniformly over \(J\ge j_0\), if \(0<\beta<r_{\mathrm{wav}}\), 
\(f\in C^\beta(\cX)\), and \(k\) is an integer with \(0\le k<\beta\), then
\begin{equation*}
  \max_{|\gamma|=k}\|\partial^\gamma(f-\Pi_Jf)\|_{L^\infty(\cX)}
  \lesssim 2^{-J(\beta-k)}\|f\|_{C^\beta(\cX)}.
\end{equation*}
In addition, every \(f\in C^{1,1}(\cX)\) satisfies
\begin{equation}
  \|\Pi_J f\|_{C^{1,1}(\cX)}\lesssim\|f\|_{C^{1,1}(\cX)}.
  \label{eq:cdv-endpoint-stability}
\end{equation}
\end{lemma}

\begin{proof}[Proof of \Cref{lem:cdv-projection-bounds}]
Set \(m=\lceil\beta\rceil-1<N_{\mathrm{wav}}\).
By \Cref{lem:cdv-system-properties}, every polynomial of degree at most \(m\) belongs to the coarse scaling space and is therefore orthogonal to every detail wavelet.
For \(\psi\in\Psi_j\), take the degree-\(m\) Taylor polynomial \(\mathsf T_{x,m}f\) of \(f\) at a point \(x\in\operatorname{supp}\psi\).
The H\"older remainder bound and \(\|\psi\|_{L^1}\lesssim2^{-dj/2}\) give
\begin{equation*}
  |\langle f,\psi\rangle|
  =|\langle f-\mathsf T_{x,m}f,\psi\rangle|
  \lesssim 2^{-j(\beta+d/2)}\|f\|_{C^\beta}.
\end{equation*}
For integer \(\beta\), the same remainder estimate follows from the Lipschitz continuity of the derivatives of order \(\beta-1\), in accordance with our H\"older convention.
For every \(|\gamma|\le k\), multiplying this coefficient bound by the derivative bound and using the bounded overlap in \Cref{lem:cdv-system-properties} yields
\begin{equation*}
  \left\|\sum_{\psi\in\Psi_j}\langle f,\psi\rangle\partial^\gamma\psi\right\|_{L^\infty}
  \lesssim2^{-j(\beta-|\gamma|)}\|f\|_{C^\beta}.
\end{equation*}
Because \(\beta-|\gamma|>0\), these level bounds are summable for every derivative through order \(k\).
The partial sums and all these derivatives therefore converge uniformly; passing to the limit in the fundamental theorem of calculus along coordinate segments identifies the limits as the derivatives of the sum.
The sum equals \(f\), since it also converges to \(f\) in the orthonormal \(L^2\) expansion.
The tail thus satisfies
\begin{equation*}
  \max_{|\gamma|=k}\|\partial^\gamma(f-\Pi_Jf)\|_{L^\infty}
  \lesssim\|f\|_{C^\beta}\sum_{j>J}2^{-j(\beta-k)}
  \lesssim2^{-J(\beta-k)}\|f\|_{C^\beta}.
\end{equation*}
For \(f\in C^{1,1}(\cX)\), the approximation bounds with \(\beta=2\) and \(k=0,1\), followed by the triangle inequality, give
\begin{equation*}
\|\Pi_Jf\|_{L^\infty}+\|\nabla\Pi_Jf\|_{L^\infty}\lesssim\|f\|_{C^{1,1}(\cX)}.
\end{equation*}

It remains to prove \eqref{eq:cdv-endpoint-stability}, where the derivative order reaches \(\beta=2\).
The space \(\mathcal S_{J+1}^{\otimes d}\) also has the single-level orthonormal basis \(\phi_{J+1,k}(x)\coloneqq\prod_{i=1}^d\phi^{\mathrm{1D}}_{J+1,k_i}(x_i)\), \(k\in K_{J+1}^d\), built from the interval scaling functions in \eqref{eq:cdv-interval-scaling-functions}.
Hence \(\Pi_J\) has the single-level expansion
\begin{equation*}
  \Pi_Jf=\sum_{k\in K_{J+1}^d}\langle f,\phi_{J+1,k}\rangle\phi_{J+1,k}.
\end{equation*}
By the same tensorization and rescaling of finitely many CDV generators as for \Cref{lem:cdv-system-properties}, the \(\phi_{J+1,k}\) have supports of diameter \(\lesssim2^{-J}\) and bounded overlap, and \(\|\partial^\gamma\phi_{J+1,k}\|_{L^\infty}\lesssim2^{J(d/2+|\gamma|)}\) for \(|\gamma|\le2<r_{\mathrm{wav}}\); in particular, \(\|\phi_{J+1,k}\|_{L^1}\lesssim2^{-dJ/2}\).
Fix \(x\in\cX\) and let \(\mathsf T_{x,1}f\) be the first-order Taylor polynomial of \(f\) at \(x\).
By \Cref{lem:cdv-system-properties}, \(\Pi_J\mathsf T_{x,1}f=\mathsf T_{x,1}f\), whose second derivatives vanish, so for \(|\gamma|=2\) the Taylor remainder on each support and the bounded overlap give
\begin{align*}
  |\partial^\gamma\Pi_Jf(x)|
  &=\Bigg|\sum_{\substack{k \colon x\in\operatorname{supp}\phi_{J+1,k}}}\langle f-\mathsf T_{x,1}f,\phi_{J+1,k}\rangle\,\partial^\gamma\phi_{J+1,k}(x)\Bigg|\\
  &\lesssim\operatorname{Lip}(\nabla f)\,2^{-2J}\,2^{-dJ/2}\,2^{J(d/2+2)}
  =\operatorname{Lip}(\nabla f).
\end{align*}
Since \(x\) is arbitrary, \(\|\nabla^2\Pi_Jf\|_{L^\infty}\lesssim\operatorname{Lip}(\nabla f)\).
Integrating its Hessian along segments controls the Lipschitz seminorm of its gradient, proving \eqref{eq:cdv-endpoint-stability}.
\end{proof}

The preceding estimates concern the projection of the true potential.
In the risk analysis, we also need to bound the \(L^2\) norm of the Hessian in terms of the \(L^2\) norm of the gradient for every function in \(V_J\).
The finest scale in the sieve is of order \(2^{-J}\), so taking one more derivative introduces a factor of order \(2^J\) in this bound.

\begin{lemma}[Bounding the Hessian by the gradient at a fixed resolution]
\label{lem:finite-resolution-hessian-gradient-bound}
\begin{equation*}
  \|\nabla^2 u\|_{L^2(\cX)}
  \lesssim
  2^J\|\nabla u\|_{L^2(\cX)},
  \qquad
  u\in V_J.
\end{equation*}
\end{lemma}

\begin{proof}[Proof of \Cref{lem:finite-resolution-hessian-gradient-bound}]
Applying \eqref{eq:sobolev-wavelet-characterization} with \(s=2\) and \(s=1\) gives
\begin{align*}
  \|\nabla^2u\|_{L^2}^2
  &\lesssim
  \sum_{\phi\in\Phi_0}|\langle u,\phi\rangle|^2
  +
  \sum_{j_0\le j\le J}2^{4j}\sum_{\psi\in\Psi_j}|\langle u,\psi\rangle|^2\\
  &\lesssim
  2^{2J}\left(
    \sum_{\phi\in\Phi_0}|\langle u,\phi\rangle|^2
    +
    \sum_{j_0\le j\le J}2^{2j}\sum_{\psi\in\Psi_j}|\langle u,\psi\rangle|^2
    \right)
    \lesssim
    2^{2J}\|u\|_{H^1}^2.
  \end{align*}
Since \(u\in {\dot H^1}(\cX)\), Poincar\'e's inequality gives \(\|u\|_{H^1}\lesssim\|\nabla u\|_{L^2}\), which proves the claim.
\end{proof}

Since the estimand is a gradient field, the potential space \(V_J\) induces the gradient sieve
\begin{equation*}
  \nabla V_J
  \coloneqq
  \left\{
    \nabla u
    \,\middle|\,
    u\in V_J
    \right\}
    \subset
    L^2(\cX;\R^d),
    \qquad
    D_J
    \coloneqq
    \dim(\nabla V_J)
    =
    \dim V_J
    \asymp
    2^{dJ}.
\end{equation*}
For the finite-dimensional optimization, we choose coordinates so that the Euclidean norm of the coefficient vector is equivalent to the \(L^2\) norm of the corresponding velocity, uniformly over resolution levels.
For an \(L^2\)-normalized wavelet at level \(j\), we have \(\|\nabla\psi_{j,k}\|_{L^2}\asymp 2^j\).
We therefore rescale each wavelet at level \(j\) by \(2^{-j}\) to keep its \(H^1\) norm of constant order.
With this scaling, \Cref{lem:uniform-gradient-gram-conditioning} gives the desired equivalence.

\begin{definition}[\(H^1\)-scaled wavelet coordinates]
\label{def:h1-scaled-wavelet-coordinates}
After fixing orderings of \(\Phi_0\setminus\{1\}\) and of the pairs \((j,k)\), we set
\begin{equation*}
  \boldsymbol{\psi}_J(x)
  \coloneqq
  \left(
    \bigl(\phi(x)\bigr)_{\phi\in\Phi_0\setminus\{1\}},
    \left(
      2^{-j}\psi_{j,k}(x)
      \right)_{\substack{j_0\le j\le J\\k\in\cI_j}}
      \right)^\top.
    \end{equation*}
We view \(\nabla\boldsymbol{\psi}_J(x)\in\R^{D_J\times d}\) as the Jacobian whose rows are the gradients of the components of \(\boldsymbol{\psi}_J\).
The components of \(\boldsymbol{\psi}_J\) form a basis of \(V_J\), and their gradients form a basis of \(\nabla V_J\).
We define the Gram matrices of the gradients, both pointwise and after integration, by
\begin{equation*}
  \bA_J(x)
  \coloneqq
  \bigl(\nabla\boldsymbol{\psi}_J(x)\bigr)
  \bigl(\nabla\boldsymbol{\psi}_J(x)\bigr)^\top,
  \qquad
  \bH_J
  \coloneqq
  \int_\cX \bA_J(x)\,dx.
\end{equation*}
\end{definition}

\begin{lemma}[Uniform conditioning of the Gram matrix of the gradients]
  \label{lem:uniform-gradient-gram-conditioning}
  Uniformly over \(\mathbf c\in\R^{D_J}\),
  \begin{equation*}
  \mathbf c^\top\bH_J\mathbf c
  =
  \|\nabla(\mathbf c^\top\boldsymbol{\psi}_J)\|_{L^2}^2
  \asymp
  \|\mathbf c\|_2^2.
\end{equation*}
In particular, there is a constant \(\underline\gamma>0\), independent of \(J\), such that \(\bH_J\succeq\underline\gamma\bI_{D_J}\).
\end{lemma}
  
\begin{lemma}[Pointwise bounds for the basis functions and their gradients]
  \label{lem:wavelet-basis-pointwise-bounds}
  Uniformly over \(J\),
  \begin{align}
    \sup_{x\in\cX}
    \boldsymbol{\psi}_J(x)^\top\bH_J^{-1}\boldsymbol{\psi}_J(x)
    &\lesssim
    \Gamma_d(J),
    \label{eq:wavelet-basis-pointwise-bound}\\
    \sup_{x\in\cX}
    \left\|
      \bH_J^{-1/2} \bA_J(x)\bH_J^{-1/2}
      \right\|_{\mathrm{op}}
      &\lesssim
      D_J,
      \label{eq:pointwise-normalized-basis-gradient-bound}
    \end{align}
    where 
    \begin{equation*}
  \Gamma_d(J)
  =
  \sum_{0\le j\le J}2^{(d-2)j}
  \asymp
  \begin{cases}
    1, & d=1,\\
    1+J, & d=2,\\
    2^{(d-2)J}, & d>2.
  \end{cases}
\end{equation*}
\end{lemma}

\subsection[Proofs of the Gram and pointwise basis bounds]{Proofs for \texorpdfstring{\Cref{lem:uniform-gradient-gram-conditioning,lem:wavelet-basis-pointwise-bounds}}{\ref*{lem:uniform-gradient-gram-conditioning}, \ref*{lem:wavelet-basis-pointwise-bounds}}}
\label{ss:deferred-wavelet-coordinate-proofs}

\begin{proof}[Proof of \Cref{lem:uniform-gradient-gram-conditioning}]
Fix \(J\ge j_0\) and \(\mathbf c\in\R^{D_J}\), index its entries as \(c_\phi\), \(\phi\in\Phi_0\setminus\{1\}\), and \(c_{j,k}\) in the order of \(\boldsymbol{\psi}_J\), and write
\begin{equation*}
  u_{\mathbf c}
  \coloneqq
  \mathbf c^\top\boldsymbol{\psi}_J
  =
  \sum_{\phi\in\Phi_0\setminus\{1\}} c_\phi \phi
  +
  \sum_{j_0\le j\le J}\sum_{k\in\cI_j} 2^{-j} c_{j,k} \psi_{j,k}.
\end{equation*}
Since \(u_{\mathbf c}\) has mean zero, its coefficients in the orthonormal basis are \(c_\phi\) and \(2^{-j}c_{j,k}\), so Poincar\'e's inequality and \eqref{eq:sobolev-wavelet-characterization} with \(s=1\) give
\begin{equation*}
  \|\nabla u_{\mathbf c}\|_{L^2(\cX)}^2
  \asymp
  \sum_{\phi\in\Phi_0\setminus\{1\}}|c_\phi|^2
  +
  \sum_{j_0\le j\le J}2^{2j}\sum_{k\in\cI_j}
  |2^{-j}c_{j,k}|^2
  =
  \|\mathbf c\|_2^2.
\end{equation*}
All equivalence constants are independent of \(J\), and the definition of \(\bH_J\) gives
\begin{equation*}
  {\mathbf c}^\top \bH_J \mathbf c = \|\nabla u_{\mathbf c}\|_{L^2(\cX)}^2 \asymp \|\mathbf c\|_2^2.
\end{equation*}
The lower bound gives \(\bH_J\succeq\underline\gamma\bI_{D_J}\).
\end{proof}

\begin{proof}[Proof of \Cref{lem:wavelet-basis-pointwise-bounds}]
For every noncoarse component \(2^{-j}\psi_{j,k}\) of \(\boldsymbol{\psi}_J\), \Cref{lem:cdv-system-properties} gives
  \begin{equation*}
    2^{-j}\|\psi_{j,k}\|_{L^\infty}
    \lesssim
    2^{j(d/2-1)},
    \qquad
    2^{-j}\|\nabla\psi_{j,k}\|_{L^\infty}
    \lesssim
    2^{jd/2}.
  \end{equation*}
  Only a uniformly bounded number of wavelets are nonzero at any fixed level and point, so the fixed coarse family and the preceding bounds give
  \begin{align}
    \|\boldsymbol{\psi}_J(x)\|_2^2
    &\lesssim
    1+\sum_{j=j_0}^J2^{(d-2)j}
    \lesssim
    \Gamma_d(J),
    \notag\\
    \operatorname{tr}\bA_J(x)
    =
    \|\nabla\boldsymbol{\psi}_J(x)\|_{\mathrm F}^2
    &\lesssim
    1+\sum_{j=j_0}^J2^{dj}
    \lesssim
    2^{dJ}
    \asymp
    D_J.
    \label{eq:wavelet-pointwise-gradient-trace-bound}
  \end{align}
  The two claims now follow from \Cref{lem:uniform-gradient-gram-conditioning} and \(\|\bA_J(x)\|_{\mathrm{op}}\le\operatorname{tr}\bA_J(x)\).
\end{proof}

\subsection{Polynomial reproduction and temporal bias}
\label{ss:polynomial-reproduction-bias}

The snapshot and trajectory estimators use different weights for smoothing in time.
In both cases, we bound the temporal bias using exact polynomial reproduction and a Banach-valued Taylor remainder.
The next lemma gives the common argument.
We apply it to the weights for local polynomial smoothing in \Cref{lem:local-polynomial-smoothing-weights} and to the operators that interpolate and differentiate trajectories in \Cref{lem:grid-interpolation-differentiation}.

\begin{lemma}[Bias from polynomial reproduction]
\label{lem:banach-polynomial-reproduction-bias}
Let \(V\) be a Banach space, let \(r\ge0\) be an integer, let \(\beta>r\), and set \(m\coloneqq\lceil\beta\rceil-1\).
Fix \(h>0\) and sampling times \(\tau_1,\ldots,\tau_M\in[0,1]\).
For each \(t\in[0,1]\), suppose weights \(\lambda_{i,r}(t)\), attached to the sampling time \(\tau_i\) and used to estimate the \(r\)th derivative at \(t\), satisfy
\begin{equation*}
  \sum_{i=1}^M\lambda_{i,r}(t)(\tau_i-t)^q
    =
    r!\,\vone\{q=r\}
\end{equation*}
for all \(0 \le q \le m\).
Assume further that, with constants \(C_0\) and \(C_1\) independent of \(t\),
\begin{equation*}
  \sum_{i=1}^M|\lambda_{i,r}(t)|
  \le
  C_0 h^{-r},
  \quad \text{and} \quad
  \lambda_{i,r}(t) = 0
  \quad \text{if} \quad
  |\tau_i-t|>C_1 h.
\end{equation*}
Then every \(f\in C^\beta([0,1];V)\) satisfies
\begin{equation}
  \sup_{t\in[0,1]}\left\|\sum_{i=1}^M\lambda_{i,r}(t)f(\tau_i)-(\partial_t^r f)(t)\right\|_V
  \lesssim
  h^{\beta-r}\|f\|_{C^\beta([0,1];V)}.
  \label{eq:banach-polynomial-reproduction-bias}
\end{equation}
\end{lemma}

\begin{proof}[Proof of \Cref{lem:banach-polynomial-reproduction-bias}]
  Fix \(t\in[0,1]\).
  Since \(r<\beta\), we have \(r\le m\).
  Let
  \begin{equation*}
    (\mathsf T_{t,m}f)(s)
    \coloneqq
    \sum_{q=0}^m
    \frac{(\partial_t^q f)(t)}{q!}(s-t)^q
  \end{equation*}
  be the order-\(m\) Banach-valued Taylor polynomial of \(f\) at \(t\).
  The moment identities give
  \begin{equation*}
    \sum_{i=1}^M\lambda_{i,r}(t)(\mathsf T_{t,m}f)(\tau_i)
    =
    \sum_{q=0}^m
    \frac{(\partial_t^q f)(t)}{q!}
    \sum_{i=1}^M\lambda_{i,r}(t)(\tau_i-t)^q
    =
    (\partial_t^r f)(t).
  \end{equation*}
  Consequently,
  \begin{equation*}
    \sum_{i=1}^M\lambda_{i,r}(t)f(\tau_i)-(\partial_t^r f)(t)
    =
    \sum_{i=1}^M\lambda_{i,r}(t)
    \left[
      f(\tau_i)-(\mathsf T_{t,m}f)(\tau_i)
    \right].
  \end{equation*}
  For every index \(i\) with \(\lambda_{i,r}(t)\ne0\), the support condition gives \(|\tau_i-t|\le C_1h\), so the Banach-valued Taylor remainder satisfies
  \begin{equation*}
    \left\|
      f(\tau_i)-(\mathsf T_{t,m}f)(\tau_i)
    \right\|_V
    \lesssim
    h^\beta\|f\|_{C^\beta([0,1];V)}.
  \end{equation*}
  The triangle inequality and
  \(\sum_{i=1}^M|\lambda_{i,r}(t)|\le C_0h^{-r}\) now give
  \begin{equation*}
    \left\|
      \sum_{i=1}^M\lambda_{i,r}(t)f(\tau_i)-(\partial_t^r f)(t)
    \right\|_V
    \lesssim
    h^{\beta-r}\|f\|_{C^\beta([0,1];V)}.
  \end{equation*}
  The implicit constant depends only on \(C_0\), \(C_1\), and \(\beta\), so taking the supremum over \(t\) proves \eqref{eq:banach-polynomial-reproduction-bias}.
\end{proof}

\section{Velocity errors and density bounds along the flow}
\label{s:wasserstein-theory-and-flow-tools}

\subsection{Velocity error in the weighted Neumann problem}
\label{ss:energy-comparison-weighted-neumann}

In the next result, the marginal density \(p_t\) stays fixed while we perturb \(\partial_t p_t\) and measure the resulting velocity error.

\begin{lemma}[Comparison of error norms for the Galerkin weighted Neumann problem]
\label{lem:weighted-neumann-energy-comparison}
Fix \(t\in[0,1]\), \(J\ge j_0\), and \(P_t(dx)=p_t(x)\,dx\), where \(0<\underline p\le p_t\le\overline p<\infty\).
Let \(g_t\) be a linear functional on \(V_J\) with dual norm
\begin{equation*}
  \|g_t\|_{V_J^*}
  \coloneqq
  \sup\left\{
    \lvert\langle g_t,\xi\rangle\rvert
    \,\middle|\,
    \xi\in V_J,\;\|\nabla\xi\|_{L^2(\cX)}\le1
  \right\},
\end{equation*}
and let \(\varepsilon_{t,J}\in V_J\) solve the Galerkin weighted Neumann problem with source \(g_t\):
\begin{equation*}
  P_t[\nabla\varepsilon_{t,J}\cdot\nabla\xi]
  =
  \langle g_t,\xi\rangle
  \qquad\text{for every }\xi\in V_J.
\end{equation*}
Then
\begin{equation*}
  \frac{1}{\overline p}
  \|g_t\|_{V_J^*}^2
  \le
  \|\nabla\varepsilon_{t,J}\|_{L^2(P_t)}^2
  \le
  \frac{1}{\underline p}
  \|g_t\|_{V_J^*}^2.
\end{equation*}
Moreover, uniformly in \(J\) and \(g_t\),
\begin{equation*}
  \|\nabla\varepsilon_{t,J}\|_{L^2(P_t)}^2
  \asymp
  \sum_{\phi\in\Phi_0,\,\phi\ne1}
  |\langle g_t,\phi\rangle|^2
  +
  \sum_{j=j_0}^{J}2^{-2j}
  \sum_{\psi\in\Psi_j}
  |\langle g_t,\psi\rangle|^2.
\end{equation*}
By linearity, if \(\varphi_{t,J}\) and \(\varphi_{t,J}'\) solve this problem on \(V_J\) with sources \(\partial_tp_t\) and \(\partial_tp_t+g_t\), then \(\varepsilon_{t,J}=\varphi_{t,J}'-\varphi_{t,J}\), so the lemma compares the sieve potential error with the source error.
In particular, the contribution to the squared \(L^2(P_t)\) error from a level-\(j\) coefficient of the error in the time derivative of the density is of order \(2^{-2j}\).
\end{lemma}

\begin{proof}[Proof of \Cref{lem:weighted-neumann-energy-comparison}]
Taking \(\xi=\varepsilon_{t,J}\in V_J\), using the definition of \(\|g_t\|_{V_J^*}\), and then using \(p_t\ge\underline p\) gives
\begin{equation*}
  \|\nabla \varepsilon_{t,J}\|_{L^2(P_t)}^2
  =
  \langle g_t,\varepsilon_{t,J}\rangle
  \le
  \|g_t\|_{V_J^*}
  \|\nabla \varepsilon_{t,J}\|_{L^2(\cX)}
  \le
  \underline p^{-1/2}
  \|g_t\|_{V_J^*}
  \|\nabla \varepsilon_{t,J}\|_{L^2(P_t)},
\end{equation*}
and hence
\(\|\nabla \varepsilon_{t,J}\|_{L^2(P_t)}^2 \le \underline p^{-1}\|g_t\|_{V_J^*}^2\).
Conversely, weighted Cauchy--Schwarz and \(p_t\le\overline p\) give, for every \(\xi\in V_J\),
\begin{equation*}
  |\langle g_t,\xi\rangle|
  \le
  \overline p^{1/2}
  \|\nabla \varepsilon_{t,J}\|_{L^2(P_t)}
  \|\nabla\xi\|_{L^2(\cX)}.
\end{equation*}
Taking the supremum over \(\xi\in V_J\) with \(\|\nabla\xi\|_{L^2(\cX)}\le1\) proves the reverse inequality.

For the wavelet equivalence, we write \(\xi=\mathbf c^\top\boldsymbol{\psi}_J\in V_J\) and let \(\mathbf b_J\in\R^{D_J}\) be the vector obtained by applying \(g_t\) componentwise to \(\boldsymbol{\psi}_J\).
By \Cref{lem:uniform-gradient-gram-conditioning}, \(\|\nabla\xi\|_{L^2(\cX)}^2=\mathbf c^\top\bH_J\mathbf c\asymp\|\mathbf c\|_2^2\) uniformly in \(\mathbf c\in\R^{D_J}\) and \(J\ge j_0\).
Consequently,
\begin{equation*}
  \|g_t\|_{V_J^*}^2
  =
  \sup_{\mathbf c\in\R^{D_J}\setminus\{0\}}
  \frac{(\mathbf c^\top\mathbf b_J)^2}{\mathbf c^\top\bH_J\mathbf c}
  \asymp
  \sup_{\mathbf c\in\R^{D_J}\setminus\{0\}}
  \frac{(\mathbf c^\top\mathbf b_J)^2}{\|\mathbf c\|_2^2}
  =
  \|\mathbf b_J\|_2^2
\end{equation*}
uniformly in \(J\) and \(g_t\).
By \Cref{def:h1-scaled-wavelet-coordinates}, the displayed wavelet sum is exactly \(\|\mathbf b_J\|_2^2\), which proves the last equivalence.
\end{proof}

\subsection{Density bounds along the flow and equivalence of losses}
\label{ss:flow-neumann-temporal-regularity}

We show that upper and lower bounds on the density propagate along the flow of a Lipschitz velocity field.
This gives the equivalence of \(\cL_P\) and \(\rho^2\) over the base parameter class.

\begin{lemma}[Density bounds along the flow]
\label{lem:flow-propagates-density-bounds}
Let \(v\colon[0,1]\times\cX\to\R^d\) be continuous with \(K\coloneqq\sup_{t\in[0,1]}\operatorname{Lip}(v_t)<\infty\), and let \(F_t\colon\cX\to\cX\) be its flow, solving \(\partial_t F_t(x)=v_t(F_t(x))\) with \(F_0(x)=x\) and \(F_t(\cX)=\cX\) for every \(t\in[0,1]\).
Assume
\begin{equation*}
  \sup_{t\in[0,1]}
  \|\nabla\cdot v_t\|_{L^\infty(\cX)}
  \le
  L_{\mathrm{div}},
\end{equation*}
let \(P_0(dx)=p_0(x)\,dx\) satisfy
\begin{equation*}
  0<p_- \le p_0\le p_+ ,
\end{equation*}
and write \(P_t=(F_t)_\#P_0\) and \(P_t(dx)=p_t(x)\,dx\).
Then, for every \(t\in[0,1]\) and almost every \(x\in\cX\),
\begin{equation*}
  p_- e^{-L_{\mathrm{div}}}
  \le
  p_t(x)
  \le
  p_+ e^{L_{\mathrm{div}}}.
\end{equation*}
\end{lemma}

\begin{proof}[Proof of \Cref{lem:flow-propagates-density-bounds}]
Gr\"onwall's inequality, applied to the difference of two trajectories, gives \(e^{-K}\|x-y\|_2\le\|F_t(x)-F_t(y)\|_2\le e^{K}\|x-y\|_2\), so \(F_t\) is a bi-Lipschitz bijection of \(\cX\).
By the area formula for Lipschitz maps, \(p_t(F_t(x))=\frac{p_0(x)}{\abs{\det\nabla F_t(x)}}\) for almost every \(x\).
By Rademacher's theorem, \(v_s\) is differentiable almost everywhere, and the bi-Lipschitz maps \(F_s\) preserve null sets, so by Fubini's theorem, for almost every \(x\), the field \(v_s\) is differentiable at \(F_s(x)\) for almost every \(s\).
Differentiating \(F_t(x)=x+\int_0^tv_s(F_s(x))\,ds\) in the weak sense then gives \(\nabla F_t(x)=\bI_d+\int_0^t\nabla v_s(F_s(x))\,\nabla F_s(x)\,ds\) for almost every \(x\), and Jacobi's formula yields Liouville's formula for the flow Jacobian:
\begin{align*}
  \det \nabla F_t(x)
  =\exp\left(
    \int_0^t\nabla\cdot v_s(F_s(x))\,ds
  \right)
  \in\left[e^{-L_{\mathrm{div}}},e^{L_{\mathrm{div}}}\right].
\end{align*}
The assumed bounds on \(p_0\) therefore imply the result.
\end{proof}

As an immediate consequence, the loss \(\cL_P\) and the unweighted metric \(\rho^2\) in \eqref{eq:fixed-lower-bound-metric} are uniformly equivalent over the base parameter class.
\begin{corollary}[Loss equivalence over the base parameter class]
\label{cor:weighted-unweighted-loss-equivalence}
Let \(\xsmooth\ge1\), let \((p_0,v)\in\cP_{\xsmooth}^{\mathrm{base}}(L,p_-,p_+)\), and write \(P_t(dx)=p_t(x)\,dx\) for its induced marginal curve.
Then, for every \(v'\in L^2([0,1]\times\cX;\R^d)\),
\begin{equation*}
  p_- e^{-dL}\,\rho^2(v',v)
  \le
  \cL_P(v',v)
  \le
  p_+ e^{dL}\,\rho^2(v',v).
\end{equation*}
\end{corollary}

\begin{proof}[Proof of \Cref{cor:weighted-unweighted-loss-equivalence}]
The base-class bound gives \(\|\nabla\cdot v_t\|_{L^\infty(\cX)}\le dL\) for every \(t\in[0,1]\), so \Cref{lem:flow-propagates-density-bounds} yields \(p_-e^{-dL}\le p_t(x)\le p_+e^{dL}\).
Multiply these inequalities by \(\|v'_t(x)-v_t(x)\|_2^2\) and integrate over \([0,1]\times\cX\).
\end{proof}

\section{Constructions for the lower bounds in both experiments}
\label{s:shared-lower-bound-constructions}

We use the same construction to prove lower bounds for both experiments.
We build the family of hypotheses one temporal block at a time.
At spatial resolution \(J\), we use the gradients of compactly supported wavelets to generate autonomous flows for which we can bound the derivatives of the density.
We reparameterize each flow within a temporal block of width \(2h\) so that the velocity has amplitude \(A\).
Combining \(D_h\asymp h^{-1}\) disjoint blocks gives an Assouad hypercube.
Each coordinate corresponds to a temporal block and a spatial cell.

\subsection{Wavelet perturbations}
\label{ss:localized-wavelet-perturbations}

For the lower-bound construction, we use the tensor mother wavelet
\begin{equation*}
  \psi^\circ(y)\coloneqq\prod_{i=1}^d\psi^{\mathrm{1D}}(y_i),
  \qquad
  y\in\R^d,
\end{equation*}
where \(\psi^{\mathrm{1D}}\) is defined in \Cref{ss:boundary_wavelets}.
Fix the interior cube \(\cX_0\coloneqq(1/4,3/4)^d\) and a reference cube \(B^{\mathrm{cell}}\) with \(\operatorname{supp}\psi^\circ\subset\operatorname{int}B^{\mathrm{cell}}\), and set
$
  r_{\mathrm{cell}}
  \coloneqq
  \operatorname{dist}\bigl(
    \operatorname{supp}\psi^\circ,
    \partial B^{\mathrm{cell}}
  \bigr)
  >
  0.
$

Recall that \(\cI_j\) indexes the level-\(j\) family \(\Psi_j\) in \eqref{eq:tensor-cdv-wavelet-basis}.
For tensor products whose factors are all interior wavelets \(2^{j/2}\psi^{\mathrm{1D}}(2^ju-k_i)\), we identify the index with \(k=(k_1,\ldots,k_d)\in K_j^d\).
Enlarging the coarse level \(j_0\) of \Cref{ss:boundary_wavelets} if necessary, for every \(j\ge j_0\), we choose a set \(\cI_j^{\circ}\) of such indices, with \(\abs{\cI_j^{\circ}}\asymp2^{dj}\), whose cells
\begin{equation*}
  B_{j,k}^{\mathrm{cell}}
  \coloneqq
  2^{-j}(k+B^{\mathrm{cell}}),
  \qquad
  k\in\cI_j^{\circ},
\end{equation*}
lie in \(\cX_0\).
Since interior CDV wavelets are unmodified Daubechies wavelets, the corresponding members of \(\Psi_j\) are
\begin{equation}
  \psi_{j,k}(x)
  \mathrel{=}
  2^{dj/2}\psi^\circ(2^j x-k),
  \qquad
  k\in \cI_j^{\circ},
  \label{eq:wavelet-basis-interior}
\end{equation}
and therefore
\begin{equation}
  \operatorname{dist}\bigl(
    \operatorname{supp}\psi_{j,k},
    \partial B_{j,k}^{\mathrm{cell}}
  \bigr)
  =
  r_{\mathrm{cell}}2^{-j} > 0.
  \label{eq:localized-wavelet-support-collar}
\end{equation}
We select indices at a fixed stride so that, for a constant \(c_{\mathrm{sep}}>0\),
\begin{equation}
  \operatorname{dist}\bigl(B_{j,k}^{\mathrm{cell}},B_{j,k'}^{\mathrm{cell}}\bigr)
  \ge
  c_{\mathrm{sep}} 2^{-j},
  \qquad
  k\ne k'.
  \label{eq:wavelet-cell-separation}
\end{equation}
Moreover, \(\operatorname{vol}(B_{j,k}^{\mathrm{cell}})=c_{\mathrm{cell}}2^{-dj}\), where \(c_{\mathrm{cell}}\coloneqq\operatorname{vol}(B^{\mathrm{cell}})>0\) is independent of \(j\) and \(k\).

We first bound the norms of linear combinations of these wavelets and their derivatives.
We use these estimates to construct perturbations for the minimax lower bounds in both experiments.

\begin{lemma}[Norms of linear combinations of wavelets and their derivatives]
\label{lem:wavelet-lower-bound-norms}
For \(k\in\cI_j^{\circ}\), we define
\begin{equation*}
  \varphi_{j,k}
  \mathrel{\coloneqq}
  2^{-j(d/2+1)}\psi_{j,k},
  \qquad
  U_{j,k}
  \mathrel{\coloneqq}
  \nabla\varphi_{j,k},
  \qquad
  g_{j,k}
  \mathrel{\coloneqq}
  -\Delta\varphi_{j,k}.
\end{equation*}
Then, the following norm scalings hold.

\paragraph{Fixed-level combinations}
For coefficients \(\omega=(\omega_k)_{k\in\cI_j^{\circ}}\), we set
\begin{equation*}
  U_{j,\omega}
  =
  \sum_{k\in\cI_j^{\circ}}\omega_k U_{j,k},
  \qquad
  g_{j,\omega}
  =
  \sum_{k\in\cI_j^{\circ}}\omega_k g_{j,k}.
\end{equation*}
Then
\begin{equation*}
  \|U_{j,\omega}\|_{L^2}^2
  \asymp
  2^{-dj}\|\omega\|_{\ell^2}^2,
  \qquad
  \|g_{j,\omega}\|_{L^2}^2
  \asymp
  2^{(2-d)j}\|\omega\|_{\ell^2}^2.
\end{equation*}
For every \(0<\beta<r_{\mathrm{wav}}-2\),
\begin{equation*}
  \|U_{j,\omega}\|_{C^\beta}
  \lesssim
  2^{\beta j}\|\omega\|_{\ell^\infty},
  \qquad
  \|g_{j,\omega}\|_{C^\beta}
  \lesssim
  2^{(\beta+1)j}\|\omega\|_{\ell^\infty}.
\end{equation*}
In particular, \(\|g_{j,\omega}\|_{L^\infty}\lesssim2^j\|\omega\|_{\ell^\infty}\).

\paragraph{Multilevel combinations in dimension two}
With $d=2$, we define
\begin{equation*}
  U_\omega
  =
  \sum_{j=j_0}^J
  \sum_{k\in\cI_j^{\circ}}
  \omega_{j,k}U_{j,k},
  \qquad
  g_\omega
  =
  \sum_{j=j_0}^J
  \sum_{k\in\cI_j^{\circ}}
  \omega_{j,k}g_{j,k}.
\end{equation*}
Then
\begin{equation*}
  \|U_\omega\|_{L^2}^2
  \asymp
  \sum_{j=j_0}^J
  2^{-2j}
  \sum_{k\in\cI_j^{\circ}}\omega_{j,k}^2.
\end{equation*}
In particular, if every coefficient is a sign, then \(\|U_\omega\|_{L^2}^2\asymp J\), since \(2^{-2j}\abs{\cI_j^{\circ}}\asymp1\) at every level and \(j_0\) is fixed.
For every \(0<\beta<r_{\mathrm{wav}}-2\),
\begin{equation*}
  \|U_\omega\|_{C^\beta}
  \lesssim
  2^{\beta J}\|\omega\|_{\ell^\infty},
  \qquad
  \|g_\omega\|_{C^\beta}
  \lesssim
  2^{(\beta+1)J}\|\omega\|_{\ell^\infty}.
\end{equation*}
Moreover,
\begin{equation*}
  \|g_\omega\|_{L^\infty}
  \lesssim
  2^J\|\omega\|_{\ell^\infty},
  \qquad
  \|g_\omega\|_{L^\infty}
  \lesssim
  2^{2J}\|U_\omega\|_{L^2}.
\end{equation*}
\end{lemma}

\begin{proof}[Proof of \Cref{lem:wavelet-lower-bound-norms}]
Fix \(0<\beta<r_{\mathrm{wav}}-2\), and write \(\beta=m+\alpha\) as in the \(C^\beta\) convention of \Cref{s:analytical_preliminaries}.
\paragraph{Fixed-level bounds}
From \eqref{eq:wavelet-basis-interior}, we have
\begin{align*}
  \varphi_{j,k}(x)&=2^{-j}\psi^\circ(2^j x-k),\\
  U_{j,k}(x)&=\nabla\psi^\circ(2^j x-k),\\
  g_{j,k}(x)&=2^j(-\Delta\psi^\circ)(2^j x-k).
\end{align*}
The change of variables \(y=2^j x-k\) gives, uniformly in \(j\), \(k\), and for every multi-index \(\gamma\) with \(|\gamma|\le m\),
\begin{equation*}
  \|\partial^\gamma U_{j,k}\|_{L^\infty}
  \lesssim
  2^{|\gamma|j},
  \qquad
  \|\partial^\gamma g_{j,k}\|_{L^\infty}
  \lesssim
  2^{(|\gamma|+1)j},
\end{equation*}
and
\begin{equation*}
  \|U_{j,k}\|_{C^\beta}
  \lesssim
  2^{\beta j},
  \qquad
  \|g_{j,k}\|_{C^\beta}
  \lesssim
  2^{(\beta+1)j}.
\end{equation*}

Since \(\operatorname{supp}U_{j,k}\cup\operatorname{supp}g_{j,k}\subset B_{j,k}^{\mathrm{cell}}\) by \eqref{eq:localized-wavelet-support-collar} and the cells \(B_{j,k}^{\mathrm{cell}}\) for all \(k\in\cI_j^{\circ}\) are pairwise disjoint by \eqref{eq:wavelet-cell-separation}, all cross terms vanish in the squared \(L^2\)-norms.
Consequently,
\begin{equation*}
  \|U_{j,\omega}\|_{L^2}^2
  =
  2^{-dj}\|\nabla\psi^\circ\|_{L^2(\R^d)}^2
  \sum_{k\in\cI_j^{\circ}}\omega_k^2,
  \qquad
  \|g_{j,\omega}\|_{L^2}^2
  =
  2^{(2-d)j}\|\Delta\psi^\circ\|_{L^2(\R^d)}^2
  \sum_{k\in\cI_j^{\circ}}\omega_k^2,
\end{equation*}
which proves the two fixed-level \(L^2\)-equivalences.

At every \(x\in\cX\), at most one summand of \(U_{j,\omega}\) and of \(g_{j,\omega}\) is nonzero, and hence the derivative bounds for each wavelet give, for every multi-index \(\gamma\) with \(|\gamma|\le m\),
\begin{equation*}
  \|\partial^\gamma U_{j,\omega}\|_{L^\infty}
  \lesssim
  2^{|\gamma|j}\|\omega\|_{\ell^\infty},
  \qquad
  \|\partial^\gamma g_{j,\omega}\|_{L^\infty}
  \lesssim
  2^{(|\gamma|+1)j}\|\omega\|_{\ell^\infty}.
\end{equation*}
It remains to bound the order-\(m\) H\"older seminorms.
If \(\|x-y\|_2<c_{\mathrm{sep}}2^{-j}\), by \eqref{eq:wavelet-cell-separation} \(x\) and \(y\) cannot lie in two distinct cells, so there is at most one \(k\) for which either point belongs to \(B_{j,k}^{\mathrm{cell}}\).
Since \(\|U_{j,k}\|_{C^\beta}\lesssim2^{\beta j}\) uniformly in \(k\), it follows that, for \(|\gamma|=m\),
\begin{equation*}
  |\partial^\gamma U_{j,\omega}(x)-\partial^\gamma U_{j,\omega}(y)|
  \lesssim
  2^{\beta j}\|\omega\|_{\ell^\infty}\|x-y\|_2^\alpha.
\end{equation*}
If \(\|x-y\|_2\ge c_{\mathrm{sep}}2^{-j}\), the preceding derivative supremum bounds instead give
\begin{equation*}
  \frac{|\partial^\gamma U_{j,\omega}(x)-\partial^\gamma U_{j,\omega}(y)|}{\|x-y\|_2^\alpha}
  \lesssim
  2^{(m+\alpha)j}\|\omega\|_{\ell^\infty}
  =
  2^{\beta j}\|\omega\|_{\ell^\infty}.
\end{equation*}
The same two cases, with \(2^{\beta j}\) replaced by \(2^{(\beta+1)j}\), give the bound for \(g_{j,\omega}\).
These two cases prove the \(C^\beta\)-bounds, while the derivative supremum estimate with \(\gamma=0\) gives \(\|g_{j,\omega}\|_{L^\infty}\lesssim2^j\|\omega\|_{\ell^\infty}\).

\paragraph{Multilevel bounds in dimension two}
Let \(d=2\).
Set
\begin{equation*}
  \varphi_\omega
  \coloneqq
  \sum_{j=j_0}^J
  \sum_{k\in\cI_j^{\circ}}
  \omega_{j,k}\varphi_{j,k}
  =
  \sum_{j=j_0}^J
  \sum_{k\in\cI_j^{\circ}}
  2^{-2j}\omega_{j,k}\psi_{j,k},
\end{equation*}
so that \(U_\omega=\nabla\varphi_\omega\).
\Cref{lem:cdv-sobolev-characterization} with \(s=1\) gives
\begin{equation*}
  \|\varphi_\omega\|_{H^1}^2
  \asymp
  \sum_{j=j_0}^J
  2^{-2j}
  \sum_{k\in\cI_j^{\circ}}
  \omega_{j,k}^2.
\end{equation*}
Since each \(\psi_{j,k}\) has mean zero, Poincar\'e's inequality gives \(\|\varphi_\omega\|_{H^1}\asymp\|\nabla\varphi_\omega\|_{L^2}=\|U_\omega\|_{L^2}\), proving the multilevel \(L^2\)-equivalence.

For the H\"older bounds, apply the fixed-level estimates and sum the geometric series:
\begin{equation*}
  \|U_\omega\|_{C^\beta}
  \lesssim
  \|\omega\|_{\ell^\infty}
  \sum_{j=j_0}^J2^{\beta j}
  \lesssim
  2^{\beta J}\|\omega\|_{\ell^\infty},
\end{equation*}
and similarly
\begin{equation*}
  \|g_\omega\|_{C^\beta}
  \lesssim
  \|\omega\|_{\ell^\infty}
  \sum_{j=j_0}^J2^{(\beta+1)j}
  \lesssim
  2^{(\beta+1)J}\|\omega\|_{\ell^\infty}.
\end{equation*}
The fixed-level supremum estimate likewise gives
\begin{equation*}
  \|g_\omega\|_{L^\infty}
  \lesssim
  \|\omega\|_{\ell^\infty}
  \sum_{j=j_0}^J2^j
  \lesssim
  2^J\|\omega\|_{\ell^\infty}.
\end{equation*}
The multilevel \(L^2\)-equivalence implies
$
  2^{-2j}\omega_{j,k}^2
  \lesssim
  \|U_\omega\|_{L^2}^2
$
for every \((j,k)\), and therefore
$
  \|\omega\|_{\ell^\infty}
  \lesssim
  2^J\|U_\omega\|_{L^2}.
$
Combining the last two inequalities proves \(\|g_\omega\|_{L^\infty}\lesssim2^{2J}\|U_\omega\|_{L^2}\).
\end{proof}

\subsection{Wavelet flows on disjoint time intervals}
\label{ss:wavelet-flows-blockwise-constructions}

At a single resolution, the wavelet perturbations in \Cref{ss:localized-wavelet-perturbations} generate autonomous flows.
For the lower bounds, we change the time parameter of each flow within disjoint temporal blocks.
We use a tilde for the flow, density, and velocity indexed by the flow parameter \(s\).
The change of time \(s=\zeta(t)\) gives the corresponding quantities as functions of time.
We first bound derivatives with respect to \(s\) so that we can control the effect of this time change.
We then construct and compare hypotheses on one block.
Combining the blocks gives the hypercube used in both lower bounds.

\begin{lemma}[Derivative bounds for wavelet flows]
\label{lem:localized-wavelet-flow-time-derivative-bounds}
Fix \(j\) and coefficients \(\omega=(\omega_k)_{k\in\cI_j^{\circ}}\) with \(\|\omega\|_{\ell^\infty}\le1\).
For the wavelet combination $U_{j,\omega}
=
\sum_{k\in\cI_j^{\circ}}\omega_k U_{j,k}$
from \Cref{lem:wavelet-lower-bound-norms}, we define the associated autonomous flow by
\begin{equation*}
  \partial_s \widetilde{F}_s^{j,\omega}(x)
  =
  U_{j,\omega}\bigl(\widetilde{F}_s^{j,\omega}(x)\bigr),
  \qquad
  \widetilde{F}_0^{j,\omega}(x)
  =
  x.
\end{equation*}
We define its pushforward density \(\widetilde{p}_s^{j,\omega}\) by
\begin{equation*}
  \widetilde{p}_s^{j,\omega}(x)\,dx
  =
  (\widetilde{F}_s^{j,\omega})_\#dx.
\end{equation*}
Uniformly over \(|s|2^j\le 1\) and \(1\le q\le \lceil 1+\tsmooth\rceil\),
\begin{equation}
  \left\|
    \partial_s^q
    \bigl(\widetilde{p}_s^{j,\omega}-1\bigr)
  \right\|_{{\dot H^{-1}}}
  \lesssim
  2^{(q-1-d/2)j}
  \|\omega\|_{\ell^2}.
  \label{eq:wavelet-density-flow-time-derivative-bound}
\end{equation}
\end{lemma}

We next restrict the construction to one temporal block and establish regularity bounds for the resulting flow, density, and tangent velocity.
Fix \(\zeta^\circ\in C_c^\infty((-1,1))\) with \(\operatorname{supp}\zeta^\circ=[-1/2,1/2]\) and \(\|\dot\zeta^\circ\|_{L^2(\R)}=1\).

\begin{lemma}[Regularity of the wavelet flow on one temporal block]
\label{lem:single-block-wavelet-flow-regularity}
Let \(A>0\) and \(I=(t_0-h,t_0+h)\), let \(j\), \(\omega\), \(U_{j,\omega}\), \(\widetilde{F}_s^{j,\omega}\), and \(\widetilde{p}_s^{j,\omega}\) be as in \Cref{lem:localized-wavelet-flow-time-derivative-bounds}, and set
\begin{equation*}
  \zeta(t)
  =
  A h
  \zeta^\circ\!\left(\frac{t-t_0}{h}\right),
\end{equation*}
and assume \(h\le1\) and \(A h 2^j\le a_0\), where \(a_0>0\) is a sufficiently small fixed constant.
We define
\begin{equation*}
  F_t^\omega
  =
  \widetilde{F}_{\zeta(t)}^{j,\omega},
  \qquad
  p_t^\omega
  =
  \widetilde{p}_{\zeta(t)}^{j,\omega},
  \qquad
  v_t^\omega
  =
  \dot\zeta(t)U_{j,\omega}.
\end{equation*}

\paragraph{Flow and density}
For every \(t\in I\), the map \(F_t^\omega\) is a diffeomorphism of \(\cX\) onto itself and equals the identity outside \(\bigcup_{k\colon\omega_k\ne0}B_{j,k}^{\mathrm{cell}}\).
For a fixed constant \(C>0\), the density satisfies
\begin{equation*}
  e^{-C|\zeta(t)|2^j}
  \le
  p_t^\omega
  \le
  e^{C|\zeta(t)|2^j}.
\end{equation*}
In particular, \(1/2\le p_t^\omega\le2\) under the smallness condition \(A h 2^j\le a_0\), and the density equals one outside the same union.
Moreover,
\begin{equation*}
  \partial_t F_t^\omega(x)
  =
  v_t^\omega(F_t^\omega(x)),
  \qquad
  p_t^\omega\,dx
  =
  (F_t^\omega)_\#dx,
  \qquad
  \partial_t p_t^\omega
  +
  \nabla\cdot(p_t^\omega v_t^\omega)
  =
  0.
\end{equation*}
The velocity is the tangent velocity field:
\begin{equation*}
  v_t^\omega
  =
  \nabla\Bigg(
    \dot\zeta(t)
    \sum_{k\in\cI_j^{\circ}}\omega_k\varphi_{j,k}
  \Bigg).
\end{equation*}
If \(\zeta(t)=0\), then \(F_t^\omega=\id\) and \(p_t^\omega=1\); if also \(\dot\zeta(t)=0\), then \(v_t^\omega=0\).

\paragraph{Class regularity}
Uniformly over such blocks, we have
\begin{align*}
  \|\partial_t p_\cdot^\omega\|_{C^{\tsmooth}(I;{\dot H^{-1}})}
  &\lesssim
  A h^{-\tsmooth}
  2^{-dj/2} \|\omega\|_{\ell^2},\\
  \sup_{t\in I}\|v_t^\omega\|_{C^{\xsmooth}}
  &\lesssim
  A 2^{\xsmooth j} \|\omega\|_{\ell^\infty},\\
  \sup_{x\in\cX}
  \|\partial_t F_\cdot^\omega(x)\|_{C^{\tsmooth}(I)}
  &\lesssim
  A h^{-\tsmooth} \|\omega\|_{\ell^\infty}.
\end{align*}
\end{lemma}

The preceding lemma establishes the required regularity for each single block and permits a smooth concatenation of multiple temporal blocks.
For the testing arguments, we also need to quantify how changing the sign for each bump changes the induced density curve and velocity field.
\begin{corollary}[Separation of densities and velocities on one temporal block]
\label{cor:single-block-separation}
We write the Hamming distance between sign vectors \(\omega,\omega'\in\{-1,1\}^{\cI_j^{\circ}}\) as
\begin{equation*}
  d_H(\omega,\omega')
  =
  \sum_k\vone\{\omega_k\ne\omega_k'\}.
\end{equation*}
Under the setup and assumptions of \Cref{lem:single-block-wavelet-flow-regularity}, the densities satisfy, at every \(t\in I\),
\begin{equation*}
  \|p_t^\omega-p_t^{\omega'}\|_{L^2}^2
  \lesssim
  \zeta(t)^2 2^{(2-d)j} d_H(\omega,\omega'),
\end{equation*}
while the velocities satisfy
\begin{equation*}
  \int_I
  \|v_t^\omega-v_t^{\omega'}\|_{L^2}^2\,dt
  =
  A^2 h
  \|U_{j,\omega}-U_{j,\omega'}\|_{L^2}^2
  \asymp
  A^2 h 2^{-dj} d_H(\omega,\omega').
\end{equation*}
\end{corollary}

When we join the blocks, we need bounds on the temporal H\"older norms of the density, velocity, and flow that do not grow with the number of blocks.
The next lemma gives such bounds.
\begin{lemma}[Joining Banach-valued H\"older functions with disjoint supports]
\label{lem:disjoint-support-banach-holder-gluing}
Let \(V\) be a Banach space, and let \(\beta>0\).
Let \(I_1,\ldots,I_D\subset[0,1]\) be pairwise disjoint open intervals.
For each \(\ell\), let \(f_\ell\in C^\beta(\overline I_\ell;V)\) vanish on neighborhoods of both endpoints of \(I_\ell\), and extend \(f_\ell\) by zero to \([0,1]\).
Then
\begin{equation*}
  \left\|
    \sum_{\ell=1}^Df_\ell
  \right\|_{C^\beta([0,1];V)}
  \le
  C_\beta
  \max_{1\le\ell\le D}
  \|f_\ell\|_{C^\beta(\overline I_\ell;V)},
\end{equation*}
where \(C_\beta\) is independent of \(D\), the interval locations, and \(V\).
\end{lemma}

We now join the flows on disjoint blocks to construct a family of hypotheses indexed by signs.
The bounds on each block control the distances between hypotheses, and the preceding lemma controls regularity across blocks.

\begin{proposition}[A wavelet hypercube at one resolution on disjoint temporal blocks]
\label{prop:time-localized-single-scale-hypercube}
Let \(h>0\), let \(I_\ell=(t_\ell-h,t_\ell+h)\), \(1\le\ell\le D_h\), be disjoint temporal blocks whose closures lie in \((0,1)\), and let \(J\ge j_0\).
Suppose that \(A>0\) satisfies
\begin{equation}
  A h^{-\tsmooth}\le a_0,\qquad A 2^{\xsmooth J}\le a_0,
  \label{eq:blockwise-wavelet-hypercube-admissibility-scales}
\end{equation}
where \(a_0>0\) is sufficiently small.
We set
\begin{equation*}
  \zeta_\ell(t)
  =
  A h
  \zeta^\circ\!\left(\frac{t-t_\ell}{h}\right),
  \qquad
  \cB
  =
  \{1,\ldots,D_h\}\times\cI_J^{\circ}.
\end{equation*}
For \(\omega=(\omega_{\ell k})_{(\ell,k)\in\cB}\in\{-1,1\}^{\cB}\), we write \(\omega_\ell=(\omega_{\ell k})_{k\in\cI_J^{\circ}}\) for its rows.
Let \(U_{J,\omega_\ell}\), \(\widetilde{F}_s^{J,\omega_\ell}\), and \(\widetilde{p}_s^{J,\omega_\ell}\) be the field, flow, and density of \Cref{lem:localized-wavelet-flow-time-derivative-bounds} for the sign vector \(\omega_\ell\).
We define
\begin{equation*}
  (F_t^\omega,p_t^\omega,v_t^\omega)
  =
  \begin{cases}
    (\widetilde{F}_{\zeta_\ell(t)}^{J,\omega_\ell},\widetilde{p}_{\zeta_\ell(t)}^{J,\omega_\ell},\dot\zeta_\ell(t)U_{J,\omega_\ell}),
      & t\in I_\ell,\\
    (\id,1,0),
      & t\notin\bigcup_{\ell=1}^{D_h}I_\ell.
  \end{cases}
\end{equation*}
Then \(\theta^\omega=(1,v^\omega)\in\cP_{\xsmooth,\tsmooth}^{\mathrm{comp}}(L,p_-,p_+)\) uniformly in \(\omega\), with \(p_t^\omega\,dx=(F_t^\omega)_\#dx\).

For a bit \(b=(\ell,k)\), let $\omega^{(b)}$ be the sign vector that differs from $\omega$ only at $b$.
Then, for \(t\in I_\ell\),
\begin{equation}
  \|p_t^\omega-p_t^{\omega^{(b)}}\|_{L^2}^2
  \lesssim
  \zeta_\ell(t)^2 2^{(2-d)J},
  \label{eq:blockwise-wavelet-density-bit-bound}
\end{equation}
and, for arbitrary \(\omega\), \(\omega'\), with \(d_H\) the Hamming distance on \(\{-1,1\}^{\cB}\) as in \Cref{cor:single-block-separation},
\begin{equation}
  \rho^2(v^\omega,v^{\omega'})
  \asymp
  A^2 h 2^{-dJ}
  d_H(\omega,\omega').
  \label{eq:blockwise-wavelet-velocity-separation}
\end{equation}
\end{proposition}

\subsection{\texorpdfstring{Proofs for \Cref{lem:localized-wavelet-flow-time-derivative-bounds,lem:single-block-wavelet-flow-regularity,cor:single-block-separation,lem:disjoint-support-banach-holder-gluing,prop:time-localized-single-scale-hypercube}}{Proofs for \ref*{lem:localized-wavelet-flow-time-derivative-bounds}, \ref*{lem:single-block-wavelet-flow-regularity}, \ref*{cor:single-block-separation}, \ref*{lem:disjoint-support-banach-holder-gluing}, \ref*{prop:time-localized-single-scale-hypercube}}}
\label{ss:deferred-wavelet-flow-proofs}
\begin{proof}[Proof of \Cref{lem:localized-wavelet-flow-time-derivative-bounds}]
We set \(U^\circ=\nabla\psi^\circ\), let \(F_s^\circ\) be the autonomous flow generated by \(U^\circ\), and define its pushforward density \(p_s^\circ\) by
\begin{equation*}
  \partial_s F_s^\circ(x) = U^\circ(F_s^\circ(x)),
  \qquad
  F_0^\circ(x) = x,
  \qquad
  p_s^\circ(y)\,dy
  =
  (F_s^\circ)_\#dy.
\end{equation*}
We call the cell \(B_{j,k}^{\mathrm{cell}}\) active if \(\omega_k\ne0\).
By \Cref{lem:wavelet-lower-bound-norms}, \(U_{j,\omega}\) is Lipschitz, by its \(C^\beta\) bound with \(\beta=1\), and its support is contained in the union of the pairwise separated active cells.
Since the wavelets have H\"older regularity \(r_{\mathrm{wav}}>2+\max\{\lceil\xsmooth\rceil,\lceil\tsmooth\rceil\}\ge3\), the field \(U_{j,\omega}\) is also continuously differentiable.
Standard ODE theory \citep[Chapters~II and~V]{Hartman2002} therefore gives a global flow \(\widetilde{F}_s^{j,\omega}\) of continuously differentiable diffeomorphisms.

\paragraph{Cellwise rescaling}
Since \(\operatorname{supp}U_{j,k}\subseteq\operatorname{supp}\psi_{j,k}\), \eqref{eq:localized-wavelet-support-collar} shows that \(U_{j,\omega}\) vanishes in a collar of each cell boundary.
Uniqueness of ODE trajectories therefore implies that every active cell is invariant, while the vanishing of \(U_{j,\omega}\) outside the active cells gives \(\widetilde{F}_s^{j,\omega}=\id\) there.
Thus \(\widetilde{F}_s^{j,\omega}\) is a diffeomorphism of \(\cX\) onto itself, and its pushforward density equals one outside the active cells.
  On the cell corresponding to \(k\), pairwise separation of the wavelet supports gives
\begin{equation}
  U_{j,\omega}(x)
  =
  \omega_k U^\circ(2^j x-k)
  \qquad
  \text{ for all } x\in B_{j,k}^{\mathrm{cell}}.
  \label{eq:wavelet-field-cell-form}
\end{equation}
Hence the rescaled trajectory \(Y_s(x)\coloneqq 2^j \widetilde{F}_s^{j,\omega}(x)-k\) satisfies
\begin{equation*}
  \partial_sY_s(x)
  =
  \omega_k 2^j U^\circ\bigl(Y_s(x)\bigr),
  \qquad
  Y_0(x)
  =
  2^j x-k.
\end{equation*}
It follows that
\begin{equation}
  \widetilde{F}_s^{j,\omega}(x)
  =
  2^{-j}
  \left(
    k+F^\circ_{\omega_k 2^j s}(2^j x-k)
  \right)
  \qquad\text{for all } x\in B_{j,k}^{\mathrm{cell}}.
  \label{eq:wavelet-flow-cell-rescaling}
\end{equation}
Pushing forward the constant initial density under this identity gives
\begin{equation}
  \widetilde{p}_s^{j,\omega}(x)
  =
  p^\circ_{\omega_k 2^j s}(2^j x-k)
  \qquad\text{for all } x\in B_{j,k}^{\mathrm{cell}}.
  \label{eq:wavelet-density-cell-rescaling}
\end{equation}

\paragraph{Density derivatives with respect to \(s\)}
Since \(|\omega_k|\le1\) and \(|s|2^j\le1\), the reference parameter \(\omega_k2^js\) lies in \([-1,1]\).
Because \((F_\tau^\circ)^{-1}=F_{-\tau}^\circ\), the change-of-variables and Liouville formulas give
\begin{equation*}
  p_\tau^\circ(y)
  =
  \det\nabla F_{-\tau}^\circ(y)
  =
  \exp\!\left(
    -\int_0^\tau (\nabla\cdot U^\circ)\bigl(F_{-r}^\circ(y)\bigr)\,dr
  \right),
  \qquad
  y\in B^{\mathrm{cell}}.
\end{equation*}
Since \(r_{\mathrm{wav}}>2+\max\{\lceil\xsmooth\rceil,\lceil\tsmooth\rceil\}\) (\Cref{ss:boundary_wavelets}), \(U^\circ=\nabla\psi^\circ\) has continuous derivatives through order \(1+\lceil\tsmooth\rceil\) and \(\nabla\cdot U^\circ=\Delta\psi^\circ\) has continuous derivatives through order \(\lceil\tsmooth\rceil\).
Differentiating \(\partial_r F_{-r}^\circ(y)=-U^\circ(F_{-r}^\circ(y))\) inductively shows that \((r,y)\mapsto(\nabla\cdot U^\circ)(F_{-r}^\circ(y))\) has continuous \(r\)-derivatives through order \(\lceil\tsmooth\rceil\) on the compact set \([-1,1]\times B^{\mathrm{cell}}\).
Integrating in \(r\) from \(0\) to \(\tau\) gives continuous \(\tau\)-derivatives of \(p_\tau^\circ\) through order \(1+\lceil\tsmooth\rceil=\lceil1+\tsmooth\rceil\) on \([-1,1]\times B^{\mathrm{cell}}\), so for every \(1\le q\le\lceil1+\tsmooth\rceil\),
\begin{equation}
  \sup_{|\tau|\le 1}
  \left\|
    \partial_\tau^q p_\tau^\circ
  \right\|_{L^2(B^{\mathrm{cell}})}
  <
  \infty.
  \label{eq:reference-density-parameter-derivative-bound}
\end{equation}
The chain rule applied to \eqref{eq:wavelet-density-cell-rescaling} therefore gives, for \(x\in B_{j,k}^{\mathrm{cell}}\),
\begin{equation*}
  \partial_s^q \widetilde{p}_s^{j,\omega}(x)
  =
  (\omega_k2^j)^q
  \left.
    \partial_\tau^q p_\tau^\circ(2^jx-k)
  \right|_{\tau=\omega_k2^js}.
\end{equation*}
Changing variables \(y=2^jx-k\), so that \(dx=2^{-dj}dy\), yields
\begin{equation*}
  \left\|
    \partial_s^q \widetilde{p}_s^{j,\omega}
  \right\|_{L^2(B_{j,k}^{\mathrm{cell}})}^2
  =
  |\omega_k|^{2q}2^{(2q-d)j}
  \left\|
    \partial_\tau^q p_\tau^\circ
  \right\|_{L^2(B^{\mathrm{cell}})}^2
  \bigg|_{\tau=\omega_k2^js}
  \lesssim
  |\omega_k|^{2q}2^{(2q-d)j},
\end{equation*}
so that
\begin{equation}
  \left\|
    \partial_s^q \widetilde{p}_s^{j,\omega}
  \right\|_{L^2(B_{j,k}^{\mathrm{cell}})}
  \lesssim
  |\omega_k|^q2^{(q-d/2)j}.
  \label{eq:wavelet-density-cellwise-derivative-bound}
\end{equation}

\paragraph{Duality with \(\dot H^1\)}
Every active cell is invariant under \(\widetilde{F}_s^{j,\omega}\), so the mass of \(\widetilde{p}_s^{j,\omega}\) on each cell is constant in \(s\), and \(\partial_s^q \widetilde{p}_s^{j,\omega}\) has integral zero on each cell.
For \(\xi\in {\dot H^1}(\cX)\), let \(\xi_{j,k}\) be its average on \(B_{j,k}^{\mathrm{cell}}\).
Cauchy--Schwarz and the Poincar\'e inequality on cells of diameter \(\asymp2^{-j}\) give
\begin{align*}
  \left|
    \int_\cX
    \partial_s^q \widetilde{p}_s^{j,\omega}\xi\,dx
  \right|
  &=
  \left|
    \sum_k
    \int_{B_{j,k}^{\mathrm{cell}}}
    \partial_s^q \widetilde{p}_s^{j,\omega}
    (\xi-\xi_{j,k})\,dx
  \right|\\
  &\le
    \sum_k
    \|\partial_s^q \widetilde{p}_s^{j,\omega}\|_{L^2(B_{j,k}^{\mathrm{cell}})}
    \|\xi-\xi_{j,k}\|_{L^2(B_{j,k}^{\mathrm{cell}})}
  \\
  &\le
  \left(
    \sum_k
    \|\partial_s^q \widetilde{p}_s^{j,\omega}\|_{L^2(B_{j,k}^{\mathrm{cell}})}^2
  \right)^{1/2}
  \left(
    \sum_k
    \|\xi-\xi_{j,k}\|_{L^2(B_{j,k}^{\mathrm{cell}})}^2
  \right)^{1/2}
  \\
  &\lesssim
  2^{-j}
  \left(
    \sum_k
    \|\partial_s^q \widetilde{p}_s^{j,\omega}\|_{L^2(B_{j,k}^{\mathrm{cell}})}^2
  \right)^{1/2}
  \|\nabla\xi\|_{L^2}.
\end{align*}
Taking the supremum over \(\|\nabla\xi\|_{L^2}\le1\), using \eqref{eq:wavelet-density-cellwise-derivative-bound}, and noting that \(|\omega_k|^q\le|\omega_k|\), we obtain \eqref{eq:wavelet-density-flow-time-derivative-bound}, since \(\partial_s^q(\widetilde{p}_s^{j,\omega}-1)=\partial_s^q\widetilde{p}_s^{j,\omega}\) for \(q\ge1\).
\end{proof}

\begin{proof}[Proof of \Cref{lem:single-block-wavelet-flow-regularity}]
By the proof of \Cref{lem:localized-wavelet-flow-time-derivative-bounds}, \(\widetilde{F}_s^{j,\omega}\) is a global flow of diffeomorphisms that leaves every active cell invariant and equals the identity outside the active cells, where its pushforward density equals one.

The fixed-level bounds in \Cref{lem:wavelet-lower-bound-norms} give \(\|\nabla\cdot U_{j,\omega}\|_{L^\infty}=\|g_{j,\omega}\|_{L^\infty}\lesssim2^j\).
For fixed \(s\), the flow \(r\mapsto \widetilde{F}_{rs}^{j,\omega}\) on \([0,1]\) has velocity \(s U_{j,\omega}\), so \Cref{lem:flow-propagates-density-bounds} gives, for a fixed constant \(C>0\),
\begin{equation*}
  e^{-C |s| 2^j}
  \le
  \widetilde{p}_s^{j,\omega}(y)
  \le
  e^{C |s| 2^j},
  \qquad
  y\in\cX.
\end{equation*}
Since \(|\zeta(t)| 2^j\le A h 2^j\|\zeta^\circ\|_\infty\), we choose \(a_0\) so that
\begin{equation}
  a_0\|\zeta^\circ\|_\infty
  \le
  1\wedge C^{-1}\log 2.
  \label{eq:single-block-amplitude-constant}
\end{equation}
The assumption \(A h 2^j \le a_0\) then gives \(|\zeta(t)| 2^j \le 1\wedge C^{-1}\log 2\) for every \(t\in I\).
Thus \(1/2\le p_t^\omega\le2\).
By the chain rule, \(\partial_tF_t^\omega=\dot\zeta(t)\,U_{j,\omega}(F_t^\omega)=v_t^\omega(F_t^\omega)\), so \(v_t^\omega\) generates \(F_t^\omega\) and satisfies \eqref{eq:weak-continuity-equation} for \(p_t^\omega\).
Since \(v_t^\omega\) is a gradient field, the minimum kinetic energy characterization in \Cref{ss:compatibility-and-tangent-velocity} identifies it as the tangent velocity field of \(p_t^\omega\).

\paragraph{Density bound}
Fix \(1\le m\le\lceil1+\tsmooth\rceil\).
By the chain rule, \(\partial_t^m \widetilde{p}_{\zeta(t)}^{j,\omega}\) is a linear combination, with coefficients depending only on \(m\), of the terms
\begin{equation*}
  \bigl(\partial_s^q \widetilde{p}_s^{j,\omega}\bigr)\big|_{s=\zeta(t)}
  \prod_{i=1}^q\partial_t^{r_i}\zeta(t),
  \qquad
  1\le q\le m,
  \qquad
  r_1+\cdots+r_q=m,
  \qquad
  r_i\ge1.
\end{equation*}
By \eqref{eq:wavelet-density-flow-time-derivative-bound} and \(|\zeta(t)|2^j\le1\) from \eqref{eq:single-block-amplitude-constant}, the first factor has \(\dot H^{-1}\)-norm at most a constant multiple of \(2^{(q-1-d/2)j}\|\omega\|_{\ell^2}\).
The identity \(\partial_t^r\zeta(t)=Ah^{1-r}(\zeta^\circ)^{(r)}((t-t_0)/h)\) bounds the product by a constant multiple of \(A^qh^{q-m}\).
Since \(Ah2^j\le a_0\), each term therefore has \(\dot H^{-1}\)-norm at most a constant multiple of
\begin{equation}
  2^{(q-1-d/2)j}\|\omega\|_{\ell^2}A^q h^{q-m}
  =2^{-dj/2}\|\omega\|_{\ell^2}A h^{1-m}(Ah 2^j)^{q-1}
  \lesssim2^{-dj/2}\|\omega\|_{\ell^2}A h^{1-m}.
  \label{eq:single-block-density-derivative-bound}
\end{equation}

We write \(m_T=\lceil1+\tsmooth\rceil-1\) and \(\alpha_T=1+\tsmooth-m_T\).
For \(t,t'\in I\), if \(|t-t'|\ge h\), apply \eqref{eq:single-block-density-derivative-bound} with \(m=m_T\) to both terms; if \(|t-t'|<h\), apply it with \(m=m_T+1\) and the mean value theorem.
Since \(\min\{1,|t-t'|/h\}\le(|t-t'|/h)^{\alpha_T}\) and \(1-m_T-\alpha_T=-\tsmooth\), this gives
\begin{align*}
  \|(\partial_t^{m_T}p^\omega)(t)-(\partial_t^{m_T}p^\omega)(t')\|_{\dot H^{-1}}
  &\lesssim 2^{-dj/2}\|\omega\|_{\ell^2}A h^{1-m_T}\min\{1,|t-t'|/h\}\\
  &\le 2^{-dj/2}\|\omega\|_{\ell^2}A h^{-\tsmooth}|t-t'|^{\alpha_T}.
\end{align*}
The bounds in \eqref{eq:single-block-density-derivative-bound} for \(1\le m\le m_T\) and the H\"older bound on \(\partial_t^{m_T}p^\omega\) give
\begin{equation*}
  \|\partial_t p_\cdot^\omega\|_{C^{\tsmooth}(I;\dot H^{-1})}
  \lesssim
  2^{-dj/2}\|\omega\|_{\ell^2}A h^{-\tsmooth},
\end{equation*}
since \(h\le1\) implies \(h^{1-m}\le h^{-\tsmooth}\) for \(1\le m\le m_T\).

\paragraph{Velocity bound}
Since \(v_t^\omega=\dot\zeta(t)U_{j,\omega}\), the bound \(\|\dot\zeta\|_\infty \lesssim A\) and \Cref{lem:wavelet-lower-bound-norms} give
\begin{equation*}
  \sup_{t\in I}
  \|v_t^\omega\|_{C^{\xsmooth}}
  \mathrel{=}
  \sup_{t\in I}|\dot\zeta(t)|\,\|U_{j,\omega}\|_{C^{\xsmooth}}
  \lesssim
  A 2^{\xsmooth j}
  \|\omega\|_{\ell^\infty}.
\end{equation*}

\paragraph{Flow bound}
We bound the material velocity \(t\mapsto v_t^\omega(F_t^\omega(x))\) in the rescaled time \(u=(t-t_0)/h\).
On \(B_{j,k}^{\mathrm{cell}}\), \eqref{eq:wavelet-field-cell-form} and \eqref{eq:wavelet-flow-cell-rescaling} give
\begin{equation*}
  v_t^\omega(F_t^\omega(x))
  =
  A\dot\zeta^\circ(u) \omega_k
  U^\circ\!\left(
    F_{\omega_k A h 2^j \zeta^\circ(u)}^\circ(2^j x-k)
  \right).
\end{equation*}
By \eqref{eq:single-block-amplitude-constant}, the parameter of the reference flow satisfies \(|\omega_k A h 2^j\zeta^\circ(u)|\le a_0\|\zeta^\circ\|_\infty\le1\).
Since \(r_{\mathrm{wav}}>2+\max\{\lceil\xsmooth\rceil,\lceil\tsmooth\rceil\}\), \(U^\circ\) has continuous derivatives through order \(1+\lceil\tsmooth\rceil\), so \((\tau,y)\mapsto U^\circ(F_\tau^\circ(y))\) has continuous \(\tau\)-derivatives through order \(1+\lceil\tsmooth\rceil\) on \([-1,1]\times B^{\mathrm{cell}}\), giving a uniform \(C^{\tsmooth}\)-bound in \(u\) after factoring out \(A\omega_k\).
Returning from \(u\) to \(t\) contributes a factor at most \(h^{-\tsmooth}\) since \(h\le1\), so taking the maximum over \(k\) gives
\begin{equation*}
  \sup_{x\in\cX}
  \|\partial_t F_\cdot^\omega(x)\|_{C^{\tsmooth}(I)}
  =
  \sup_{x\in\cX}
  \|t\mapsto v_t^\omega(F_t^\omega(x))\|_{C^{\tsmooth}(I)}
  \lesssim
  A h^{-\tsmooth}
  \|\omega\|_{\ell^\infty}.
\end{equation*}
\end{proof}

\begin{proof}[Proof of \Cref{cor:single-block-separation}]
Fix \(t\in I\).
Since \(p_t^\omega=\widetilde{p}_{\zeta(t)}^{j,\omega}\), \eqref{eq:wavelet-density-cell-rescaling} gives
\begin{equation*}
  p_t^\omega(x)
  =
  p^\circ_{\omega_k 2^j\zeta(t)}(2^j x-k),
  \qquad
  x\in B_{j,k}^{\mathrm{cell}},
\end{equation*}
and \(p_t^\omega=1\) outside the cells, where \(F_t^\omega\) is the identity.
By the proof of \Cref{lem:single-block-wavelet-flow-regularity}, \(|\zeta(t)|2^j\le1\), so the parameters of the reference flow \(\omega_k 2^j\zeta(t)\) and \(\omega_k' 2^j\zeta(t)\) lie in \([-1,1]\).
The case \(q=1\) of \eqref{eq:reference-density-parameter-derivative-bound} gives, uniformly over \(|\tau|,|\tau'|\le1\),
\begin{equation*}
  \|p_\tau^\circ-p_{\tau'}^\circ\|_{L^2(B^{\mathrm{cell}})}
  \lesssim
  |\tau-\tau'|.
\end{equation*}
For \(\omega,\omega'\in\{-1,1\}^{\cI_j^{\circ}}\), a change of variables on each separated cell therefore yields
\begin{equation*}
  \|p_t^\omega-p_t^{\omega'}\|_{L^2}^2
  \lesssim
  2^{-dj}
  \sum_{k\in\cI_j^{\circ}}
  \left|
    (\omega_k-\omega_k') 2^j\zeta(t)
  \right|^2
  \lesssim
  \zeta(t)^2 2^{(2-d)j}
  d_H(\omega,\omega').
\end{equation*}

For the velocities,
\begin{equation*}
  v_t^\omega-v_t^{\omega'}
  =
  \dot\zeta(t)
  \bigl(U_{j,\omega}-U_{j,\omega'}\bigr),
\end{equation*}
and the normalization \(\|\dot\zeta^\circ\|_{L^2(\R)}=1\) gives
\begin{equation*}
  \int_I |\dot\zeta(t)|^2\,dt
  =
  A^2 h
  \int_\R |\dot\zeta^\circ(u)|^2\,du
  =
  A^2 h.
\end{equation*}
Thus
\begin{equation*}
  \int_I
  \|v_t^\omega-v_t^{\omega'}\|_{L^2}^2
  \,dt
  =
  A^2 h
  \|U_{j,\omega}-U_{j,\omega'}\|_{L^2}^2
  =
  A^2 h
  \|U_{j,\omega - \omega'}\|_{L^2}^2.
\end{equation*}
By \Cref{lem:wavelet-lower-bound-norms} and \(\|\omega-\omega'\|_{\ell^2}^2=4d_H(\omega,\omega')\), the last display is of order \(A^2 h 2^{-dj} d_H(\omega,\omega')\).
\end{proof}

\begin{proof}[Proof of \Cref{lem:disjoint-support-banach-holder-gluing}]
We write \(m\coloneqq\lceil\beta\rceil-1\) and \(\alpha\coloneqq\beta-m\in(0,1]\).
Extending each function by zero gives a function in \(C^\beta([0,1];V)\).
At any given time, at most one term contributes to the sum, so the bounds on the derivatives through order \(m\) follow directly.
If \(s\) and \(t\) belong to the same interval \(I_\ell\), the H\"older quotient for the sum reduces to that for \(f_\ell\) and is therefore bounded by \(\|f_\ell\|_{C^\beta(\overline I_\ell;V)}\).
Let \(s\in I_\ell\) and \(t\in I_r\) with \(\ell\ne r\), and assume \(s<t\).
Since \(f_\ell\) vanishes near the right endpoint of \(I_\ell\) and \(f_r\) vanishes near the left endpoint of \(I_r\), we can choose \(a\in[s,t]\) with \(\partial_t^mf_\ell(a)=0\) and \(b\in[s,t]\) with \(\partial_t^mf_r(b)=0\).
Then
\begin{equation*}
  \left\|(\partial_t^m f_r)(t)-(\partial_t^m f_\ell)(s)\right\|_V
  \le
  \left\|(\partial_t^m f_r)(t)-(\partial_t^m f_r)(b)\right\|_V
  +
  \left\|(\partial_t^m f_\ell)(a)-(\partial_t^m f_\ell)(s)\right\|_V.
\end{equation*}
Since \(t-b\le t-s\) and \(a-s\le t-s\), the right-hand side is bounded by \(2\max_q\|f_q\|_{C^\beta}|t-s|^\alpha\).
If one of the two times lies outside all the intervals, we use the same argument with the missing term set to zero.
If both lie outside, the difference is zero.
\end{proof}

\begin{proof}[Proof of \Cref{prop:time-localized-single-scale-hypercube}]
At any given time at most one block is active.
Near the endpoints of each block, the bump and all its derivatives vanish.
The flow, density, and velocity thus agree there with their respective values outside the blocks, namely the identity map, the constant density one, and zero.
Since \(\xsmooth\ge1\), \(J\ge j_0>0\), and \(2h<1\), the spatial bound in \eqref{eq:blockwise-wavelet-hypercube-admissibility-scales} gives \(A h 2^J\le A 2^{\xsmooth J}\le a_0\), so \Cref{lem:single-block-wavelet-flow-regularity} applies on every block.
By \Cref{lem:single-block-wavelet-flow-regularity,lem:disjoint-support-banach-holder-gluing},
\begin{align*}
  \|\partial_t p_\cdot^\omega\|_{C^{\tsmooth}([0,1];{\dot H^{-1}})}
  &\lesssim
  A h^{-\tsmooth},\\
  \sup_t\|v_t^\omega\|_{C^{\xsmooth}}
  &\lesssim
  A 2^{\xsmooth J},\\
  \sup_x\|\partial_t F_\cdot^\omega(x)\|_{C^{\tsmooth}}
  &\lesssim
  A h^{-\tsmooth}.
\end{align*}
The first bound uses \(2^{-dJ/2}\|\omega_\ell\|_{\ell^2}=2^{-dJ/2}\abs{\cI_J^{\circ}}^{1/2}\asymp1\).
Then \eqref{eq:blockwise-wavelet-hypercube-admissibility-scales} bounds all three quantities by a constant multiple of \(a_0\).
The initial density \(p_0^\omega=1\) satisfies \(p_-<1<p_+\), and \Cref{lem:single-block-wavelet-flow-regularity} shows that \(v^\omega\) is a gradient field generating the flow \(F^\omega\), which leaves \(\cX\) invariant, with \(p_t^\omega\,dx=(F_t^\omega)_\#dx\).
Taking \(a_0\) small enough gives the norm bounds of the comparison parameter class, which proves membership in that class.

Summing the bounds on the density difference and velocity separation in \Cref{cor:single-block-separation} over the disjoint blocks gives \eqref{eq:blockwise-wavelet-density-bit-bound} and \eqref{eq:blockwise-wavelet-velocity-separation}.
\end{proof}

\subsection{Standard testing reductions}
\label{ss:standard-testing-reductions}

All lower-bound reductions use the fixed decision metric \(\rho\) defined in \eqref{eq:fixed-lower-bound-metric}.
Every submodel below has a uniform density lower bound \(p_t^\theta\ge\underline p\) thanks to \Cref{lem:flow-propagates-density-bounds}.
Hence \Cref{cor:weighted-unweighted-loss-equivalence} gives
\begin{equation*}
  \cL_{P^\theta}(\widehat v,v^\theta)
  \ge
  \underline p\,\rho^2(\widehat v,v^\theta).
\end{equation*}
We may therefore carry out all testing reductions in the fixed metric \(\rho\) and transfer the resulting lower bounds to the loss \(\cL_P\).

For snapshot lower bounds, we control the KL divergence between product observation laws by an \(L^2\) distance between densities.
We do this by splitting the KL divergence over observation times and replicates, and bounding each coordinatewise term using a uniform lower bound on the density.

\begin{lemma}[Bounding the KL divergence between product measures by density differences]
\label{lem:density-l2-to-product-kl}
Let \(P_i\), \(Q_i\), \(1\le i\le M\), have densities \(p_i\), \(q_i\) on \(\cX\), and suppose \(q_i\ge\underline q>0\) uniformly in \(i\).
Then, for every \(N\in\mathbb N\),
\begin{equation}
  \KL\!\left(\bigotimes_{i=1}^M P_i^{\otimes N}\,\middle\|\,\bigotimes_{i=1}^M Q_i^{\otimes N}\right)
  \le
  \frac{N}{\underline q}\sum_{i=1}^M\|p_i-q_i\|_{L^2}^2.
\end{equation}
\end{lemma}

\begin{proof}[Proof of \Cref{lem:density-l2-to-product-kl}]
The inequality \(\log u\le u-1\), the lower bound on \(q_i\), and product additivity give
\begin{equation*}
  \KL(P_i\,\|\,Q_i)\le\int_\cX\frac{(p_i-q_i)^2}{q_i}\,dx\le\underline q^{-1}\|p_i-q_i\|_{L^2}^2,
\end{equation*}
and summing over the factors of the product law proves the claim.
\end{proof}

We use Le Cam's two-point method to establish the temporal lower bound and Assouad's lemma to establish the statistical lower bound in both experiments.

\begin{fact}[Standard minimax lower-bound tools]
  \label{fact:standard-minimax-lower-bounds}
  Suppose each parameter \(\theta\) determines an observation law \(\Pobs{\theta}\) and a velocity \(v^\theta\), and let the infimum below range over estimators \(\widehat v\), that is, measurable functions of the observation with values in \(L^2([0,1]\times\cX;\R^d)\).
  Applying Le Cam's two-point lemma and the weighted Assouad lemma with the metric in \eqref{eq:fixed-lower-bound-metric} gives the bounds below (see \citet[Theorems~2.2 and~2.12]{Tsybakov2009} and \citet{Yu1997}).
  \begin{enumerate}
    \item \textbf{Le Cam's two-point method.}
    If \(\rho(v^{\theta_0},v^{\theta_1})\ge2a\), then
    \begin{equation*}
      \inf_{\widehat v}
      \sup_{i\in\{0,1\}}
      \int \rho^2(\widehat v,v^{\theta_i})\,d\Pobs{\theta_i}
      \ge
      \frac{a^2}{2}
      \left(
        1-\TV(\Pobs{\theta_0},\Pobs{\theta_1})
      \right).
    \end{equation*}

    \item \textbf{Weighted Assouad lemma.}
    Let \(\cB\) be a finite index set, let \(a_b\ge 0\) for \(b\in\cB\), and let each \(\omega\in\{-1,1\}^{\cB}\) index a parameter \(\theta_\omega\) and an observation law \(\Pobs{\omega}\).
    For \(b\in\cB\), let \(\omega^{(b)}\) denote \(\omega\) with its \(b\)-th coordinate flipped.
    Suppose that, for every \(\omega,\omega'\in\{-1,1\}^{\cB}\),
    \begin{equation*}
      \rho^2\bigl(v^{\theta_\omega},v^{\theta_{\omega'}}\bigr)
      \ge
      \sum_{b\in\cB}
      a_b^2\,
      \vone\{\omega_b\ne\omega_b'\}.
    \end{equation*}
    Then we have
    \begin{equation*}
      \inf_{\widehat v}
      \sup_{\omega}
      \int \rho^2(\widehat v,v^{\theta_\omega})\,d\Pobs{\omega}
      \gtrsim
      \sum_{b\in\cB}
      a_b^2
      \min_{\omega\in\{-1,1\}^{\cB}}
      \left(
        1-\TV(\Pobs{\omega},\Pobs{\omega^{(b)}})
      \right),
    \end{equation*}
    where the implicit constant is universal.
    Suppose \(\KL(\Pobs{\omega}\,\|\,\Pobs{\omega^{(b)}})\le1\) for every \(\omega\) and \(b\).
    By Pinsker's inequality \(\TV\le\sqrt{\KL/2}\), each factor \(1-\TV\) is then at least \(1-1/\sqrt2\), so
    \begin{equation*}
      \inf_{\widehat v}
      \sup_{\omega}
      \int \rho^2(\widehat v,v^{\theta_\omega})\,d\Pobs{\omega}
      \gtrsim
      \sum_{b\in\cB}
      a_b^2.
    \end{equation*}
  \end{enumerate}
\end{fact}

\subsection{Temporal lower bound}
\label{ss:temporal-lower-bound}

To prove the temporal lower bound in both experiments, we construct two hypotheses that agree at the observation times.

\begin{lemma}[Temporal two-point construction]
\label{lem:temporal-two-point-construction}
Let \(M\ge2\).
Fix a sufficiently small constant \(\alpha_0\in(0,1/4)\), and set
\begin{equation*}
  h
  =
  \frac{\alpha_0}{M-1},
  \qquad
  D_h
  =
  M-1,
\end{equation*}
and let \(A>0\) satisfy \(A h^{-\tsmooth}\le a_0\), with \(a_0\) as in \Cref{prop:time-localized-single-scale-hypercube}.
At the fixed coarse resolution \(j_0\), fix two sign vectors
\begin{equation*}
  \omega^\pm
  =
  (\pm1)_{k\in \cI_{j_0}^{\circ}}.
\end{equation*}
For \(\ell=1,\ldots,D_h\), we set
\begin{equation*}
  t_\ell
  =
  \frac{\ell-\frac12}{M-1},
  \qquad
  I_\ell
  =
  (t_\ell-h,t_\ell+h),
  \qquad
  \zeta_\ell(t)
  =
  A h
  \zeta^\circ\!\left(\frac{t-t_\ell}{h}\right).
\end{equation*}
We define the parameter pairs
$
  \theta^\pm
  \coloneqq
  (1,v^\pm),
$
where
\begin{equation*}
  v_t^\pm
  =
  \begin{cases}
    \dot\zeta_\ell(t)U_{j_0,\omega^\pm},
      & t\in I_\ell,\\
    0,
      & t\notin\bigcup_{\ell=1}^{D_h}I_\ell.
  \end{cases}
\end{equation*}
The pairs \(\theta^\pm\) belong to \(\cP_{\xsmooth,\tsmooth}^{\mathrm{comp}}(L,p_-,p_+)\), and their observed laws coincide in both experiments.
Moreover,
\begin{equation*}
  \int_0^1
  \|v_t^+-v_t^-\|_{L^2(\cX)}^2\,dt
  \asymp
  A^2.
\end{equation*}
\end{lemma}

\begin{proof}[Proof of \Cref{lem:temporal-two-point-construction}]
The first bound in \eqref{eq:blockwise-wavelet-hypercube-admissibility-scales} is the assumption \(Ah^{-\tsmooth}\le a_0\). Since \(h\le\alpha_0\), it also gives \(A2^{\xsmooth j_0}\le a_0\alpha_0^{\tsmooth}2^{\xsmooth j_0}\le a_0\), once \(\alpha_0\) is small enough that \(\alpha_0^{\tsmooth}2^{\xsmooth j_0}\le1\).
The two hypotheses \(\theta^\pm\) are members of the family constructed in \Cref{prop:time-localized-single-scale-hypercube} and hence belong to the comparison parameter class.

The choice \(\alpha_0<1/4\) places each \(I_\ell\) strictly between \(\tau_\ell\) and \(\tau_{\ell+1}\).
At every grid time, \(\zeta_\ell(\tau_i)=\dot\zeta_\ell(\tau_i)=0\) for all \(\ell\).
Hence
$
  F_{\tau_i}^\pm
  =
  \id$ and $
  p_{\tau_i}^\pm
  =
  1
$
at all observation times $\tau_i$.
Thus the two hypotheses induce the same observed law in both experiments.
The induced blockwise sign arrays differ in \(D_h|\cI_{j_0}^{\circ}|\asymp D_h\) coordinates, so \eqref{eq:blockwise-wavelet-velocity-separation} gives \(\rho^2(v^+,v^-)\asymp D_h A^2 h\asymp A^2\).
\end{proof}

\section{Snapshot experiment: estimation and lower bounds}
\label{s:snapshot-experiment-details}

This section proves the snapshot upper and lower bounds.
We construct local polynomial weights that account for the endpoints of the time interval.
We also project the velocity potential onto the sieve.
To bound the risk of the quadratic and semi-dual estimators, we prove a basic inequality and a concentration bound that apply to both criteria.
For the matching lower bounds, we use a wavelet hypercube at a single resolution.
For \(d=2\), we also use a hypercube that combines several resolutions.

\subsection{Temporal smoothing weights}
\label{ss:snapshot-temporal-weights}

The temporally smoothed quadratic criterion \eqref{eq:main-quadratic-criterion} uses local polynomial weights that reproduce polynomials through degree \(m_T\).
The weights vanish outside the window \(|\tau_i-t|\le h\) and satisfy uniform bounds that we use to control bias and variance (see \citet[Section~3.2]{Fan1996} and \citet{Fan1992}).
Reproducing polynomials controls the temporal bias.
The weights, however, can be negative.
In that case the empirical Gram matrix need not be positive definite, and we may lose the curvature needed for both the quadratic and the semi-dual criteria.
We therefore construct weights whose total negative mass is arbitrarily small, so that the positive part dominates in expectation.
This ensures that \(\widehat{\cQ}_t\) is strongly convex with high probability (\Cref{lem:quadratic-gram-conditioning-event}).
It also gives a lower bound on the curvature of \(\widehat{\cS}_{t,\delta}\) around the sieve projection with high probability (\Cref{lem:semidual-curvature-at-projection}).
We first choose a nonnegative design kernel \(K_{m_T,\varepsilon}\).
The associated local-polynomial weight function \(w^\star\) has arbitrarily small total negative mass; the construction is proved below.

\begin{lemma}[Polynomial-reproducing kernel with controlled negative mass]
\label{lem:one-sided-polynomial-reproducing-kernel}
Fix an integer \(m_T\ge0\), and write \(\mathbf r_{m_T}(u)=(1,u,\ldots,u^{m_T})^\top\) and \(\mathbf e_0=(1,0,\ldots,0)^\top\).
For every \(\varepsilon>0\), there exists a nonnegative \(K_{m_T,\varepsilon}\in C_c^\infty((0,1))\) such that, with
\begin{equation*}
  \mathbf R^\star
  =
  \int_0^1\mathbf r_{m_T}(u)\mathbf r_{m_T}(u)^\top K_{m_T,\varepsilon}(u)\,du,
  \qquad
  w^\star(u)
  =
  \mathbf e_0^\top(\mathbf R^\star)^{-1}\mathbf r_{m_T}(u)K_{m_T,\varepsilon}(u),
\end{equation*}
the matrix \(\mathbf R^\star\) is positive definite and
\begin{equation*}
  \int_0^1(-w^\star(u))_+\,du
  \le
  \frac{\varepsilon}{2}.
\end{equation*}
\end{lemma}

Using the kernel \(K_{m_T,\varepsilon}\), we construct forward and backward local polynomial weights on the regular observation grid.
We use the forward weights near the left endpoint and the backward weights near the right endpoint.
In the middle third of the time interval, we take a convex combination that varies smoothly with time.
The next lemma shows that the resulting weights are smooth for every \(t\in[0,1]\) and reproduce polynomials through degree \(m_T\).
It bounds their total negative mass by \(\varepsilon\) and gives uniform bounds on the weights and their derivatives, together with their support restrictions.
We prove \Cref{lem:one-sided-polynomial-reproducing-kernel,lem:local-polynomial-smoothing-weights,cor:smooth-path-secant-coefficients} in \Cref{ss:deferred-temporal-smoothing-proofs}.

\begin{lemma}[Local-polynomial weights with controlled negative mass]
\label{lem:local-polynomial-smoothing-weights}
We write \(m_T = \lceil 1+\tsmooth \rceil-1\).
Fix \(\varepsilon>0\) and let \(K_{m_T,\varepsilon}\) be supplied by \Cref{lem:one-sided-polynomial-reproducing-kernel}.
There are a cutoff \(\chi\in C^\infty([0,1])\) and constants \(H,C<\infty\) such that the following holds whenever \(H/M\le h\le h_0\coloneqq1/3\).
The cutoff satisfies
\begin{equation*}
  0\le\chi\le1,
  \qquad
  \chi=1\text{ on }[0,1/3],
  \qquad
  \chi=0\text{ on }[2/3,1].
\end{equation*}
We write
\begin{equation*}
  \mathbf r_{m_T}(u)
  =
  (1,u,\ldots,u^{m_T})^\top,
  \qquad
  \mathbf e_0
  =
  (1,0,\ldots,0)^\top,
\end{equation*}
and define the forward and backward coordinates
\begin{equation*}
  u_{i,+}(t;h)
  =
  \frac{\tau_i-t}{h},
  \qquad
  u_{i,-}(t;h)
  =
  \frac{t-\tau_i}{h}.
\end{equation*}
For the forward family on \(t\le2/3\) and the backward family on \(t\ge1/3\), we set
\begin{equation*}
  \mathbf R_\pm(t;h)
  =
  \frac1{M h}
  \sum_{i=1}^M
  \mathbf r_{m_T}(u_{i,\pm}(t;h))
  \mathbf r_{m_T}(u_{i,\pm}(t;h))^\top
  K_{m_T,\varepsilon}(u_{i,\pm}(t;h))
\end{equation*}
and
\begin{equation*}
  w_{i,\pm}(t;h)
  =
  \frac1{M h}
  \mathbf e_0^\top
  \mathbf R_\pm(t;h)^{-1}
  \mathbf r_{m_T}(u_{i,\pm}(t;h))
  K_{m_T,\varepsilon}(u_{i,\pm}(t;h)).
\end{equation*}
Choose arbitrary smooth extensions of \(w_{i,+}(\cdot;h)\) from \([0,2/3]\) to \([0,1]\) and of \(w_{i,-}(\cdot;h)\) from \([1/3,1]\) to \([0,1]\).
Because \(\chi=0\) on \([2/3,1]\) and \(1-\chi=0\) on \([0,1/3]\), the blend below is independent of the chosen extensions.
We define the global weight path by
\begin{equation}
  w_i(t;h)
  \coloneqq
  \chi(t)w_{i,+}(t;h)
  +
  \bigl(1-\chi(t)\bigr)w_{i,-}(t;h),
  \label{eq:smooth-temporal-coefficient-path}
\end{equation}
which is smooth in \(t\).
It satisfies, uniformly over \(t\), \(M\), \(h\),
\begin{equation}
  \sum_{i=1}^M w_i(t;h)(\tau_i-t)^k
  =
  \vone\{k=0\},
  \qquad
  0\le k\le m_T,
  \label{eq:smooth-path-polynomial-reproduction}
\end{equation}
\begin{equation}
  \sum_{i=1}^M(-w_i(t;h))_+
  \le
  \varepsilon,
  \quad
  \begin{gathered}
    \max_{1\le i\le M}|w_i(t;h)|
    \lesssim
    \frac1{M h},
    \qquad
    \sum_{i=1}^M|w_i(t;h)|
    \lesssim
    1,
    \\
    \sum_{i=1}^M w_i(t;h)^2
    \lesssim
    \frac1{M h},
  \end{gathered}
  \label{eq:smooth-path-value-stability}
\end{equation}
and \(w_i(t;h)=0\) if \(|\tau_i-t|>h\).
Its derivative satisfies
\begin{equation}
  \max_{1\le i\le M}|\partial_t w_i(t;h)|
  \lesssim
  \frac1{M h^2},
  \qquad
  \sum_{i=1}^M|\partial_t w_i(t;h)|
  \lesssim
  \frac1h,
  \qquad
  \sum_{i=1}^M[\partial_t w_i(t;h)]^2
  \lesssim
  \frac1{M h^3}.
  \label{eq:smooth-path-derivative-stability}
\end{equation}
For every Banach space \(V\) and every \(f\in C^{1+\tsmooth}([0,1];V)\),
\begin{equation}
  \sup_{t\in[0,1]}
  \left\|
    \sum_{i=1}^M w_i(t;h)f(\tau_i)-f(t)
  \right\|_{V}
  \lesssim
  h^{1+\tsmooth}
  \|\dot f\|_{C^{\tsmooth}([0,1];V)}
  \label{eq:smooth-path-value-bias}
\end{equation}
and
\begin{equation}
  \sup_{t\in[0,1]}
  \left\|
    \sum_{i=1}^M\partial_t w_i(t;h)f(\tau_i)-\dot f(t)
  \right\|_{V}
  \lesssim
  h^{\tsmooth}
  \|\dot f\|_{C^{\tsmooth}([0,1];V)}.
  \label{eq:smooth-path-derivative-bias}
\end{equation}
\end{lemma}

The semi-dual criterion \eqref{eq:main-semidual-criterion} uses the same temporal smoothing weights as the quadratic criterion.
The quadratic analysis uses the derivatives \(\partial_t w_i(t;h)\), whereas the semi-dual analysis uses the difference quotients \(\delta^{-1}(w_i(t+\delta;h)-w_i(t;h))\).
The next corollary gives stability and approximation bounds for these difference quotients.

\begin{corollary}[Secants of the smooth weight path]
\label{cor:smooth-path-secant-coefficients}
For \(\delta\ne0\) with \(t+\delta\in[0,1]\), we define
\begin{equation*}
  \Delta_\delta w_i(t;h)
  \coloneqq
  \frac{w_i(t+\delta;h)-w_i(t;h)}{\delta}.
\end{equation*}
Then, uniformly over admissible \(t\), \(h\), \(\delta\),
\begin{equation}
  \sum_{i=1}^M[\Delta_\delta w_i(t;h)]^2
  \lesssim
  \frac1{M h^3}.
  \label{eq:coefficient-path-secant-stability}
\end{equation}
For every Banach space \(V\) and every \(f\in C^{1+\tsmooth}([0,1];V)\),
\begin{equation}
  \left\|
    \sum_{i=1}^M\Delta_\delta w_i(t;h)f(\tau_i)-\dot f(t)
  \right\|_{V}
  \lesssim
  \left(
    h^{\tsmooth}
    +
    |\delta|^{\tsmooth \wedge 1}
  \right)
  \|\dot f\|_{C^{\tsmooth}([0,1];V)}.
  \label{eq:coefficient-path-secant-bias}
\end{equation}
\end{corollary}

\subsection{\texorpdfstring{Proofs for \Cref{lem:one-sided-polynomial-reproducing-kernel,lem:local-polynomial-smoothing-weights,cor:smooth-path-secant-coefficients}}{Proofs for \ref*{lem:one-sided-polynomial-reproducing-kernel}, \ref*{lem:local-polynomial-smoothing-weights}, \ref*{cor:smooth-path-secant-coefficients}}}
\label{ss:deferred-temporal-smoothing-proofs}

\begin{proof}[Proof of \Cref{lem:one-sided-polynomial-reproducing-kernel}]
If \(m_T=0\), let \(K_{0,\varepsilon}\) be any nonnegative smooth unit-mass kernel supported in \((0,1)\); then \(\mathbf R^\star=1\) and \(w^\star=K_{0,\varepsilon}\ge0\), which proves the claim.
Now, assume that \(m_T\ge1\).
We build the kernel \(K_{m_T,\varepsilon}\) as a mixture of \(m_T+1\) narrow bumps centered at distinct nodes \(q_0,\ldots,q_{m_T}\in(0,1)\); we choose the nodes before the bump width \(\eta\).

\paragraph{Node weights}
Fix \(0<q_1<\cdots<q_{m_T}<1\), and for \(0<q_0<q_1/2\) write \(\mathbf q\coloneqq(q_0,\ldots,q_{m_T})\) and define
\begin{equation*}
  \mathbf R_{\mathbf q,0}
  \coloneqq
  \frac1{m_T+1}
  \sum_{j=0}^{m_T}
  \mathbf r_{m_T}(q_{j})\mathbf r_{m_T}(q_{j})^\top.
\end{equation*}
This matrix is positive definite because, for every nonzero \(\mathbf c\in\R^{m_T+1}\), the polynomial \(\mathbf c^\top \mathbf r_{m_T}\) has degree at most \(m_T\) and therefore cannot vanish at all \(m_T+1\) distinct nodes:
\begin{equation*}
  \mathbf c^\top\mathbf R_{\mathbf q,0}\mathbf c
  =
  \frac1{m_T+1}
  \sum_{j=0}^{m_T}
  \bigl(\mathbf c^\top \mathbf r_{m_T}(q_{j})\bigr)^2
  >
  0.
\end{equation*}
Let \(\ell_j(u)\coloneqq\prod_{r\ne j}(u-q_r)/(q_j-q_r)\), \(0\le j\le m_T\), be the Lagrange basis polynomials for the nodes \(q_0,\ldots,q_{m_T}\).
Lagrange interpolation is exact for polynomials of degree at most \(m_T\), so \(\sum_{j=0}^{m_T}\ell_j(0)q_j^k=\vone\{k=0\}\) for \(0\le k\le m_T\).
The node coefficients \(\frac1{m_T+1}\mathbf e_0^\top\mathbf R_{\mathbf q,0}^{-1}\mathbf r_{m_T}(q_j)\), \(0\le j\le m_T\), solve the same Vandermonde system, since \(\sum_{j=0}^{m_T}\frac1{m_T+1}\mathbf e_0^\top\mathbf R_{\mathbf q,0}^{-1}\mathbf r_{m_T}(q_j)\mathbf r_{m_T}(q_j)^\top=\mathbf e_0^\top\) by the definition of \(\mathbf R_{\mathbf q,0}\).
The nodes are distinct, so this system has a unique solution, and
\begin{equation*}
  \frac1{m_T+1}\mathbf e_0^\top\mathbf R_{\mathbf q,0}^{-1}\mathbf r_{m_T}(q_j)
  =
  \ell_j(0)
  =\prod_{\substack{0\le r\le m_T\\r\ne j}}\frac{-q_r}{q_j-q_r},
  \qquad 0\le j\le m_T.
\end{equation*}

\paragraph{Choice of nodes}
Keep \(q_1,\ldots,q_{m_T}\) fixed and let \(q_0\downarrow0\).
Then \(\ell_0(0)>0\) tends to one, and \(\ell_j(0)=O(q_0)\) for every \(j\ge1\), since its product contains the factor \(-q_0/(q_j-q_0)\), and \(q_j-q_0\ge q_j/2\) because \(q_0<q_1/2\).
We choose \(q_0\) so that \(\sum_{j=0}^{m_T}(-\ell_j(0))_+<\varepsilon/2\), and now fix all nodes.

\paragraph{Bump kernel}
Fix a nonnegative function \(K^\circ\in C_c^\infty((-1,1))\) with \(\int_\R K^\circ(u)\,du=1\).
For
\begin{equation*}
  0<\eta
  <
  \frac12
  \left\{
    q_0
    \wedge
    (1-q_{m_T})
    \wedge
    \min_{0\le r<m_T}(q_{r+1}-q_r)
  \right\},
\end{equation*}
we define
\begin{equation*}
  K_{\mathbf q,\eta}(u)
  \coloneqq
  \frac1{m_T+1}
  \sum_{r=0}^{m_T}
  \frac1\eta K^\circ\!\left(\frac{u-q_r}{\eta}\right).
\end{equation*}
Thus \(K_{\mathbf q,\eta}\) is a nonnegative smooth density on \((0,1)\).
Its \(m_T+1\) bumps have unit mass and pairwise disjoint supports.
We define
\begin{equation*}
  \mathbf R_{\mathbf q,\eta}
  \coloneqq
  \int_0^1 \mathbf r_{m_T}(u)\mathbf r_{m_T}(u)^\top K_{\mathbf q,\eta}(u)\,du,
  \qquad
  w^\star_{\mathbf q,\eta}(u)
  \coloneqq
  \mathbf e_0^\top\mathbf R_{\mathbf q,\eta}^{-1}\mathbf r_{m_T}(u)K_{\mathbf q,\eta}(u).
\end{equation*}
For every nonzero \(\mathbf c\in\R^{m_T+1}\), the polynomial \(\mathbf c^\top \mathbf r_{m_T}\) is not identically zero and cannot vanish on the nonempty open set where a bump component is positive, and hence
\begin{equation*}
  \mathbf c^\top\mathbf R_{\mathbf q,\eta}\mathbf c
  =
  \int_0^1
  \bigl(\mathbf c^\top \mathbf r_{m_T}(u)\bigr)^2
  K_{\mathbf q,\eta}(u)
  \,du
  >
  0.
\end{equation*}
Thus \(\mathbf R_{\mathbf q,\eta}\) is positive definite.

\paragraph{Limit as \(\eta\downarrow0\)}
As \(\eta\downarrow0\), \(\mathbf R_{\mathbf q,\eta}\) converges to \(\mathbf R_{\mathbf q,0}\) because the \(j\)th bump component of \(K_{\mathbf q,\eta}\) has unit mass and support in \([q_{j}-\eta,q_{j}+\eta]\), while \(\mathbf r_{m_T}\mathbf r_{m_T}^\top\) is continuous.
Since \(\mathbf R_{\mathbf q,0}\) is positive definite, continuity of matrix inversion gives \(\lim_{\eta\downarrow0}\mathbf R_{\mathbf q,\eta}^{-1} = \mathbf R_{\mathbf q,0}^{-1}\).
The disjoint bump supports and the substitution \(u=q_j+\eta v\) give
\begin{equation*}
  \int_0^1(-w^\star_{\mathbf q,\eta}(u))_+\,du
  =\frac1{m_T+1}\sum_{j=0}^{m_T}\int_{-1}^1
  \left(-\mathbf e_0^\top\mathbf R_{\mathbf q,\eta}^{-1}\mathbf r_{m_T}(q_j+\eta v)\right)_+K^\circ(v)\,dv.
\end{equation*}
For each \(j\), the expression inside the positive part converges uniformly in \(v\in[-1,1]\) to \(-(m_T+1)\ell_j(0)\), because \(\lim_{\eta \downarrow 0} \mathbf R_{\mathbf q,\eta}^{-1}=\mathbf R_{\mathbf q,0}^{-1}\) and \(\sup_{|v|\le1}\|\mathbf r_{m_T}(q_j+\eta v)-\mathbf r_{m_T}(q_j)\|_2\lesssim\eta\), as \(\mathbf r_{m_T}\) is Lipschitz on \([0,1]\).
Since the positive-part map is Lipschitz and \(\int_\R K^\circ(u)\,du=1\), the displayed integral converges to \(\sum_{j=0}^{m_T}(-\ell_j(0))_+<\varepsilon/2\) as \(\eta \downarrow 0\).
A sufficiently small fixed \(\eta\) therefore gives the required negative-mass bound with \(K_{m_T,\varepsilon}=K_{\mathbf q,\eta}\).
\end{proof}

\begin{proof}[Proof of \Cref{lem:local-polynomial-smoothing-weights}]
Since \(K_{m_T,\varepsilon}\) is supported in \((0,1)\), \(w_{i,\pm}(t;h)=0\) unless \(0<u_{i,\pm}(t;h)<1\).
Hence \(w_i(t;h)=0\) when \(|\tau_i-t|\ge h\), and at most \(O(Mh)\) indices \(i\), called active, satisfy \(|\tau_i-t|<h\).

\paragraph{Moment matrices}
Since \(h\le1/3\), the forward window \([t,t+h]\) for \(t\le2/3\) and the backward window \([t-h,t]\) for \(t\ge1/3\) lie in \([0,1]\).
For every fixed Lipschitz matrix-valued \(\mathbf Q\) with compact support in \((0,1)\), the forward and backward shifted grids therefore obey the uniform Riemann-sum estimate
\begin{equation*}
  \left\|\frac1{M h}\sum_i\mathbf Q(u_{i,\pm}(t;h))-\int_0^1\mathbf Q(u)\,du\right\|_{\mathrm{op}}
  \lesssim
  (M h)^{-1}.
\end{equation*}
A scalar function is the \(1\times1\) case, where the operator norm is the absolute value.
Let \(\mathbf R^\star\) and \(w^\star\) be the matrix and equivalent weight function of \(K_{m_T,\varepsilon}\) in \Cref{lem:one-sided-polynomial-reproducing-kernel}, and let \(\mathbf R(u)\coloneqq\mathbf r_{m_T}(u)\mathbf r_{m_T}(u)^\top K_{m_T,\varepsilon}(u)\), so that
\begin{equation*}
  \mathbf R^\star=\int_0^1\mathbf R(u)\,du,
  \qquad
  \mathbf R_\pm=(Mh)^{-1}\sum_i\mathbf R(u_{i,\pm}(t;h)).
\end{equation*}
Applying the Riemann-sum estimate to \(\mathbf R\) gives \(\|\mathbf R_\pm-\mathbf R^\star\|_{\mathrm{op}}\lesssim(Mh)^{-1}\).
Increase \(H\) so that, for \(Mh\ge H\), this bound is at most \(\lambda_{\min}(\mathbf R^\star)/2\) and the \(O((Mh)^{-1})\) term in the negative-mass bound below is at most \(\varepsilon/2\).
Since \(\mathbf R^\star\) is positive definite, Weyl's inequality then gives \(\lambda_{\min}(\mathbf R_\pm)\ge\lambda_{\min}(\mathbf R^\star)-\|\mathbf R_\pm-\mathbf R^\star\|_{\mathrm{op}}\ge\lambda_{\min}(\mathbf R^\star)/2\).
Hence \(\mathbf R_\pm\) is invertible with
\begin{equation}
  \sup_{t}\|\mathbf R_\pm^{-1}\|_{\mathrm{op}}
  \lesssim
  1.
  \label{eq:one-sided-moment-matrix-inverse-bound}
\end{equation}

\paragraph{Polynomial reproduction}
For \(0\le k\le m_T\), let \(\mathbf e_k\) be the \((k+1)\)st standard basis vector; since \(u^k\) is the \((k+1)\)st entry of \(\mathbf r_{m_T}(u)\), the vector in square brackets below is \(\mathbf R_\pm\mathbf e_k\).
Writing \(u_i=u_{i,\pm}(t;h)\), we get
\begin{align*}
  \sum_{i=1}^M w_{i,\pm}(t;h)u_i^k
  &=
  \mathbf e_0^\top\mathbf R_\pm^{-1}
  \left[
    \frac1{M h}
    \sum_{i=1}^M
    \mathbf r_{m_T}(u_i)u_i^k
    K_{m_T,\varepsilon}(u_i)
  \right]\\
  &=
  \mathbf e_0^\top \mathbf R_{\pm}^{-1} \mathbf R_{\pm} \mathbf e_k
  =
  \vone\{k=0\}.
\end{align*}
Since \(\tau_i-t=h u_{i,+}=-h u_{i,-}\), the blend \eqref{eq:smooth-temporal-coefficient-path} proves \eqref{eq:smooth-path-polynomial-reproduction} and is smooth in \(t\).

\paragraph{Value bounds}
The resolvent identity \(\mathbf R_\pm^{-1}-(\mathbf R^\star)^{-1}=\mathbf R_\pm^{-1}(\mathbf R^\star-\mathbf R_\pm)(\mathbf R^\star)^{-1}\) and \eqref{eq:one-sided-moment-matrix-inverse-bound} give \(\|\mathbf R_\pm^{-1}-(\mathbf R^\star)^{-1}\|_{\mathrm{op}}\lesssim(Mh)^{-1}\).
By the definitions of \(w_{i,\pm}\) and \(w^\star\),
\begin{align*}
  &w_{i,\pm}(t;h)
  -
  \frac1{M h}w^\star(u_{i,\pm}(t;h))
  \\
  &=
  \frac1{Mh}\mathbf e_0^\top\bigl(\mathbf R_\pm^{-1}-(\mathbf R^\star)^{-1}\bigr)\mathbf r_{m_T}(u_{i,\pm}(t;h))K_{m_T,\varepsilon}(u_{i,\pm}(t;h)),
\end{align*}
so the preceding bound and the boundedness of \(\mathbf r_{m_T}K_{m_T,\varepsilon}\) give, uniformly over active indices,
\begin{equation*}
  \left|
    w_{i,\pm}(t;h)
    -
    \frac1{M h}w^\star(u_{i,\pm}(t;h))
  \right|
  \lesssim
  \frac1{(M h)^2}.
\end{equation*}
By \Cref{lem:one-sided-polynomial-reproducing-kernel}, \(\int_0^1(-w^\star(u))_+\,du\le\varepsilon/2\).
Summing this perturbation over the \(O(Mh)\) active indices and applying the Riemann-sum estimate to the Lipschitz function \((-w^\star)_+\), which has compact support in \((0,1)\), gives
\begin{align*}
  \sum_{i=1}^M(-w_{i,\pm}(t;h))_+
  &\le
  \frac1{M h}
  \sum_{i=1}^M
  (-w^\star(u_{i,\pm}(t;h)))_+
  +
  O((M h)^{-1}) \\
  &\le
  \int_0^1(-w^\star(u))_+\,du
  +
  O((M h)^{-1}) \\
  &\le
  \varepsilon,
\end{align*}
where the last step holds by choosing \(H\) sufficiently large.
Convexity of $a \mapsto (-a)_+$ preserves this bound under blending.

We also have \(\max_{1\le i\le M}|w_i(t;h)|\lesssim(M h)^{-1}\) from \eqref{eq:one-sided-moment-matrix-inverse-bound} and boundedness of \(\mathbf r_{m_T}K_{m_T,\varepsilon}\).
Since only \(O(M h)\) coefficients are active,
\begin{equation*}
  \sum_{i=1}^M w_i(t;h)^2
  \le
  O(M h)
  \left(
    \frac1{M h}
  \right)^2
  \lesssim
  \frac1{M h}.
\end{equation*}
The case \(k=0\) of \eqref{eq:smooth-path-polynomial-reproduction} and the negative-mass bound give
\begin{equation*}
  \sum_{i=1}^M|w_i(t;h)|
  =
  1+2\sum_{i=1}^M(-w_i(t;h))_+
  \le
  1+2\varepsilon.
\end{equation*}
This proves all the bounds on the weights themselves in \eqref{eq:smooth-path-value-stability}.

\paragraph{Derivative bounds}
Since \(\partial_tu_{i,\pm}(t;h)=\mp h^{-1}\),
\begin{equation*}
  \partial_t\mathbf R_\pm
  =
  \frac1{M h}
  \sum_{i=1}^M
  \dot{\mathbf R}(u_{i,\pm}(t;h))\partial_tu_{i,\pm}(t;h).
\end{equation*}
Only \(O(M h)\) summands are nonzero, so \(\|\partial_t\mathbf R_\pm\|_{\mathrm{op}}\lesssim h^{-1}\).
The identity
\begin{equation*}
  \partial_t\mathbf R_\pm^{-1}
  =
  -\mathbf R_\pm^{-1}
  (\partial_t\mathbf R_\pm)
  \mathbf R_\pm^{-1}
\end{equation*}
and \eqref{eq:one-sided-moment-matrix-inverse-bound} give \(\|\partial_t\mathbf R_\pm^{-1}\|_{\mathrm{op}}\lesssim h^{-1}\).
We write \(\mathbf k\coloneqq\mathbf r_{m_T}K_{m_T,\varepsilon}\), so that differentiating the definition of \(w_{i,\pm}(t;h)\) gives
\begin{equation*}
  \partial_tw_{i,\pm}(t;h)
  =
  \frac1{Mh}\mathbf e_0^\top\Bigl[(\partial_t\mathbf R_\pm^{-1})\mathbf k(u_{i,\pm}(t;h))+\mathbf R_\pm^{-1}\dot{\mathbf k}(u_{i,\pm}(t;h))\partial_tu_{i,\pm}(t;h)\Bigr].
\end{equation*}
Both \(\mathbf k\) and \(\dot{\mathbf k}\) are bounded and vanish unless \(u_{i,\pm}(t;h)\in(0,1)\), in particular unless \(|\tau_i-t|<h\).
Combined with \(\|\partial_t\mathbf R_\pm^{-1}\|_{\mathrm{op}}\lesssim h^{-1}\), \eqref{eq:one-sided-moment-matrix-inverse-bound}, and \(|\partial_tu_{i,\pm}(t;h)|=h^{-1}\), this gives
\begin{equation*}
  |\partial_t w_{i,\pm}(t;h)|
  \lesssim
  \frac{\vone\{|\tau_i-t|\le h\}}{M h^2}.
\end{equation*}
For both the forward and backward weights, we obtain the derivative bounds by summing over the active indices.
On the overlap,
\begin{equation*}
  \partial_t w_i(t;h)
  =
  \chi\,\partial_t w_{i,+}(t;h)
  +(1-\chi)\partial_t w_{i,-}(t;h)
  +\dot\chi(w_{i,+}(t;h)-w_{i,-}(t;h)).
\end{equation*}
The cutoff derivative \(\dot\chi\) is fixed, while \(|w_{i,+}(t;h)|+|w_{i,-}(t;h)|\lesssim(M h)^{-1}\) on only \(O(M h)\) indices.
Thus the cutoff term satisfies the same, or smaller, maximum, \(\ell^1\), and squared \(\ell^2\) bounds as the first two terms, proving \eqref{eq:smooth-path-derivative-stability} globally.

\paragraph{Bias}
Apply \Cref{lem:banach-polynomial-reproduction-bias} to \(f-f(0)\) with \(\beta=1+\tsmooth\), so that \(m=m_T\).
For \(r=0\), take \(\lambda_{i,0}=w_i(t;h)\).
For \(r=1\), take \(\lambda_{i,1}=\partial_tw_i(t;h)\).
The fundamental theorem of calculus gives \(\|{f-f(0)}\|_{C^{1+\tsmooth}}\le2\|\dot f\|_{C^{\tsmooth}}\).
For \(r=0\), the moment identities are \eqref{eq:smooth-path-polynomial-reproduction}.
For \(r=1\), differentiating the \(k=0\) identity \(\sum_{i=1}^M w_i(t;h)=1\) in \eqref{eq:smooth-path-polynomial-reproduction} gives \(\sum_{i=1}^M\partial_t w_i(t;h)=0\), while differentiating \eqref{eq:smooth-path-polynomial-reproduction} for \(1\le q\le m_T\) gives
\begin{equation*}
  \sum_{i=1}^M\partial_t w_i(t;h)(\tau_i-t)^q
  =
  q\sum_{i=1}^M w_i(t;h)(\tau_i-t)^{q-1}
  =
  \vone\{q=1\},
\end{equation*}
where the second equality is \eqref{eq:smooth-path-polynomial-reproduction} at degree \(q-1\).
Hence \(\sum_{i=1}^M\partial_t w_i(t;h)(\tau_i-t)^q=\vone\{q=1\}\) holds for all \(0\le q\le m_T\).
The support and \(\ell^1\)-bounds are contained in \eqref{eq:smooth-path-value-stability} and \eqref{eq:smooth-path-derivative-stability}.
The identities \(\sum_i w_i(t;h)=1\) and \(\sum_i\partial_t w_i(t;h)=0\) show that subtracting \(f(0)\) leaves both approximation errors unchanged, so \Cref{lem:banach-polynomial-reproduction-bias} gives \eqref{eq:smooth-path-value-bias} and \eqref{eq:smooth-path-derivative-bias} with the stated bounds in terms of \(\dot f\).
\end{proof}

\begin{proof}[Proof of \Cref{cor:smooth-path-secant-coefficients}]
The fundamental theorem of calculus expresses the difference quotient as an average of derivatives
\begin{equation*}
  \Delta_\delta w_i(t;h)
  =
  \frac1{\delta}
  \int_t^{t+\delta}
  \partial_sw_i(s;h)
  \,ds.
\end{equation*}
Jensen's inequality on the interval between \(t\) and \(t+\delta\), followed by \eqref{eq:smooth-path-derivative-stability}, gives
\begin{equation*}
  \sum_{i=1}^M[\Delta_\delta w_i(t;h)]^2
  \le
  \frac1{|\delta|}
  \int_{t \wedge (t+\delta)}^{t \vee (t+\delta)}
  \sum_{i=1}^M[\partial_sw_i(s;h)]^2
  \,ds
  \lesssim
  \frac1{M h^3}.
\end{equation*}
Adding and subtracting \(\dot f(s)\) gives
\begin{align*}
  \sum_{i=1}^M\Delta_\delta w_i(t;h)f(\tau_i)-\dot f(t)
  &=
  \frac1\delta
  \int_t^{t+\delta}
  \left(
    \sum_{i=1}^M\partial_s w_i(s;h)f(\tau_i)-\dot f(s)
  \right)
  \,ds\\
  &\quad+
  \frac1\delta
  \int_t^{t+\delta}
  \bigl(\dot f(s)-\dot f(t)\bigr)
  \,ds.
\end{align*}
By \eqref{eq:smooth-path-derivative-bias} at each \(s\) between \(t\) and \(t+\delta\), the first term has \(V\)-norm \(\lesssim h^{\tsmooth}\|\dot f\|_{C^{\tsmooth}([0,1];V)}\).
For the second term, \(\dot f\) is \((\tsmooth \wedge 1)\)-H\"older with constant \(\|\dot f\|_{C^{\tsmooth}([0,1];V)}\), so
\begin{align*}
  \left\|
    \frac1\delta
    \int_t^{t+\delta}
    \bigl(\dot f(s)-\dot f(t)\bigr)
    \,ds
  \right\|_{V}
  &\le
  \frac1{|\delta|}
  \int_{t \wedge (t+\delta)}^{t \vee (t+\delta)}
  |s-t|^{\tsmooth \wedge 1}
  \,ds
  \|\dot f\|_{C^{\tsmooth}([0,1];V)}\\
  &\lesssim
  |\delta|^{\tsmooth \wedge 1}
  \|\dot f\|_{C^{\tsmooth}([0,1];V)}.
\end{align*}
Adding the two bounds proves \eqref{eq:coefficient-path-secant-bias}.
\end{proof}

\subsection{Collar extension and the sieve projection of the velocity potential}
\label{ss:collar-extension-and-velocity-potential-projection}

For the quadratic estimator it suffices to know the potential on \(\cX\).
In the semi-dual problem, however, the point at which the supremum defining the conjugate is attained may lie just outside \(\cX\).
We extend each \(u\in V_J\) to a fixed collar \(\cU\supset\cX\) by a linear operator \(\mathsf E_\cU\).
The extension bounds \(\|\nabla\mathsf E_\cU u\|_{C^{0,1}(\cU)}\) in terms of \(\|u\|_{C^{1,1}(\cX)}\) and preserves the bound in \Cref{lem:finite-resolution-hessian-gradient-bound} on the collar.
We use these estimates to specify the compact convex set \(\cC_J\) of coefficients over which we optimize both criteria.

\begin{lemma}[Stable collar extension for the potential sieve]
\label{lem:stable-potential-sieve-collar-extension}
There are a fixed compact convex collar \(\cU\) with \(\cX\subset\operatorname{int}(\cU)\), an open neighborhood \(\cV\supset\cU\), and a linear extension operator \(\mathsf E_\cU\) whose outputs are defined on \(\cV\).
The extension satisfies \(\mathsf E_\cU u=u\) on \(\cX\) and, for every \(u\in V_J\),
\begin{equation}
    \|\nabla\mathsf E_\cU u\|_{C^{0,1}(\cU)}
    \lesssim
    \|u\|_{C^{1,1}(\cX)},
    \qquad
    \|\nabla^2\mathsf E_\cU u\|_{L^2(\cU)}
    \lesssim
    2^J\|\nabla u\|_{L^2(\cX)}.
    \label{eq:collar-extension-bounds}
\end{equation}
\end{lemma}

The matrix \(\bA_J\) contains the inner products of the gradients of the basis functions.
The pointwise bound in \Cref{lem:wavelet-basis-pointwise-bounds} extends from \(\cX\) to the collar \(\cU\) by \Cref{lem:stable-potential-sieve-collar-extension}.

\begin{corollary}[Bound on the Gram matrix of the gradients on the collar]
\label{cor:extended-potential-sieve-bounds}
For \(y\in\cU\), we define
\begin{equation*}
  \bA_J(y)
  \coloneqq
  \bigl(\nabla \mathsf E_\cU\boldsymbol{\psi}_J(y)\bigr)
  \bigl(\nabla \mathsf E_\cU\boldsymbol{\psi}_J(y)\bigr)^\top,
\end{equation*}
where \(\mathsf E_\cU\) acts componentwise.
On \(\cX\), this is the matrix \(\bA_J\) of \Cref{lem:wavelet-basis-pointwise-bounds}, since \(\mathsf E_\cU\) preserves the potential and its gradient there.
Then
\begin{equation}
    \Lambda_J
    \coloneqq
    \sup_{y\in\cU}
    \left\|\bH_J^{-1/2}\bA_J(y)\bH_J^{-1/2}\right\|_{\mathrm{op}}
    \lesssim
    D_J.
    \label{eq:extended-pointwise-normalized-basis-gradient-bound}
\end{equation}
\end{corollary}

The next lemma controls how the gradient of a sieve potential changes when it is pulled back along a small displacement.
\Cref{ss:semidual-oracle-inequality} uses this bound in the analysis of the semi-dual criterion.

\begin{lemma}[Effect of a small displacement on the gradient of a sieve potential]
\label{lem:gradient-sieve-small-pullback}
Let \(T\colon\cX\to\cU\) be continuously differentiable, and set \(T_s=(1-s)T+s\id\) for \(0\le s\le1\).
Suppose that \(T_s(\cX)\subset\cU\), every \(T_s\) is injective, and
\begin{equation*}
  \sup_{0\le s\le1}
  \bigl\||\det\nabla T_s|^{-1}\bigr\|_{L^\infty(\cX)}
  \le
  C_T.
\end{equation*}
Then every \(u\in V_J\) satisfies
\begin{equation}
  \sup_{0\le s\le1}
  \|\nabla \mathsf E_\cU u\circ T_s-\nabla u\|_{L^2(\cX)}
  \lesssim
  C_T^{1/2} 2^J\|T-\id\|_{L^\infty(\cX)}
  \|\nabla u\|_{L^2(\cX)}.
  \label{eq:gradient-sieve-small-pullback}
\end{equation}
\end{lemma}

For the zero-mean velocity potential, \(v_t=\nabla\varphi_t\), the spatial bound in \Cref{def:base-parameter-class}, the zero-mean normalization, and \(\xsmooth\ge1\) give
\begin{equation*}
  \operatorname*{ess\,sup}_{t\in[0,1]}
  \|\varphi_t\|_{C^{1,1}(\cX)}
  \lesssim
  \operatorname*{ess\,sup}_{t\in[0,1]}
  \|\varphi_t\|_{C^{1+\xsmooth}(\cX)}
  \lesssim
  L.
\end{equation*}
Since \(\Pi_J\varphi_t\in V_J\), the first bound in \eqref{eq:collar-extension-bounds}, the \(C^{1,1}\) stability \eqref{eq:cdv-endpoint-stability}, and the previous display yield, for a constant \(C_{\mathsf E}\) depending only on the extension, the CDV system, and \(d\),
\begin{equation}
  \operatorname*{ess\,sup}_{t\in[0,1]}
  \|\nabla \mathsf E_\cU\Pi_J\varphi_t\|_{C^{0,1}(\cU)}
  \le
  C_{\mathsf E} L.
  \label{eq:velocity-potential-lipschitz-bound}
\end{equation}

Without restrictions on the coefficients, neither criterion need be well posed.
The semi-dual criterion uses the conjugate of \(\tfrac12\|\cdot\|_2^2+\delta\mathsf E_\cU(\mathbf c^\top\boldsymbol{\psi}_J)\).
A Hessian bound \(R\) on the collar keeps this function strongly convex whenever \(|\delta|R<1\), so the maximizer in the definition of the conjugate is unique.
With a gradient bound of \(R\), the maximizer lies at distance at most \(|\delta|R\) from the argument of the conjugate.
It therefore lies in \(\cU\) whenever \(|\delta|R\) is smaller than the width of the collar.
For the quadratic estimator, the empirical Gram matrix \(\widehat{\bG}_t\) need not be positive definite because the local polynomial weights can be negative.
If this matrix has a negative eigenvalue, the quadratic criterion is unbounded below over the full coefficient space.
Restricting the coefficients to the compact set \(\cC_J\) guarantees that the minimum is attained.
The gradient bound \(R\) controls the risk even on the low-probability event that the empirical Gram matrix fails to be positive definite.
With \(R=2C_{\mathsf E}L\), \eqref{eq:velocity-potential-lipschitz-bound} bounds both the gradient and the Hessian of the extended projection of the true potential by \(R/2\) for almost every \(t\).

\begin{definition}[Coefficient constraint set]
\label{def:coefficient-constraint-set}
Fix the extension \(\mathsf E_\cU\) and compact collar \(\cU\) supplied by \Cref{lem:stable-potential-sieve-collar-extension}, and set \(R=2 C_{\mathsf E} L\).
We define a convex and closed set $\cC_J$ as
\begin{equation}
  \cC_J
  \coloneqq
  \left\{
    \mathbf c\in\R^{D_J}
    \,\middle|\,
    \|\nabla \mathsf E_\cU(\mathbf c^\top\boldsymbol{\psi}_J)\|_{L^\infty(\cU)}
    \le
    R,\quad
    \sup_{y\in\cU}\|\nabla^2 \mathsf E_\cU(\mathbf c^\top\boldsymbol{\psi}_J)(y)\|_{\mathrm{op}}
    \le
    R
  \right\}.
  \label{eq:coefficient-constraint-set}
\end{equation}
\end{definition}

The set \(\cC_J\) is convex and closed, since both constraints bound seminorms of \(\mathbf c\).
It is also bounded: a mean-zero sieve potential with zero gradient vanishes, so \(\mathbf c\mapsto\nabla(\mathbf c^\top\boldsymbol{\psi}_J)\) is injective on the finite-dimensional space \(\R^{D_J}\), and the gradient constraint bounds \(\|\mathbf c\|_2\).
Hence \(\cC_J\) is compact.

Both risk analyses compare the estimators with the sieve projection of the velocity potential, which lies in \(\cC_J\).

\begin{lemma}[Sieve projection of the velocity potential]
\label{lem:velocity-potential-sieve-projection}
For the zero-mean velocity potential \(\varphi_t\), we define
\begin{equation*}
  \widetilde\varphi_{t,J}
  \coloneqq
  \Pi_J\varphi_t
  =
  \widetilde{\mathbf c}_{t,J}^\top
  \boldsymbol{\psi}_J,
  \qquad
  \widetilde v_{t,J}
  \coloneqq
  \nabla\widetilde\varphi_{t,J}.
\end{equation*}
For each parameter and almost every \(t\), uniformly in \(t\) and \(J\),
\begin{equation}
  \|v_t-\widetilde v_{t,J}\|_{L^2(P_t)}
  \asymp \|v_t-\widetilde v_{t,J}\|_{L^2(\cX)}
  \lesssim L 2^{-\xsmooth J},
  \qquad
  \|\widetilde v_{t,J}\|_{C^{0,1}}\lesssim L.
  \label{eq:velocity-potential-sieve-projection}
\end{equation}
Moreover, \(\widetilde{\mathbf c}_{t,J}\) lies in the interior of \(\cC_J\), with uniform slack in the defining norm constraints for these \(t\) and all \(J\).
\end{lemma}

Even when a criterion has several minimizers, we need a measurable rule for choosing one so that the estimator and its integrated risk are defined for every realization of the data.
For fixed \(J\) and \(h\), both empirical criteria are continuous in \(\mathbf c\) and jointly Borel measurable in the observations and time, and also in the admissible nonzero displacement \(\delta\) for the semi-dual criterion.
For the semi-dual criterion, continuity follows because its conjugate is obtained by maximizing a jointly continuous function over the fixed compact collar \(\cU\).
Both minima are attained because \(\cC_J\) is nonempty and compact.
For each criterion, we can choose a minimizing coefficient vector as a Borel-measurable function of the inputs.
We use these rules to define \(\widehat{\mathbf c}_t\) and \(\widehat{\mathbf c}_{t,\delta}\) in \eqref{eq:main-quadratic-estimator} and \eqref{eq:semidual-estimator-definition}, respectively.
If \(\delta=\delta_t\) is a Borel function of time satisfying the stated displacement restrictions, the selected semi-dual coefficients remain jointly Borel measurable in the observations and time.
The resulting vector fields are jointly measurable in the observations, time, and space, and their spatial supremum norms are bounded by \(R\) because their coefficients lie in \(\cC_J\).
Thus both fields are square-integrable in time and space, and the expectations and time integrals in their risks are well-defined.

\subsection[Proofs of the collar and projection results]{Proofs for \texorpdfstring{\Cref{lem:stable-potential-sieve-collar-extension,cor:extended-potential-sieve-bounds,lem:gradient-sieve-small-pullback,lem:velocity-potential-sieve-projection}}{\ref*{lem:stable-potential-sieve-collar-extension}, \ref*{cor:extended-potential-sieve-bounds}, \ref*{lem:gradient-sieve-small-pullback}, \ref*{lem:velocity-potential-sieve-projection}}}
\label{ss:deferred-collar-extension-proofs}

\begin{proof}[Proof of \Cref{lem:stable-potential-sieve-collar-extension}]
We choose \(0<r_0<1/6\), take \(\cV=(-r_0,1+r_0)^d\), and let \(\cU=[-r_0/2,1+r_0/2]^d\).
We choose the coefficients \((c_1,c_2,c_3)=(6,-8,3)\), which solve the one-dimensional moment system
\begin{equation*}
  \sum_{\ell=1}^3 c_\ell(-\ell)^m=1,
  \quad
  m=0,1,2.
\end{equation*}
For a function \(g\) of one variable,
\begin{equation*}
  \frac{d^m}{dx^m}\Big|_{x=0}\sum_{\ell=1}^3c_\ell g(-\ell x)
  =
  \sum_{\ell=1}^3c_\ell(-\ell)^mg^{(m)}(0)
  =
  g^{(m)}(0),
\end{equation*}
so these identities make the reflected formula below match \(g\) in value and first two derivatives across each face.

For \(k=0,\ldots,d\), we set \(\cV_k\coloneqq(-r_0,1+r_0)^k\times[0,1]^{d-k}\), so that \(\cV_0=\cX\) and \(\cV_d=\cV\).
For \(k=1,\ldots,d\), we define the coordinatewise extension \(\mathsf E_k\) from functions on \(\cV_{k-1}\) to functions on \(\cV_k\) by
\begin{equation*}
  (\mathsf E_k g)(x)
  \coloneqq
  \begin{cases}
    \displaystyle\sum_{\ell=1}^3 c_\ell g(x_1,\ldots,x_{k-1},-\ell x_k,x_{k+1},\ldots,x_d),
      & -r_0<x_k<0,\\[2ex]
    g(x),
      & 0\le x_k\le1,\\[1ex]
    \displaystyle\sum_{\ell=1}^3 c_\ell g(x_1,\ldots,x_{k-1},1-\ell(x_k-1),x_{k+1},\ldots,x_d),
      & 1<x_k<1+r_0.
  \end{cases}
\end{equation*}
We define the full extension by \(\mathsf E_\cU\coloneqq \mathsf E_d\circ\cdots\circ \mathsf E_1\).
Since each operator acts on a separate coordinate, their composition gives the tensor product extension.
If exactly \(q\) coordinates of \(x\) lie outside \([0,1]\), the formula uses \(3^q\) evaluations of the function on the cube and weights each value by the product of the corresponding coefficients \(c_\ell\).

Let \(u\in V_J\); it has continuous second derivatives because \(r_{\mathrm{wav}}>2\).
The moment identities ensure that the extension agrees with \(u\) across each face in value and in its first and second derivatives.
Indeed, tangential differentiation commutes with reflection, while the identities for \(m=0,1,2\) give agreement in the normal direction.
Thus \(\mathsf E_\cU u\) has continuous second derivatives on \(\cV\).

On each coordinate region of \(\cV\), we can write \(\mathsf E_\cU u\) as a linear combination of at most \(3^d\) functions obtained by composing \(u\) with affine maps into \(\cX\).
The coefficients in this combination and the linear parts of the maps depend only on \(d\).
By the chain rule, each first or second derivative of the extension is a linear combination of the corresponding derivatives of \(u\) at the reflected points, with coefficients depending only on \(d\).
A change of variables in each term bounds the \(L^2\) and \(L^\infty\) norms of the gradient and Hessian by the corresponding norms on \(\cX\).
By continuity of the second derivatives of \(\mathsf E_\cU u\), the bounds extend across the interfaces and hold throughout \(\cV\), with constants depending only on \(d\) and \(r_0\).
In particular, as \(\cV\) is convex, \(\|\nabla\mathsf E_\cU u\|_{C^{0,1}(\cV)}\lesssim\|u\|_{C^{1,1}(\cX)}\), which is the first bound in \eqref{eq:collar-extension-bounds}.

The regional \(L^2\) bounds give \(\|\nabla^2\mathsf E_\cU u\|_{L^2(\cU)}\lesssim\|\nabla^2u\|_{L^2(\cX)}\), and \Cref{lem:finite-resolution-hessian-gradient-bound} then proves the second bound in \eqref{eq:collar-extension-bounds}.
\end{proof}

\begin{proof}[Proof of \Cref{cor:extended-potential-sieve-bounds}]
Let \(y\in\cU\) lie outside exactly \(q\le d\) coordinate faces of \(\cX\). The construction of \(\mathsf E_\cU\) in the proof of \Cref{lem:stable-potential-sieve-collar-extension} gives
\begin{equation*}
  \mathsf E_\cU u(y)=\sum_{\boldsymbol\ell\in\{1,2,3\}^q}c_{\boldsymbol\ell}\,u(R_{\boldsymbol\ell}y),
  \qquad c_{\boldsymbol\ell}\coloneqq\prod_{k=1}^qc_{\ell_k}.
\end{equation*}
The affine maps \(R_{\boldsymbol\ell}\) take values in \(\cX\), and their derivatives and the coefficients \(c_{\boldsymbol\ell}\) are bounded independently of the wavelet level.
For fixed \(y\), \(\nabla \mathsf E_\cU\psi_{j,k}(y)\) can be nonzero only if at least one of these evaluation points lies in \(\operatorname{supp}\psi_{j,k}\).
The CDV overlap bound in \Cref{lem:cdv-system-properties} applies at each evaluation point, giving
\begin{equation*}
  \sup_{j\ge j_0}\sup_{y\in\cU}
  \abs*{\left\{
    k\in\cI_j
    \,\middle|\,
    \nabla \mathsf E_\cU\psi_{j,k}(y)\ne0
  \right\}}
  \lesssim1.
\end{equation*}
The derivative bound in the same lemma gives \(2^{-j}\|\nabla \mathsf E_\cU\psi_{j,k}\|_\infty\lesssim2^{dj/2}\).
Including the fixed coarse family, the trace calculation in \eqref{eq:wavelet-pointwise-gradient-trace-bound} thus yields
\begin{equation*}
  \sup_{y\in\cU}\operatorname{tr}\bA_J(y)
  \lesssim 1+\sum_{j=j_0}^J2^{dj}
  \lesssim D_J.
\end{equation*}
Since $\bH_J \gtrsim \underline{\gamma} \bI_{{D_J}}$, we conclude that \eqref{eq:extended-pointwise-normalized-basis-gradient-bound} holds.
\end{proof}

\begin{proof}[Proof of \Cref{lem:gradient-sieve-small-pullback}]
The fundamental theorem of calculus along \(T_s\) gives
\begin{equation*}
  \nabla \mathsf E_\cU u(T(x))-\nabla u(x)
  =
  \int_0^1
  \nabla^2\mathsf E_\cU u(T_s(x))(T(x)-x)
  \,ds.
\end{equation*}
The change of variables through \(T_s\), the assumed inverse-Jacobian bound, and \eqref{eq:collar-extension-bounds} therefore yield
\begin{equation*}
  \|\nabla \mathsf E_\cU u\circ T-\nabla u\|_{L^2}
  \lesssim
  C_T^{1/2}\|T-\id\|_{L^\infty}
  \|\nabla^2\mathsf E_\cU u\|_{L^2(\cU)}
  \lesssim
  C_T^{1/2}2^J\|T-\id\|_{L^\infty}
  \|\nabla u\|_{L^2}.
\end{equation*}
Replacing \(T\) by \(T_s\) proves \eqref{eq:gradient-sieve-small-pullback} uniformly in \(s\).
\end{proof}

\begin{proof}[Proof of \Cref{lem:velocity-potential-sieve-projection}]
As \(\nabla\varphi_t=v_t\) and \(\varphi_t\) has mean zero, the spatial bound gives \(\|\varphi_t\|_{C^{1+\xsmooth}}\lesssim L\).
Applying the first inequality in \Cref{lem:cdv-projection-bounds} with \(\beta=1+\xsmooth\) and \(k=1\) gives
\begin{equation*}
  \|v_t-\widetilde v_{t,J}\|_{L^2(\cX)}
  =\|\nabla(\varphi_t-\Pi_J\varphi_t)\|_{L^2(\cX)}
  \lesssim\|\nabla(\varphi_t-\Pi_J\varphi_t)\|_{L^\infty(\cX)}
  \lesssim L 2^{-\xsmooth J}.
\end{equation*}
The density bounds in \Cref{lem:flow-propagates-density-bounds} give the stated norm equivalence.
Since \(\xsmooth\ge1\), \(\|\varphi_t\|_{C^{1,1}(\cX)}\lesssim\|\varphi_t\|_{C^{1+\xsmooth}(\cX)}\lesssim L\), and by \eqref{eq:cdv-endpoint-stability},
\begin{equation*}
  \|\widetilde v_{t,J}\|_{C^{0,1}(\cX)}\lesssim\|\Pi_J\varphi_t\|_{C^{1,1}(\cX)} \lesssim \|\varphi_t\|_{C^{1,1}(\cX)} \lesssim L.
\end{equation*}
Equation~\eqref{eq:velocity-potential-lipschitz-bound} and \(R=2C_{\mathsf E} L\) bound both \(\|\nabla\mathsf E_\cU\widetilde\varphi_{t,J}\|_{L^\infty(\cU)}\) and \(\|\nabla^2\mathsf E_\cU\widetilde\varphi_{t,J}\|_{L^\infty(\cU)}\) by \(R/2\).
Both constraints in \eqref{eq:coefficient-constraint-set} therefore have slack at least \(R/2\), and their continuity in \(\mathbf c\) gives interiority in \(\cC_J\) for each fixed \(J\).
\end{proof}

\subsection{\texorpdfstring{Basic inequality for sieve \(M\)-estimators}{Basic inequality for sieve M-estimators}}
\label{ss:basic-inequality}

Both snapshot estimators are analyzed through the same basic inequality \Cref{prop:sieve-basic-inequality}, together with a weighted matrix concentration bound \Cref{lem:weighted-matrix-concentration}.

For a function \(F\) differentiable at \(z'\), we write its first-order remainder as
\begin{equation*}
    D_F(z,z')
    \coloneqq
    F(z)-F(z')
    -
    \langle\nabla F(z'),z-z'\rangle.
\end{equation*}
When \(F\) is convex, this is its Bregman divergence.
The following basic inequality is an analogue of C\'ea's lemma for \(M\)-estimation with a strongly convex criterion \citep{Cea1964,NegahbanEtAl2012}.
For a positive-definite matrix \(\bG\), we write \(\|\mathbf z\|_{\bG^{-1}}^2\coloneqq \mathbf z^\top \bG^{-1}\mathbf z\).

\begin{proposition}[Basic inequality for sieve \(M\)-estimators]
\label{prop:sieve-basic-inequality}
Let \((\cH,\langle\cdot,\cdot\rangle_{\cH})\) be a real Hilbert space with induced norm \(\|\cdot\|_{\cH}\), and fix a target \(f^\star\in\cH\).
For linearly independent \(\Psi_1,\ldots,\Psi_{D}\in\cH\), we set \(\boldsymbol\Psi=(\Psi_1,\ldots,\Psi_{D})^\top\) and define the Gram matrix \(\bG\coloneqq(\langle\Psi_k,\Psi_\ell\rangle_{\cH})_{k,\ell=1}^{D}\in\R^{D\times D}\).

Let \(\cC\subseteq\R^{D}\) be nonempty, closed, and convex, let \(\widehat{\cL}\colon\cC\to\R\) be a random empirical criterion, and let \(\widehat{\mathbf c}\) be a measurable minimizer:
\begin{equation*}
    \widehat{\mathbf c}
    \in
    \operatorname*{argmin}_{\mathbf c\in\cC}\widehat{\cL}(\mathbf c).
\end{equation*}
Assume that, almost surely, \(\widehat{\cL}\) extends differentiably to an open neighborhood of the comparator introduced below, and set \(\widehat f=\widehat{\mathbf c}^\top\boldsymbol\Psi\).

Fix a deterministic comparator \(\widetilde{\mathbf c}\in\cC\), set \(\widetilde f=\widetilde{\mathbf c}^\top\boldsymbol\Psi\), and define the gradient of the empirical criterion at this comparator by
\begin{equation*}
    \widehat{\mathbf s}
    =
    \nabla_{\mathbf c}\widehat{\cL}(\widetilde{\mathbf c}).
\end{equation*}
Assume that \(\widehat{\mathbf s}\) is square-integrable and that, for a fixed constant \(\kappa>0\), on a good event \(\cG\),
\begin{equation}
    D_{\widehat{\cL}}(\mathbf c,\widetilde{\mathbf c})
    \ge
    \frac{\kappa}{2}
    \|(\mathbf c-\widetilde{\mathbf c})^\top\boldsymbol\Psi\|_{\cH}^2
    \qquad
    \text{for every }\mathbf c\in\cC.
    \label{eq:sieve-basic-inequality-margin}
\end{equation}
Set \(R_\star\coloneqq\|f^\star\|_{\cH}\) and \(R_{\cC}\coloneqq\sup_{\mathbf c\in\cC}\|\mathbf c^\top\boldsymbol\Psi\|_{\cH}\), and assume \(R_{\cC}<\infty\).
Writing \(\overline{\mathbf s}=\E\widehat{\mathbf s}\) and \(\mathbf\Sigma=\operatorname{Cov}(\widehat{\mathbf s})\), we have
\begin{equation}
    \E
    \|\widehat f-f^\star\|_{\cH}^2
    \le
    2\|\widetilde f-f^\star\|_{\cH}^2
    +
    \frac{8}{\kappa^2}
    \left\{
        \overline{\mathbf s}^\top\bG^{-1}\overline{\mathbf s}
        +
        \operatorname{tr}(\bG^{-1}\mathbf\Sigma)
    \right\}
    +
    (R_{\cC}+R_\star)^2\mathbb P(\cG^c).
    \label{eq:sieve-basic-inequality-risk}
\end{equation}
\end{proposition}

Both snapshot applications use the comparator \(\widetilde{\mathbf c}_{t,J}\), the coefficient vector of \(\widetilde v_{t,J}=\nabla\Pi_J\varphi_t\) from \Cref{lem:velocity-potential-sieve-projection}, where \(\Pi_J\) is the CDV projection on \(L^2(\cX)\).
They differ only in the empirical criterion.

\begin{proof}[Proof of \Cref{prop:sieve-basic-inequality}]
Optimality of \(\widehat{\mathbf c}\) and \eqref{eq:sieve-basic-inequality-margin} with \(\mathbf c=\widehat{\mathbf c}\) give, on \(\cG\),
\begin{equation*}
    \frac{\kappa}{2}
    \|\widehat f-\widetilde f\|_{\cH}^2
    \le
    -\widehat{\mathbf s}^\top(\widehat{\mathbf c}-\widetilde{\mathbf c})
    \le
    \|\widehat{\mathbf s}\|_{\bG^{-1}}
    \|\widehat{\mathbf c}-\widetilde{\mathbf c}\|_{\bG}
    =
    \|\widehat{\mathbf s}\|_{\bG^{-1}}
    \|\widehat f-\widetilde f\|_{\cH}.
\end{equation*}
Hence \(\norm{\widehat f-\widetilde f}_{\cH} \le \tfrac{2}{\kappa} \norm{\widehat{\mathbf s}}_{\bG^{-1}}\).
Consequently, on \(\cG\),
\begin{equation*}
    \|\widehat f-f^\star\|_{\cH}^2
    \le
    2\|\widetilde f-f^\star\|_{\cH}^2
    +
    2\|\widehat f-\widetilde f\|_{\cH}^2
    \le
    2\|\widetilde f-f^\star\|_{\cH}^2
    +
    \frac{8}{\kappa^2}
    \|\widehat{\mathbf s}\|_{\bG^{-1}}^2.
\end{equation*}
Taking expectations over \(\cG\) and using
\begin{equation*}
    \E\|\widehat{\mathbf s}\|_{\bG^{-1}}^2
    =
    \overline{\mathbf s}^\top\bG^{-1}\overline{\mathbf s}
    +
    \operatorname{tr}(\bG^{-1}\mathbf\Sigma)
\end{equation*}
bounds the good-event contribution.
On \(\cG^c\), the triangle inequality gives
\begin{equation}
    \E
    \left[
        \|\widehat f-f^\star\|_{\cH}^2
        \vone_{\cG^c}
    \right]
    \le
    (R_{\cC}+R_\star)^2\mathbb P(\cG^c).
    \label{eq:sieve-basic-inequality-bad-event}
\end{equation}
Adding the two contributions proves \eqref{eq:sieve-basic-inequality-risk}.
\end{proof}

\subsection{Conditioning of the empirical Gram matrix}
\label{ss:empirical-gram-conditioning}

In this section, we provide a matrix concentration inequality, and as a consequence, show that the quadratic coefficient \(\widehat{\bG}_t\) defined in \eqref{eq:main-empirical-quadratic-coefficients} is positive definite with high probability.

\begin{lemma}[Weighted matrix concentration]
\label{lem:weighted-matrix-concentration}
Let \(\bG\in\R^{D\times D}\) be positive definite, and let \(\mathbf A_1,\ldots,\mathbf A_m\in\R^{D\times D}\) be independent positive semidefinite random matrices.
For a weight vector \(\mathbf b=(b_1,\ldots,b_m)^\top\in\R^m\), we define
\begin{equation*}
    \widehat{\bG}_{\mathbf b}
    \coloneqq
    \sum_{k=1}^m
    b_k\mathbf A_k,
    \qquad
    \overline{\bG}_{\mathbf b}
    \coloneqq
    \sum_{k=1}^m
    b_k\E\mathbf A_k.
\end{equation*}
Suppose that, for constants \(\kappa_0\), \(\overline\kappa\), \(\Lambda>0\) and every \(k\),
\begin{equation*}
    \overline{\bG}_{\mathbf b}
    \succeq
    \kappa_0\bG,
    \qquad
    \E\mathbf A_k
    \preceq
    \overline\kappa\bG,
    \qquad
    \left\|
        \bG^{-1/2}
        \mathbf A_k
        \bG^{-1/2}
    \right\|_{\mathrm{op}}
    \le
    \Lambda
    \quad
    \text{almost surely}.
\end{equation*}
We write \(\|\mathbf b\|_{\ell^\infty}=\max_k|b_k|\) and \(\|\mathbf b\|_{\ell^2}^2=\sum_k b_k^2\).
For every \(0<\eta<\kappa_0\),
\begin{equation*}
    \mathbb P
    \left\{
        \widehat{\bG}_{\mathbf b}
        \not\succeq
        (\kappa_0-\eta)\bG
    \right\}
    \le
    D
    \exp\left(
        -
        \frac{\eta^2 / 2}{
            \overline\kappa\Lambda \|\mathbf b\|_{\ell^2}^2
            +
            \Lambda \|\mathbf b\|_{\ell^\infty}\eta
        }
    \right).
\end{equation*}
\end{lemma}

\begin{proof}[Proof of \Cref{lem:weighted-matrix-concentration}]
Set
\begin{equation*}
    \mathbf Y_k
    =
    \bG^{-1/2}
    \mathbf A_k
    \bG^{-1/2},
    \qquad
    \mathbf X_k
    =
    b_k
    (\mathbf Y_k-\E\mathbf Y_k).
\end{equation*}
In normalized form, the second and third assumptions read
\begin{equation*}
  \E\mathbf Y_k
  \preceq
  \overline\kappa\bI_{D},
  \qquad
  0
  \preceq
  \mathbf Y_k
  \preceq
  \Lambda\bI_{D}
\end{equation*}
almost surely.
Hence \(\|\mathbf X_k\|_{\mathrm{op}}\le2\|\mathbf b\|_{\ell^\infty}\Lambda\).
Moreover,
\begin{equation*}
    \E\mathbf X_k^2
    =
    b_k^2
    \left\{
        \E\mathbf Y_k^2
        -
        (\E\mathbf Y_k)^2
    \right\}
    \preceq
    b_k^2\E\mathbf Y_k^2
    \preceq
    \overline\kappa\Lambda b_k^2\bI_{D},
\end{equation*}
where the last inequality uses \(\mathbf Y_k^2\preceq\Lambda\mathbf Y_k\) and \(\E\mathbf Y_k\preceq \overline\kappa\bI_D\).
Consequently,
\begin{equation*}
    \left\|
        \sum_k\E\mathbf X_k^2
    \right\|_{\mathrm{op}}
    \le
    \overline\kappa\Lambda \|\mathbf b\|_{\ell^2}^2.
\end{equation*}
Applying the matrix Bernstein inequality \citep[Theorem~1.4]{Tropp2012} to \((-\mathbf X_k)_k\) with these two bounds gives
\begin{equation*}
  \mathbb P\left\{\lambda_{\min}\Bigl(\sum_k\mathbf X_k\Bigr)\le-\eta\right\}
  \le
  D\exp\left(-\frac{\eta^2/2}{\overline\kappa\Lambda\|\mathbf b\|_{\ell^2}^2+\Lambda\|\mathbf b\|_{\ell^\infty}\eta}\right).
\end{equation*}
Since \(\bG^{-1/2}\widehat{\bG}_{\mathbf b}\bG^{-1/2}=\bG^{-1/2}\overline{\bG}_{\mathbf b}\bG^{-1/2}+\sum_k\mathbf X_k\succeq\kappa_0\bI_D+\sum_k\mathbf X_k\), the event \(\{\widehat{\bG}_{\mathbf b}\not\succeq(\kappa_0-\eta)\bG\}\) is contained in \(\{\lambda_{\min}(\sum_k\mathbf X_k)<-\eta\}\), which proves the claim.
\end{proof}

For the remainder of this section, fix \(\theta\in\cP_{\xsmooth,\tsmooth}^{\mathrm{snap}}(L,p_-,p_+)\), abbreviate \(\Esnap{\theta}\) as \(\E\), and take probabilities under \(\Psnap{\theta}\).
Fix
\begin{equation}
  0<\varepsilon_w
  <
  \frac{\underline p}{243\overline p-\underline p},
  \label{eq:negative-mass-tolerance}
\end{equation}
and let \(w_i(t;h)\) be the weights supplied by
\Cref{lem:local-polynomial-smoothing-weights} with
\(\varepsilon=\varepsilon_w\).
Assume \(H/M\le h\le h_0=1/3\), where \(H\) is the fixed constant supplied by \Cref{lem:local-polynomial-smoothing-weights}.
Recall \(\widehat P_t^h\) and \(\overline P_t^h=\E\widehat P_t^h\) from \eqref{eq:main-smoothed-empirical-marginals}.

Let \(\widehat{\bG}_t\) and \(\widehat{\mathbf g}_t\) be the empirical quantities defined in \eqref{eq:main-empirical-quadratic-coefficients}.
We write
\begin{equation*}
  \overline{\bG}_t
  \coloneqq
  \E\widehat{\bG}_t,
  \qquad
  \overline{\mathbf g}_t
  \coloneqq
  \E\widehat{\mathbf g}_t
\end{equation*}
for their expectations, and define the corresponding population quantities
\begin{equation*}
  \bG_t
  \coloneqq
  P_t[
    (\nabla\boldsymbol{\psi}_J)
    (\nabla\boldsymbol{\psi}_J)^\top
  ],
  \qquad
  \mathbf g_t
  \coloneqq
  \partial_tP_t[\boldsymbol{\psi}_J].
\end{equation*}
The uniform density bounds imply
\begin{equation}
  \underline p\,\bH_J
  \preceq
  \bG_t
  \preceq
  \overline p\,\bH_J.
  \label{eq:population-weighted-unweighted-gram-comparison}
\end{equation}

\begin{lemma}[A lower bound on the empirical Gram matrix with high probability]
\label{lem:quadratic-gram-conditioning-event}
Let $\widehat{\bG}_t$ be as in \eqref{eq:main-empirical-quadratic-coefficients}.
We define the positive definiteness event
\begin{equation*}
  \cG_t
  \coloneqq
  \left\{
    \widehat{\bG}_t
    \succeq
    \frac{\underline p}{2}\bH_J
  \right\}.
\end{equation*}
There is a constant \(c_g>0\) such that, uniformly over the snapshot parameter class and \(t\in[0,1]\),
\begin{equation*}
  \mathbb P(\cG_t^c)
  \lesssim
  D_J
  \exp\left(-c_g\frac{M N h}{D_J}\right).
\end{equation*}
\end{lemma}

\begin{proof}[Proof of \Cref{lem:quadratic-gram-conditioning-event}]
Recall from \Cref{def:h1-scaled-wavelet-coordinates} that \(\bA_J(x)=(\nabla\boldsymbol{\psi}_J(x))(\nabla\boldsymbol{\psi}_J(x))^\top\).
In \Cref{lem:weighted-matrix-concentration}, we replace the index \(k\) by the pair \((i,r)\) and take \(\bG=\bH_J\) as the reference matrix.
The independent random matrices \(\mathbf A_{i,r}=\bA_J(X_{\tau_i}^r)\) have expectations \(\E\mathbf A_{i,r}=P_{\tau_i}[\bA_J]\).
We use weights \(b_{i,r}=w_i(t;h)/N\).
To bound \(\overline{\bG}_t\), we set \(\overline p_t^h(x)=\sum_{i=1}^M w_i(t;h) p_{\tau_i}(x)\), so that \(\overline P_t^h(dx)=\overline p_t^h(x)\,dx\).
The weights sum to one by the case \(k=0\) of \eqref{eq:smooth-path-polynomial-reproduction}, and their negative mass \(\sum_{i=1}^M(-w_i(t;h))_+\) is at most \(\varepsilon_w\) by \eqref{eq:smooth-path-value-stability}.
Hence the density bounds and \eqref{eq:negative-mass-tolerance} give
\begin{equation*}
  \overline p_t^h
  \ge
  \underline p-\varepsilon_w(\overline p-\underline p)
  \ge
  \frac{3\underline p}{4}.
\end{equation*}
Since \(\overline{\bG}_t=\int_\cX\bA_J\,\overline p_t^h\,dx\), \(\bH_J=\int_\cX\bA_J\,dx\), and \(\bA_J\succeq0\), it follows that \(\overline{\bG}_t\succeq(3\underline p/4)\bH_J\).
As in \eqref{eq:population-weighted-unweighted-gram-comparison}, the upper density bound gives \(P_{\tau_i}[\bA_J]\preceq\overline p\,\bH_J\) for every \(i\).
By \eqref{eq:smooth-path-value-stability},
\begin{equation*}
  \max_{i,r}|b_{i,r}|
  \lesssim
  \frac1{M N h},
  \qquad
  \sum_{i,r}b_{i,r}^2
  =
  \frac1N\sum_{i=1}^M w_i(t;h)^2
  \lesssim
  \frac1{M N h}.
\end{equation*}
Because \(\cX\subset\cU\), \eqref{eq:extended-pointwise-normalized-basis-gradient-bound} gives the almost-sure bound in \Cref{lem:weighted-matrix-concentration} with \(\Lambda=\Lambda_J\).
\Cref{lem:weighted-matrix-concentration} therefore applies with
\begin{equation*}
  \kappa_0
  =
  \frac{3\underline p}{4},
  \qquad
  \overline\kappa
  =
  \overline p,
  \qquad
  \eta
  =
  \frac{\underline p}{4},
  \qquad
  \Lambda = \Lambda_J \lesssim D_J.
\end{equation*}
In particular, \(\kappa_0-\eta=\underline p/2\), and
\begin{equation*}
  \overline\kappa\Lambda_J
  \sum_{i,r}b_{i,r}^2
  +
  \Lambda_J
  \max_{i,r}|b_{i,r}|\eta
  \lesssim
  \frac{D_J}{M N h}.
\end{equation*}
Substituting these bounds into \Cref{lem:weighted-matrix-concentration} proves the claim.
\end{proof}

\subsection{Oracle inequality for the quadratic estimator}
\label{ss:quadratic-oracle-inequality}

We state and prove the precise version of \Cref{thm:quadratic-estimator-risk-bound}.

\begin{theorem}[Risk bound for the quadratic estimator]
  \label{thm:quadratic-estimator-risk-bound-formal}
  Let the parameter restrictions of \Cref{thm:snapshot_rate} hold, let \(\widehat v\) be the quadratic estimator \eqref{eq:main-quadratic-estimator}, and let \(H\) and \(h_0=1/3\) be the constants of \Cref{lem:local-polynomial-smoothing-weights}.
  For each \(\theta=(p_0,v)\in\cP_{\xsmooth,\tsmooth}^{\mathrm{snap}}(L,p_-,p_+)\), the oracle inequality
\begin{equation*}
  \begin{aligned}
    &\Esnap{\theta}
    \|\widehat v_t-v_t\|_{L^2(P_t)}^2 \\
    &\quad\lesssim
    2^{-2\xsmooth J}
    +
    h^{2\tsmooth}
    +
    \frac{\Gamma_d(J)}{M N h^3}
    +
    2^{2J}h^{2(1+\tsmooth)}
    +
    \frac{D_J}{M N h}
    +
    D_J
    \exp\left(
      -c\frac{M N h}{D_J}
    \right)
  \end{aligned}
\end{equation*}
  holds for almost every \(t\), where \(\Gamma_d(J)=\sum_{0\le j\le J}2^{(d-2)j}\) and the omitted constants and \(c>0\) are uniform over \(\theta\), \(t\), bandwidths \(H/M\le h\le h_0\), and sieve resolutions \(J\).
  Under the choice of \(h\) and \(J\) in \Cref{prop:joint-snapshot-bandwidth-resolution-tuning},
\begin{equation*}
  \sup_{\theta=(p_0,v)\in
  \cP_{\xsmooth,\tsmooth}^{\mathrm{snap}}(L,p_-,p_+)}
  \Esnap{\theta} \cL_P(\widehat v,v)
  \lesssim
  M^{-2\tsmooth}
  \vee
  r_{\mathrm{snap}}(M N).
\end{equation*}
\end{theorem}

The optimized bound is \Cref{prop:joint-snapshot-bandwidth-resolution-tuning}.
It remains to prove the oracle inequality.

\begin{proof}[Proof of the oracle inequality in \Cref{thm:quadratic-estimator-risk-bound-formal} (\Cref{thm:quadratic-estimator-risk-bound})]
We use \Cref{prop:sieve-basic-inequality} with the following choices, fixing a parameter and a time \(t\) at which the equation for the tangent velocity holds:
\begin{equation*}
  \cH
  =
  L^2(P_t;\R^d),
  \qquad
  f^\star
  =
  v_t,
  \qquad
  \boldsymbol\Psi
  =
  \nabla\boldsymbol{\psi}_J,
  \qquad
  \cC
  =
  \cC_J,
  \qquad
  \widehat{\cL}
  =
  \widehat{\cQ}_t,
  \qquad
  \bG
  =
  \bG_t.
\end{equation*}
We use the sieve projection \((\widetilde\varphi_{t,J},\widetilde{\mathbf c}_{t,J},\widetilde v_{t,J})\) from \Cref{lem:velocity-potential-sieve-projection}, and set \(\widetilde f=\widetilde v_{t,J}\).
The approximation and \(C^{0,1}\)-bounds are \eqref{eq:velocity-potential-sieve-projection}.

\paragraph{Curvature}
We write \(\Delta\mathbf c=\mathbf c-\widetilde{\mathbf c}_{t,J}\).
On \(\cG_t\), the Bregman divergence satisfies
\begin{align*}
  D_{\widehat{\cQ}_t}
  (\mathbf c,\widetilde{\mathbf c}_{t,J})
  &=\frac12(\Delta\mathbf c)^\top\widehat{\bG}_t\Delta\mathbf c\\
  &\ge\frac{\underline p}{4}(\Delta\mathbf c)^\top\bH_J\Delta\mathbf c\\
  &\overset{(*)}{\ge}\frac{\underline p}{4\overline p}(\Delta\mathbf c)^\top \bG_t\Delta\mathbf c\\
  &=\frac{\underline p}{4\overline p}
  \left\|
    (\mathbf c - \widetilde{\mathbf c}_{t,J})^\top
    \nabla\boldsymbol{\psi}_J
  \right\|_{L^2(P_t)}^2.
\end{align*}
Inequality \((*)\) uses \(\bG_t\preceq\overline p\,\bH_J\) from \eqref{eq:population-weighted-unweighted-gram-comparison}.
In the convention of \Cref{prop:sieve-basic-inequality}, $\kappa
=
\underline p / (2\overline p)$.

\paragraph{Mean gradient}
The gradient of the quadratic criterion at the sieve projection is
\begin{align*}
  \widehat{\mathbf s}_t
  &=
  \nabla
  \widehat{\cQ}_t
  (\widetilde{\mathbf c}_{t,J}) \\
  &=
  \widehat{\bG}_t
  \widetilde{\mathbf c}_{t,J}
  -
  \widehat{\mathbf g}_t \\
  &=
  (\bG_t\widetilde{\mathbf c}_{t,J}-\mathbf g_t) + (\overline{\bG}_t-\bG_t)\widetilde{\mathbf c}_{t,J} - (\overline{\mathbf g}_t-\mathbf g_t) \\
  &\quad + (\widehat{\bG}_t-\overline{\bG}_t)\widetilde{\mathbf c}_{t,J} - (\widehat{\mathbf g}_t-\overline{\mathbf g}_t).
\end{align*}
The first three terms form \(\E\widehat{\mathbf s}_t\), while the last two sum to \(\widehat{\mathbf s}_t-\E\widehat{\mathbf s}_t\).
For \(\mathbf a\in\R^{D_J}\), we set \(\xi=\mathbf a^\top\boldsymbol{\psi}_J\), so that \(\nabla\xi\in\nabla V_J\).
For the first term, the definitions of \(\bG_t\) and \(\widetilde v_{t,J}\) give \(\mathbf a^\top \bG_t\widetilde{\mathbf c}_{t,J}=P_t[\widetilde v_{t,J}\cdot\nabla\xi]\), and \eqref{eq:weighted-neumann-problem} gives \(\mathbf a^\top \mathbf g_t=\partial_tP_t[\xi]=P_t[v_t\cdot\nabla\xi]\).
Subtracting and applying \eqref{eq:velocity-potential-sieve-projection} gives
\begin{align*}
  \left|\mathbf a^\top(\bG_t\widetilde{\mathbf c}_{t,J}-\mathbf g_t)\right|
  &=
  \left|P_t[(\widetilde v_{t,J}-v_t)\cdot \nabla\xi]\right|
  \lesssim
  2^{-\xsmooth J}\|\nabla\xi\|_{L^2}.
\end{align*}
For the second term, \eqref{eq:main-smoothed-empirical-marginals}, \Cref{def:snapshot-parameter-class}, and \eqref{eq:smooth-path-value-bias} give
\begin{align*}
  \left|\mathbf a^\top(\overline{\bG}_t-\bG_t)\widetilde{\mathbf c}_{t,J}\right|
  &=
  \left|(\overline P_t^h-P_t)[\widetilde v_{t,J}\cdot \nabla\xi]\right|
  \lesssim
  h^{1+\tsmooth}\|\widetilde v_{t,J}\cdot \nabla\xi\|_{H^1}
  \lesssim
  2^J h^{1+\tsmooth}\|\nabla\xi\|_{L^2}.
\end{align*}
By the product rule \(\nabla(\widetilde v_{t,J}\cdot\nabla\xi)=(\nabla\widetilde v_{t,J})^\top\nabla\xi+(\nabla^2\xi)\widetilde v_{t,J}\), the \(C^{0,1}\) bound in \eqref{eq:velocity-potential-sieve-projection} controls multiplication by \(\widetilde v_{t,J}\), while \Cref{lem:finite-resolution-hessian-gradient-bound} bounds \(\|\nabla\xi\|_{H^1}\) by \(2^J\|\nabla\xi\|_{L^2}\), yielding
\begin{equation*}
  \|\widetilde v_{t,J}\cdot \nabla\xi\|_{H^1}\lesssim\|\widetilde v_{t,J}\|_{C^{0,1}}\|\nabla\xi\|_{H^1}\lesssim L 2^J\|\nabla\xi\|_{L^2}.
\end{equation*}
For the third term, \Cref{def:snapshot-parameter-class} gives \(\|\partial_t p_\cdot\|_{C^{\tsmooth}([0,1];\dot H^{-1})}\le L\).
Applying \eqref{eq:smooth-path-derivative-bias} to \(s\mapsto p_s-p_0\) bounds the error of the smoothed derivative in \(\dot H^{-1}\) by a constant multiple of \(L h^{\tsmooth}\); the constant \(p_0\) cancels because \(\sum_i\partial_t w_i(t;h)=0\) by \eqref{eq:smooth-path-polynomial-reproduction}.
Pairing with the mean-zero \(\xi\in V_J\) gives
\begin{align*}
  \left|\mathbf a^\top(\overline{\mathbf g}_t-\mathbf g_t)\right|
  &=
  \left|
    \sum_{i=1}^M\partial_t w_i(t;h)P_{\tau_i}[\xi]
    -
    \partial_tP_t[\xi]
  \right|
  \lesssim
  h^{\tsmooth}\|\nabla\xi\|_{L^2}.
\end{align*}
Taking the supremum over \(\mathbf a\) such that \(\mathbf a^\top\bH_J\mathbf a=\|\nabla\xi\|_{L^2}^2\le1\), and then using \eqref{eq:population-weighted-unweighted-gram-comparison}, gives
\begin{equation}
  \|\E\widehat{\mathbf s}_t\|_{\bG_t^{-1}}
  \le
  \underline p^{-1/2}
  \|\E\widehat{\mathbf s}_t\|_{\bH_J^{-1}}
  \lesssim
  2^{-\xsmooth J}
  +
  2^J h^{1+\tsmooth}
  +
  h^{\tsmooth}.
  \label{eq:quadratic-gradient-mean-bound}
\end{equation}

\paragraph{Gradient covariance}
Writing \(\mathbf z_{t,J}(x) \coloneqq \nabla\boldsymbol{\psi}_J(x)\widetilde v_{t,J}(x)\),
we obtain the exact decomposition of the criterion gradient
\begin{align*}
  \widehat{\mathbf s}_t
  =
  \frac1N\sum_{i=1}^M\sum_{r=1}^N \mathbf s_{i,r},
  \qquad
  \mathbf s_{i,r}
  \coloneqq
    w_i(t;h)\mathbf z_{t,J}(X_{\tau_i}^r)
    - \partial_tw_i(t;h)\boldsymbol{\psi}_J(X_{\tau_i}^r).
\end{align*}
By \eqref{eq:pointwise-normalized-basis-gradient-bound} and \(\|\widetilde v_{t,J}\|_{L^\infty}\lesssim L\), $\mathbf z_{t,J}(x)^\top\bH_J^{-1}\mathbf z_{t,J}(x)
\lesssim
{D_J}$ uniformly in \(x\).
Together with \Cref{lem:wavelet-basis-pointwise-bounds} and the inequality \(\|\mathbf z+\mathbf z'\|_{\bH_J^{-1}}^2\le2\|\mathbf z\|_{\bH_J^{-1}}^2+2\|\mathbf z'\|_{\bH_J^{-1}}^2\), this yields
\begin{align*}
  \operatorname{tr}
  \left(
    \bH_J^{-1}
    \operatorname{Cov}(\widehat{\mathbf s}_t)
  \right)
  &\le
  \frac1{N^2}
  \sum_{i=1}^M\sum_{r=1}^N
  \E\|\mathbf s_{i,r}\|_{\bH_J^{-1}}^2
  \\
  &\lesssim
  \frac1N
  \sum_{i=1}^M
  \left\{
    w_i(t;h)^2{D_J}
    +
    [\partial_tw_i(t;h)]^2\Gamma_d(J)
  \right\}.
\end{align*}
The bounds \(\sum_iw_i(t;h)^2\lesssim1/(Mh)\) and \(\sum_i[\partial_tw_i(t;h)]^2\lesssim1/(Mh^3)\) from \eqref{eq:smooth-path-value-stability} and \eqref{eq:smooth-path-derivative-stability} control the last sum.
Since \eqref{eq:population-weighted-unweighted-gram-comparison} implies \(\bG_t^{-1}\preceq\underline p^{-1}\bH_J^{-1}\), we conclude
\begin{equation}
  \operatorname{tr}
  \left(
    \bG_t^{-1}
    \operatorname{Cov}(\widehat{\mathbf s}_t)
  \right)
  \lesssim
  \frac{\Gamma_d(J)}{M N h^3}
  +
  \frac{{D_J}}{M N h}.
  \label{eq:quadratic-gradient-covariance}
\end{equation}

\paragraph{Bad event and conclusion}
The gradient constraint in \Cref{def:coefficient-constraint-set} bounds every candidate velocity by \(R=2C_{\mathsf E}L\) in \(L^\infty\), so \(R_{\cC}\le R\), and \Cref{def:base-parameter-class} gives \(R_\star=\|v_t\|_{L^2(P_t)}\lesssim L\).
With these radii, \eqref{eq:sieve-basic-inequality-bad-event} and \Cref{lem:quadratic-gram-conditioning-event} bound the contribution of \(\cG_t^c\).
Combining this with \eqref{eq:velocity-potential-sieve-projection}, \eqref{eq:quadratic-gradient-mean-bound}, and \eqref{eq:quadratic-gradient-covariance} in \Cref{prop:sieve-basic-inequality} gives the stated bound.
\end{proof}

\subsection{Oracle inequality for the semi-dual estimator}
\label{ss:semidual-oracle-inequality}

In this section, we establish oracle inequalities for the semi-dual estimator \(\widehat{v}_{t,\delta}\) defined in \eqref{eq:semidual-estimator-definition}.
As in \Cref{ss:quadratic-oracle-inequality}, we use \Cref{prop:sieve-basic-inequality} to bound the risk.
We need to control the curvature of the criterion around the sieve projection \(\widetilde{\mathbf c}_{t,J}\) and the mean and covariance of the gradient at that point.
\Cref{lem:semidual-conjugate-calculus} identifies the maximizer in the definition of the conjugate.
It also gives the derivative of the conjugate term with respect to the coefficients and its expansion for small \(\delta\).
We combine the curvature bound in \Cref{lem:semidual-curvature-at-projection} and the gradient bounds in \Cref{lem:semidual-gradient-bounds} to prove \Cref{prop:semidual-oracle-inequality}.
The proofs are in \Cref{ss:deferred-semidual-oracle-proofs}.
On \(\cU\), we identify \(\boldsymbol\psi_J\) and \(\mathbf c^\top\boldsymbol\psi_J\) with their collar extensions from \Cref{lem:stable-potential-sieve-collar-extension}, so \(f_{\delta,\mathbf c}\) in \eqref{eq:main-semidual-potential} is defined on \(\cU\).

\begin{lemma}[Properties of the conjugate in the semi-dual criterion]
\label{lem:semidual-conjugate-calculus}
Let \(r_{\cU}\coloneqq\operatorname{dist}(\cX,\partial\cU)>0\), fix \(\mathbf c\in\cC_J\), and let \(f_{\delta,\mathbf c}\) be as in \eqref{eq:main-semidual-potential}.
We define its conjugate on \(\cX\) by
\begin{equation*}
  f_{\delta,\mathbf c}^*(x)
  \coloneqq
  \sup_{y\in\cU}
  \left\{
    x^\top y-f_{\delta,\mathbf c}(y)
  \right\}.
\end{equation*}
For a nonzero displacement \(\delta\), assume
\begin{equation}
  |\delta|R<r_{\cU},
  \qquad
  |\delta|R\le\frac12.
  \label{eq:semidual-geometric-smallness}
\end{equation}
Then there is a unique function \(Y_{\delta,\mathbf c}\colon\cX\to\operatorname{int}(\cU)\) given by
\begin{equation*}
  Y_{\delta,\mathbf c}(x)
  \coloneqq
  \operatorname*{argmax}_{y\in\cU}
  \left\{
    x^\top y-f_{\delta,\mathbf c}(y)
  \right\}
\end{equation*}
for each \(x\in\cX\).
Moreover, \(f_{\delta,\mathbf c}^*\) is differentiable on \(\cX\), with \(\nabla f_{\delta,\mathbf c}^*= Y_{\delta,\mathbf c}\), and
\begin{equation}
  x
  =
  \nabla f_{\delta,\mathbf c}(Y_{\delta,\mathbf c}(x))
  =
  Y_{\delta,\mathbf c}(x)+\delta\nabla(\mathbf c^\top\boldsymbol{\psi}_J)(Y_{\delta,\mathbf c}(x)),
  \qquad
  \|Y_{\delta,\mathbf c}-\id\|_{L^\infty(\cX)}
  \le
  |\delta|R.
  \label{eq:semidual-inverse-identity}
\end{equation}
For every \(\mathbf a\in\R^{D_J}\),
\begin{equation}
  \left.
  \frac{d}{d\varepsilon}
  f_{\delta,\mathbf c+\varepsilon \mathbf a}^*(x)
  \right|_{\varepsilon=0}
  =
  -\delta \mathbf a^\top\boldsymbol{\psi}_J(Y_{\delta,\mathbf c}(x)).
  \label{eq:semidual-danskin-identity}
\end{equation}
Moreover, uniformly for \(\mathbf c\in\cC_J\) and \(x\in\cX\),
\begin{equation}
  \lim_{\delta\to0}
  \frac{
    f_{\delta,\mathbf c}(x)
    +
    f_{\delta,\mathbf c}^*(x)
    -
    \norm{x}_2^2
  }{
    \delta^2
  }
  =
  \frac12\norm{\nabla(\mathbf c^\top\boldsymbol{\psi}_J)(x)}_2^2.
  \label{eq:semidual-quadratic-expansion}
\end{equation}
\end{lemma}

\begin{lemma}[Semi-dual curvature at the sieve projection]
\label{lem:semidual-curvature-at-projection}
In addition to \eqref{eq:semidual-geometric-smallness}, assume
\begin{equation}
  t+\delta\in[0,1],
  \qquad
  |\delta|2^J\le c_1,
  \label{eq:semidual-oracle-smallness}
\end{equation}
where \(c_1>0\) is a sufficiently small fixed constant.
For the sieve projection \(\widetilde{\mathbf c}_{t,J}\) in \Cref{lem:velocity-potential-sieve-projection}, there is an event \(\cG_{t,\delta}\) such that
\begin{equation}
  \operatorname*{ess\,sup}_{t \colon t+\delta\in[0,1]}
  \mathbb P(\cG_{t,\delta}^c)
  \lesssim
  D_J\exp\left(-c\frac{M N h}{D_J}\right),
  \label{eq:semidual-curvature-event-probability}
\end{equation}
and, on \(\cG_{t,\delta}\), uniformly over \(\mathbf c\in\cC_J\),
\begin{equation}
  D_{\widehat{\cS}_{t,\delta}}(\mathbf c,\widetilde{\mathbf c}_{t,J})
  \ge
  c_0
  \left\|
    \nabla\left[
      (\mathbf c-\widetilde{\mathbf c}_{t,J})^\top
      \boldsymbol{\psi}_J
    \right]
  \right\|_{L^2(P_t)}^2
  \label{eq:semidual-curvature-constant}
\end{equation}
for a fixed \(c_0>0\).
\end{lemma}

\begin{lemma}[Semi-dual gradient bounds]
\label{lem:semidual-gradient-bounds}
Under the assumptions of \Cref{lem:semidual-curvature-at-projection}, let
$
  \widehat{\mathbf s}_{t,\delta}
  =
  \nabla_{\mathbf c}
  \widehat{\cS}_{t,\delta}
  (\widetilde{\mathbf c}_{t,J})
$
be the gradient of the semi-dual criterion at the sieve projection.
Then
\begin{align}
  (\E\widehat{\mathbf s}_{t,\delta})^\top
  \bG_t^{-1}
  (\E\widehat{\mathbf s}_{t,\delta})
  &\lesssim
  L^2 2^{-2\xsmooth J}
  +
  h^{2\tsmooth}
  +
  L^2 2^{2J}h^{2(1+\tsmooth)}
  +
  |\delta|^{2(\tsmooth \wedge 1)}
  +
  2^{2J}\delta^2,
  \label{eq:semidual-gradient-mean-bound}
  \\
  \operatorname{tr}\left(
    \bG_t^{-1}\operatorname{Cov}(\widehat{\mathbf s}_{t,\delta})
  \right)
  &\lesssim
  \frac{\Gamma_d(J)}{M N h^3}
  +
  \frac{D_J}{M N h}.
  \label{eq:semidual-gradient-covariance}
\end{align}
\end{lemma}

\begin{proposition}[Semi-dual oracle inequality]
\label{prop:semidual-oracle-inequality}
Let \(\widehat{\mathbf c}_{t,\delta}\), \(\widehat\varphi_{t,\delta}\), and \(\widehat v_{t,\delta}\) be defined by \eqref{eq:semidual-estimator-definition}.
Assume the parameter restrictions of \Cref{thm:snapshot_rate}, the bandwidth range \(H/M\le h\le h_0\) of \Cref{lem:local-polynomial-smoothing-weights}, and the smallness conditions \eqref{eq:semidual-geometric-smallness} and \eqref{eq:semidual-oracle-smallness} on the displacement \(\delta\).
For each parameter \(\theta\) in the snapshot parameter class and Lebesgue-almost every \(t\), with constants independent of \(\theta\) and \(t\),
\begin{align*}
  &\Esnap{\theta}\|\widehat v_{t,\delta}-v_t\|_{L^2(P_t)}^2 
  \\
  &\lesssim 
  2^{-2\xsmooth J}
  +
  h^{2\tsmooth}
  +
  2^{2J}h^{2(1+\tsmooth)}
  +
  \frac{\Gamma_d(J)}{M N h^3}
  +
  \frac{D_J}{M N h}
  +
  D_J\exp\left(-c\frac{M N h}{D_J}\right)
  \\
  &\quad +
  |\delta|^{2(\tsmooth \wedge 1)}
  +
  2^{2J}\delta^2.
\end{align*}
\end{proposition}

\subsection[Proofs of the semi-dual oracle results]{Proofs for \texorpdfstring{\Cref{lem:semidual-conjugate-calculus,lem:semidual-curvature-at-projection,lem:semidual-gradient-bounds,prop:semidual-oracle-inequality}}{\ref*{lem:semidual-conjugate-calculus}, \ref*{lem:semidual-curvature-at-projection}, \ref*{lem:semidual-gradient-bounds}, \ref*{prop:semidual-oracle-inequality}}}
\label{ss:deferred-semidual-oracle-proofs}

\begin{proof}[Proof of \Cref{lem:semidual-conjugate-calculus}]
We write \(u_{\mathbf c}\coloneqq\mathbf c^\top\boldsymbol{\psi}_J\), extended to \(\cU\) by \(\mathsf E_\cU\).
Then \(\nabla^2f_{\delta,\mathbf c}=\bI_d+\delta\nabla^2\mathsf E_\cU u_{\mathbf c}\), and the Hessian constraint in \eqref{eq:coefficient-constraint-set} together with \(|\delta|R\le1/2\) gives
\begin{equation}
  \frac12\bI_d
  \preceq
  \nabla^2f_{\delta,\mathbf c}(y)
  \preceq
  \frac32\bI_d,
  \qquad
  y\in\cU.
  \label{eq:semidual-curvature-bound}
\end{equation}
Fix \(x\in\cX\) and set \(F_x(y)\coloneqq f_{\delta,\mathbf c}(y)-x^\top y\) for \(y\in\cU\), so that \(Y_{\delta,\mathbf c}(x)\) is the minimizer of \(F_x\) over \(\cU\).
By \eqref{eq:semidual-curvature-bound}, \(F_x\) is strongly convex on \(\cU\).
Continuity on this compact set guarantees that the minimum is attained, and strong convexity gives uniqueness.
We write \(Y=Y_{\delta,\mathbf c}(x)\).
If \(Y\in\partial\cU\), the directional derivative of \(F_x\) at \(Y\) in the direction \(x-Y\) is at most
\begin{equation*}
  -\norm{Y-x}_2
  \left(
    \norm{Y-x}_2-|\delta|R
  \right)
  <0,
\end{equation*}
because \(\norm{Y-x}_2\ge r_{\cU}>|\delta|R\).
Thus \(Y\) is interior, where the stationarity condition \(\nabla F_x(Y)=0\) gives
\begin{equation*}
  x
  =
  \nabla f_{\delta,\mathbf c}(Y)
  =
  Y+\delta\nabla u_{\mathbf c}(Y).
\end{equation*}
The gradient constraint in \eqref{eq:coefficient-constraint-set} then gives \(\|Y_{\delta,\mathbf c}-\id\|_{L^\infty(\cX)}\le|\delta|R\), which proves \eqref{eq:semidual-inverse-identity}.
Uniqueness of the minimizer and Danskin's theorem, applied with respect to \(x\) and \(\mathbf c\), give \(\nabla f_{\delta,\mathbf c}^*=Y_{\delta,\mathbf c}\) and \eqref{eq:semidual-danskin-identity}.

For \eqref{eq:semidual-quadratic-expansion}, the Fenchel--Young equality \(f_{\delta,\mathbf c}^*(x)+f_{\delta,\mathbf c}(Y)=x^\top Y\) and \(f_{\delta,\mathbf c}=\tfrac12\|\cdot\|_2^2+\delta u_{\mathbf c}\) give
\begin{equation*}
  f_{\delta,\mathbf c}(x)+f_{\delta,\mathbf c}^*(x)-\norm{x}_2^2
  =
  \delta\bigl(u_{\mathbf c}(x)-u_{\mathbf c}(Y)\bigr)-\frac12\norm{x-Y}_2^2.
\end{equation*}
By \eqref{eq:semidual-inverse-identity}, \(x-Y=\delta\nabla u_{\mathbf c}(Y)\), so
\begin{equation*}
  \frac{f_{\delta,\mathbf c}(x)+f_{\delta,\mathbf c}^*(x)-\norm{x}_2^2}{\delta^2}
  =
  \frac{u_{\mathbf c}(x)-u_{\mathbf c}(Y)}{\delta}
  -
  \frac12\norm{\nabla u_{\mathbf c}(Y)}_2^2.
\end{equation*}
The gradient and Hessian constraints in \eqref{eq:coefficient-constraint-set}, together with \(x-Y=\delta\nabla u_{\mathbf c}(Y)\), give
\begin{align*}
  \left|
    \frac{u_{\mathbf c}(x)-u_{\mathbf c}(Y)}{\delta}
    -\|\nabla u_{\mathbf c}(Y)\|_2^2
  \right|
  &\le \frac12 |\delta|R^3,\\
  \|\nabla u_{\mathbf c}(Y)-\nabla u_{\mathbf c}(x)\|_2
  &\le |\delta|R^2.
\end{align*}
For the first bound we apply Taylor's inequality along the segment from \(Y\) to \(x\).
For the second we use the \(R\)-Lipschitz bound on \(\nabla u_{\mathbf c}\).
Since \(\|\nabla u_{\mathbf c}\|_2\le R\), the second bound gives \(\tfrac12\bigl|\|\nabla u_{\mathbf c}(Y)\|_2^2-\|\nabla u_{\mathbf c}(x)\|_2^2\bigr|\le\tfrac12|\delta|R^2\cdot2R=|\delta|R^3\).
Adding this last bound to the Taylor bound gives an error of at most \(\tfrac12|\delta|R^3+|\delta|R^3=\tfrac32|\delta|R^3\) in \eqref{eq:semidual-quadratic-expansion}, uniformly over \(\mathbf c\in\cC_J\) and \(x\in\cX\).
\end{proof}

\begin{proof}[Proof of \Cref{lem:semidual-curvature-at-projection}]
For \(\mathbf c\in\cC_J\), we write \(\Delta\mathbf c=\mathbf c-\widetilde{\mathbf c}_{t,J}\), set \(u=(\Delta\mathbf c)^\top\boldsymbol{\psi}_J\), and define
\begin{equation*}
  \widetilde Y\coloneqq Y_{\delta,\widetilde{\mathbf c}_{t,J}},
  \qquad
  Y\coloneqq Y_{\delta,\mathbf c}.
\end{equation*}
The term involving \(\widehat P_t^h\) in \eqref{eq:main-semidual-criterion} is affine in \(\mathbf c\), so it cancels from the first-order remainder.
By \eqref{eq:semidual-danskin-identity}, the directional derivative of the conjugate term at \(\widetilde{\mathbf c}_{t,J}\) in the direction \(\Delta\mathbf c\) is \(-\delta u\circ\widetilde Y\).
Hence
\begin{equation}
  D_{\widehat{\cS}_{t,\delta}}(\mathbf c,\widetilde{\mathbf c}_{t,J})
  =\frac1{\delta^2}\sum_{i=1}^M w_i(t+\delta;h)\widehat P_{\tau_i}
  \left[f_{\delta,\mathbf c}^*-f_{\delta,\widetilde{\mathbf c}_{t,J}}^*+\delta u\circ\widetilde Y\right].
  \label{eq:semidual-exact-bregman}
\end{equation}

\paragraph{Pointwise bounds}
Fix \(x\in\cX\) and let \(F_x(y)=f_{\delta,\mathbf c}(y)-x^\top y\) be as in the proof of \Cref{lem:semidual-conjugate-calculus}, so that \(Y(x)\) minimizes \(F_x\) and lies in \(\operatorname{int}(\cU)\).
The definition of the two conjugates and \(f_{\delta,\mathbf c}=f_{\delta,\widetilde{\mathbf c}_{t,J}}+\delta u\) give
\begin{equation}
  f_{\delta,\mathbf c}^*(x)-f_{\delta,\widetilde{\mathbf c}_{t,J}}^*(x)+\delta u(\widetilde Y(x))
  =F_x(\widetilde Y(x))-F_x(Y(x)).
  \label{eq:semidual-conjugate-bregman}
\end{equation}
Moreover, \eqref{eq:semidual-inverse-identity} gives \(\nabla F_x(Y(x))=0\) and \(\nabla F_x(\widetilde Y(x))=\delta\nabla u(\widetilde Y(x))\).
Since \(F_x-f_{\delta,\mathbf c}\) is linear, \eqref{eq:semidual-curvature-bound} also bounds \(\nabla^2F_x\), so Taylor's theorem at the minimizer \(Y(x)\) gives
\begin{align*}
  \frac14\|\widetilde Y(x)-Y(x)\|_2^2
  &\le F_x(\widetilde Y(x))-F_x(Y(x))
  \le\frac34\|\widetilde Y(x)-Y(x)\|_2^2,
  \\
  \frac12\|\widetilde Y(x)-Y(x)\|_2
  &\le\|\nabla F_x(\widetilde Y(x))\|_2
  \le\frac32\|\widetilde Y(x)-Y(x)\|_2.
\end{align*}
Combining these bounds with \eqref{eq:semidual-conjugate-bregman} yields
\begin{equation}
  \frac19\|\nabla u(\widetilde Y(x))\|_2^2
  \le\frac{f_{\delta,\mathbf c}^*(x)-f_{\delta,\widetilde{\mathbf c}_{t,J}}^*(x)+\delta u(\widetilde Y(x))}{\delta^2}
  \le3\|\nabla u(\widetilde Y(x))\|_2^2.
  \label{eq:semidual-pointwise-bregman}
\end{equation}

\paragraph{Change of variables}
By \eqref{eq:semidual-inverse-identity} with \(\mathbf c=\widetilde{\mathbf c}_{t,J}\),
\begin{equation*}
  x-\widetilde Y(x)
  =
  \delta\widetilde v_{t,J}(\widetilde Y(x)),
  \qquad
  \|\widetilde Y-\id\|_{L^\infty(\cX)}
  \lesssim
  |\delta| L.
\end{equation*}
Differentiating the first identity gives \(\nabla\widetilde Y(x)=[\nabla^2f_{\delta,\widetilde{\mathbf c}_{t,J}}(\widetilde Y(x))]^{-1}\), so \eqref{eq:semidual-curvature-bound} places the eigenvalues of \(\nabla\widetilde Y\) in \([2/3,2]\).
For \(0\le s\le1\), the segment maps \(E_s\coloneqq(1-s)\widetilde Y+s\id\) therefore satisfy
\begin{equation}
  \frac23\bI_d
  \preceq
  \nabla E_s(x)
  \preceq
  2\bI_d,
  \qquad
  0\le s\le1,\quad x\in\cX.
  \label{eq:semidual-segment-map-jacobian}
\end{equation}
Each \(E_s\) is thus the gradient of a uniformly strongly convex function, hence injective with inverse Jacobian bounded uniformly in \(t\), \(J\), \(\delta\), \(s\), so \Cref{lem:gradient-sieve-small-pullback} applies to it.
With the extension \(\mathsf E_\cU\) suppressed from the notation, \eqref{eq:gradient-sieve-small-pullback} and \(\|\widetilde Y-\id\|_{L^\infty(\cX)}\lesssim|\delta|L\) give
\begin{equation}
  \sup_{0\le s\le1}
  \|\nabla u\circ E_s-\nabla u\|_{L^2(\cX)}
  \lesssim
  |\delta| 2^J
  \|\nabla u\|_{L^2(\cX)}.
  \label{eq:semidual-segment-gradient-pullback}
\end{equation}
We choose \(c_1\) in \eqref{eq:semidual-oracle-smallness} so that the right-hand side of \eqref{eq:semidual-segment-gradient-pullback} is at most \(\tfrac12\|\nabla u\|_{L^2(\cX)}\).
Taking \(s=0\), where \(E_0=\widetilde Y\), then gives
\begin{equation}
  \frac12\|\nabla u\|_{L^2(\cX)}
  \le
  \|\nabla u\circ\widetilde Y\|_{L^2(\cX)}
  \le
  \frac32\|\nabla u\|_{L^2(\cX)}.
  \label{eq:semidual-gradient-pullback-comparison}
\end{equation}

\paragraph{Upper and lower bounds for the population matrix}
Fix \(\mathbf a\in\R^{D_J}\) and write \(u_{\mathbf a}=\mathbf a^\top\boldsymbol{\psi}_J\).
Then \(\mathbf a^\top P_{\tau_i}[\bA_J(\widetilde Y)]\mathbf a=P_{\tau_i}[\|\nabla u_{\mathbf a}\circ\widetilde Y\|_2^2]\).
The density bounds place this quantity between \(\underline p\|\nabla u_{\mathbf a}\circ\widetilde Y\|_{L^2}^2\) and \(\overline p\|\nabla u_{\mathbf a}\circ\widetilde Y\|_{L^2}^2\).
Combining this with \eqref{eq:semidual-gradient-pullback-comparison} for \(u_{\mathbf a}\) gives
\begin{equation}
  \frac{\underline p}{4}\bH_J
  \preceq
  P_{\tau_i}\left[\bA_J(\widetilde Y)\right]
  \preceq
  \frac{9\overline p}{4}\bH_J
  \label{eq:semidual-component-energy}
\end{equation}
uniformly over \(i\), \(t\), \(J\), \(\delta\) satisfying \eqref{eq:semidual-geometric-smallness} and \eqref{eq:semidual-oracle-smallness}.

\paragraph{Concentration}
We write
\begin{equation*}
  \widehat{\bG}_+
  =\sum_{i=1}^M(w_i(t+\delta;h))_+\widehat P_{\tau_i}[\bA_J(\widetilde Y)],
  \qquad
  \widehat{\bG}_-
  =\sum_{i=1}^M(-w_i(t+\delta;h))_+\widehat P_{\tau_i}[\bA_J(\widetilde Y)].
\end{equation*}
Since the weights sum to one, their total positive mass is one plus their negative mass \(\sum_{i=1}^M(-w_i(t+\delta;h))_+\le\varepsilon_w\), so \eqref{eq:semidual-component-energy} and \eqref{eq:negative-mass-tolerance} give
\begin{equation*}
  \frac19\E\widehat{\bG}_+-3\E\widehat{\bG}_-
  \succeq
  \kappa_{\varepsilon_w}\bH_J,
  \qquad
  \kappa_{\varepsilon_w}
  \coloneqq
  \frac{\underline p}{36} (1 + \varepsilon_w) - \frac{27\overline p}{4}\varepsilon_w
  >0.
\end{equation*}
Since \(\widetilde Y\) does not depend on \(\mathbf c\), the single event
\begin{equation*}
  \cG_{t,\delta}
  =
  \left\{
    \frac19\widehat{\bG}_+
    -
    3\widehat{\bG}_-
    \succeq
    \frac{\kappa_{\varepsilon_w}}{2}
    \bH_J
  \right\}
\end{equation*}
serves every \(\mathbf c\in\cC_J\).
Apply \Cref{lem:weighted-matrix-concentration} with the index \(k\) replaced by the pair \((i,r)\), with random matrix and weight
\begin{equation*}
  \mathbf A_{i,r}=\bA_J(\widetilde Y(X_{\tau_i}^r)),
  \qquad
  b_{i,r} = \frac{\tfrac{1}{9} (w_i(t+\delta;h))_+-3(-w_i(t+\delta;h))_+}{N}.
\end{equation*}
Since \(\widetilde Y(\cX)\subset\cU\), \eqref{eq:extended-pointwise-normalized-basis-gradient-bound} gives the almost-sure bound in \Cref{lem:weighted-matrix-concentration} with \(\Lambda=\Lambda_J\), and \eqref{eq:smooth-path-value-stability} gives
\begin{equation*}
  \max_{i,r} \abs{b_{i,r}}
  \lesssim
  \frac1{M N h},
  \qquad
  \sum_{i,r} b_{i,r}^2
  \lesssim
  \frac1{M N h}.
\end{equation*}
\Cref{lem:weighted-matrix-concentration} therefore proves \eqref{eq:semidual-curvature-event-probability}.

\paragraph{Conclusion}
In \eqref{eq:semidual-exact-bregman}, apply the lower bound in \eqref{eq:semidual-pointwise-bregman} to the positive weights and the upper bound to the negative weights.
Since \((\Delta\mathbf c)^\top\bA_J(\widetilde Y(x))\Delta\mathbf c=\|\nabla u(\widetilde Y(x))\|_2^2\), this gives
\begin{equation*}
  D_{\widehat{\cS}_{t,\delta}}
  (\mathbf c,\widetilde{\mathbf c}_{t,J})
  \ge
  (\Delta\mathbf c)^\top
  \left(
    \frac19\widehat{\bG}_+
    -
    3\widehat{\bG}_-
  \right)
  \Delta\mathbf c.
\end{equation*}
Thus, on \(\cG_{t,\delta}\), \eqref{eq:population-weighted-unweighted-gram-comparison} gives
\begin{equation*}
  D_{\widehat{\cS}_{t,\delta}}
  (\mathbf c,\widetilde{\mathbf c}_{t,J})
  \ge
  \frac{\kappa_{\varepsilon_w}}{2\overline p}
  \left\|
    \nabla
    \left(
      (\mathbf c-\widetilde{\mathbf c}_{t,J})^\top
      \boldsymbol{\psi}_J
    \right)
  \right\|_{L^2(P_t)}^2,
\end{equation*}
which proves \eqref{eq:semidual-curvature-constant} with \(c_0=\kappa_{\varepsilon_w}/(2\overline p)\).
\end{proof}

\begin{proof}[Proof of \Cref{lem:semidual-gradient-bounds}]
Let \(\widetilde Y\) and the segment maps \(E_s\) be as in the proof of \Cref{lem:semidual-curvature-at-projection}.

\paragraph{Mean gradient}
Writing \(\Delta_\delta w_i(t;h) = \delta^{-1}(w_i(t+\delta;h)-w_i(t;h))\), we can rewrite the criterion as
\begin{equation}
  \widehat{\cS}_{t,\delta}(\mathbf c)
  =
  \frac1{\delta^2}
  \sum_{i=1}^M
  w_i(t+\delta;h)\widehat P_{\tau_i}
  \left[
    f_{\delta,\mathbf c}
    +
    f_{\delta,\mathbf c}^*
    -
    \norm{\cdot}_2^2
  \right]
  -
  \sum_{i=1}^M
  \Delta_\delta w_i(t;h)
  \widehat P_{\tau_i}
  [\mathbf c^\top\boldsymbol{\psi}_J].
  \label{eq:semidual-criterion-rewrite}
\end{equation}
We define the difference-quotient vector
\begin{equation*}
  \boldsymbol{\Delta}_{\delta,t,J}(x)
  \coloneqq
  \frac{
    \boldsymbol{\psi}_J(x)
    -
    \boldsymbol{\psi}_J(\widetilde Y(x))
  }{\delta}
  =
  \int_0^1
  \nabla\boldsymbol{\psi}_J(E_s(x))
  \widetilde v_{t,J}(\widetilde Y(x))
  \,ds,
\end{equation*}
where the integral form follows from \(x-\widetilde Y(x)=\delta\widetilde v_{t,J}(\widetilde Y(x))\) and the fundamental theorem of calculus along \(E_s\).
For \(\mathbf a\in\R^{D_J}\), we write \(u_{\mathbf a}=\mathbf a^\top\boldsymbol{\psi}_J\).
Differentiating \eqref{eq:semidual-criterion-rewrite} and using \eqref{eq:semidual-danskin-identity} gives
\begin{equation*}
  \mathbf a^\top\widehat{\mathbf s}_{t,\delta}
  =
  -
  \sum_{i=1}^M
  \Delta_\delta w_i(t;h)\widehat P_{\tau_i}[u_{\mathbf a}]
  +
  \sum_{i=1}^M
  w_i(t+\delta;h)\widehat P_{\tau_i}
  [\mathbf a^\top\boldsymbol{\Delta}_{\delta,t,J}].
\end{equation*}
We show that
\begin{equation}
  \|
    \mathbf a^\top\boldsymbol{\Delta}_{\delta,t,J}
    -
    \widetilde v_{t,J}\cdot\nabla u_{\mathbf a}
  \|_{L^2}
  \lesssim
  2^J |\delta|
  \|\nabla u_{\mathbf a}\|_{L^2},
  \qquad
  \|
    \widetilde v_{t,J}\cdot\nabla u_{\mathbf a}
  \|_{H^1}
  \lesssim
  L 2^J
  \|\nabla u_{\mathbf a}\|_{L^2}.
  \label{eq:semidual-small-displacement-linearization}
\end{equation}
For the first bound, subtracting \(\widetilde v_{t,J}\cdot\nabla u_{\mathbf a}\) from the integral form gives
\begin{align*}
  \mathbf a^\top\boldsymbol{\Delta}_{\delta,t,J}(x)
  -
  \widetilde v_{t,J}(x)^\top\nabla u_{\mathbf a}(x)
  ={}&
  \int_0^1
  \bigl(\nabla u_{\mathbf a}(E_s(x))-\nabla u_{\mathbf a}(x)\bigr)^\top
  \widetilde v_{t,J}(\widetilde Y(x))
  \,ds
  \\
  &+
  \nabla u_{\mathbf a}(x)^\top
  \bigl(\widetilde v_{t,J}(\widetilde Y(x))-\widetilde v_{t,J}(x)\bigr).
\end{align*}
\eqref{eq:semidual-segment-gradient-pullback}, \eqref{eq:semidual-inverse-identity}, and \eqref{eq:velocity-potential-lipschitz-bound} then give
\begin{align*}
  &\left\|
    \mathbf a^\top\boldsymbol{\Delta}_{\delta,t,J}
    -
    \widetilde v_{t,J}\cdot\nabla u_{\mathbf a}
  \right\|_{L^2} \\
  &\lesssim
  \|\widetilde v_{t,J}\|_{L^\infty}
  \int_0^1
  \|\nabla u_{\mathbf a}\circ E_s-\nabla u_{\mathbf a}\|_{L^2}
  \,ds
  +
  \|\widetilde v_{t,J}\circ\widetilde Y-\widetilde v_{t,J}\|_{L^\infty}
  \|\nabla u_{\mathbf a}\|_{L^2}
  \\
  &\lesssim
  \left(L|\delta|2^J+L^2|\delta|\right)
  \|\nabla u_{\mathbf a}\|_{L^2} \\
  &\lesssim
  2^J|\delta|
  \|\nabla u_{\mathbf a}\|_{L^2}.
\end{align*}
For the second bound, the product rule, \eqref{eq:velocity-potential-lipschitz-bound}, and \Cref{lem:finite-resolution-hessian-gradient-bound} give
\begin{equation*}
  \|\widetilde v_{t,J}\cdot\nabla u_{\mathbf a}\|_{H^1}
  \lesssim
  \|\widetilde v_{t,J}\|_{C^{0,1}}
  \left(
    \|\nabla u_{\mathbf a}\|_{L^2}
    +
    \|\nabla^2u_{\mathbf a}\|_{L^2}
  \right)
  \lesssim
  L 2^J
  \|\nabla u_{\mathbf a}\|_{L^2}.
\end{equation*}

Since \eqref{eq:weighted-neumann-problem} gives \(P_t[v_t\cdot\nabla u_{\mathbf a}]=\partial_tP_t[u_{\mathbf a}]\), the mean gradient decomposes as
\begin{align*}
  \mathbf a^\top\E\widehat{\mathbf s}_{t,\delta}
  ={}&
  -
  \left(
    \sum_{i=1}^M\Delta_\delta w_i(t;h)P_{\tau_i}
    -
    \partial_tP_t
  \right)[u_{\mathbf a}]
  +
  \left(
    \overline P_{t+\delta}^h
    -
    P_t
  \right)
  [
    \widetilde v_{t,J}\cdot\nabla u_{\mathbf a}
  ]\\
  &+
  \overline P_{t+\delta}^h
  [
    \mathbf a^\top\boldsymbol{\Delta}_{\delta,t,J}
    -
    \widetilde v_{t,J}\cdot\nabla u_{\mathbf a}
  ]+
  P_t[
    (\widetilde v_{t,J}-v_t)
    \cdot\nabla u_{\mathbf a}
  ].
\end{align*}
By \Cref{def:snapshot-parameter-class} and \eqref{eq:coefficient-path-secant-bias}, the first term is at most a constant multiple of \((h^{\tsmooth}+|\delta|^{\tsmooth \wedge 1})\|\nabla u_{\mathbf a}\|_{L^2}\).
For the two middle terms, \Cref{def:snapshot-parameter-class} and \eqref{eq:smooth-path-value-bias} give
\begin{equation*}
  \|\overline P_{t+\delta}^h-P_t\|_{{\dot H^{-1}}}
  \le
  \|\overline P_{t+\delta}^h-P_{t+\delta}\|_{{\dot H^{-1}}}
  +
  \|P_{t+\delta} - P_t\|_{{\dot H^{-1}}}
  \lesssim
  L\left(h^{1+\tsmooth}+|\delta|\right),
\end{equation*}
and together with \eqref{eq:smooth-path-value-stability} and \eqref{eq:semidual-small-displacement-linearization}, their sum is \(\lesssim(L 2^J h^{1+\tsmooth}+2^J|\delta|)\|\nabla u_{\mathbf a}\|_{L^2}\).
By \eqref{eq:velocity-potential-sieve-projection}, the last term is at most a constant multiple of \(L 2^{-\xsmooth J}\|\nabla u_{\mathbf a}\|_{L^2}\).
Taking the supremum over \(\mathbf a\) such that \(\mathbf a^\top\bH_J\mathbf a=\|\nabla u_{\mathbf a}\|_{L^2}^2\le1\) therefore yields
\begin{equation*}
  \|
    \E
    \widehat{\mathbf s}_{t,\delta}
  \|_{\bH_J^{-1}}
  \lesssim
  L 2^{-\xsmooth J}
  +
  h^{\tsmooth}
  +
  |\delta|^{\tsmooth \wedge 1}
  +
  L 2^J h^{1+\tsmooth}
  +
  2^J |\delta|.
\end{equation*}
Squaring this bound and applying \eqref{eq:population-weighted-unweighted-gram-comparison} proves \eqref{eq:semidual-gradient-mean-bound}.

\paragraph{Gradient covariance}
By Jensen's inequality applied to the integral form of \(\boldsymbol{\Delta}_{\delta,t,J}\), \eqref{eq:velocity-potential-lipschitz-bound}, and \eqref{eq:extended-pointwise-normalized-basis-gradient-bound},
\begin{align*}
  \boldsymbol{\Delta}_{\delta,t,J}(x)^\top
  \bH_J^{-1}
  \boldsymbol{\Delta}_{\delta,t,J}(x)
  &\le
  \int_0^1
  \left\|
    \bH_J^{-1/2}
    \nabla\boldsymbol{\psi}_J(E_s(x))
    \widetilde v_{t,J}(\widetilde Y(x))
  \right\|_2^2
  \,ds \\
  &\lesssim
  D_J
  \|\widetilde v_{t,J}\|_{L^\infty(\cU)}^2 \\
  &\lesssim
  L^2 D_J.
\end{align*}
Integrating this pointwise bound under \(P_{\tau_i}\) gives
\begin{equation}
  P_{\tau_i}
  \left[
    \boldsymbol{\Delta}_{\delta,t,J}^\top
    \bH_J^{-1}
    \boldsymbol{\Delta}_{\delta,t,J}
  \right]
  \lesssim
  {D_J}
  \label{eq:semidual-difference-quotient-bound}
\end{equation}
uniformly in \(i\), \(t\), \(J\), \(\delta\) satisfying \eqref{eq:semidual-geometric-smallness} and \eqref{eq:semidual-oracle-smallness}.
The contribution of \(X_{\tau_i}^r\) to \(\widehat{\mathbf s}_{t,\delta}\) is
\begin{equation*}
  \frac{1}{N}\left(  
  -\Delta_\delta w_i(t;h)\boldsymbol{\psi}_J(X_{\tau_i}^r)
  +
  w_i(t+\delta;h)
  \boldsymbol{\Delta}_{\delta,t,J}(X_{\tau_i}^r) \right).
\end{equation*}
Using \eqref{eq:population-weighted-unweighted-gram-comparison} for the first inequality, and \eqref{eq:wavelet-basis-pointwise-bound}, \eqref{eq:semidual-difference-quotient-bound}, \eqref{eq:coefficient-path-secant-stability}, and \eqref{eq:smooth-path-value-stability} for the others, gives
\begin{align*}
  \operatorname{tr}
  \left(
    \bG_t^{-1}
    \operatorname{Cov}
    (
      \widehat{\mathbf s}_{t,\delta}
    )
  \right)
  &\le
  \underline p^{-1}
  \operatorname{tr}
  \left(
    \bH_J^{-1}
    \operatorname{Cov}
    (
      \widehat{\mathbf s}_{t,\delta}
    )
  \right)
  \\
  &\lesssim
  \frac1N
  \sum_{i=1}^M[\Delta_\delta w_i(t;h)]^2\Gamma_d(J)
  +
  \frac1N
  \sum_{i=1}^M w_i(t+\delta;h)^2{D_J}
  \\
  &\lesssim
  \frac{\Gamma_d(J)}{M N h^3}
  +
  \frac{{D_J}}{M N h}.
\end{align*}
\end{proof}

\begin{proof}[Proof of \Cref{prop:semidual-oracle-inequality}]
Apply \Cref{prop:sieve-basic-inequality} with
\begin{equation*}
  \cH=L^2(P_t;\R^d),
  \qquad
  f^\star=v_t,
  \qquad
  \boldsymbol\Psi=\nabla\boldsymbol{\psi}_J,
  \qquad
  \cC=\cC_J,
  \qquad
  \widehat{\cL}=\widehat{\cS}_{t,\delta},
  \qquad
  \bG=\bG_t.
\end{equation*}
\Cref{lem:velocity-potential-sieve-projection} supplies the admissible comparator \(\widetilde{\mathbf c}_{t,J}\), and \eqref{eq:velocity-potential-sieve-projection} bounds the approximation term \(2\|\widetilde v_{t,J}-v_t\|_{L^2(P_t)}^2\) in \eqref{eq:sieve-basic-inequality-risk} by a constant multiple of \(2^{-2\xsmooth J}\).
\Cref{lem:semidual-curvature-at-projection} supplies the curvature event and its probability, with curvature constant \(\kappa=2c_0\), while \Cref{lem:semidual-gradient-bounds} supplies the mean and covariance of the gradient.

The gradient constraint in \eqref{eq:coefficient-constraint-set} gives \(R_{\cC}\le R\), and \Cref{def:base-parameter-class} gives \(R_\star=\|v_t\|_{L^2(P_t)}\lesssim L\).
With these radii, \eqref{eq:sieve-basic-inequality-bad-event} and \eqref{eq:semidual-curvature-event-probability} bound the contribution of \((\cG_{t,\delta})^c\).
Substituting the approximation bound and \eqref{eq:semidual-curvature-constant}, \eqref{eq:semidual-gradient-mean-bound}, and \eqref{eq:semidual-gradient-covariance} into \eqref{eq:sieve-basic-inequality-risk} proves the result.
\end{proof}

\subsection{Small-displacement limit of the semi-dual estimator}
\label{ss:proof-small-displacement-local-semidual-estimator}

We state and prove the precise version of \Cref{thm:small-displacement-semidual-estimator}.

\begin{theorem}[Small-displacement limit of the semi-dual estimator]
\label{thm:small-displacement-semidual-estimator-formal}
Fix the data, \(t\), \(h\), \(J\), and use the coefficient constraint set \(\cC_J\).
Let \(\delta\to0\) through nonzero displacements satisfying \(t+\delta\in[0,1]\) and the conditions in \eqref{eq:semidual-geometric-smallness}.
Then
\begin{equation*}
  \sup_{{\mathbf c}\in\cC_J}
  \left|
    \widehat{\cS}_{t,\delta}({\mathbf c})
    -
    \widehat{\cQ}_t({\mathbf c})
  \right|
  \xrightarrow{\delta \to 0}
  0.
\end{equation*}
On the event \(\widehat{\bG}_t\succ0\), the criterion \(\widehat{\cQ}_t\) is strongly convex and has a unique minimizer \(\widehat{\mathbf c}_t\) on \(\cC_J\).
For each \(\delta\), choose any minimizer \(\widehat{\mathbf c}_{t,\delta}\) of \(\widehat{\cS}_{t,\delta}\) on \(\cC_J\).
Then, as \(\delta\to0\),
\begin{equation*}
  {\widehat{\mathbf c}}_{t,\delta}
  \xrightarrow{\delta \to 0}
  {\widehat{\mathbf c}}_t,
  \qquad
  \widehat v_{t,\delta}
  = \frac{\widehat{T}_{t,\delta} - \id}{\delta}
  \xrightarrow{\delta \to 0}
  \widehat v_t
  \quad\text{in }L^2(P_t).
\end{equation*}
\end{theorem}

Since \(R\) and \(r_{\cU}\) are fixed, the conditions in \eqref{eq:semidual-geometric-smallness} hold for all sufficiently small \(\abs{\delta}\); this is why \Cref{thm:small-displacement-semidual-estimator} can omit them.

\begin{proof}[Proof of \Cref{thm:small-displacement-semidual-estimator-formal} (\Cref{thm:small-displacement-semidual-estimator})]
\Cref{lem:semidual-conjugate-calculus} gives \eqref{eq:semidual-quadratic-expansion} uniformly over \(\mathbf c\in\cC_J\) and \(x\in\cX\).
By smoothness of the weight path \eqref{eq:smooth-temporal-coefficient-path}, with \(\Delta_\delta w_i\) as in \Cref{cor:smooth-path-secant-coefficients},
\begin{equation*}
  \max_{1\le i\le M}
  |w_i(t+\delta;h)-w_i(t;h)|
  +
  \max_{1\le i\le M}
  \left|
    \Delta_\delta w_i(t;h)
    -
    \partial_tw_i(t;h)
  \right|
  \xrightarrow{\delta \to 0}
  0.
\end{equation*}
Substituting \eqref{eq:semidual-quadratic-expansion} and these weight limits into \eqref{eq:semidual-criterion-rewrite}, then comparing with \eqref{eq:main-quadratic-criterion}, proves the first claim:
\begin{equation*}
  \varepsilon_\delta
  \coloneqq
  \sup_{\mathbf c\in\cC_J}
  |\widehat{\cS}_{t,\delta}(\mathbf c)-\widehat{\cQ}_t(\mathbf c)|
  \xrightarrow{\delta \to 0}
  0.
\end{equation*}

\paragraph{Convergence of the minimizers}
Assume that \(\widehat{\bG}_t\succ0\), so \(\widehat{\cQ}_t\) is strongly convex and has a unique minimizer \(\widehat{\mathbf c}_t\) over the convex set \(\cC_J\).
The optimality of \(\widehat{\mathbf c}_{t,\delta}\) for \(\widehat{\cS}_{t,\delta}\) and the definition of \(\varepsilon_\delta\) give
\begin{equation*}
  \widehat{\cQ}_t(\widehat{\mathbf c}_{t,\delta})
  \le
  \widehat{\cS}_{t,\delta}(\widehat{\mathbf c}_{t,\delta})+\varepsilon_\delta
  \le
  \widehat{\cS}_{t,\delta}(\widehat{\mathbf c}_t)+\varepsilon_\delta
  \le
  \widehat{\cQ}_t(\widehat{\mathbf c}_t)+2\varepsilon_\delta.
\end{equation*}
We write \(\mathbf d_\delta=\widehat{\mathbf c}_{t,\delta}-\widehat{\mathbf c}_t\).
Since \(\widehat{\cQ}_t\) is quadratic with Hessian \(\widehat{\bG}_t\), the first-order optimality condition at \(\widehat{\mathbf c}_t\) gives
\begin{equation*}
  \widehat{\cQ}_t(\widehat{\mathbf c}_{t,\delta})-\widehat{\cQ}_t(\widehat{\mathbf c}_t)
  =\nabla\widehat{\cQ}_t(\widehat{\mathbf c}_t)^\top\mathbf d_\delta
    +\frac12\mathbf d_\delta^\top\widehat{\bG}_t\mathbf d_\delta
  \ge\frac12\mathbf d_\delta^\top\widehat{\bG}_t\mathbf d_\delta.
\end{equation*}
Consequently, \(\mathbf d_\delta^\top\widehat{\bG}_t\mathbf d_\delta\le4\varepsilon_\delta\to0\).
Since \(\widehat{\bG}_t\succ0\) is fixed as \(\delta\to0\), this implies \(\mathbf d_\delta\to0\) and hence \(\widehat{\mathbf c}_{t,\delta}\to\widehat{\mathbf c}_t\).
The finite-dimensional map \(\mathbf c\mapsto(\nabla\boldsymbol{\psi}_J)^\top\mathbf c\) is continuous into \(L^2(P_t;\R^d)\), so \(\widehat v_{t,\delta}\to\widehat v_t\) in \(L^2(P_t)\).
\end{proof}

\subsection{Action Matching on straight-line paths}
\label{ss:action-matching-straight-line}

This subsection derives the identity \eqref{eq:action-matching-semidual-identity} used in \Cref{rem:endpoint-semidual}.

\begin{lemma}[Action Matching on straight-line paths]
\label{lem:action-matching-semidual-identity}
Let \(0\le t<t+\delta\le1\), and let \(\psi_t\colon\R^d\to\R\) be twice continuously differentiable such that \(\Psi_t^\delta\coloneqq\tfrac12\norm{\cdot}_2^2+\delta\psi_t\) is \(\mu\)-strongly convex on \(\R^d\) for some \(\mu>0\).
We define \((\psi_s)_{s\in[t,t+\delta]}\) on \(\R^d\) by the global Hopf--Lax evolution: for \(r\in(0,\delta]\) and \(y\in\R^d\),
\begin{equation*}
  \psi_{t+r}(y)
  \coloneqq
  \inf_{x\in\R^d}
  \left\{
    \psi_t(x)+\frac{\|y-x\|_2^2}{2r}
  \right\}.
\end{equation*}
Then \((s,y)\mapsto\psi_s(y)\) is continuously differentiable on \([t,t+\delta]\times\R^d\), \(\nabla\psi_{t+r}(x+r\nabla\psi_t(x))=\nabla\psi_t(x)\) for all \(r\in[0,\delta]\) and \(x\in\R^d\), \(\partial_s\psi_s+\tfrac12\|\nabla\psi_s\|_2^2=0\) on \([t,t+\delta]\times\R^d\), and
\begin{equation*}
  \psi_{t+\delta}(y)
  =
  \frac{\tfrac12\|y\|_2^2-(\Psi_t^\delta)^*(y)}{\delta},
  \qquad
  y\in\R^d.
\end{equation*}
Consequently, for any marginal curve \((P_s)_{s\in[t,t+\delta]}\) on \(\cX\) satisfying \eqref{eq:interval-action-matching-identity},
\begin{equation*}
  \cL_{t,t+\delta}^{\mathrm{AM}}(\psi)
  =
  \frac{1}{\delta}
  \left\{
    P_t[\Psi_t^\delta]
    +
    P_{t+\delta}[(\Psi_t^\delta)^*]
  \right\}
  -
  \frac{1}{2\delta}
  \left\{
    P_t[\norm{\cdot}_2^2]
    +
    P_{t+\delta}[\norm{\cdot}_2^2]
  \right\}.
\end{equation*}
\end{lemma}

\begin{proof}
For \(r\in[0,\delta]\), we set \(\varphi_r(x)\coloneqq\tfrac12\|x\|_2^2+r\psi_t(x)=(1-r/\delta)\tfrac12\|x\|_2^2+(r/\delta)\Psi_t^\delta(x)\).
With \(\mu_0\coloneqq\mu\wedge1>0\), we have \(\nabla^2\varphi_r(x)=\bI_d+r\nabla^2\psi_t(x)\succeq\mu_0\bI_d\) on \(\R^d\), so \(x\mapsto\varphi_r(x)-y^\top x\) has a unique global minimizer \(x_r(y)\in\R^d\), characterized by
\begin{equation*}
  \nabla\varphi_r(x_r(y))
  =
  x_r(y)+r\nabla\psi_t(x_r(y))
  =
  y.
\end{equation*}
In particular, \(x_0(y)=y\), and \(x\mapsto x+r\nabla\psi_t(x)\) is a bijection of \(\R^d\) with inverse \(y\mapsto x_r(y)\).

Because \(\psi_t\) is twice continuously differentiable on \(\R^d\), the map \((r,y,x)\mapsto x+r\nabla\psi_t(x)-y\) is continuously differentiable on \(\R\times\R^d\times\R^d\), and its Jacobian in \(x\) is \(\bI_d+r\nabla^2\psi_t(x)\succeq\mu_0\bI_d\), which is invertible at every \((r,y,x)\in[0,\delta]\times\R^d\times\R^d\).
By the implicit function theorem and uniqueness of the solution \(x_r(y)\), the map \((r,y)\mapsto x_r(y)\) is continuously differentiable on \([0,\delta]\times\R^d\), with one-sided \(r\)-derivatives at \(0\) and \(\delta\), and satisfies
\begin{align*}
  \nabla_y x_r(y)
  &=
  \bigl(\bI_d+r\nabla^2\psi_t(x_r(y))\bigr)^{-1},
  \\
  \partial_r x_r(y)
  &=
  -\bigl(\bI_d+r\nabla^2\psi_t(x_r(y))\bigr)^{-1}\nabla\psi_t(x_r(y)).
\end{align*}

For \(r\in(0,\delta]\) and \(y\in\R^d\), completing the square yields
\begin{equation*}
  \psi_t(x)+\frac{\|y-x\|_2^2}{2r}
  =
  \frac{\|y\|_2^2}{2r}
  -\frac{1}{r}\bigl(y^\top x-\varphi_r(x)\bigr),
\end{equation*}
which is minimized uniquely at \(x_r(y)\).
Hence \(\psi_{t+r}(y)=\tfrac{1}{2r}\|y\|_2^2-r^{-1}\varphi_r^*(y)\) \citep[eq.~(3)]{KornilovKorotin2025}; taking \(r=\delta\) uses \(\varphi_\delta=\Psi_t^\delta\) and gives the endpoint conjugate identity.
Substituting \(y-x_r(y)=r\nabla\psi_t(x_r(y))\) into the infimum gives
\begin{equation*}
  \psi_{t+r}(y)
  =
  \psi_t(x_r(y))+\frac{r}{2}\|\nabla\psi_t(x_r(y))\|_2^2,
  \qquad
  (r,y)\in[0,\delta]\times\R^d,
\end{equation*}
which holds at \(r=0\) as well.
Thus \((s,y)\mapsto\psi_s(y)\) is continuously differentiable on \([t,t+\delta]\times\R^d\), and the chain rule with symmetry of \(\nabla^2\psi_t\) yields
\begin{align*}
  \nabla_y\psi_{t+r}(y)
  &=
  \bigl(\nabla_y x_r(y)\bigr)^\top
  \bigl(\bI_d+r\nabla^2\psi_t(x_r(y))\bigr)\nabla\psi_t(x_r(y))
  =
  \nabla\psi_t(x_r(y)),
  \\
  \partial_r\psi_{t+r}(y)
  &=
  \nabla\psi_t(x_r(y))^\top
  \bigl(\bI_d+r\nabla^2\psi_t(x_r(y))\bigr)\partial_r x_r(y)
  +\frac12\|\nabla\psi_t(x_r(y))\|_2^2
  \\
  &=
  -\frac12\|\nabla\psi_t(x_r(y))\|_2^2
  =
  -\frac12\|\nabla_y\psi_{t+r}(y)\|_2^2.
\end{align*}
Evaluating the first identity at \(y=x+r\nabla\psi_t(x)\) gives the characteristic identity on \([0,\delta]\times\R^d\), and the second is the Hamilton--Jacobi equation on \([t,t+\delta]\times\R^d\).
The Hamilton--Jacobi equation cancels the integral term in \eqref{eq:interval-action-matching-identity}, leaving \(\cL_{t,t+\delta}^{\mathrm{AM}}(\psi)=P_t[\psi_t]-P_{t+\delta}[\psi_{t+\delta}]\).
Substituting \(\psi_t=(\Psi_t^\delta-\tfrac12\norm{\cdot}_2^2)/\delta\) and the endpoint conjugate identity for \(\psi_{t+\delta}\) proves the claim.
\end{proof}

\subsection{Joint bandwidth and resolution tuning for the snapshot estimators}
\label{ss:common-snapshot-tuning}

It remains to choose \(h\) and \(J\) so that every term in the quadratic and semi-dual oracle inequalities has the target order.

\begin{proposition}[Joint bandwidth and resolution tuning for the snapshot estimators]
\label{prop:joint-snapshot-bandwidth-resolution-tuning}
Let the parameter restrictions of \Cref{thm:snapshot_rate} hold.
For all sufficiently large \(M\), \(N\), choose \(h\) with \(H/M\le h\le1/3\), where \(H\) is as in \Cref{lem:local-polynomial-smoothing-weights}, and \(J\) so that
\begin{equation}
  h\asymp M^{-1}\vee r_{\mathrm{snap}}(M N)^{1/(2\tsmooth)},
  \qquad
  2^{-\xsmooth J}
  \asymp
  h^{\tsmooth},
  \label{eq:common-snapshot-bandwidths}
\end{equation}
with \(r_{\mathrm{snap}}\) as in \eqref{eq:snapshot-statistical-rate}.
Then the quadratic estimator \(\widehat v\) in \eqref{eq:main-quadratic-estimator} satisfies
\begin{equation*}
  \sup_{\theta=(p_0,v)\in
    \cP_{\xsmooth,\tsmooth}^{\mathrm{snap}}(L,p_-,p_+)}
  \Esnap{\theta}
  \cL_P(\widehat v,v)
  \lesssim
  M^{-2\tsmooth}
  \vee
  r_{\mathrm{snap}}(M N).
\end{equation*}
For the semi-dual estimator \(\widehat v_{t,\delta}\) in \eqref{eq:semidual-estimator-definition}, take \(0<\eta\le1/2\) and define the signed step
\begin{equation}
  \delta_{t,\eta}
  \coloneqq
  \begin{cases}
    \eta,
      & t\le1-\eta,\\
    -\eta,
      & t>1-\eta,
  \end{cases}
  \qquad
  \widehat v^\eta_t
  \coloneqq
  \widehat v_{t,\delta_{t,\eta}}.
  \label{eq:common-semidual-signed-step}
\end{equation}
If, in addition,
\begin{equation}
  \abs{\delta_{t,\eta}}
  =
  \eta
  \lesssim
  h^{1 \vee \tsmooth}
  \wedge
  2^{-J}h^{\tsmooth},
  \label{eq:common-semidual-displacement}
\end{equation}
then
\begin{equation*}
  \sup_{\theta=(p_0,v)\in
    \cP_{\xsmooth,\tsmooth}^{\mathrm{snap}}(L,p_-,p_+)}
  \Esnap{\theta}
  \cL_P(\widehat v^\eta,v)
  \lesssim
  M^{-2\tsmooth}
  \vee
  r_{\mathrm{snap}}(M N).
\end{equation*}
\end{proposition}

\begin{proof}[Proof of \Cref{prop:joint-snapshot-bandwidth-resolution-tuning}]
By \eqref{eq:main-quadratic-oracle} and \Cref{prop:semidual-oracle-inequality}, the terms to control are
\begin{equation*}
  \begin{aligned}
    &2^{-2\xsmooth J}+h^{2\tsmooth}+2^{2J}h^{2(1+\tsmooth)}
      +\frac{\Gamma_d(J)}{M N h^3}+\frac{D_J}{M N h}
      +D_J\exp\left(-c\frac{M N h}{D_J}\right)
      \\
    &\qquad{}
      +\eta^{2(\tsmooth\wedge1)}+2^{2J}\eta^2.
  \end{aligned}
\end{equation*}
We bound each term by a constant multiple of \(h^{2\tsmooth}\); since \(h^{2\tsmooth}\asymp M^{-2\tsmooth}\vee r_{\mathrm{snap}}(M N)\) by the choice of \(h\), their sum is \(\lesssim M^{-2\tsmooth}\vee r_{\mathrm{snap}}(M N)\).
By \eqref{eq:common-snapshot-bandwidths}, the spatial bias is \(2^{-2\xsmooth J}\asymp h^{2\tsmooth}\), and the temporal bias already has this order.

Since \(2^{\xsmooth J}\asymp h^{-\tsmooth}\) and \(h\gtrsim M^{-1}\), we have \(J\lesssim\log(M N)\), so the definition of \(\Gamma_d(J)\) below \eqref{eq:main-quadratic-oracle} and \eqref{eq:common-snapshot-bandwidths} give
\begin{equation*}
  \Gamma_d(J)
  \lesssim
  \begin{cases}
    1, & d=1,\\
    \log(M N), & d=2,\\
    h^{-\frac{\tsmooth(d-2)}{\xsmooth}}, & d>2.
  \end{cases}
\end{equation*}
The choice of \(h\) gives \(h\gtrsim r_{\mathrm{snap}}(M N)^{1/(2\tsmooth)}\), with \(r_{\mathrm{snap}}\) as in \eqref{eq:snapshot-statistical-rate}.
Hence \(M N h^{2\tsmooth+3}\) is \(\gtrsim1\), \(\gtrsim\log(M N)\), and \(\gtrsim h^{-\tsmooth(d-2)/\xsmooth}\) for \(d=1\), \(d=2\), and \(d>2\), respectively.
By the preceding display, each of these is \(\gtrsim\Gamma_d(J)\), so \(\Gamma_d(J)/(M N h^3)\lesssim h^{2\tsmooth}\).

The squared bias from estimating \(P_t\) satisfies
\begin{equation*}
  2^{2J}h^{2(1+\tsmooth)}
  \asymp
  h^{2(1+\tsmooth-\tsmooth/\xsmooth)}
  \lesssim
  h^{2\tsmooth},
\end{equation*}
where the last inequality uses \(\tsmooth\le\xsmooth\).
Since \(D_J\asymp2^{dJ}\) and \(\Gamma_d(J)\ge2^{(d-2)J}\), \eqref{eq:common-snapshot-bandwidths} and \(\tsmooth\le\xsmooth\) give
\begin{equation*}
  \frac{D_J h^2}{\Gamma_d(J)}
  \lesssim
  2^{2J} h^2
  \asymp
  h^{2-2\tsmooth/\xsmooth}
  \le
  1,
\end{equation*}
so the variance from estimating \(P_t\) is of no larger order than the variance from estimating the time derivatives of the moments:
\begin{equation*}
  \frac{D_J}{M N h}
  \lesssim
  \frac{\Gamma_d(J)}{M N h^3}
  \lesssim
  h^{2\tsmooth}.
\end{equation*}

The bound \(D_J/(M N h)\lesssim h^{2\tsmooth}\) gives \(M N h/D_J\gtrsim h^{-2\tsmooth}\), and \(D_J\asymp2^{dJ}\asymp h^{-d\tsmooth/\xsmooth}\) by \eqref{eq:common-snapshot-bandwidths}.
Hence
\begin{equation*}
  D_J
  \exp\left(
    -c \frac{M N h}{D_J}
  \right)
  \lesssim
  h^{-d\tsmooth/\xsmooth}
  \exp(-c' h^{-2\tsmooth})
  =
  o(h^{2\tsmooth}),
\end{equation*}
so the contribution from failure of positive definiteness is negligible for sufficiently small \(h\).

Since \(\tsmooth/(\tsmooth\wedge1)=1\vee\tsmooth\), \eqref{eq:common-semidual-displacement} gives
\begin{equation*}
  \eta^{2(\tsmooth \wedge 1)}
  \lesssim
  h^{2\tsmooth},
  \qquad
  2^{2J}\eta^2
  \lesssim
  h^{2\tsmooth}.
\end{equation*}
The one-sided step in \eqref{eq:common-semidual-signed-step} keeps \(t+\delta_{t,\eta}\in[0,1]\), and the same restriction gives \(|\delta_{t,\eta}|2^J\lesssim h^{\tsmooth}\to0\), so the conditions in \eqref{eq:semidual-geometric-smallness} and \eqref{eq:semidual-oracle-smallness} hold for all sufficiently large \(M,N\).

We choose the fixed multiplicative constant in \(h\) so that \(M h\ge H\), where \(H\) is from \Cref{lem:local-polynomial-smoothing-weights}.
Since \(h\to0\), we also have \(h\le h_0\) for sufficiently large \(M,N\), so both oracle inequalities apply.
Integrating the pointwise oracle bounds over \(t\in[0,1]\) bounds \(\E\cL_P(\widehat v,v)\) and \(\E\cL_P(\widehat v^\eta,v)\), and since these bounds are uniform over \(\theta\), taking the supremum proves both claims.
\end{proof}

\subsection{Snapshot lower bound}
\label{ss:snapshot-lower-bound}

\Cref{cor:single-scale-snapshot-kl-bound,lem:critical-multiscale-snapshot-hypercube} verify class membership and bound the KL divergence and velocity separation used in \Cref{thm:snapshot-minimax-lower-bounds}.
\Cref{ss:proof-snapshot-minimax-lower-bounds} applies \Cref{lem:critical-multiscale-snapshot-hypercube} to prove its logarithmic \(d=2\) term.

\subsubsection{A wavelet hypercube at a single resolution}
\label{ss:single-scale-snapshot-hypercube}

\begin{corollary}[KL divergence between snapshot laws at a single wavelet resolution]
\label{cor:single-scale-snapshot-kl-bound}
Fix \(c_{\mathrm{grid}}>0\), independently of \(M\) and \(N\), and let \(h\ge c_{\mathrm{grid}} M^{-1}\).
Let \(J\ge j_0\), choose the \(D_h\asymp h^{-1}\) disjoint temporal blocks in \Cref{prop:time-localized-single-scale-hypercube}, and set
\begin{equation*}
  A=c_A h^{\tsmooth},\qquad h^{\tsmooth} 2^{\xsmooth J}\lesssim1,
\end{equation*}
where \(c_A>0\) is sufficiently small.
Then the hypercube parameters \(\theta^\omega=(1,v^\omega)\) defined in \Cref{prop:time-localized-single-scale-hypercube} satisfy \(\theta^\omega\in\cP_{\xsmooth,\tsmooth}^{\mathrm{comp}}(L,p_-,p_+)\) uniformly in \(\omega\), and their velocities satisfy \(\rho^2(v^\omega,v^{\omega'})\asymp A^2 h 2^{-dJ}d_H(\omega,\omega')\), as in \eqref{eq:blockwise-wavelet-velocity-separation}.
Its adjacent snapshot laws satisfy
\begin{equation*}
  \KL(\Psnap{\theta^\omega}\,\|\,\Psnap{\theta^{\omega^{(b)}}})
  \lesssim
  M N h^3 A^2 2^{(2-d)J},
\end{equation*}
for every bit \(b\in\cB=\{1,\ldots,D_h\}\times\cI_J^{\circ}\).
\end{corollary}

\begin{proof}[Proof of \Cref{cor:single-scale-snapshot-kl-bound}]
Let \(C\) be the constant in \(h^{\tsmooth}2^{\xsmooth J}\lesssim1\), and let \(a_0\) be the threshold in \eqref{eq:blockwise-wavelet-hypercube-admissibility-scales}.
Then \(Ah^{-\tsmooth}=c_A\) and \(A2^{\xsmooth J}\le Cc_A\), so choosing \(c_A\le a_0/\max\{1,C\}\) gives \eqref{eq:blockwise-wavelet-hypercube-admissibility-scales}.
Thus \Cref{prop:time-localized-single-scale-hypercube} gives membership in the comparison parameter class and \eqref{eq:blockwise-wavelet-velocity-separation}.
For a bit \(b=(\ell,k)\), \eqref{eq:blockwise-wavelet-density-bit-bound} and the density agreement outside \(I_\ell\) give
\begin{equation*}
  \sum_{i=1}^M
  \|p_{\tau_i}^\omega-p_{\tau_i}^{\omega^{(b)}}\|_{L^2}^2
  \lesssim
  \abs{\{i\,|\,\tau_i\in I_\ell\}}
  (A h)^2 2^{(2-d)J}.
\end{equation*}
Each interval \(I_\ell\) has length \(2h\), and the observation times have spacing \((M-1)^{-1}\), so the grid count satisfies
\begin{equation*}
  \abs{\{i\,|\,\tau_i\in I_\ell\}}
  \le
  2M h+1
  \le
  (2+c_{\mathrm{grid}}^{-1}) M h.
\end{equation*}
The uniform density lower bound and \Cref{lem:density-l2-to-product-kl} therefore imply
\begin{equation*}
  \KL(\Psnap{\theta^\omega}\,\|\,\Psnap{\theta^{\omega^{(b)}}})
  \lesssim
  M N h^3 A^2 2^{(2-d)J}.
\end{equation*}
\end{proof}

\subsubsection[Bounds and flows for the weighted Neumann problem]{Bounds and flows for the weighted Neumann problem}
\label{ss:neumann-projection-weighted-flows}

Throughout this subsection, we assume \(d=2\).
\Cref{prop:time-localized-single-scale-hypercube} first constructs a potential from wavelet bumps, takes its gradient as the velocity, and defines the density by the resulting flow.
\Cref{lem:critical-multiscale-snapshot-hypercube} instead prescribes density first and solves the weighted Neumann problem for its transporting velocity.

\begin{lemma}[Neumann gradient projection]
\label{lem:neumann-gradient-projection}
Let \(\beta>0\) be noninteger and fix \(0<r_\partial<1/4\).
For \(W\in L^2(\cX;\R^2)\), let \(\varphi_W\in {\dot H^1}(\cX)\) be the weak solution satisfying
\begin{equation*}
  \int_\cX \nabla\varphi_W\cdot\nabla\xi\,dx
  =
  \int_\cX W\cdot\nabla\xi\,dx
  \qquad
  \text{for every }\xi\in {\dot H^1}(\cX).
\end{equation*}
If \(W\in C^\beta(\cX;\R^2)\) vanishes on
$
  \cC_\partial
  \coloneqq
  \left\{
    x\in\cX
    \,\middle|\,
    \operatorname{dist}(x,\partial\cX)<r_\partial
  \right\}
$, then
\begin{equation*}
  \|\nabla\varphi_W\|_{C^\beta(\cX)}
  \lesssim
  \|W\|_{C^\beta(\cX)}.
\end{equation*}
\end{lemma}

\begin{proof}[Proof of \Cref{lem:neumann-gradient-projection}]
Lax--Milgram gives a unique \(\varphi_W\).
To obtain the \(C^\beta\) bound at the faces and corners of the cube, we reflect the problem to a torus, where it has no boundary, and apply the periodic Schauder estimate there.

\paragraph{Periodic reflection}
For \((x_1,x_2)\in\cX\), we define \(V\) on \([-1,1]^2\) by \(V=W\) on \(\cX\) and
\begin{equation*}
  \begin{aligned}
    V(-x_1,x_2)&=\bigl(-W_1(x_1,x_2),\ W_2(x_1,x_2)\bigr),\\
    V(x_1,-x_2)&=\bigl(W_1(x_1,x_2),\ -W_2(x_1,x_2)\bigr),\\
    V(-x_1,-x_2)&=\bigl(-W_1(x_1,x_2),\ -W_2(x_1,x_2)\bigr),
  \end{aligned}
\end{equation*}
so that \(V_1\) is odd in \(x_1\) and even in \(x_2\), and \(V_2\) is odd in \(x_2\) and even in \(x_1\); then extend \(V\) \(2\)-periodically in each coordinate to \(\hT_2^2\coloneqq(\R/2\mathbb Z)^2\).
Periodicity makes \(V\) satisfy the same rule across the faces \(x_j=1\).
Because \(W\) vanishes on \(\cC_\partial\), the resulting vector field \(V\) belongs to \(C^\beta(\hT_2^2;\R^2)\) and satisfies
\begin{equation}
  \|V\|_{C^\beta(\hT_2^2)}\lesssim\|W\|_{C^\beta(\cX)}.
  \label{eq:periodic-extension-estimate}
\end{equation}
\paragraph{Periodic H\"older estimate}
Let \(\varphi_{\hT,W}\) be the mean-zero periodic weak solution of
\begin{equation*}
  \int_{\hT_2^2}\nabla\varphi_{\hT,W}\cdot\nabla\xi\,dx
  =
  \int_{\hT_2^2}V\cdot\nabla\xi\,dx
  \qquad
  \text{for every mean-zero }\xi\in H^1(\hT_2^2),
\end{equation*}
which exists and is unique by Lax--Milgram, since Poincar\'e's inequality makes the left-hand side coercive on mean-zero functions.
Constants have zero gradient, so the identity holds for every \(\xi\in H^1(\hT_2^2)\), and hence \(\Delta\varphi_{\hT,W}=\nabla\cdot V\) in the weak sense.
We write \(\beta=m+\alpha\) with \(m\ge0\) and \(\alpha\in(0,1)\).
The periodic Schauder estimate for this equation, stated on \(\mathbb T^3\) in \citet[Proposition~5.1]{DeLellisSzekelyhidi2013} with a dimension-free proof based on \citet[Chapter~4]{GilbargTrudinger2001}, gives \(\|\varphi_{\hT,W}\|_{C^{m+1,\alpha}(\hT_2^2)}\lesssim\|V\|_{C^{m,\alpha}(\hT_2^2)}\), and hence
\begin{equation*}
  \|\nabla\varphi_{\hT,W}\|_{C^\beta(\hT_2^2)}
  \lesssim
  \|V\|_{C^\beta(\hT_2^2)}.
\end{equation*}

\paragraph{Restriction to the cube}
We first show that \(\varphi_{\hT,W}\) is even in \(x_1\); the argument in \(x_2\) is the same.
For \(\xi\in H^1(\hT_2^2)\), with all integrals over \(\hT_2^2\), the chain rule, the substitution \(x_1\mapsto-x_1\), and the parities of \(V_1\) and \(V_2\) in \(x_1\) give
\begin{align*}
  \int V(x)\cdot\nabla[\xi(-x_1,x_2)]\,dx
  &=\int\bigl[-V_1(x)\,\partial_1\xi(-x_1,x_2)+V_2(x)\,\partial_2\xi(-x_1,x_2)\bigr]dx\\
  &=\int\bigl[-V_1(-x_1,x_2)\,\partial_1\xi(x)+V_2(-x_1,x_2)\,\partial_2\xi(x)\bigr]dx\\
  &=\int\bigl[V_1(x_1,x_2)\,\partial_1\xi(x)+V_2(x_1,x_2)\,\partial_2\xi(x)\bigr]dx\\
  &=\int V\cdot\nabla\xi\,dx.
\end{align*}
The same two steps, without the parities, give
\begin{equation*}
  \int\nabla[\varphi_{\hT,W}(-x_1,x_2)]\cdot\nabla\xi(x)\,dx
  =
  \int\nabla\varphi_{\hT,W}(x)\cdot\nabla[\xi(-x_1,x_2)]\,dx.
\end{equation*}
Testing the periodic identity with \(\xi(-x_1,x_2)\) therefore shows that \(\varphi_{\hT,W}(-x_1,x_2)\) is again a mean-zero weak solution, and uniqueness gives \(\varphi_{\hT,W}(-x_1,x_2)=\varphi_{\hT,W}(x)\).
Hence \(\varphi_{\hT,W}\) is even in each coordinate, so \(\partial_1\varphi_{\hT,W}\) and \(\partial_2\varphi_{\hT,W}\) have the same parities as \(V_1\) and \(V_2\).

For \(\xi\in{\dot H^1}(\cX)\), let \(\xi^{\mathrm{ev}}(x_1,x_2)\coloneqq\xi(|x_1|,|x_2|)\) on \([-1,1]^2\), extended periodically; its partial derivatives also have the parities of \(V_1\) and \(V_2\).
Each term of \(\nabla\varphi_{\hT,W}\cdot\nabla\xi^{\mathrm{ev}}\) and of \(V\cdot\nabla\xi^{\mathrm{ev}}\) is a product of two factors with the same parity, so both integrands are even in each coordinate, and each integral over \(\hT_2^2\) is four times the integral over \(\cX=[0,1]^2\), where \(V=W\).
Testing the periodic identity with \(\xi^{\mathrm{ev}}\) and dividing by four gives \(\int_\cX\nabla\varphi_{\hT,W}\cdot\nabla\xi\,dx=\int_\cX W\cdot\nabla\xi\,dx\).
By evenness, \(\varphi_{\hT,W}\) also has mean zero on \(\cX\), so uniqueness gives \(\nabla\varphi_{\hT,W}|_\cX=\nabla\varphi_W\).
Therefore, using \eqref{eq:periodic-extension-estimate},
\begin{equation*}
  \|\nabla\varphi_W\|_{C^\beta(\cX)}
  \lesssim
  \|\nabla\varphi_{\hT,W}\|_{C^\beta(\hT_2^2)}
  \lesssim
  \|V\|_{C^\beta(\hT_2^2)}
  \lesssim
  \|W\|_{C^\beta(\cX)}.
\end{equation*}
\end{proof}

\Cref{lem:weighted-neumann-elliptic-inversion-bounds} bounds \(\widetilde{v}_s^\omega\), the velocity obtained by solving the weighted Neumann problem with weight \(\widetilde{p}_s^\omega=1+sg_\omega\).
\Cref{cor:weighted-neumann-problem-flow-pushforward,lem:weighted-neumann-problem-velocity-separation} then identify the transported density and give a lower bound on \(\|\widetilde{v}_s^\omega-\widetilde{v}_s^{\omega'}\|_{L^2}^2\).

\begin{lemma}[Uniform bounds for solutions of the weighted Neumann problem]
\label{lem:weighted-neumann-elliptic-inversion-bounds}
Choose once and for all a noninteger exponent $\bar\beta$ such that
\begin{equation*}
  \xsmooth \vee 1<\bar\beta<r_{\mathrm{wav}}-2.
\end{equation*}
The exponent is noninteger so that \Cref{lem:neumann-gradient-projection} applies with \(\beta=\bar\beta\).
For signs \(\omega_{j,k}\in\{-1,1\}\), indexed by \(j_0\le j\le J\) and \(k\in\cI_j^{\circ}\), we use the wavelet perturbations in \Cref{lem:wavelet-lower-bound-norms} to define
\begin{equation*}
  U_\omega
  =
  \sum_{j=j_0}^J
  \sum_{k\in\cI_j^{\circ}}
  \omega_{j,k}U_{j,k},
  \qquad
  g_\omega 
  =
  -\nabla\cdot U_\omega.
\end{equation*}
Fix sufficiently small \(0<\varepsilon_0<1/4\).
For \(s\) in an interval containing zero on which
$
  \|s g_\omega \|_{C^{\bar\beta}}
  \le
  \varepsilon_0,
$
we set
\begin{equation*}
  \widetilde{p}_s^{\omega}
  =
  1+s g_\omega 
\end{equation*}
and let \(\widetilde{\varphi}_s^{\omega}\in {\dot H^1}(\cX)\) be the mean-zero weak solution satisfying
\begin{equation}
  \int_\cX \widetilde{p}_s^\omega\nabla\widetilde{\varphi}_s^\omega\cdot\nabla\xi\,dx
  =
  \int_\cX U_\omega\cdot\nabla\xi\,dx
  \qquad
  \text{for every }\xi\in {\dot H^1}(\cX).
  \label{eq:weighted-neumann-problem-wavelet-construction}
\end{equation}
We set \(\widetilde{v}_s^{\omega}=\nabla\widetilde{\varphi}_s^{\omega}\).
The solution is unique and satisfies
\begin{equation}
  \|\widetilde{v}_s^{\omega}\|_{L^2}
  \lesssim
  \|U_\omega\|_{L^2},
  \qquad
  \|\widetilde{v}_s^{\omega}\|_{C^{\xsmooth}}
  \lesssim
  2^{\bar\beta J}\|\omega\|_{\ell^\infty}.
  \label{eq:weighted-neumann-problem-solution-bounds}
\end{equation}
Moreover, for \(s,s'\) in this interval,
\begin{equation}
  \|\widetilde{v}_s^\omega-\widetilde{v}_{s'}^\omega\|_{C^{\bar\beta}}
  \lesssim
  |s-s'|
  \|g_\omega\|_{C^{\bar\beta}}
  \|U_\omega\|_{C^{\bar\beta}}.
  \label{eq:weighted-neumann-problem-lipschitz-in-s}
\end{equation}
\end{lemma}

For every admissible \(s\), the second bound in \eqref{eq:weighted-neumann-problem-solution-bounds} shows that \(\widetilde{v}_s^{\omega}\) is Lipschitz in space.
In the proof of \Cref{cor:weighted-neumann-problem-flow-pushforward}, we use integration by parts in \eqref{eq:weighted-neumann-problem-wavelet-construction} to show that \(\widetilde{\varphi}_s^\omega\) satisfies the homogeneous Neumann boundary condition.
We can therefore identify both the flow generated by \(\widetilde{v}_s^{\omega}\) and the density curve transported by that flow.

\begin{corollary}[Flow and pushforward for the weighted Neumann problem]
\label{cor:weighted-neumann-problem-flow-pushforward}
Under the setup and assumptions of \Cref{lem:weighted-neumann-elliptic-inversion-bounds}, the ODE
\begin{equation*}
  \partial_s\widetilde{F}_s^{\omega}(x)
  =
  \widetilde{v}_s^{\omega}(\widetilde{F}_s^{\omega}(x)),
  \qquad
  \widetilde{F}_0^{\omega}(x)=x,
\end{equation*}
has a classical flow that leaves \(\cX\) invariant, and
\begin{equation}
  \widetilde{p}_s^{\omega}\,dx
  =
  (\widetilde{F}_s^{\omega})_\#dx.
  \label{eq:weighted-neumann-problem-pushforward}
\end{equation}
\end{corollary}

Having identified the transported density curve, we next quantify how a change in the sign array changes its velocity.

\begin{lemma}[Velocity separation for the weighted Neumann problem]
\label{lem:weighted-neumann-problem-velocity-separation}
Let the objects satisfy the setup of \Cref{lem:weighted-neumann-elliptic-inversion-bounds}.
For two sign arrays \(\omega,\omega'\), suppose that
\begin{equation*}
  \abs{s}(
    \|g_\omega \|_{C^{\bar\beta}}
    \vee
    \|g_{\omega'}\|_{C^{\bar\beta}}
    \vee
    2^{2J}\sqrt J
  )
  \le
  \varepsilon_0.
\end{equation*}
Then
\begin{equation}
  \|\widetilde{v}_s^{\omega}-\widetilde{v}_s^{\omega'}\|_{L^2}^2
  \gtrsim
  \sum_{j=j_0}^J
  2^{-2j}
  d_H(\omega_{j,\cdot},\omega'_{j,\cdot}).
  \label{eq:weighted-neumann-problem-velocity-separation}
\end{equation}
\end{lemma}

\subsubsection[Proofs of the weighted-Neumann results]{Proofs for \texorpdfstring{\Cref{lem:weighted-neumann-elliptic-inversion-bounds,cor:weighted-neumann-problem-flow-pushforward,lem:weighted-neumann-problem-velocity-separation}}{\ref*{lem:weighted-neumann-elliptic-inversion-bounds}, \ref*{cor:weighted-neumann-problem-flow-pushforward}, \ref*{lem:weighted-neumann-problem-velocity-separation}}}
\label{ss:deferred-weighted-neumann-proofs}

\begin{proof}[Proof of \Cref{lem:weighted-neumann-elliptic-inversion-bounds}]
Since \(\widetilde{p}_s^\omega\ge1-\varepsilon_0>0\), the quadratic form is coercive on \({\dot H^1}(\cX)\).
Lax--Milgram therefore gives a unique mean-zero solution \(\widetilde{\varphi}_s^\omega\).
Testing \eqref{eq:weighted-neumann-problem-wavelet-construction} with \(\widetilde{\varphi}_s^{\omega}\) gives
\begin{equation*}
  (1-\varepsilon_0)
  \|\widetilde{v}_s^{\omega}\|_{L^2}^2
  \le
  \int_\cX \widetilde{p}_s^{\omega}\norm{\widetilde{v}_s^{\omega}}_2^2\,dx
  =
  \int_\cX U_\omega\cdot \widetilde{v}_s^{\omega}\,dx,
\end{equation*}
and hence the first bound in \eqref{eq:weighted-neumann-problem-solution-bounds}.

\paragraph{Fixed-point form}
For \(u\in L^2(\cX;\R^2)\), we set \(\mathsf K_\omega u\coloneqq\nabla\varphi_{g_\omega u}\), with \(\varphi_W\) as in \Cref{lem:neumann-gradient-projection}.
Substituting \(\widetilde{p}_s^\omega=1+sg_\omega\) in \eqref{eq:weighted-neumann-problem-wavelet-construction} and using the identity defining \(\varphi_{g_\omega\nabla\widetilde{\varphi}_s^\omega}\) gives
\begin{equation*}
  \int_\cX
  \left(\nabla\widetilde{\varphi}_s^\omega
    +s\nabla\varphi_{g_\omega\nabla\widetilde{\varphi}_s^\omega}-U_\omega\right)
  \cdot\nabla\xi\,dx=0
  \qquad\text{for every }\xi\in{\dot H^1}(\cX).
\end{equation*}
Since \(U_\omega=\nabla\sum_{j,k}\omega_{j,k}\varphi_{j,k}\), the field in parentheses is a gradient; testing with its mean-zero potential shows that it vanishes.
Thus \eqref{eq:weighted-neumann-problem-wavelet-construction} is equivalent to
\begin{equation}
  (\id+s\mathsf K_\omega)\widetilde{v}_s^\omega
  =
  U_\omega.
  \label{eq:weighted-neumann-fixed-point}
\end{equation}

\paragraph{H\"older bound}
The cells \(B_{j,k}^{\mathrm{cell}}\) lie in \(\cX_0=(1/4,3/4)^d\) by \Cref{ss:localized-wavelet-perturbations}; since \(r_\partial<1/4\) in \Cref{lem:neumann-gradient-projection}, we have \(\cX_0\cap\cC_\partial=\varnothing\).
Thus, for \(u\in C^{\bar\beta}(\cX;\R^2)\), the product \(g_\omega u\) vanishes on \(\cC_\partial\), because \(g_\omega\) is supported in the union of these cells, and \Cref{lem:neumann-gradient-projection} together with the H\"older product bound gives
\begin{equation}
  \|\mathsf K_\omega u\|_{C^{\bar\beta}}
  \lesssim
  \|g_\omega u\|_{C^{\bar\beta}}
  \lesssim
  \|g_\omega \|_{C^{\bar\beta}}
  \|u\|_{C^{\bar\beta}}.
  \label{eq:weighted-neumann-problem-operator-bound}
\end{equation}
Thus \(\mathsf K_\omega\) is a bounded linear operator on \(C^{\bar\beta}(\cX;\R^2)\).
After decreasing \(\varepsilon_0\), the assumption \(\|s g_\omega \|_{C^{\bar\beta}}\le\varepsilon_0\) gives
\begin{equation}
  \|s\mathsf K_\omega u\|_{C^{\bar\beta}}
  \le
  \frac12\|u\|_{C^{\bar\beta}}
  \label{eq:weighted-neumann-problem-operator-bound-contraction}
\end{equation}
for every \(u\in C^{\bar\beta}(\cX;\R^2)\).
The contraction bound implies that \(\id +s\mathsf K_\omega\) is invertible on \(C^{\bar\beta}(\cX;\R^2)\) with \(\|(\id +s\mathsf K_\omega)^{-1}u\|_{C^{\bar\beta}}\le2\|u\|_{C^{\bar\beta}}\).
Set \(\widetilde{u}_s\coloneqq(\id+s\mathsf K_\omega)^{-1}U_\omega\in C^{\bar\beta}\).
The identity \(\widetilde{u}_s=U_\omega-s\mathsf K_\omega \widetilde{u}_s\) shows that \(\widetilde{u}_s\) is a gradient, so \eqref{eq:weighted-neumann-fixed-point} implies that it satisfies \eqref{eq:weighted-neumann-problem-wavelet-construction}.
Uniqueness therefore identifies \(\widetilde{u}_s\) with \(\widetilde{v}_s^\omega\):
\begin{equation*}
  \widetilde{v}_s^\omega
  =
  (\id +s\mathsf K_\omega)^{-1}U_\omega.
\end{equation*}
Consequently,
\begin{equation*}
  \|\widetilde{v}_s^{\omega}\|_{C^{\xsmooth}}
  \lesssim
  \|\widetilde{v}_s^{\omega}\|_{C^{\bar\beta}}
  \lesssim
  \|U_\omega\|_{C^{\bar\beta}},
\end{equation*}
and \Cref{lem:wavelet-lower-bound-norms} proves the second bound in \eqref{eq:weighted-neumann-problem-solution-bounds}.

\paragraph{Lipschitz dependence on \(s\)}
For \(s\), \(s'\) in the admissible interval, subtracting \eqref{eq:weighted-neumann-fixed-point} at these two parameters gives
\begin{equation*}
  \widetilde{v}_s^\omega-\widetilde{v}_{s'}^\omega
  =
  -s\mathsf K_\omega(\widetilde{v}_s^\omega-\widetilde{v}_{s'}^\omega)
  +
  (s'-s)\mathsf K_\omega \widetilde{v}_{s'}^\omega.
\end{equation*}
The triangle inequality and the contraction bound \eqref{eq:weighted-neumann-problem-operator-bound-contraction} yield
\begin{equation*}
  \|\widetilde{v}_s^\omega-\widetilde{v}_{s'}^\omega\|_{C^{\bar\beta}}
  \le \frac{1}{2}\|\widetilde{v}_s^\omega-\widetilde{v}_{s'}^\omega\|_{C^{\bar\beta}}
  +|s-s'|\,\|\mathsf K_\omega \widetilde{v}_{s'}^\omega\|_{C^{\bar\beta}}.
\end{equation*}
By \eqref{eq:weighted-neumann-fixed-point}, \(\widetilde{v}_{s'}^\omega=(\id+s'\mathsf K_\omega)^{-1}U_\omega\), and \eqref{eq:weighted-neumann-problem-operator-bound-contraction} bounds the inverse operator norm by \(2\); hence \(\|\widetilde{v}_{s'}^\omega\|_{C^{\bar\beta}}\le2\|U_\omega\|_{C^{\bar\beta}}\).
After rearranging, this inequality and \eqref{eq:weighted-neumann-problem-operator-bound} prove \eqref{eq:weighted-neumann-problem-lipschitz-in-s}.
\end{proof}

\begin{proof}[Proof of \Cref{cor:weighted-neumann-problem-flow-pushforward}]
Since \(\bar\beta>1\), the embedding \(C^{\bar\beta}\subset C^{0,1}\) and \eqref{eq:weighted-neumann-problem-lipschitz-in-s} prove that \(s\mapsto \widetilde{v}_s^\omega\) is locally Lipschitz in \(C^{0,1}\).
Integration by parts in \eqref{eq:weighted-neumann-problem-wavelet-construction} gives the boundary condition \(\widetilde{p}_s^\omega \widetilde{v}_s^\omega\cdot\nu=U_\omega\cdot\nu=0\) on every face, since \(U_\omega\) vanishes near \(\partial\cX\).
Because \(\widetilde{p}_s^\omega\ge1-\varepsilon_0>0\), \(\widetilde{v}_s^\omega\cdot\nu=0\) on each face, with the coordinate-wise tangency extending to the corners by continuity.
This tangency and the \(C^{0,1}\)-continuity in \(s\) give a unique parameter flow that preserves the cube.

Because \(\partial_s \widetilde{p}_s^\omega=g_\omega=-\nabla\cdot U_\omega\) and \(U_\omega\) vanishes near \(\partial\cX\), integration by parts and \eqref{eq:weighted-neumann-problem-wavelet-construction} give, for every \(\xi\in{\dot H^1}(\cX)\),
\begin{equation*}
  \int_\cX \partial_s \widetilde{p}_s^{\omega}\xi\,dx
  =
  \int_\cX U_\omega\cdot\nabla\xi\,dx
  =
  \int_\cX \widetilde{p}_s^{\omega} \widetilde{v}_s^{\omega}\cdot\nabla\xi\,dx.
\end{equation*}
Thus \(\widetilde{p}_s^\omega\) solves the continuity equation in the weak sense:
\begin{equation*}
  \partial_s \widetilde{p}_s^{\omega}
  +
  \nabla\cdot(\widetilde{p}_s^{\omega} \widetilde{v}_s^{\omega})
  =
  0,
  \qquad
  \widetilde{p}_0^{\omega}=1.
\end{equation*}
Uniqueness for the continuity equation with a spatially Lipschitz velocity proves \eqref{eq:weighted-neumann-problem-pushforward}.
\end{proof}

\begin{proof}[Proof of \Cref{lem:weighted-neumann-problem-velocity-separation}]
We write
\begin{equation*}
  \mathsf D \widetilde{v}_s
  \coloneqq
  \widetilde{v}_s^\omega-\widetilde{v}_s^{\omega'},
  \qquad
  \mathsf D U
  \coloneqq
  U_\omega-U_{\omega'},
  \qquad
  \mathsf D g
  \coloneqq
  g_\omega - g_{\omega'}.
\end{equation*}
Since \(\mathsf D U\) is a gradient field, we choose \(\Phi\in {\dot H^1}(\cX)\) such that \(\nabla\Phi=\mathsf D U\).
Subtracting \eqref{eq:weighted-neumann-problem-wavelet-construction} for \(\omega'\) from that for \(\omega\), using \(\widetilde{p}_s^\omega-\widetilde{p}_s^{\omega'}=s\,\mathsf D g\), while retaining \(\widetilde{p}_s^\omega\) on the left gives
\begin{equation*}
  \int_\cX
  \widetilde{p}_s^\omega\mathsf D \widetilde{v}_s\cdot\nabla\xi\,dx
  =
  \int_\cX \mathsf D U\cdot\nabla\xi\,dx
  -
  s\int_\cX \mathsf D g\,\widetilde{v}_s^{\omega'}\cdot\nabla\xi\,dx.
\end{equation*}
Taking \(\xi=\Phi\) yields
\begin{equation*}
  \int_\cX \widetilde{p}_s^\omega\mathsf D \widetilde{v}_s\cdot\mathsf D U\,dx
  =
  \|\mathsf D U\|_{L^2}^2
  -
  s\int_\cX \mathsf D g\,\widetilde{v}_s^{\omega'}\cdot\mathsf D U\,dx.
\end{equation*}
Since \(\|\widetilde{p}_s^\omega\|_\infty\le1+\varepsilon_0\),
\begin{equation*}
  (1+\varepsilon_0)
  \|\mathsf D \widetilde{v}_s\|_{L^2}
  \|\mathsf D U\|_{L^2}
  \ge
  \|\mathsf D U\|_{L^2}^2
  -
  |s|
  \|\mathsf D g\|_\infty
  \|\widetilde{v}_s^{\omega'}\|_{L^2}
  \|\mathsf D U\|_{L^2}.
\end{equation*}
The first bound in \eqref{eq:weighted-neumann-problem-solution-bounds} and the multilevel bounds of \Cref{lem:wavelet-lower-bound-norms}, applied to the coefficients \(\omega'\) and \(\omega-\omega'\), give
\begin{equation*}
  \|\widetilde{v}_s^{\omega'}\|_{L^2}
  \lesssim
  \sqrt J,
  \qquad
  \|\mathsf D g\|_{L^\infty}
  \lesssim
  2^{2J}\|\mathsf D U\|_{L^2}.
\end{equation*}
If \(\mathsf D U=0\), the desired conclusion is immediate.
Otherwise, dividing by \(\|\mathsf D U\|_{L^2}\) gives
\begin{equation*}
  \|\mathsf D \widetilde{v}_s\|_{L^2}
  \ge
  \frac{1-C|s|2^{2J}\sqrt J}{1+\varepsilon_0}
  \|\mathsf D U\|_{L^2}.
\end{equation*}
Here \(C\) is the product of the fixed constants in the two preceding norm bounds, independent of \(s\), \(J\), \(\omega\), and \(\omega'\).
Since \(\varepsilon_0\) is sufficiently small, we may assume \(C\varepsilon_0\le1/2\); then the hypothesis \(|s|2^{2J}\sqrt J\le\varepsilon_0\) gives \(\|\mathsf D \widetilde{v}_s\|_{L^2}\gtrsim\|\mathsf D U\|_{L^2}\).
The multilevel \(L^2\)-equivalence in \Cref{lem:wavelet-lower-bound-norms} proves \eqref{eq:weighted-neumann-problem-velocity-separation}.
\end{proof}

\subsubsection{A multiscale hypercube in dimension two}
\label{ss:critical-multiscale-hypercube}

In dimension two, the separation in \Cref{prop:time-localized-single-scale-hypercube} comes from a single resolution, so this construction does not recover the logarithmic factor in the upper bound.
In \Cref{lem:critical-multiscale-snapshot-hypercube}, the perturbation uses all wavelet levels up to \(J\).
Adding the contributions to the separation from these levels gives the logarithmic factor.

\begin{lemma}[A multiscale hypercube for snapshots in dimension two]
\label{lem:critical-multiscale-snapshot-hypercube}
Let \(d=2\), \(\xsmooth\ge1\), and \(0<\tsmooth\le\xsmooth\).
Take the fixed constant \(c_{\mathrm{grid}}>0\) from \Cref{cor:single-scale-snapshot-kl-bound}, and let \(h\ge c_{\mathrm{grid}} M^{-1}\) be sufficiently small.
Choose a noninteger exponent \(\bar\beta\) and a constant \(\mu\) such that
\begin{equation*}
  \xsmooth \vee 1
  <
  \bar\beta
  <
  r_{\mathrm{wav}}-2,
  \qquad
  0
  <
  \mu
  <
  \frac{\tsmooth}{\bar\beta}.
\end{equation*}
Set
\begin{equation*}
  2^J \asymp h^{-\mu},
  \qquad
  A
  =
  c_A \frac{h^{\tsmooth}}{\sqrt J},
\end{equation*}
where \(0<c_A\le c_A^*\) for a sufficiently small fixed constant \(c_A^*>0\), with the smallness threshold on \(h\) uniform over \(0<c_A\le c_A^*\).
Choose \(D_h\asymp h^{-1}\) centers \(t_1,\ldots,t_{D_h}\), and define the disjoint temporal blocks \(I_\ell\coloneqq(t_\ell-h,t_\ell+h)\) for \(1\le\ell\le D_h\), whose closures lie in \((0,1)\), with at most one block active at each time.
Set the temporal bump functions \(\zeta_\ell\) by
\begin{equation*}
  \zeta_\ell(t)
  =
  A h
  \zeta^\circ\!\left(\frac{t-t_\ell}{h}\right).
\end{equation*}
We define the multiscale coordinate set
\begin{equation*}
  \cB_{\le J}
  =
  \{
    (\ell,j,k)
    \,|\,
    1 \le \ell \le D_h,
    j_0 \le j \le J,
    k \in \cI_j^{\circ}
  \}.
\end{equation*}
For \(\omega=(\omega_b)_{b\in\cB_{\le J}}\in\{-1,1\}^{\cB_{\le J}}\), we write \(\omega_\ell=(\omega_{\ell,j,k})_{j_0\le j\le J,\,k\in\cI_j^{\circ}}\) and set
\begin{equation*}
  U_{\omega_\ell}
  =
  \sum_{j=j_0}^J
  \sum_{k\in\cI_j^{\circ}}
  \omega_{\ell,j,k}U_{j,k},
  \qquad
  g_{\omega_\ell}
  =
  -\nabla\cdot U_{\omega_\ell}
  =
  \sum_{j=j_0}^J
  \sum_{k\in\cI_j^{\circ}}
  \omega_{\ell,j,k}g_{j,k}.
\end{equation*}
Here \(U_{j,k}\) and \(g_{j,k}\) are the localized velocity and density perturbations from \Cref{lem:wavelet-lower-bound-norms}.
For each \(\ell\), let \(\widetilde{p}_s^{\omega_\ell}\), \(\widetilde{v}_s^{\omega_\ell}\), \(\widetilde{F}_s^{\omega_\ell}\) be the solutions and flows of the weighted Neumann problem in \Cref{lem:weighted-neumann-elliptic-inversion-bounds,cor:weighted-neumann-problem-flow-pushforward}.
We define the parameter pair \(\theta^\omega\coloneqq(p_0^\omega,v^\omega)=(1,v^\omega)\), where
\begin{equation*}
  v_t^\omega
  =
  \begin{cases}
    \dot\zeta_\ell(t)\widetilde{v}_{\zeta_\ell(t)}^{\omega_\ell},
      & t\in I_\ell,\\
    0,
      & t\notin\bigcup_{\ell=1}^{D_h}I_\ell.
  \end{cases}
\end{equation*}
Then \(\theta^\omega\in\cP_{\xsmooth,\tsmooth}^{\mathrm{snap}}(L,p_-,p_+)\) uniformly in \(\omega\).
For \(b=(\ell,j,k)\in\cB_{\le J}\), let \(\omega^{(b)}\) differ from \(\omega\) only in bit \(b\).
Then
\begin{equation*}
  \KL(\Psnap{\theta^\omega}\,\|\,\Psnap{\theta^{\omega^{(b)}}})
  \lesssim
  M N h^3 A^2.
\end{equation*}
Moreover,
\begin{equation*}
  \rho^2(v^\omega,v^{\omega'})
  =
  \int_0^1
  \|v_t^\omega-v_t^{\omega'}\|_{L^2}^2\,dt
  \gtrsim
  A^2 h
  \sum_{\ell=1}^{D_h}
  \sum_{j=j_0}^J
  2^{-2j}
  d_H(\omega_{\ell,j,\cdot},\omega'_{\ell,j,\cdot}).
\end{equation*}
Thus the bit weights in the weighted Assouad lemma of \Cref{fact:standard-minimax-lower-bounds} are \(a_b^2\asymp A^2 h 2^{-2j}\) for \(b=(\ell,j,k)\in\cB_{\le J}\).
\end{lemma}

\begin{proof}[Proof of \Cref{lem:critical-multiscale-snapshot-hypercube}]
Consider \(\omega\in\{-1,1\}^{\cB_{\le J}}\).
\paragraph{Wavelet norms and scale relations}
We define, using \(\varphi_{j,k}\) from \Cref{lem:wavelet-lower-bound-norms},
\begin{equation*}
  \varphi_{\omega_\ell}
  \coloneqq
  \sum_{j=j_0}^J
  \sum_{k\in\cI_j^{\circ}}
  \omega_{\ell,j,k}\varphi_{j,k}.
\end{equation*}
Then \(U_{\omega_\ell}=\nabla\varphi_{\omega_\ell}\) and \(g_{\omega_\ell}=-\Delta\varphi_{\omega_\ell}\).
Integration by parts and the definition of the dual norm give
\begin{equation*}
  \|g_{\omega_\ell}\|_{{\dot H^{-1}}}
  =
  \sup_{\substack{\xi\in {\dot H^1}(\cX)\\\|\nabla\xi\|_{L^2}\le1}}
  \left|
    \int_\cX\nabla\varphi_{\omega_\ell}\cdot\nabla\xi\,dx
  \right|
  =
  \|U_{\omega_\ell}\|_{L^2}.
\end{equation*}
The supremum is at most \(\|U_{\omega_\ell}\|_{L^2}\) by Cauchy--Schwarz, and this value is attained by the mean-zero version of \(\varphi_{\omega_\ell}\), divided by \(\|U_{\omega_\ell}\|_{L^2}\), as the unit-norm test function.
Therefore, \Cref{lem:wavelet-lower-bound-norms} gives, with constants uniform in \(J\), \(\ell\), and \(\omega\),
\begin{equation}
  \|g_{\omega_\ell}\|_{{\dot H^{-1}}}
  =
  \|U_{\omega_\ell}\|_{L^2}
  \asymp
  \sqrt J,
  \qquad
  \|g_{\omega_\ell}\|_{C^{\bar\beta}}
  \lesssim
  2^{(\bar\beta+1)J}.
  \label{eq:snapshot-multiscale-wavelet-bounds}
\end{equation}
Since \(A=c_Ah^{\tsmooth}/\sqrt J\) and \(2^J\asymp h^{-\mu}\), the four scales used below satisfy
\begin{equation}
  \begin{aligned}
    A h^{-\tsmooth}\sqrt J
    &=
    c_A,
    \\
    A h 2^{(\bar\beta+1)J}
    &\lesssim
    c_A\frac{h^{1+\tsmooth-\mu(\bar\beta+1)}}{\sqrt J}
    =
    o(1),
    \\
    A 2^{\bar\beta J}
    &\lesssim
    c_A\frac{h^{\tsmooth-\mu\bar\beta}}{\sqrt J}
    =
    o(1),
    \\
    A h 2^{2J}\sqrt J
    &\lesssim
    c_A h^{1+\tsmooth-2\mu}
    =
    o(1).
  \end{aligned}
  \label{eq:snapshot-multiscale-scale-relations}
\end{equation}
The last three bounds are $o(1)$ because their three exponents \(1+\tsmooth-\mu(\bar\beta+1)\), \(\tsmooth-\mu\bar\beta\), and \(1+\tsmooth-2\mu\) are positive.
This is because \(\bar\beta>\xsmooth\vee1\ge\tsmooth\vee1\) and \(\mu<\tsmooth/\bar\beta\) give \(\mu\bar\beta<\tsmooth\) and \(\mu<\tsmooth\wedge1\le(1+\tsmooth)/2\); in particular, \(1+\tsmooth-\mu(\bar\beta+1)=(\tsmooth-\mu\bar\beta)+(1-\mu)>0\).

\paragraph{Well-definedness of marginals}
On \(I_\ell\), we have \(p_t^\omega=\widetilde{p}_{\zeta_\ell(t)}^{\omega_\ell}\).
Since at most one temporal block is active at each time, the associated marginal density and flow are
\begin{equation*}
  p_t^\omega
  =
  1+
  \sum_{\ell=1}^{D_h}\zeta_\ell(t)g_{\omega_\ell},
  \qquad
  F_t^\omega
  =
  \begin{cases}
    \widetilde{F}_{\zeta_\ell(t)}^{\omega_\ell},
      & t\in I_\ell,\\
    \id,
      & t\notin\bigcup_{\ell=1}^{D_h}I_\ell.
  \end{cases}
\end{equation*}
Compact interior support and the divergence theorem give
\begin{equation*}
  \int_\cX g_{\omega_\ell}\,dx
  =
  -\int_\cX\nabla\cdot U_{\omega_\ell}\,dx
  =
  0,
\end{equation*}
so \(p_t^\omega\) has unit mass.

By \eqref{eq:snapshot-multiscale-wavelet-bounds}, \(|\zeta_\ell(t)|\lesssim A h\), and the second line of \eqref{eq:snapshot-multiscale-scale-relations},
\begin{equation}
  \|\zeta_\ell(t)g_{\omega_\ell}\|_{C^{\bar\beta}}
  \lesssim
  A h 2^{(\bar\beta+1)J}
  =
  o(1).
  \label{eq:snapshot-multiscale-coefficient-smallness}
\end{equation}
For sufficiently small \(h\), this norm is at most \(\varepsilon_0\).
The \(C^{\bar\beta}\)-bound also gives \(\|p^\omega-1\|_{L^\infty}=o(1)\), so the densities satisfy \(p_-\le p_t^\omega\le p_+\) for sufficiently small \(h\).
Hence \(\|s g_{\omega_\ell}\|_{C^{\bar\beta}}\le\varepsilon_0\) for every \(s\) in the range of \(\zeta_\ell\), which is an interval containing zero.
This is the hypothesis of \Cref{lem:weighted-neumann-elliptic-inversion-bounds}, so the lemma and \Cref{cor:weighted-neumann-problem-flow-pushforward} apply on every block.

\paragraph{Class membership}
By \eqref{eq:snapshot-multiscale-wavelet-bounds}, \Cref{lem:disjoint-support-banach-holder-gluing}, \(\|\dot\zeta_\ell\|_{C^{\tsmooth}}\lesssim Ah^{-\tsmooth}\), and the first line of \eqref{eq:snapshot-multiscale-scale-relations},
\begin{equation*}
  \|\partial_t p_\cdot^\omega\|_{C^{\tsmooth}([0,1];{\dot H^{-1}}(\cX))}
  \lesssim
  c_A.
\end{equation*}
Since \(\|\omega_\ell\|_{\ell^\infty}=1\), the second bound in \eqref{eq:weighted-neumann-problem-solution-bounds} gives
\begin{equation*}
  \|\widetilde{v}_{\zeta_\ell(t)}^{\omega_\ell}\|_{C^{\xsmooth}}
  \lesssim
  2^{\bar\beta J}.
\end{equation*}
Since \(|\dot\zeta_\ell|\lesssim A\), the third line of \eqref{eq:snapshot-multiscale-scale-relations} therefore gives
\begin{equation*}
  \sup_t\|v_t^\omega\|_{C^{\xsmooth}}
  \lesssim
  A 2^{\bar\beta J}
  =
  o(1).
\end{equation*}
Because \(\zeta_\ell\) vanishes near both endpoints of \(I_\ell\), the blockwise flow \(\widetilde{F}_{\zeta_\ell(t)}^{\omega_\ell}\) is the identity there, so we can join the flows by taking the identity outside the active blocks.
By \eqref{eq:weighted-neumann-problem-pushforward} and the chain rule, the resulting flow satisfies
\begin{equation*}
  \partial_tF_t^\omega(x)
  =
  v_t^\omega(F_t^\omega(x)),
  \qquad
  p_t^\omega\,dx
  =
  (F_t^\omega)_\#dx.
\end{equation*}
On \(I_\ell\), \eqref{eq:weighted-neumann-problem-wavelet-construction} gives, for every \(\xi\in {\dot H^1}(\cX)\),
\begin{equation*}
  \int_\cX \partial_t p_t^\omega\xi\,dx
  =
  \dot\zeta_\ell(t)\int_\cX U_{\omega_\ell}\cdot\nabla\xi\,dx
  =
  \int_\cX p_t^\omega v_t^\omega\cdot\nabla\xi\,dx.
\end{equation*}
Thus \(v^\omega\) is the tangent velocity field of \(p^\omega\).
We choose \(c_A\) and then \(h\) sufficiently small so that the \(C^{\tsmooth}(\dot H^{-1})\) bound on \(\partial_t p^\omega\), the density bounds, and the \(C^{\xsmooth}\) velocity bound above give all defining bounds of \(\cP_{\xsmooth,\tsmooth}^{\mathrm{snap}}(L,p_-,p_+)\) uniformly in \(\omega\).

\paragraph{KL divergence of adjacent hypotheses}
For \(b=(\ell,j,k)\in\cB_{\le J}\), let \(\omega^{(b)}\) differ from \(\omega\) only in bit \(b\).
Then
\begin{equation*}
  p_t^\omega-p_t^{\omega^{(b)}}
  =
  2\omega_{\ell,j,k}\zeta_\ell(t)g_{j,k}
\end{equation*}
on \(I_\ell\), and the two densities agree outside this block.
We apply \Cref{lem:density-l2-to-product-kl} with the density lower bound \(p_t^{\omega^{(b)}}\ge p_-\).
Using \(\|g_{j,k}\|_{L^2}\asymp1\) from \Cref{lem:wavelet-lower-bound-norms} and the bound \(|\zeta_\ell|\lesssim A h\) gives
\begin{equation*}
  \KL(\Psnap{\theta^\omega}\,\|\,\Psnap{\theta^{\omega^{(b)}}})
  \lesssim
  N\abs{\{i\,|\,\tau_i\in I_\ell\}}(A h)^2.
\end{equation*}
The condition \(h\ge c_{\mathrm{grid}}M^{-1}\) gives \(\abs{\{i\,|\,\tau_i\in I_\ell\}}\lesssim M h\), and hence
\begin{equation*}
  \KL(\Psnap{\theta^\omega}\,\|\,\Psnap{\theta^{\omega^{(b)}}})
  \lesssim
  M N h^3 A^2.
\end{equation*}

\paragraph{Velocity separation}
For \(s=\zeta_\ell(t)\), \eqref{eq:snapshot-multiscale-coefficient-smallness} for \(\omega_\ell\) and \(\omega_\ell'\), the last line of \eqref{eq:snapshot-multiscale-scale-relations}, and \(|\zeta_\ell(t)|\lesssim A h\) verify the condition of \Cref{lem:weighted-neumann-problem-velocity-separation}.
Therefore, for \(t\in I_\ell\), \eqref{eq:weighted-neumann-problem-velocity-separation} gives
\begin{equation*}
  \|v_t^\omega-v_t^{\omega'}\|_{L^2}^2
  =
  |\dot\zeta_\ell(t)|^2
  \|\widetilde{v}_{\zeta_\ell(t)}^{\omega_\ell}-\widetilde{v}_{\zeta_\ell(t)}^{\omega_\ell'}\|_{L^2}^2
  \gtrsim
  |\dot\zeta_\ell(t)|^2
  \sum_{j=j_0}^J
  2^{-2j}
  d_H(\omega_{\ell,j,\cdot},\omega'_{\ell,j,\cdot}).
\end{equation*}
Since the temporal blocks are disjoint and \(\int_{I_\ell}|\dot\zeta_\ell(t)|^2\,dt=A^2 h\) by \(\|\dot\zeta^\circ\|_{L^2(\R)}=1\), summing over \(\ell\) gives
\begin{equation*}
  \rho^2(v^\omega,v^{\omega'})
  \gtrsim
  A^2 h
  \sum_{\ell=1}^{D_h}
  \sum_{j=j_0}^J
  2^{-2j}
  d_H(\omega_{\ell,j,\cdot},\omega'_{\ell,j,\cdot}),
\end{equation*}
as claimed.
\end{proof}

\subsubsection{\texorpdfstring{Proof of the logarithmic lower bound for snapshots in dimension two}{Proof of the logarithmic lower bound for snapshots in dimension two}}
\label{ss:proof-snapshot-minimax-lower-bounds}

\begin{proof}[Proof of the logarithmic \(d=2\) term in \Cref{thm:snapshot-minimax-lower-bounds}]
Let \(d=2\).
Set
\begin{equation*}
  h_\star\coloneqq\left(\frac{\log(M N)}{M N}\right)^{1/(2\tsmooth+3)}.
\end{equation*}
If \(h_\star\ge c_{\mathrm{grid}}M^{-1}\), take \(h\asymp h_\star\) in \Cref{lem:critical-multiscale-snapshot-hypercube}.
Then \(J\asymp\log(1/h)\asymp\log(M N)\) and \(M N h^{2\tsmooth+3}\asymp\log(M N)\asymp J\).
Hence the adjacent KL bounds of \Cref{lem:critical-multiscale-snapshot-hypercube} satisfy
\begin{equation*}
  M N h^3 A^2=c_A^2\frac{M N h^{2\tsmooth+3}}{J}\lesssim c_A^2,
\end{equation*}
which is small after reducing \(c_A\).
The KL form of the weighted Assouad lemma in \Cref{fact:standard-minimax-lower-bounds} reduces the risk lower bound to a constant multiple of \(\sum_{b\in\cB_{\le J}}a_b^2\).
Since \(D_h\asymp h^{-1}\) and \(\lvert\cI_j^{\circ}\rvert\asymp2^{2j}\), this sum satisfies
\begin{align*}
  \sum_{b\in\cB_{\le J}}a_b^2
  &\asymp A^2 h D_h\sum_{j=j_0}^J2^{-2j}\lvert\cI_j^{\circ}\rvert\\
  &\asymp A^2J\\
  &\asymp h^{2\tsmooth}\\
  &\asymp\left(\frac{\log(M N)}{M N}\right)^{2\tsmooth/(2\tsmooth+3)}.
\end{align*}
If \(h_\star<c_{\mathrm{grid}}M^{-1}\), the target rate \(h_\star^{2\tsmooth}\) is at most a constant multiple of \(M^{-2\tsmooth}\), which \Cref{lem:temporal-two-point-construction} already gives as a lower bound.
\end{proof}

\section{Trajectory experiment: estimation and lower bounds}
\label{s:trajectory-experiment-details}

To bound the risk of the trajectory estimator, we first bound the error in differentiating the observed trajectories on the time grid.
We then bound the error in recovering the field from the resulting velocities at random particle locations.
\Cref{ss:trajectory-temporal-interpolation-differentiation,ss:stable-recovery-random-point-samples} establish these separately, and \Cref{ss:proof-trajectory-upper-bound} combines them.
Finally, \Cref{ss:trajectory-lower-bound} gives the matching lower bound by analyzing the trajectory observations for a wavelet hypercube at a single resolution.

\subsection{Temporal interpolation and differentiation}
\label{ss:trajectory-temporal-interpolation-differentiation}

\begin{lemma}[Grid interpolation and differentiation]
\label{lem:grid-interpolation-differentiation}
Let \(f\in C^{1+\tsmooth}([0,1];\R^d)\), where \(\tsmooth>0\), and suppose \(f\) is observed at
\begin{equation*}
  \tau_i
  =
  \frac{i-1}{M-1},
  \qquad
  i=1,\ldots,M.
\end{equation*}
Write \(m_T = \lceil 1+\tsmooth\rceil-1\) and assume \(M\ge m_T+1\).
There exist local-polynomial operators \(\mathsf I_t^M\) and \(\mathsf D_t^M\) producing
\begin{equation*}
  \widehat f(t)
  =
  \mathsf I_t^M(f(\tau_1),\ldots,f(\tau_M)),
  \qquad
  \widehat{\dot f}(t)
  =
  \mathsf D_t^M(f(\tau_1),\ldots,f(\tau_M)),
\end{equation*}
such that
\begin{equation*}
  \sup_{t\in[0,1]}\norm{\widehat f(t)-f(t)}_2
  \lesssim
  M^{-(1+\tsmooth)}\|f\|_{C^{1+\tsmooth}},
  \qquad
  \sup_{t\in[0,1]}\norm{\widehat{\dot f}(t)-\dot f(t)}_2
  \lesssim
  M^{-\tsmooth}\|f\|_{C^{1+\tsmooth}}.
\end{equation*}
\end{lemma}

\begin{proof}[Proof of \Cref{lem:grid-interpolation-differentiation}]
For \(t\in[0,1]\), let \(i_t\) be the first index of the block of \(m_T+1\) consecutive grid points containing \(t\), shifted inward near the boundary, and let \(s_t\) be the position of \(t\) in that block:
\begin{equation*}
  i_t
  \coloneqq
  1+\left((M-1-m_T) \wedge \lfloor(M-1)t\rfloor\right),
  \qquad
  s_t\coloneqq(M-1)t-(i_t-1)\in[0,m_T].
\end{equation*}
Let \(\ell_0,\ldots,\ell_{m_T}\) be the Lagrange basis polynomials for the reference nodes \(0,\ldots,m_T\).
For \(\boldsymbol y=(y_1,\ldots,y_M)\in(\R^d)^M\), we define
\begin{equation*}
  \mathsf I_t^M\boldsymbol y
  \coloneqq
  \sum_{q=0}^{m_T}\ell_q(s_t)y_{i_t+q},
  \qquad
  \mathsf D_t^M\boldsymbol y
  \coloneqq
  (M-1)\sum_{q=0}^{m_T}\dot\ell_q(s_t)y_{i_t+q}.
\end{equation*}
Because the reference polynomials are fixed and \(s_t\in[0,m_T]\), their weights satisfy, uniformly in \(t\) and \(M\),
\begin{equation}
  \sum_{q=0}^{m_T}|\ell_q(s_t)|\lesssim1,
  \qquad
  (M-1)\sum_{q=0}^{m_T}|\dot\ell_q(s_t)|\lesssim M.
  \label{eq:grid-differentiation-weight-bounds}
\end{equation}
Both operators reproduce, respectively, the value and derivative at \(t\) of every polynomial of degree at most \(m_T\); these are the moment identities of \Cref{lem:banach-polynomial-reproduction-bias}.
Apply \Cref{lem:banach-polynomial-reproduction-bias} with \(V=\R^d\), \(\beta=1+\tsmooth\), so that \(m=m_T\), and \(h=(M-1)^{-1}\).
For \(\mathsf I_t^M\), take \(r=0\) and \(\lambda_{i_t+q,0}(t)=\ell_q(s_t)\); for \(\mathsf D_t^M\), take \(r=1\) and \(\lambda_{i_t+q,1}(t)=(M-1)\dot\ell_q(s_t)\), for \(0\le q\le m_T\), with all other weights zero.
All selected nodes are within \(m_T h\) of \(t\), and \eqref{eq:grid-differentiation-weight-bounds} gives the required \(\ell^1\) bounds on the weights.
Applying \eqref{eq:banach-polynomial-reproduction-bias} and using \(M-1\asymp M\) yields the stated rates for interpolation and differentiation.
\end{proof}

\subsection{Stable recovery from random point samples}
\label{ss:stable-recovery-random-point-samples}

We next study how the distance to the nearest site affects recovery of the velocity field.
We first bound the error for fixed sites in terms of this distance and the errors in the labels.
When the sites are sampled independently from a density bounded below, we also bound the integrated moments of this distance.

\begin{lemma}[Stable recovery from \(C^\beta\) point samples]
\label{lem:stable-recovery-from-point-samples}
Fix \(N\in\mathbb N\) and \(\beta\ge1\).
For \(\boldsymbol x=(x_1,\ldots,x_N)\in\cX^N\), we define
\begin{equation*}
  d_{\boldsymbol x}(y)
  =
  \min_{1\le r\le N}\|y-x_{r}\|_2.
\end{equation*}
For each \(\boldsymbol x\), there is a map \(\mathsf R_{\boldsymbol x}\colon(\R^d)^N\to L^2(\cX;\R^d)\) such that \((\boldsymbol x,\boldsymbol z)\mapsto\mathsf R_{\boldsymbol x}\boldsymbol z\) is jointly Borel measurable into \(L^2(\cX;\R^d)\) and satisfies the following property.
For every \(f\in C^\beta(\cX;\R^d)\) and label array \(\boldsymbol z=(z_1,\ldots,z_N)\),
\begin{equation}
  \left\|
    \mathsf R_{\boldsymbol x}\boldsymbol z
    -
    f
  \right\|_{L^2}
  \lesssim
  \|d_{\boldsymbol x}\|_{L^{2\beta}}^\beta
  \|f\|_{C^\beta}
  +
  \max_{r}\|z_r-f(x_r)\|_2.
  \label{eq:stable-point-sample-recovery}
\end{equation}
The constants are independent of \(N\) and \(\boldsymbol x\).
\end{lemma}

When the sites are random, \Cref{lem:integrated-nearest-site-distance-moment} bounds the integrated moment of the distance to the nearest site.

\begin{lemma}[Integrated moment of the distance to the nearest site]
\label{lem:integrated-nearest-site-distance-moment}
Let \(X^1,\ldots,X^N\) be independent samples on \(\cX\) from a density bounded below by a positive constant, let \(\boldsymbol X_N=(X^1,\ldots,X^N)\), and set
\begin{equation*}
  d_{\boldsymbol X_N}(x)=\min_{1\le r\le N}\|x-X^{r}\|_2.
\end{equation*}
Then, for every \(\beta>0\),
\begin{equation*}
  \E\|d_{\boldsymbol X_N}\|_{L^{2\beta}(\cX)}^{2\beta}
  \lesssim
  N^{-2\beta/d}.
\end{equation*}
\end{lemma}

\subsection[Proofs of the point-sample recovery results]{Proofs for \texorpdfstring{\Cref{lem:stable-recovery-from-point-samples,lem:integrated-nearest-site-distance-moment}}{\ref*{lem:stable-recovery-from-point-samples}, \ref*{lem:integrated-nearest-site-distance-moment}}}
\label{ss:deferred-random-point-recovery-proofs}

\begin{proof}[Proof of \Cref{lem:stable-recovery-from-point-samples}]
We write \(e_r=z_r-f(x_r)\) for the label errors.
For \(\beta=1\) and \(y\in\cX\), let \(r\) be the smallest index of a site nearest to \(y\), and set \((\mathsf R_{\boldsymbol x}\boldsymbol z)(y)=z_r\).
For any fixed index, the pairs in \(\cX^N\times\cX\) for which the rule selects that index form a Borel set.
Hence \((\boldsymbol x,\boldsymbol z)\mapsto\mathsf R_{\boldsymbol x}\boldsymbol z\) is jointly Borel measurable into \(L^2(\cX;\R^d)\).
Then the identity \(z_r-f(y)=e_r+f(x_r)-f(y)\) gives
\begin{equation*}
  \|z_r-f(y)\|_2
  \le\|e_r\|_2+\operatorname{Lip}(f)d_{\boldsymbol x}(y)
  \lesssim\max_j\|e_j\|_2+\|f\|_{C^1}d_{\boldsymbol x}(y).
\end{equation*}
Since \(\vol(\cX)=1\), taking the \(L^2\)-norm gives \eqref{eq:stable-point-sample-recovery} with \(\beta=1\).

Now let \(\beta>1\).
For noninteger \(\beta\), apply \citet[Theorem~4.1]{KriegSonnleitner2024} with source exponent \(p=\infty\), target exponent \(q=2\), and smoothness \(s=\beta\).
In their notation, the exponent for the distance to the nearest site is then \(\gamma=s(1/q-1/p)^{-1}=2\beta\).
For integer \(\beta\), our convention gives \(C^\beta=C^{\beta-1,1}\), whose elements have bounded weak derivatives through order \(\beta\); this is the Sobolev class to which \citet[Theorem~0.1]{KriegSonnleitner2024} applies, and we use that theorem instead.
In both cases, their equation~(2.8) and \citet[Lemma~1.7]{KriegSonnleitner2024} give, for every tuple \(\boldsymbol x'=(x_1',\ldots,x_N')\) of pairwise distinct interior sites, a linear recovery operator \(\mathsf A_{\boldsymbol x'}\colon\R^N\to L^2(\cX)\) that maps the values of a scalar function at these sites to an approximation of that function.
We extend it to vector-valued labels coordinatewise, keeping the same notation: for \(\boldsymbol z=(z_1,\ldots,z_N)\in(\R^d)^N\), with \(z_{r,j}\) the \(j\)th coordinate of \(z_r\), we define \(\mathsf A_{\boldsymbol x'}\boldsymbol z\in L^2(\cX;\R^d)\) by
\begin{equation*}
  (\mathsf A_{\boldsymbol x'}\boldsymbol z)_j
  \coloneqq
  \mathsf A_{\boldsymbol x'}(z_{1,j},\ldots,z_{N,j}),
  \qquad
  j=1,\ldots,d.
\end{equation*}
For a vector field \(f\), we write \(\boldsymbol f_{\boldsymbol x'}\coloneqq(f(x_1'),\ldots,f(x_N'))\).
Applying the scalar bounds of \citet{KriegSonnleitner2024} to each coordinate gives, uniformly in \(\boldsymbol x'\),
\begin{equation}
  \|\mathsf A_{\boldsymbol x'}\boldsymbol z\|_{L^2}
  \lesssim
  \max_r\|z_r\|_2,
  \qquad
  \left\|\mathsf A_{\boldsymbol x'}\boldsymbol f_{\boldsymbol x'}-f\right\|_{L^2}
  \lesssim
  \|d_{\boldsymbol x'}\|_{L^{2\beta}}^\beta\|f\|_{C^\beta}.
  \label{eq:krieg-sonnleitner-recovery-bounds}
\end{equation}

The construction in \citet[Proposition~2.4 and equation~(2.8)]{KriegSonnleitner2024} takes a point set in the open domain, as in their Theorem~0.1, so \(\mathsf A_{\boldsymbol x'}\) is defined only for pairwise distinct interior sites \(\boldsymbol x'\), whereas the sites \(x_r\) may coincide or lie on \(\partial\cX\).
We move each site \(x_r\) to a nearby site \(x_r'\) without changing its label \(z_r\).
To control how far we move the sites, we use
\begin{equation*}
  \delta_\beta(\boldsymbol x)=\frac12\left(1 \wedge \|d_{\boldsymbol x}\|_{L^{2\beta}}^\beta\right).
\end{equation*}
The function \(d_{\boldsymbol x}\) vanishes only on the finite set \(\{x_1,\ldots,x_N\}\), which has Lebesgue measure zero, so \(\|d_{\boldsymbol x}\|_{L^{2\beta}}>0\).
Since \(\boldsymbol x\mapsto\|d_{\boldsymbol x}\|_{L^{2\beta}}\) is continuous and strictly positive on the compact set \(\cX^N\), \(\delta_{\min}\coloneqq\min_{\boldsymbol x\in\cX^N}\delta_\beta(\boldsymbol x)>0\).
We cover \(\cX^N\) by finitely many open balls of radius \(\varepsilon\in(0,\delta_{\min})\) in \(\max_r\|x_r-u_r\|_2\) centered at tuples \(\boldsymbol u_1,\ldots,\boldsymbol u_K\) of pairwise distinct interior sites.
We fix a bounded linear recovery operator \(\mathsf A_{\boldsymbol u_m}\) satisfying \eqref{eq:krieg-sonnleitner-recovery-bounds} for each \(m\).
We take \(\boldsymbol x'\) to be the first \(\boldsymbol u_m\) within max-norm distance \(\varepsilon\) of \(\boldsymbol x\) and set \(\mathsf R_{\boldsymbol x}\boldsymbol z\coloneqq\mathsf A_{\boldsymbol x'}\boldsymbol z\).
This selection among finitely many centers is Borel measurable, so \((\boldsymbol x,\boldsymbol z)\mapsto\mathsf R_{\boldsymbol x}\boldsymbol z\) is jointly Borel measurable into \(L^2(\cX;\R^d)\).

Moving each site by less than \(\delta_\beta(\boldsymbol x)\) gives \(d_{\boldsymbol x'}\le d_{\boldsymbol x}+\delta_\beta(\boldsymbol x)\) and \(\|f(x_r)-f(x_r')\|_2\lesssim\norm{f}_{C^\beta}\,\delta_\beta(\boldsymbol x)\).
Since \(\beta\ge1\), \(\delta_\beta(\boldsymbol x)\le \|d_{\boldsymbol x}\|_{L^{2\beta}}\wedge\|d_{\boldsymbol x}\|_{L^{2\beta}}^\beta\), so these two bounds give
\begin{equation*}
  \|d_{\boldsymbol x'}\|_{L^{2\beta}}^\beta
  \lesssim
  \|d_{\boldsymbol x}\|_{L^{2\beta}}^\beta,
  \qquad
  \max_{r}\|f(x_{r})-f(x_{r}')\|_2
  \lesssim
  \|d_{\boldsymbol x}\|_{L^{2\beta}}^\beta\|f\|_{C^\beta}.
\end{equation*}
Since \(\mathsf A_{\boldsymbol x'}\) is linear, \(\mathsf R_{\boldsymbol x}\boldsymbol z-f=\mathsf A_{\boldsymbol x'}(\boldsymbol z-\boldsymbol f_{\boldsymbol x'})+(\mathsf A_{\boldsymbol x'}\boldsymbol f_{\boldsymbol x'}-f)\).
The first bound in \eqref{eq:krieg-sonnleitner-recovery-bounds} controls the first term by \(\max_r\|z_r-f(x_r')\|_2\), and the second bound controls the second term by \(\|d_{\boldsymbol x'}\|_{L^{2\beta}}^\beta\|f\|_{C^\beta}\).
Both quantities refer to the moved sites, and the preceding display converts them to the original sites:
\begin{equation*}
  \begin{aligned}
    \|\mathsf R_{\boldsymbol x}\boldsymbol z-f\|_{L^2}
    &\lesssim
    \max_r\|z_r-f(x_r')\|_2
    +\|d_{\boldsymbol x'}\|_{L^{2\beta}}^\beta\|f\|_{C^\beta}\\
    &\le
    \max_r\|z_r-f(x_r)\|_2
    +\max_r\|f(x_r)-f(x_r')\|_2
    +\|d_{\boldsymbol x'}\|_{L^{2\beta}}^\beta\|f\|_{C^\beta}\\
    &\lesssim
    \max_r\|z_r-f(x_r)\|_2
    +\|d_{\boldsymbol x}\|_{L^{2\beta}}^\beta\|f\|_{C^\beta},
  \end{aligned}
\end{equation*}
which is \eqref{eq:stable-point-sample-recovery}.
\end{proof}

\begin{proof}[Proof of \Cref{lem:integrated-nearest-site-distance-moment}]
Fix \(x\in\cX\) and \(0<r\le\operatorname{diam}(\cX)\).
Since \(\cX\) is a cube, \(\operatorname{vol}(B(x,r)\cap\cX)\gtrsim r^d\wedge1\), so the lower density bound gives \(\Pr\{X^1\in B(x,r)\}\ge c(r^d\wedge1)\) for a constant \(c>0\) depending only on \(d\) and that bound.
The event \(d_{\boldsymbol X_N}(x)>r\) means that no sample lies in \(B(x,r)\), so independence gives
\begin{equation*}
  \Pr\{d_{\boldsymbol X_N}(x)>r\}
  \le
  \bigl(1-c(r^d\wedge1)\bigr)^N
  \le
  \exp\!\left(-cN\left(r^d \wedge 1\right)\right).
\end{equation*}
We then have
\begin{equation*}
  \begin{aligned}
    \E d_{\boldsymbol X_N}(x)^{2\beta}
    &=
    2\beta\int_0^{\operatorname{diam}(\cX)}
    r^{2\beta-1}\Pr\{d_{\boldsymbol X_N}(x)>r\}\,dr\\
    &\le
    2\beta\int_0^1 r^{2\beta-1}e^{-cNr^d}\,dr
    +2\beta\int_1^{\operatorname{diam}(\cX)}r^{2\beta-1}e^{-cN}\,dr\\
    &\le
    2\beta N^{-2\beta/d}\int_0^\infty u^{2\beta-1}e^{-cu^d}\,du
    +\operatorname{diam}(\cX)^{2\beta}e^{-cN}
    \lesssim
    N^{-2\beta/d}.
  \end{aligned}
\end{equation*}
In the third line, substituting \(r=N^{-1/d}u\) in the first integral gives a bound of \(N^{-2\beta/d}\) times a finite constant.
In the second term, \(e^{-cN}\) decays faster than any inverse power of \(N\).
Tonelli's theorem gives
\begin{equation*}
  \E\|d_{\boldsymbol X_N}\|_{L^{2\beta}(\cX)}^{2\beta}
  =
  \int_\cX \E d_{\boldsymbol X_N}(x)^{2\beta}\,dx
  \lesssim
  N^{-2\beta/d}.
\end{equation*}
\end{proof}

\subsection{Trajectory upper bound}
\label{ss:proof-trajectory-upper-bound}

We now prove \Cref{thm:trajectory-estimator-risk-bound}.
At each time, \Cref{lem:stable-recovery-from-point-samples} bounds the estimation error in terms of the label errors and the distance to the nearest reconstructed position.
\Cref{lem:grid-interpolation-differentiation} bounds the label errors by \(M^{-\tsmooth}\).
By \Cref{lem:integrated-nearest-site-distance-moment}, the distance contributes a term of order at most \(N^{-2\xsmooth/d}\), up to the error in reconstructing the positions.

\begin{proof}[Proof of \Cref{thm:trajectory-estimator-risk-bound}]
Fix \(\theta\in\cP_{\xsmooth,\tsmooth}^{\mathrm{traj}}(L,p_-,p_+)\) and abbreviate \(\Etraj{\theta}\) as \(\E\) throughout the proof.
The reconstructed locations \(\widehat X_t^{r}\) and velocity labels \(\smash{\widehat{\dot X}}_t^{r}\) are defined in \eqref{eq:main-trajectory-local-polynomial-labels}, and the reconstructed design \(\widehat{\boldsymbol X}_t=(\widehat X_t^1,\ldots,\widehat X_t^N)\) and the estimator \(\widehat v_t^{\mathrm{traj}}\) in \Cref{ss:trajectory-upper-bound}.
By \Cref{lem:grid-interpolation-differentiation,lem:stable-recovery-from-point-samples}, \((t,\boldsymbol X_{M,N})\mapsto\widehat v_t^{\mathrm{traj}}\) is jointly Borel measurable into \(L^2(\cX)\) and uniformly bounded by \eqref{eq:stable-point-sample-recovery} and \eqref{eq:grid-differentiation-weight-bounds}, so \(\widehat v^{\mathrm{traj}}\) is a Borel measurable \(L^2([0,1]\times\cX;\R^d)\)-valued estimator.
We write \(\boldsymbol X_t=(X_t^1,\ldots,X_t^N)\) for the latent design and \(e_{r}(t)=\smash{\widehat{\dot X}}_t^{r}-v_t(\widehat X_t^{r})\) for the label errors.
Apply \eqref{eq:stable-point-sample-recovery} with \(f=v_t\) and \(\|v_t\|_{C^{\xsmooth}}\le L\) (\Cref{def:base-parameter-class}) to the labels in \eqref{eq:main-trajectory-local-polynomial-labels}.
For every \(t\in[0,1]\), this gives
\begin{equation}
  \|\widehat v_t^{\mathrm{traj}}-v_t\|_{L^2}^2
  \lesssim
  \|d_{\widehat{\boldsymbol X}_t}\|_{L^{2\xsmooth}}^{2\xsmooth}
  +
  \max_{r}\|e_{r}(t)\|_2^2.
  \label{eq:trajectory-recovery-reduction}
\end{equation}

We first bound the label error term in \eqref{eq:trajectory-recovery-reduction}.
Since \(F_0(x)=x\), the fundamental theorem of calculus gives \(\sup_t\|F_t(x)-x\|_2\le\sup_t\|\partial_tF_t(x)\|_2\).
The H\"older norm of \Cref{ss:holder-sobolev-norms} and \Cref{def:trajectory-parameter-class} therefore give, for every \(x\in\cX\),
\begin{equation}
  \|F_\cdot(x)-x\|_{C^{1+\tsmooth}([0,1];\R^d)}
  \le
  2\|\partial_t F_\cdot(x)\|_{C^{\tsmooth}([0,1];\R^d)}
  \le 2L.
  \label{eq:trajectory-displacement-holder-norm}
\end{equation}
By \eqref{eq:trajectory-displacement-holder-norm} and the boundedness of \(\cX\), each trajectory \(t\mapsto X_t^r=X_0^r+(F_t(X_0^r)-X_0^r)\) satisfies \(\sup_r\|X_\cdot^r\|_{C^{1+\tsmooth}([0,1];\R^d)}\lesssim1+L\).
Since \(X_t^{r}\in\cX\) and \(\operatorname{proj}_{\cX}\) is nonexpansive, \Cref{lem:grid-interpolation-differentiation} (valid for \(M\ge m_T+1\)) gives
\begin{equation}
  \max_{r}\|\widehat X_t^{r}-X_t^{r}\|_2
  \le
  \max_{r}\|\mathsf I_t^M(X_{\tau_1}^{r},\ldots,X_{\tau_M}^{r})-X_t^{r}\|_2
  \lesssim
  M^{-(1+\tsmooth)}.
  \label{eq:trajectory-location-reconstruction-error}
\end{equation}
Since \(v\) is continuous on \([0,1]\times\cX\) and uniformly Lipschitz in space, the flow ODE in \Cref{ss:compatibility-and-tangent-velocity} has a unique continuously differentiable solution from every starting point, so \(v_t(X_t^{r})=\dot F_t(X_0^{r})\) for every \(r\) and every \(t\in[0,1]\).
The differentiation bound in \Cref{lem:grid-interpolation-differentiation} gives
\begin{equation*}
  \max_{r}\|\smash{\widehat{\dot X}}_t^{r}-v_t(X_t^{r})\|_2
  =
  \max_{r}\|\smash{\widehat{\dot X}}_t^{r}-\dot F_t(X_0^{r})\|_2
  \lesssim
  M^{-\tsmooth}.
\end{equation*}
Because \(\xsmooth\ge1\), the \(C^{\xsmooth}\)-bound in \Cref{def:base-parameter-class} bounds \(\operatorname{Lip}(v_t)\) uniformly, and \eqref{eq:trajectory-location-reconstruction-error} gives
\begin{equation}
  \begin{aligned}
    \max_{r}\|e_r(t)\|_2
    &\le
    \max_{r}\|\smash{\widehat{\dot X}}_t^{r}-v_t(X_t^{r})\|_2
    +
    \operatorname{Lip}(v_t)\max_{r}\|\widehat X_t^{r}-X_t^{r}\|_2\\
    &\lesssim
    M^{-\tsmooth}+M^{-(1+\tsmooth)}
    \lesssim
    M^{-\tsmooth}.
  \end{aligned}
  \label{eq:trajectory-label-error}
\end{equation}

Next, we bound the contribution from the distance to the nearest site.
The latent sites \(X_t^1,\ldots,X_t^N\) are i.i.d. from \(P_t\), whose density satisfies \(p_t\ge \underline p\) by \Cref{lem:flow-propagates-density-bounds}.
Moving each site by at most \(\max_r\|\widehat X_t^r-X_t^r\|_2\) changes the distance to the nearest site by at most the same amount, so \eqref{eq:trajectory-location-reconstruction-error} gives \(d_{\widehat{\boldsymbol X}_t}\le d_{\boldsymbol X_t}+CM^{-(1+\tsmooth)}\) for a constant \(C\).
Consequently, \Cref{lem:integrated-nearest-site-distance-moment} and \eqref{eq:trajectory-location-reconstruction-error} give
\begin{equation}
  \E\|d_{\widehat{\boldsymbol X}_t}\|_{L^{2\xsmooth}}^{2\xsmooth}
  \lesssim
  \E\|d_{\boldsymbol X_t}\|_{L^{2\xsmooth}}^{2\xsmooth}
  +
  M^{-2\xsmooth(1+\tsmooth)}
  \lesssim
  N^{-2\xsmooth/d}
  +
  M^{-2\xsmooth(1+\tsmooth)}.
  \label{eq:trajectory-random-design-bound}
\end{equation}

For each realization, \eqref{eq:trajectory-label-error} holds for every \(t\in[0,1]\).
Integrating \eqref{eq:trajectory-recovery-reduction} over \(t\in[0,1]\), taking expectations, and applying Tonelli's theorem with \eqref{eq:trajectory-label-error} and \eqref{eq:trajectory-random-design-bound} give, with \(\rho^2\) as in \eqref{eq:fixed-lower-bound-metric},
\begin{equation*}
  \E\rho^2(\widehat v^{\mathrm{traj}},v)
  \lesssim
  M^{-2\tsmooth}
  +
  M^{-2\xsmooth(1+\tsmooth)}
  +
  N^{-2\xsmooth/d}
  \lesssim
  M^{-2\tsmooth}
  +
  N^{-2\xsmooth/d},
\end{equation*}
since \(\xsmooth\ge1\).
The upper inequality in \Cref{cor:weighted-unweighted-loss-equivalence} gives
\begin{equation*}
  \sup_{\theta\in\cP_{\xsmooth,\tsmooth}^{\mathrm{traj}}(L,p_-,p_+)}
  \Etraj{\theta} \cL_P(\widehat v^{\mathrm{traj}},v)
  \lesssim
  M^{-2\tsmooth}
  +
  N^{-2\xsmooth/d}.
\end{equation*}
\end{proof}

\subsection{Trajectory lower bound}
\label{ss:trajectory-lower-bound}

In \Cref{cor:single-scale-trajectory-tv-bound}, we compare two adjacent vertices of the wavelet hypercube at a single resolution.
Bounding the total variation distance between the corresponding trajectory laws gives the spatial term in \Cref{thm:trajectory-minimax-lower-bounds}.

\begin{corollary}[Total variation between trajectory laws at a single wavelet resolution]
\label{cor:single-scale-trajectory-tv-bound}
Let \(h>0\) be sufficiently small, let \(J\ge j_0\), choose the \(D_h\asymp h^{-1}\) disjoint temporal blocks in \Cref{prop:time-localized-single-scale-hypercube}, and suppose that \(A>0\) satisfies
\begin{equation*}
  A\le a_0 h^{\tsmooth},\qquad A 2^{\xsmooth J}\le a_0,
\end{equation*}
where \(a_0>0\) is sufficiently small.
Then the hypercube parameters \(\theta^\omega=(1,v^\omega)\) defined in \Cref{prop:time-localized-single-scale-hypercube} satisfy \(\theta^\omega\in\cP_{\xsmooth,\tsmooth}^{\mathrm{comp}}(L,p_-,p_+)\) uniformly in \(\omega\), and their velocities satisfy \(\rho^2(v^\omega,v^{\omega'})\asymp A^2 h 2^{-dJ}d_H(\omega,\omega')\), as in \eqref{eq:blockwise-wavelet-velocity-separation}.
Its adjacent trajectory laws satisfy
\begin{equation*}
  \TV(\Ptraj{\theta^\omega},\Ptraj{\theta^{\omega^{(b)}}})
  \le
  1-(1-c_{\mathrm{cell}} 2^{-dJ})^N,
\end{equation*}
for every bit \(b\in\cB\).
\end{corollary}

\begin{proof}[Proof of \Cref{cor:single-scale-trajectory-tv-bound}]
The two assumed bounds are exactly \eqref{eq:blockwise-wavelet-hypercube-admissibility-scales}.
Therefore, \Cref{prop:time-localized-single-scale-hypercube} gives \(\theta^\omega\in\cP_{\xsmooth,\tsmooth}^{\mathrm{comp}}(L,p_-,p_+)\) and \eqref{eq:blockwise-wavelet-velocity-separation}.
For a bit \(b=(\ell,k)\), the two velocity fields differ only inside \(B_{J,k}^{\mathrm{cell}}\), and each cell is invariant under both flows by \Cref{lem:single-block-wavelet-flow-regularity}; hence trajectories started outside \(B_{J,k}^{\mathrm{cell}}\) coincide under the two hypotheses.
Couple the two experiments by generating both data sets from the same initial positions \(X_0^1,\ldots,X_0^N\), drawn independently from \(p_0\equiv1\), and write \(\boldsymbol X^{\omega}\) and \(\boldsymbol X^{\omega^{(b)}}\) for the resulting data sets observed on the grid under \(\theta^\omega\) and \(\theta^{\omega^{(b)}}\).
If \(X_0^r\notin B_{J,k}^{\mathrm{cell}}\) for every \(r=1,\ldots,N\), then every trajectory is the same under the two hypotheses, so \(\boldsymbol X^{\omega}=\boldsymbol X^{\omega^{(b)}}\).
Since \(\operatorname{vol}(B_{J,k}^{\mathrm{cell}})=c_{\mathrm{cell}} 2^{-dJ}\), this event has probability \((1-c_{\mathrm{cell}} 2^{-dJ})^N\), so \(\Pr\{\boldsymbol X^{\omega}\ne\boldsymbol X^{\omega^{(b)}}\}\le1-(1-c_{\mathrm{cell}} 2^{-dJ})^N\).
Under this coupling, for any measurable set \(S\) of data sets,
\begin{equation*}
  \bigl|\Pr\{\boldsymbol X^{\omega}\in S\}-\Pr\{\boldsymbol X^{\omega^{(b)}}\in S\}\bigr|
  \le
  \Pr\{\boldsymbol X^{\omega}\ne\boldsymbol X^{\omega^{(b)}}\},
\end{equation*}
since the indicators of \(\{\boldsymbol X^{\omega}\in S\}\) and \(\{\boldsymbol X^{\omega^{(b)}}\in S\}\) agree unless \(\boldsymbol X^{\omega}\ne\boldsymbol X^{\omega^{(b)}}\).
Taking the supremum over \(S\) bounds the total variation distance between \(\Ptraj{\theta^\omega}\) and \(\Ptraj{\theta^{\omega^{(b)}}}\), the laws of \(\boldsymbol X^{\omega}\) and \(\boldsymbol X^{\omega^{(b)}}\), by \(\Pr\{\boldsymbol X^{\omega}\ne\boldsymbol X^{\omega^{(b)}}\}\), which proves the claim.
\end{proof}

\section{Rate and allocation algebra}
\label{s:rate-and-allocation-algebra}

The allocation comparisons below follow from the minimax rates in \Cref{cor:common-comparison-class-rates}, inherited from \Cref{thm:snapshot_rate,thm:trajectory_rate}, whose parameter restrictions we assume throughout.
\Cref{prop:polynomial-allocation-regimes} considers a polynomial allocation \(M\asymp N^\gamma\).
In \Cref{prop:budget-optimal-allocations}, we fix a budget for the total number of recorded positions, so that \(M N\asymp B\), and optimize the allocation separately for each experiment.
Throughout this section, we compare rates at polynomial order and ignore logarithmic factors, which arise only in the snapshot rate for \(d=2\).

\begin{proposition}[Polynomial allocation regimes]
  \label{prop:polynomial-allocation-regimes}
The snapshot rate denominator from \eqref{eq:snapshot-effective-denominator} is
\(
\mathfrak d_{\mathrm{snap}}
=
2+3/\tsmooth+(d-2)_+/\xsmooth\).
Let \(M\asymp N^\gamma\) with \(\gamma>0\).
Up to a logarithmic factor when \(d=2\), the snapshot risk, as a function of \(N\), satisfies
\begin{equation*}
  \mathfrak R_{\mathrm{snap}}
  \left(
    M,N;
    \cP_{\xsmooth,\tsmooth}^{\mathrm{comp}}(L,p_-,p_+)
  \right)
  \asymp
  N^{-((2\gamma\tsmooth)\wedge(2(\gamma+1)/\mathfrak d_{\mathrm{snap}}))}.
\end{equation*}
The trajectory risk satisfies
\begin{equation*}
  \mathfrak R_{\mathrm{traj}}
  \left(
    M,N;
    \cP_{\xsmooth,\tsmooth}^{\mathrm{comp}}(L,p_-,p_+)
  \right)
  \asymp
  N^{-((2\gamma\tsmooth)\wedge(2\xsmooth/d))}.
\end{equation*}
Let
\begin{equation*}
  \gamma_1^*
  \coloneqq
  \frac1{\tsmooth\mathfrak d_{\mathrm{snap}}-1},
  \qquad
  \gamma_2^*
  \coloneqq
  \frac{\xsmooth\mathfrak d_{\mathrm{snap}}}{d}-1.
\end{equation*}
Then \(\gamma_1^*<\gamma_2^*\).
At polynomial order, the two rates coincide for \(0<\gamma\le\gamma_1^*\) and at \(\gamma=\gamma_2^*\).
The trajectory rate is faster for \(\gamma_1^*<\gamma<\gamma_2^*\), and the snapshot rate is faster for \(\gamma>\gamma_2^*\).
\end{proposition}

\begin{proof}[Proof of \Cref{prop:polynomial-allocation-regimes}]
At polynomial order, the two risks in the statement are \(N^{-e_{\mathrm{snap}}(\gamma)}\) for snapshots and \(N^{-e_{\mathrm{traj}}(\gamma)}\) for trajectories, where
\begin{equation*}
  e_{\mathrm{snap}}(\gamma)
  =
  2\gamma\tsmooth\wedge\frac{2(\gamma+1)}{\mathfrak d_{\mathrm{snap}}},
  \qquad
  e_{\mathrm{traj}}(\gamma)
  =
  2\gamma\tsmooth\wedge\frac{2\xsmooth}{d},
\end{equation*}
and a larger exponent means a faster rate.

The thresholds are the values of \(\gamma\) at which two of the three powers \(2\gamma\tsmooth\), \(2(\gamma+1)/\mathfrak d_{\mathrm{snap}}\), and \(2\xsmooth/d\) coincide:
\begin{equation*}
  \begin{aligned}
    2\gamma\tsmooth=\frac{2(\gamma+1)}{\mathfrak d_{\mathrm{snap}}}
    &\iff
    \gamma=\gamma_1^*,\\
    \frac{2(\gamma+1)}{\mathfrak d_{\mathrm{snap}}}=\frac{2\xsmooth}{d}
    &\iff
    \gamma=\gamma_2^*,\\
    2\gamma\tsmooth=\frac{2\xsmooth}{d}
    &\iff
    \gamma=\gamma_3^*\coloneqq\frac{\xsmooth}{\tsmooth d}.
  \end{aligned}
\end{equation*}

Clearing denominators shows that \(\gamma_1^*<\gamma_3^*\) is equivalent to \(\tsmooth d<\xsmooth(\tsmooth\mathfrak d_{\mathrm{snap}}-1)\), and that \(\gamma_3^*<\gamma_2^*\) is equivalent to \(\xsmooth<\xsmooth\tsmooth\mathfrak d_{\mathrm{snap}}-\tsmooth d\), which is the same inequality.
It holds because
\begin{equation*}
  \xsmooth(\tsmooth\mathfrak d_{\mathrm{snap}}-1)-\tsmooth d
  =
  \begin{cases}
    2\tsmooth\xsmooth+2\xsmooth-\tsmooth d,
      & d\le2,\\
    2(\tsmooth\xsmooth+\xsmooth-\tsmooth),
      & d>2,
  \end{cases}
  >0,
\end{equation*}
using \(\xsmooth\ge1\) and \(0<\tsmooth\le\xsmooth\).

Since \(\gamma_1^*<\gamma_3^*\), the two exponents are
\begin{equation*}
  \bigl(e_{\mathrm{snap}}(\gamma),e_{\mathrm{traj}}(\gamma)\bigr)
  =
  \begin{cases}
    \bigl(2\gamma\tsmooth,\ 2\gamma\tsmooth\bigr),
      & 0<\gamma\le\gamma_1^*,\\
    \bigl(2(\gamma+1)/\mathfrak d_{\mathrm{snap}},\ 2\gamma\tsmooth\bigr),
      & \gamma_1^*<\gamma\le\gamma_3^*,\\
    \bigl(2(\gamma+1)/\mathfrak d_{\mathrm{snap}},\ 2\xsmooth/d\bigr),
      & \gamma>\gamma_3^*.
  \end{cases}
\end{equation*}
In the first case the exponents are equal.
In the second case \(2(\gamma+1)/\mathfrak d_{\mathrm{snap}}<2\gamma\tsmooth\) because \(\gamma>\gamma_1^*\), so trajectories are faster.
In the third case, \(2(\gamma+1)/\mathfrak d_{\mathrm{snap}}\) increases in \(\gamma\) and equals \(2\xsmooth/d\) at \(\gamma=\gamma_2^*>\gamma_3^*\).
Thus trajectories are faster for \(\gamma_3^*<\gamma<\gamma_2^*\), the rates coincide at \(\gamma=\gamma_2^*\), and snapshots are faster for \(\gamma>\gamma_2^*\).
Together, the three cases give the stated comparison.
\end{proof}

\begin{proposition}[Budget-optimal allocations]
  \label{prop:budget-optimal-allocations}
Fix constants \(0<c_1<c_2<\infty\) and let \(M_0,N_0\in\mathbb N\) be large enough that \Cref{cor:common-comparison-class-rates} applies for all \(M\ge M_0\) and \(N\ge N_0\).
For a budget \(B>0\) on the total number of recorded positions, we set
\begin{equation*}
  \mathcal A(B)
  \coloneqq
  \left\{
    (M,N)\in\mathbb N^2
    \,\middle|\,
    M\ge M_0,\;
    N\ge N_0,\;
    c_1 B\le M N\le c_2 B
  \right\}.
\end{equation*}
For all sufficiently large \(B\), up to a logarithmic factor when \(d=2\), the optimal snapshot risk over \(\mathcal A(B)\) is
\begin{equation*}
  \inf_{(M,N)\in\mathcal A(B)}
  \mathfrak R_{\mathrm{snap}}
  \left(
    M,N;
    \cP_{\xsmooth,\tsmooth}^{\mathrm{comp}}(L,p_-,p_+)
  \right)
  \asymp
  B^{-2/\mathfrak d_{\mathrm{snap}}},
\end{equation*}
where \(\mathfrak d_{\mathrm{snap}}\) is the snapshot rate denominator in \eqref{eq:snapshot-effective-denominator}.
The optimal trajectory risk over \(\mathcal A(B)\) is
\begin{equation*}
  \inf_{(M,N)\in\mathcal A(B)}
  \mathfrak R_{\mathrm{traj}}
  \left(
    M,N;
    \cP_{\xsmooth,\tsmooth}^{\mathrm{comp}}(L,p_-,p_+)
  \right)
  \asymp
  B^{-2\tsmooth\xsmooth/(d\tsmooth+\xsmooth)}.
\end{equation*}
The trajectory exponent \(2\tsmooth\xsmooth/(d\tsmooth+\xsmooth)\) is strictly larger than the snapshot exponent \(2/\mathfrak d_{\mathrm{snap}}\).
Thus, when we optimize each allocation under the same budget, the risk decreases polynomially faster for trajectories than for snapshots.
\end{proposition}

\begin{proof}[Proof of \Cref{prop:budget-optimal-allocations}]
For every \((M,N)\in\mathcal A(B)\), \Cref{cor:common-comparison-class-rates} applies with \(M N\asymp B\), giving snapshot risk of order \(M^{-2\tsmooth}\vee B^{-2/\mathfrak d_{\mathrm{snap}}}\), up to a logarithm at \(d=2\).
This is at least of order \(B^{-2/\mathfrak d_{\mathrm{snap}}}\).
For any exponent \(a\in(0,1)\), taking \(M\coloneqq\lfloor B^a\rfloor\) and \(N\coloneqq\lceil c_1 B/M\rceil\) yields \(M\asymp B^a\to\infty\) and \(N\asymp B^{1-a}\to\infty\).
Since \(c_1<c_2\) and \(M=o(B)\), we have \(c_1 B\le M N<c_1 B+M\le c_2 B\) and hence \((M,N)\in\mathcal A(B)\) for all sufficiently large \(B\).
Since \(\tsmooth\mathfrak d_{\mathrm{snap}}=2\tsmooth+3+\tsmooth(d-2)_+/\xsmooth>1\), choosing \(a\coloneqq1/(\tsmooth\mathfrak d_{\mathrm{snap}})\in(0,1)\) gives a feasible allocation in \(\mathcal A(B)\) balancing \(M^{-2\tsmooth}\asymp B^{-2/\mathfrak d_{\mathrm{snap}}}\), proving the snapshot claim.

For allocations \((M,N)\in\mathcal A(B)\), the trajectory rate and \(N\asymp B/M\) give
\begin{equation*}
  \mathfrak R_{\mathrm{traj}}
  \left(
    M,N;
    \cP_{\xsmooth,\tsmooth}^{\mathrm{comp}}(L,p_-,p_+)
  \right)
  \asymp
  M^{-2\tsmooth}
  \vee
  \left(\frac{M}{B}\right)^{2\xsmooth/d}.
\end{equation*}
The first term decreases and the second increases in \(M\), so the maximum is minimized, up to constants, where the two terms are equal.
This happens at \(M=\lfloor B^a\rfloor\) and \(N=\lceil c_1 B/M\rceil\) with \(a=\xsmooth/(d\tsmooth+\xsmooth)\in(0,1)\), which lies in \(\mathcal A(B)\) for all sufficiently large \(B\) by the construction above and makes both terms of order \(B^{-2\tsmooth\xsmooth/(d\tsmooth+\xsmooth)}\).
This proves the trajectory claim.

Finally, clearing denominators gives
\begin{equation*}
  \frac{2\tsmooth\xsmooth}{d\tsmooth+\xsmooth}>\frac{2}{\mathfrak d_{\mathrm{snap}}}
  \iff
  \xsmooth(\tsmooth\mathfrak d_{\mathrm{snap}}-1)-\tsmooth d>0,
\end{equation*}
and the right-hand inequality is established in the proof of \Cref{prop:polynomial-allocation-regimes}.
\end{proof}

\section{Implementation details and simulation study}
\label{s:numerical-cv-details}

We specify the estimator and cross-validation procedure used in \Cref{s:implementation}.
\Cref{ss:estimator-implementation} describes how we implement the quadratic estimator.
In \Cref{ss:cv-procedure}, we use cross-validation based on moment smoothing to select its tuning parameters and examine how well the validation score tracks the population criterion.
\Cref{ss:simulation-study} describes the simulation study.

\subsection{Estimator implementation}
\label{ss:estimator-implementation}

For the potential, we use tensor products of cosines to form an \({\dot H^1}\)-orthonormal basis \(\boldsymbol\psi_J^{\cos}\), defined by
\begin{equation*}
 \psi_k^{\cos}(x)\coloneqq\frac{2^{\abs{\{j\,|\,k_j>0\}}/2}}{\pi\|k\|_2}\prod_{j=1}^d\cos(\pi k_jx_j),
 \qquad
 \boldsymbol\psi_J^{\cos}\coloneqq(\psi_k^{\cos})_{k\in\mathbb N_0^d,\,0<\|k\|_2\leq J}.
\end{equation*}
The cutoff \(J \le J_{\max}\) is a tuning parameter later selected by cross-validation, and we write \(\boldsymbol\psi^{\cos} =\boldsymbol\psi_{J_{\max}}^{\cos}\).
The basis functions have analytic gradients and yield velocity fields satisfying the no-flux boundary condition.

Taking expectations of the basis functions under each marginal gives the moment curve
\begin{equation}
  \mathbf m_t\coloneqq P_t[\boldsymbol\psi^{\cos}],
  \label{eq:moment-curve}
\end{equation}
which we estimate by local quadratic regression in time with bandwidth \(h\) and tricube kernel
\begin{equation}
  \label{eq:tricube-kernel}
  K_{\mathrm{tri}}(u) = \frac{70}{81}(1 - |u|^3)^3 \vone\{|u|<1\}.
\end{equation}
Explicitly, for \(\mathbf y\in\R^M\), we set
\begin{equation}
 \widehat{\mathbf a}(t;h,\mathbf y)
 \coloneqq
 \argmin_{\mathbf a\in\R^3}
 \sum_{i=1}^MK_{\mathrm{tri}}\!\left(\frac{\tau_i-t}{h}\right)
 \bigg[y_i-a_0-a_1\frac{\tau_i-t}{h}-a_2\bigg(\frac{\tau_i-t}{h}\bigg)^2\bigg]^2.
 \label{eq:local-quadratic-weights}
\end{equation}
The fitted intercept \(\widehat a_0(t;h,\mathbf y)\) is linear in \(\mathbf y\), and we write \(w_i(t;h)\) for its \(i\)th coefficient, so that
\begin{equation}
  \widehat a_0(t;h,\mathbf y)=\sum_{i=1}^M w_i(t;h)\,y_i.
  \label{eq:local-quadratic-weight-coefficients}
\end{equation}
The tricube kernel \eqref{eq:tricube-kernel} is supported on \(|u|<1\).
On the uniform grid \(\tau_i=(i-1)/(M-1)\), full rank of the local quadratic design \eqref{eq:local-quadratic-weights} at the endpoints \(\tau_1=0\) and \(\tau_M=1\) requires \(h>2/(M-1)\).
For each bandwidth, we use a singular value decomposition at every evaluation time to check that the weighted design matrix has rank \(3\) and that its Gram matrix has condition number at most \(10^6\).
If either condition fails at any time, we discard the bandwidth.
We do not increase it at the boundary, use a pseudoinverse, or substitute another fitting procedure.
The smoothed empirical measure is then \(\widehat P_t^h=\sum_{i=1}^M w_i(t;h)\widehat P_{\tau_i}\), of the same form as \eqref{eq:main-smoothed-empirical-marginals}, where \(\widehat P_{\tau_i}\) is the empirical measure of the observations at \(\tau_i\).
For the potential we take \(\widehat\varphi_t=\widehat{\mathbf c}_t^\top\boldsymbol\psi^{\cos}\), and for numerical stability, we employ ridge regularization with parameter \(\lambda\).
For a candidate \((h,J,\lambda)\), the cutoff \(J\) restricts the system to the coordinates of \(\boldsymbol\psi^{\cos}\) with \(\|k\|_2\le J\).
The penalized empirical criterion is
\begin{equation*}
  \widehat{\cQ}_t({\mathbf c}_t) + \frac{\lambda}{2} \|{\mathbf c}_t\|_2^2
  =
  \frac12 {\mathbf c}_t^\top (\widehat{\bG}_t + \lambda\bI) {\mathbf c}_t - {\mathbf c}_t^\top \widehat{\mathbf g}_t,
\end{equation*}
where \(\widehat{\bG}_t\) is the empirical Gram matrix of the gradients and \(\widehat{\mathbf g}_t\) is the moment vector in \eqref{eq:main-empirical-quadratic-coefficients}.
We use the local quadratic weights \(w_i(t;h)\) in place of the weights of \Cref{lem:local-polynomial-smoothing-weights} and \(\boldsymbol\psi^{\cos}\) in place of \(\boldsymbol{\psi}_J\).
We obtain the coefficient path by solving its stationarity equation
\begin{equation}
  (\widehat{\bG}_t+\lambda\bI)\widehat{\mathbf c}_t=\widehat{\mathbf g}_t,
  \label{eq:ridge-coefficient-path}
\end{equation}
with the entries of \(\widehat{\mathbf c}_t\) corresponding to \(\|k\|_2>J\) set to zero.

The local quadratic fit can assign negative weights, so \(\widehat{\bG}_t\) need not be positive semidefinite.
We check the system at the observation times \(\tau_1,\ldots,\tau_M\) and on a uniform grid of \(\max(129,2M-1)\) validation points on \([0,1]\).
We include all nodes of the eight-point Gauss--Legendre rule used in \eqref{eq:numerical-smoothed-validation}.
At each of these times we symmetrize \(\widehat{\bG}_t+\lambda\bI\) and require both \(\lambda_{\min}(\widehat{\bG}_t+\lambda\bI)>0\) and \(\lambda_{\max}(\widehat{\bG}_t+\lambda\bI)/\lambda_{\min}(\widehat{\bG}_t+\lambda\bI)\le10^6\).
We call a candidate \((h,J,\lambda)\) eligible if it passes the design and eigenvalue checks at each of these times in every outer fold.
We use the same checks when refitting, with no fallback.
In all \(640\) runs, the selected candidate passed these checks.

\subsection{Cross-validation procedure}
\label{ss:cv-procedure}

\subsubsection{Validation score and selection}
\label{sss:validation-score}

\begin{figure}[t]
  \centering
  \resizebox{0.95\linewidth}{!}{\begingroup%
\definecolor{cvink}{RGB}{35,55,59}%
\definecolor{cvsoftgray}{RGB}{112,120,123}%
\definecolor{cvaccent}{RGB}{192,97,106}%
\begin{tikzpicture}[
  x=1cm,y=1cm,scale=0.92,transform shape,
  every node/.style={text=cvink},
  box/.style={draw=cvink,rounded corners=2pt,line width=0.7pt,align=center,font=\footnotesize,inner sep=4pt},
  arr/.style={-{Latex[length=2mm]},line width=0.7pt,color=cvink},
  cell/.style={draw=cvink,line width=0.7pt},
  lab/.style={font=\scriptsize,color=cvsoftgray!80!black}
]
  \filldraw[cell,fill=cvsoftgray!12] (0,3.0) rectangle (4.2,4.0);
  \filldraw[cell,fill=cvsoftgray!24] (4.2,3.0) rectangle (7.0,4.0);
  \filldraw[cell,fill=cvaccent!10] (7.0,3.0) rectangle (12.2,4.0);
  \node[font=\footnotesize,align=center] at (2.1,3.5) {\([-f,-g]\)\\[-1pt]{\scriptsize inner training}};
  \node[font=\footnotesize,align=center] at (5.6,3.5) {\([-f,g]\)\\[-1pt]{\scriptsize inner validation}};
  \node[font=\footnotesize] at (9.6,3.5) {\([f]\)};
  \draw[decorate,decoration={brace,amplitude=4pt},color=cvsoftgray!80!black] (0.02,4.04) -- (6.98,4.04)
    node[midway,above=3pt,font=\footnotesize,color=cvink] {\([-f]\): outer training};
  \draw[decorate,decoration={brace,amplitude=4pt},color=cvsoftgray!80!black] (7.02,4.04) -- (12.18,4.04)
    node[midway,above=3pt,font=\footnotesize,color=cvink] {\([f]\): outer validation};

  \node[box,text width=5.5cm,fill=cvsoftgray!12] (stage1) at (3.25,1.45)
    {\textbf{Stage 1 Cross-validation}
    \mbox{\scriptsize \(b^{[f]}=\operatorname*{argmin}_{b}\widehat R_M^{[f]}(b)\) in \eqref{eq:numerical-moment-prediction}}};
  \node[box,text width=5.5cm,minimum height=0.95cm] (fit) at (3.25,-0.1)
    {Fit estimators \(\widehat{\mathbf c}^{[-f]}_{\vartheta}\) using training data from \([-f]\) for all \(\vartheta=(h,J,\lambda)\)};
  \node[box,text width=4.7cm,minimum height=2.0cm,fill=cvaccent!10] (score) at (9.6,0.7)
    {\textcolor{cvaccent}{\textbf{Stage 2 Cross-validation}}\\ $\widehat\vartheta=\operatorname*{argmin}_\vartheta\sum_f\widehat\cL^{[f]}(\vartheta)$ in \eqref{eq:numerical-smoothed-validation}};

  \draw[arr] (2.1,3.0) -- node[right,lab]{predictor} (2.1,0|-stage1.north);
  \draw[arr] (5.6,3.0) -- node[right,lab]{target} (5.6,0|-stage1.north);
  \draw[arr] (9.6,3.0) -- node[right,lab]{validation} (score.north);
  \draw[arr] (0,3.4) -| (-0.5,-0.1) -- (fit.west);
  \node[lab,rotate=90,anchor=south] at (-0.5,1.5) {all of \([-f]\)};
  \draw[arr] (stage1.east) -- node[above,lab]{\(b^{[f]}\)} (stage1.east-|score.west);
  \draw[arr] (fit.east) -- node[above,lab]{\(\widehat{\mathbf c}^{[-f]}_{\vartheta}\)} (fit.east-|score.west);
\end{tikzpicture}%
\endgroup%
}
  \caption{Schematic of the two-stage cross-validation procedure.
  Observations are split at each observation time.
  Within each outer (stage~2) training fold, an inner (stage~1) cross-validation selects the moment-smoothing bandwidth \(b^{[f]}\).
  With \(b^{[f]}\) held fixed, the velocity candidates \(\vartheta=(h,J,\lambda)\) are compared on the outer validation fold.
  The selected candidate is refitted on all observations.}
  \label{fig:two-stage-cv}
\end{figure}
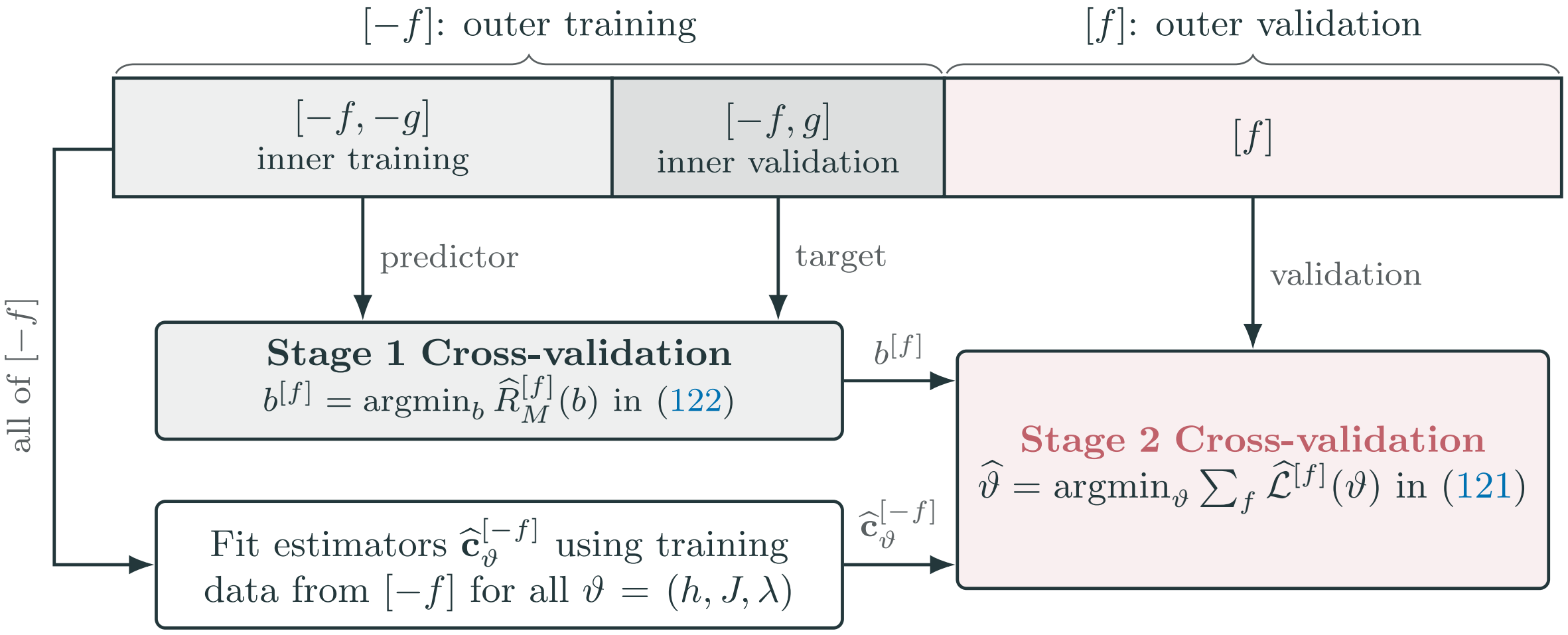

We select the three tuning parameters \(h\), \(J\), and \(\lambda\) by cross-validation.
Recall that the quadratic variational criterion for a candidate potential \(\psi_t=\mathbf c_t^\top\boldsymbol\psi^{\cos}\) is
\begin{equation*}
 \cQ_t(\psi_t)
 =\frac12\mathbf c_t^\top \bG_t\mathbf c_t
 -\mathbf c_t^\top\partial_t\mathbf m_t,
 \qquad
 \bG_t=P_t[\nabla\boldsymbol\psi^{\cos}\nabla{\boldsymbol\psi^{\cos}}^\top].
\end{equation*}
The validation score approximates the integrated criterion \(\int_0^1\cQ_t(\psi_t)\,dt\).
Cross-validation runs on two nested levels of folds, outer and inner, as summarized in \Cref{fig:two-stage-cv}.

In each outer fold, we evaluate the velocity candidates \(\vartheta=(h,J,\lambda)\) on the validation data.
For outer fold \(f\), let \(\widehat P_{\tau_i}^{[-f]}\) and \(\widehat P_{\tau_i}^{[f]}\) be the empirical measures of the training and validation groups at time \(\tau_i\).
For an eligible candidate \(\vartheta=(h,J,\lambda)\), let \(\widehat{\mathbf c}_{t,\vartheta}^{[-f]}\) be the coefficient path \eqref{eq:ridge-coefficient-path} computed with \(\widehat P_{\tau_i}^{[-f]}\) in place of \(\widehat P_{\tau_i}\).
On the validation side, we write
\begin{equation*}
 \widehat{\bG}_i^{[f]}
 \coloneqq
 \widehat P_{\tau_i}^{[f]}[\nabla\boldsymbol\psi^{\cos}\nabla{\boldsymbol\psi^{\cos}}^\top],
 \qquad
 \widehat{\mathbf m}_i^{[f]}
 \coloneqq
 \widehat P_{\tau_i}^{[f]}[\boldsymbol\psi^{\cos}]
\end{equation*}
for the Gram matrices of the gradients and the moments of the potentials computed from the raw validation data.
A natural way to approximate the integrated quadratic criterion on the validation set is to replace \(\bG_t\) by \(\widehat{\bG}^{[f]}(t)\), which interpolates \(\widehat{\bG}_i^{[f]}\) linearly in \(t\).
We can also replace \(\partial_t\mathbf m_t\) on \([\tau_i,\tau_{i+1}]\) by the finite difference \((\widehat{\mathbf m}_{i+1}^{[f]}-\widehat{\mathbf m}_i^{[f]})/(\tau_{i+1}-\tau_i)\) of the raw validation moments.

While pointwise differencing \((\widehat{\mathbf m}_{i+1}^{[f]}-\widehat{\mathbf m}_i^{[f]})/(\tau_{i+1}-\tau_i)\) amplifies noise by \((\tau_{i+1}-\tau_i)^{-1}\), that factor cancels upon integration against a fitted path \(\mathbf c_t\coloneqq\widehat{\mathbf c}_{t,\vartheta}^{[-f]}\).
Writing \(\mathbf a_i\coloneqq(\tau_{i+1}-\tau_i)^{-1}\int_{\tau_i}^{\tau_{i+1}}\mathbf c_t\,dt\), we apply summation by parts to obtain
\begin{equation*}
  -\sum_{i=1}^{M-1}\int_{\tau_i}^{\tau_{i+1}}
  \mathbf c_t^\top
  \frac{\widehat{\mathbf m}_{i+1}^{[f]}-\widehat{\mathbf m}_i^{[f]}}{\tau_{i+1}-\tau_i}\,dt
  =
  \mathbf a_1^\top\widehat{\mathbf m}_1^{[f]}
  +\sum_{i=2}^{M-1}(\mathbf a_i-\mathbf a_{i-1})^\top\widehat{\mathbf m}_i^{[f]}
  -\mathbf a_{M-1}^\top\widehat{\mathbf m}_M^{[f]},
\end{equation*}
so variability in the integrated score stems from the unaveraged endpoint moments \(\widehat{\mathbf m}_1^{[f]}\), \(\widehat{\mathbf m}_M^{[f]}\) and interior jumps \(\mathbf a_i-\mathbf a_{i-1}\) when \(\mathbf c_t\) varies rapidly in time.
We therefore difference the smoothed curve \(\widehat{\mathbf m}_b^{[f]}\coloneqq\mathbf S_b\widehat{\mathbf m}^{[f]}\), where \(\widehat{\mathbf m}^{[f]}\) stacks the rows \(\widehat{\mathbf m}_i^{[f]}\) and \(\mathbf S_b\) is the local quadratic smoother in time with bandwidth \(b\) constructed in \Cref{sss:moment-smoothing}.
In \Cref{sss:validation-score-analysis}, \Cref{fig:ellipse-validation-criterion-bias-variance} illustrates on a representative ellipse dataset that this smoothing lowers the variance of the validation score by more than an order of magnitude, at a far smaller cost in squared bias.

As detailed in \Cref{sss:moment-smoothing}, we choose the bandwidth \(b^{[f]}\) by cross-validation within the outer training fold.
We split this fold into inner training and validation folds to avoid reusing the observations that score the velocity candidates.
The validation score of outer fold \(f\) is then
\begin{equation}
 \widehat\cL^{[f]}(\vartheta)
 \coloneqq
 \sum_{i=1}^{M-1}\int_{\tau_i}^{\tau_{i+1}}
 \left[
  \frac12\bigl(\widehat{\mathbf c}_{t,\vartheta}^{[-f]}\bigr)^\top
  \widehat{\bG}^{[f]}(t)
  \widehat{\mathbf c}_{t,\vartheta}^{[-f]}
  -\bigl(\widehat{\mathbf c}_{t,\vartheta}^{[-f]}\bigr)^\top
  \frac{\widehat{\mathbf m}_{i+1,b^{[f]}}^{[f]}-\widehat{\mathbf m}_{i,b^{[f]}}^{[f]}}
  {\tau_{i+1}-\tau_i}
 \right]dt.
 \label{eq:numerical-smoothed-validation}
\end{equation}
We evaluate this by eight-point Gauss--Legendre quadrature, splitting \([0,1]\) at the points \(\tau_i\) and \(\tau_i\pm h\), where the integrand is not smooth.
With \(F_{\mathrm{out}}\) outer folds, the resulting cross-validation score is \(\widehat\cL(\vartheta)\coloneqq F_{\mathrm{out}}^{-1}\sum_{f=1}^{F_{\mathrm{out}}}\widehat\cL^{[f]}(\vartheta)\); with \(\mathbf S_{b^{[f]}}\) fixed in each outer fold, \(\widehat\cL(\vartheta)\) depends on the velocity candidate alone.
The selected candidate minimizes \(\widehat\cL(\vartheta)\) over the candidate grid, and is refit on all \(M N\) observations.

\subsubsection{Moment smoothing and inner bandwidth selection}
\label{sss:moment-smoothing}

We now construct the temporal smoother applied to the moment curve \(\widehat{\mathbf m}^{[f]}\) in \eqref{eq:numerical-smoothed-validation}.
The smoother reuses the weights \(w_i\) from \eqref{eq:local-quadratic-weight-coefficients}, evaluated at the observation times and at bandwidth \(b\) separately from \(h\).
For \(b>0\), let \(\mathbf S_b\in\R^{M\times M}\) be the matrix with entries \((\mathbf S_b)_{ii'}\coloneqq w_{i'}(\tau_i;b)\), so that \(\mathbf S_b\mathbf y\) smooths each column of a moment array \(\mathbf y\) with \(M\) rows in time: the \(i\)th row of \(\mathbf S_b\mathbf y\) is the local quadratic estimate at \(\tau_i\) from all rows of \(\mathbf y\).
We consider \(b\) in a finite grid \(\cH\) containing \(0\), with \(\mathbf S_0=\bI\).
For each positive \(b\in\cH\), we check that the design has full rank at \(\tau_1,\ldots,\tau_M\), which requires \(b>2/(M-1)\), and that its Gram matrix has condition number at most \(10^6\).
We discard any bandwidth that fails either check.
We denote the set of eligible bandwidths by \(\cH_{\mathrm{elig}}\), including \(b=0\), which corresponds to no smoothing.

We write \(F_{\mathrm{in}}\) for the number of inner folds.
For outer fold \(f\), we split the outer training set into inner folds \(g=1,\ldots,F_{\mathrm{in}}\), and write \(\widehat{\mathbf m}^{[-f,-g]}\) and \(\widehat{\mathbf m}^{[-f,g]}\) for the arrays with rows \(\widehat P_{\tau_i}[\boldsymbol\psi^{\cos}]\) formed from the training and validation observations of inner fold \(g\).
Each outer fold keeps \(\tfrac{F_{\mathrm{out}}-1}{F_{\mathrm{out}}}N\) of the \(N\) observations at each time for training, so each inner fold builds its predictor from \(\tfrac{(F_{\mathrm{in}}-1)(F_{\mathrm{out}}-1)}{F_{\mathrm{in}}F_{\mathrm{out}}}N\) observations and its target from \(\tfrac{F_{\mathrm{out}}-1}{F_{\mathrm{in}}F_{\mathrm{out}}}N\).
We take the moment-smoothing bandwidth for outer fold \(f\) to be
\begin{equation}
 b^{[f]}
 \coloneqq
 \argmin_{b\in\cH_{\mathrm{elig}}}\widehat R_M^{[f]}(b),
 \qquad
 \widehat R_M^{[f]}(b)
 \coloneqq
 \frac{1}{F_{\mathrm{in}}}\sum_{g=1}^{F_{\mathrm{in}}}
 \left\|\mathbf S_b\widehat{\mathbf m}^{[-f,-g]}-\widehat{\mathbf m}^{[-f,g]}\right\|_F^2,
 \label{eq:numerical-moment-prediction}
\end{equation}
breaking exact ties toward larger \(b\).
The inner validation moments \(\widehat{\mathbf m}^{[-f,g]}\) are independent of the inner training moments \(\widehat{\mathbf m}^{[-f,-g]}\) and have rows with expectations \(\mathbf m_{\tau_i}\).
The contribution of the validation noise to the expected score is therefore independent of \(b\).
In expectation, \eqref{eq:numerical-moment-prediction} thus targets the bandwidth that minimizes the mean squared error \(\E\|\mathbf S_b\widehat{\mathbf m}^{[-f,-g]}-\mathbf m\|_F^2\) of the smoothed moments on the time grid.
When \(F_{\mathrm{out}}=F_{\mathrm{in}}=4\), the inner folds apply \(\mathbf S_b\) to moments computed from \(9N/16\) training observations per time.
The outer validation moments \(\widehat{\mathbf m}^{[f]}\) use \(N/4\) observations per time.

\subsubsection{Diagnostics of the validation score}
\label{sss:validation-score-analysis}

With access to the exact marginal laws \(P_t\), one could select the tuning parameters with the population cross-validation score
\begin{equation}
 \cL^{\mathrm{pop}}(\vartheta)
 \coloneqq
 \frac1{F_{\mathrm{out}}}\sum_{f=1}^{F_{\mathrm{out}}}\int_0^1
 \cQ_t\!\left((\widehat{\mathbf c}_{t,\vartheta}^{[-f]})^\top\boldsymbol\psi^{\cos}\right)dt.
 \label{eq:population-cv-score}
\end{equation}
The selection rule of \Cref{sss:validation-score} works well when the fold-averaged score \(\widehat\cL(\vartheta)\) is close to \(\cL^{\mathrm{pop}}(\vartheta)\).
We check this agreement as a function of the smoothing bandwidth \(b\) on one representative sample of the ellipse example \eqref{eq:ellipse-toy}, with \(M=64\) and \(N=128\).

\begin{figure}[ht!]
\centering
\includegraphics[width=0.9\textwidth]{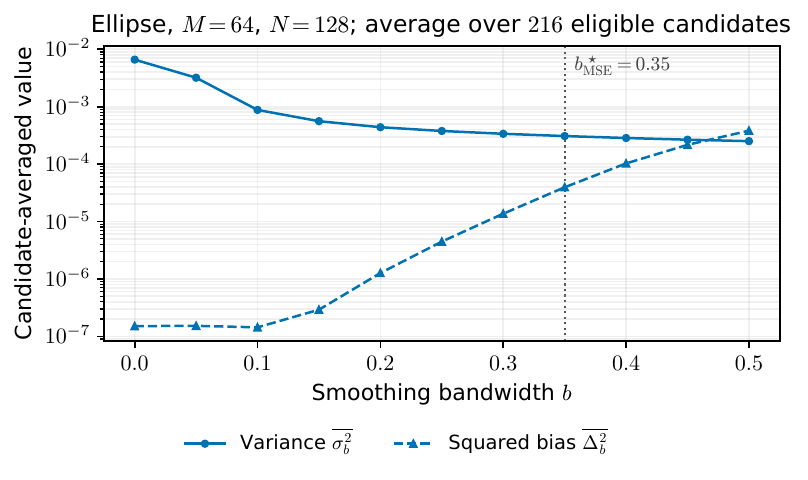}
\caption{Variance \(\overline{\sigma_b^2}\) and squared bias \(\overline{\Delta_b^2}\) of the score on fresh validation data \(F_{\mathrm{out}}^{-1}\sum_{f=1}^{F_{\mathrm{out}}}\widehat\cL_b^{[f]}(\vartheta)\) relative to \(\cL^{\mathrm{pop}}(\vartheta)\), averaged over \(\vartheta\in\Theta_{\mathrm{val}}\), for a representative ellipse dataset with \(M=64\) and \(N=128\).
The point \(b=0\) is the raw validation score, while positive \(b\) smooths the curve of validation moments.
The vertical dotted line marks \(b_{\mathrm{MSE}}^\star=0.35\), which minimizes \(\overline{\sigma_b^2}+\overline{\Delta_b^2}\) over the displayed grid.
For this dataset, inner cross-validation based on moment prediction selects \((b^{[f]})_{f=1}^4=(0.30,0.35,0.35,0.35)\) across the four outer folds.}
\label{fig:ellipse-validation-criterion-bias-variance}
\end{figure}

Let \(\widehat\cL_b^{[f]}(\vartheta)\) be \eqref{eq:numerical-smoothed-validation} with a general bandwidth \(b\) in place of \(b^{[f]}\), evaluated on a fresh validation group of \(N/F_{\mathrm{out}}\) observations per time with the fitted paths \(\widehat{\mathbf c}_{t,\vartheta}^{[-f]}\) held fixed.
Let \(\sigma_b^2(\vartheta)\) and \(\Delta_b(\vartheta)\) be the variance and bias of \(F_{\mathrm{out}}^{-1}\sum_{f=1}^{F_{\mathrm{out}}}\widehat\cL_b^{[f]}(\vartheta)\) as an estimate of \(\cL^{\mathrm{pop}}(\vartheta)\).
We compute \(\sigma_b^2(\vartheta)\) and \(\Delta_b(\vartheta)\) from the exact ellipse law by numerical integration with product Gauss--Legendre quadrature.
Let \(\Theta_{\mathrm{val}}\) be the set of eligible candidates as defined in \Cref{ss:estimator-implementation}.
For the \(250\)-point grid in \Cref{ss:simulation-study}, we have \(|\Theta_{\mathrm{val}}|=216\).
The candidate averages
\begin{equation*}
 \overline{\sigma_b^2}
 \coloneqq
 \frac{1}{|\Theta_{\mathrm{val}}|}\sum_{\vartheta\in\Theta_{\mathrm{val}}}\sigma_b^2(\vartheta),
 \qquad
 \overline{\Delta_b^2}
 \coloneqq
 \frac{1}{|\Theta_{\mathrm{val}}|}\sum_{\vartheta\in\Theta_{\mathrm{val}}}\Delta_b^2(\vartheta)
\end{equation*}
are plotted in \Cref{fig:ellipse-validation-criterion-bias-variance} against the moment-smoothing bandwidth \(b\), with \(b=0\) giving the raw score.
Smoothing reduces the candidate-averaged mean squared error \(\overline{\sigma_b^2}+\overline{\Delta_b^2}\) from \(6.59\times10^{-3}\) at \(b=0\) to its minimum \(3.47\times10^{-4}\) at \(b=0.35\), an approximately \(19\)-fold reduction, mainly by lowering the variance of the score.
Inner cross-validation based on moment prediction selects \((b^{[f]})_{f=1}^4=(0.30,0.35,0.35,0.35)\) across the four outer folds.
These values are close to the minimizer, suggesting that the selected bandwidths allow the validation score to track \(\cL^{\mathrm{pop}}\) closely.

\subsection{Simulation study}
\label{ss:simulation-study}

We now describe the distributions in the simulation study, the grids of tuning parameters, and how we evaluate the estimator.
We study four density curves on \([0,1]^2\), each named after its motion: S-shaped, ellipse, split/rejoin, and changing variance.
We write \(q_{\mu,\sigma}\) for the density of the Gaussian distribution with mean \(\mu\) and variance \(\sigma^2\), truncated and normalized on \([0,1]\).
The S-shaped and ellipse examples have densities \(p_t(x)=\prod_{j=1}^2q_{\mu_j(t),0.20}(x_j)\), with location parameters
\begin{align}
  \mu^{\text{S-shaped}}(t)&=\left(0.35+0.30t,\ 0.50+0.10\frac{\tanh(4(t-1/2))}{\tanh(2)}\right),\notag\\
  \mu^{\text{ellipse}}(t)&=\left(0.50+0.15\cos(2\pi t),\ 0.50+0.10\sin(2\pi t)\right).
  \label{eq:ellipse-toy}
\end{align}
For split/rejoin, we use
\begin{equation*}
 \begin{aligned}
 p_t^{\text{split/rejoin}}(x)
 &=\frac{q_{0.5-a(t),0.20}(x_1)+q_{0.5+a(t),0.20}(x_1)}2\,q_{0.5,0.20}(x_2),\\
 a(t)&=0.25\sin^2(\pi t).
 \end{aligned}
\end{equation*}
For changing variance, we use \(p_t(x)=\prod_{j=1}^2q_{0.5,\sigma_j(t)}(x_j)\), where
\begin{equation*}
 (\sigma_1(t),\sigma_2(t))=(0.20 + 0.05\sin(2\pi t), 0.20 + 0.05\cos(2\pi t)).
\end{equation*}
The location and scale parameters above refer to the underlying untruncated Gaussian components.
Let \(\mathcal F_{t,j}\) and \(p_{t,j}\) be the cumulative distribution function and density of the \(j\)th truncated and normalized marginal; the tangent velocity is then \(v_{t,j}(x)=-\partial_t\mathcal F_{t,j}(x_j)/p_{t,j}(x_j)\).
This field is separable for each coordinate and is a gradient of a potential.
It also satisfies the no-flux boundary condition \((p_tv_t)\cdot\nu=0\) on \(\partial[0,1]^2\): the \(j\)th component of the flux is \(p_t(x)v_{t,j}(x)=-\partial_t\mathcal F_{t,j}(x_j)\prod_{k\neq j}p_{t,k}(x_k)\), and normalizing each marginal on \([0,1]\) fixes \(\mathcal F_{t,j}(0)=0\) and \(\mathcal F_{t,j}(1)=1\) for every \(t\), so \(\partial_t\mathcal F_{t,j}\) vanishes at \(x_j\in\{0,1\}\).

For all four examples and every sample size, we use \(F_{\mathrm{out}}=F_{\mathrm{in}}=4\) outer and inner folds, the moment-smoothing grid \(\cH=\{0,0.05,0.10,\ldots,0.50\}\), and the same tuning-parameter grid
\begin{align*}
  h&\in\{0.05,0.10,\ldots,0.50\},\\
  J&\in\{1,2,3,4,5\},\\
  \lambda&\in\{0,10^{-4},10^{-3},10^{-2},10^{-1}\}.
\end{align*}
Candidates that are not eligible in the sense of \Cref{ss:estimator-implementation} are excluded, as are positive \(b\in\cH\) failing the design check in \Cref{sss:moment-smoothing}; for example, at \(M=8\) the bandwidths \(0.05\) through \(0.25\) are excluded.
At \(M\in\{8,16\}\), the sample sizes are \(128\), \(256\), \(512\), \(1024\), and \(2048\).
At each \(N\in\{128,256\}\), the numbers of observation times are \(8\), \(16\), \(32\), \(64\), and \(128\).
For each of the four examples, we generate \(10\) independent datasets at each of the \(16\) distinct pairs \((M,N)\), giving \(640\) independent datasets in all.
We compute the integrated \(L^2(P_t)\) error of the estimated velocity by tensor product of Gauss--Legendre quadrature in space and time.

\begin{figure}[p]
 \centering
 \includegraphics[width=\textwidth]{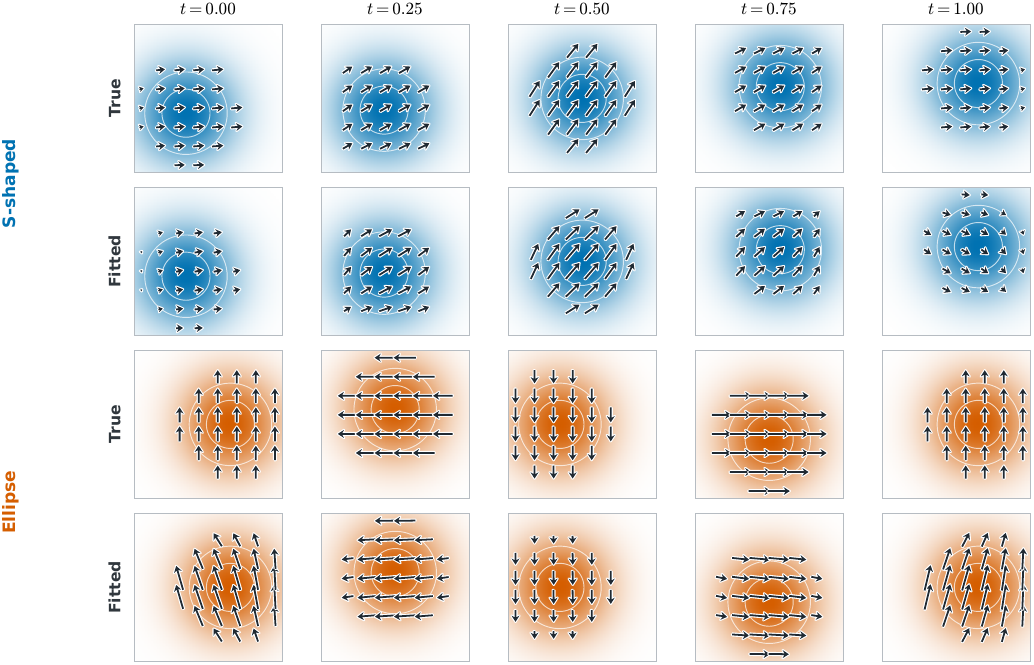}
 \caption{Exact and fitted velocity fields for the S-shaped and ellipse toys at five equally spaced times \(t\in\{0,0.25,0.5,0.75,1\}\), with \(M=64\), \(N=128\), and seed \(3001\).
 For each example, the upper row shows the exact tangent velocity field and the lower row shows the quadratic estimate.
 After selecting the tuning parameters by cross-validation as in \Cref{ss:cv-procedure}, we refit the estimator on all \(M N\) observations.
 The shading gives the exact density for spatial reference.
 Within each example, the arrows for the exact and fitted fields use the same scale.}
 \label{fig:toy-velocity-comparison-translation}
\end{figure}

\begin{figure}[p]
 \centering
 \includegraphics[width=\textwidth]{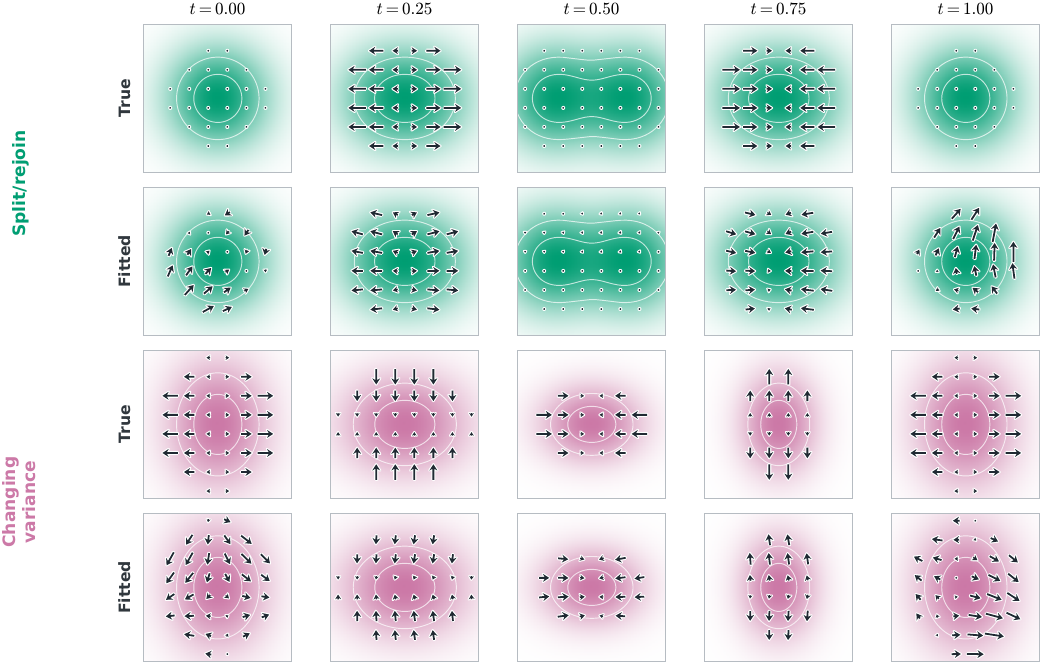}
 \caption{Exact and fitted velocity fields for the split/rejoin and changing-variance toys at five equally spaced times \(t\in\{0,0.25,0.5,0.75,1\}\), with \(M=64\), \(N=128\), and seed \(3001\).
 For each example, the upper row shows the exact tangent velocity field and the lower row shows the quadratic estimate.
 After selecting the tuning parameters by cross-validation as in \Cref{ss:cv-procedure}, we refit the estimator on all \(M N\) observations.
 The shading gives the exact density for spatial reference.
 Within each example, the arrows for the exact and fitted fields use the same scale.}
 \label{fig:toy-velocity-comparison-deformation}
\end{figure}

\Cref{fig:snapshot-mn-error-tendencies} shows how the mean integrated \(L^2(P_t)\) error of the estimator tuned by two-stage cross-validation varies with the sampling design.
In all four examples, the error generally decreases as \(M\) increases at each \(N\in\{128,256\}\).
Increasing \(N\) at fixed \(M\in\{8,16\}\) also tends to reduce the error, although the gain from increasing \(N\) depends on the temporal resolution.
\Cref{fig:toy-velocity-comparison-translation,fig:toy-velocity-comparison-deformation} illustrate the fitted velocity fields for one dataset with \(M=64\) and \(N=128\).

\end{document}